\documentclass[11pt,reqno]{amsart}
\usepackage[T1]{fontenc}

\rmfamily{\fontsize{12pt}{\baselineskip}\selectfont}
\usepackage{amsmath,amssymb,mathtools,mathrsfs}
\usepackage{needspace}
\usepackage[hidelinks]{hyperref}
\numberwithin{equation}{section}
\newtheorem{proposition}{Proposition}[section]
\newtheorem{lemma}{Lemma}[section]
\newtheorem{theorem}{Theorem}[section]
\newcommand{\R}{\mathbb R}
\newcommand{\dd}{\,\mathrm d}

\allowdisplaybreaks[2]
\newcommand{\proofstep}[1]{\par\noindent\textbf{Step~#1.}\enspace\ignorespaces}
\newcommand{\proofcase}[1]{\par\noindent\textbf{Case~\MakeUppercase{\romannumeral #1\relax}.}\enspace\ignorespaces}
\title[Blowdown multiplicity for the Allen--Cahn equation]{Finite Morse index solutions of the Allen--Cahn equation II: Blowdown multiplicity}

\author[C. Gui]{Changfeng Gui}
\address{Department of Mathematics, University of Macau, Taipa,
	Macau SAR 519000, China.}
\email{changfenggui@um.edu.mo}

\author[J. Jin]{Jiaming Jin}
\address{School of Mathematics and Computer Sciences,
	Nanchang University, Nanchang 330031, China.}
\email{jinjiaming@ncu.edu.cn}

\author[Y. Liu]{Yong Liu}
\address{School of Mathematics and Statistics, Beijing Technology and Business University, Beijing,
	China.}
\email{yliumath@btbu.edu.cn}

\author[K. Wang]{Kelei Wang}
\address{School of Mathematics and Statistics, Wuhan University, Wuhan, China.}
\email{wangkelei@whu.edu.cn}

\author[J. Wei]{Juncheng Wei}
\address{Department of Mathematics, The Chinese University of Hong Kong, Shatin, New Territories,
	Hong Kong.}
\email{wei@math.cuhk.edu.hk}

\author[M. Zhao]{Mingfeng Zhao}
\address{School of Mathematics, Southwestern University of Finance
	and Economics, Chengdu 611130, China.}
\email{mingfengzhao@swufe.edu.cn}

\begin{document}
\begin{abstract}
For $k\geq2$, we determine the least dimension $n\geq11$ in which a
globally stable entire solution of the Allen--Cahn equation admits
a planar blowdown of multiplicity $k$. We show that this dimension is
$3+\lceil4\min_{p=\pm1}\Lambda_k(p)\rceil$. Here $\Lambda_k(p)$ is the largest eigenvalue of a tridiagonal matrix
which depends on the curvatures of the two wells and on the order in
which the wells occur between the $k$ layers. We also obtain
the same lower bound for the dimension at each nonzero regular point
of multiplicity $k\geq2$ of a blowdown of a solution stable outside a ball.
Conversely, for each admissible order of the wells, we construct a
globally stable entire solution whose zero set consists of $k$ smooth
entire graphs. In particular, the construction applies when equality
holds in the dimension estimate.
\end{abstract}
\maketitle

\tableofcontents

\section{Introduction}\label{sec:1}

Suppose that the blowdown of a stable solution of the Allen--Cahn
equation is a hyperplane. How many transition layers can converge to
this hyperplane under rescaling? In this paper, we study this question
for a general double-well potential.

To see why the choice of the potential enters into this question, let's
consider two consecutive layers. If the well between them is $p$ and the
distance between them is $l$, then their interaction is of order $e^{-\sqrt{W''(p)}\,l}$.
Hence, although each layer has the same energy, the rates of interaction
in two successive gaps may be different. We therefore keep track of
the well between the first two layers throughout the proof.

Throughout this paper, let's define $m=n-1$ and $d=m-2=n-3$. We assume
that $n\geq11$ and that the potential and the solution satisfy
\begin{equation}\label{eqn:1-1}
\begin{gathered}
 W\in C^\infty([-1,1]),\qquad W(\pm1)=0,\qquad W(s)>0\quad(-1<s<1),\\
 \{s\in[-1,1]:W'(s)=0\}=\{-1,0,1\},\qquad W''(0)<0,\qquad
 \lambda_p:=\sqrt{W''(p)}>0\quad(p=\pm1),\\
 u\in C^2(\R^n),\qquad \Delta u=W'(u),\qquad |u|\leq1 .
\end{gathered}
\end{equation}
For an open set $U$, a solution is said to be stable in $U$ if
\begin{align*}
    Q_u(\eta):=\int_U\bigl(|\nabla\eta|^2+W''(u)\eta^2\bigr)\,dx
    \geq0\qquad\textnormal{for all }\eta\in C_c^1(U).
\end{align*}
We will consider both the case where $U=\R^n$ and the case where the
domain is the exterior of a closed ball. The Morse index of a solution
is defined to be the supremum of the dimensions of the subspaces of
$C_c^1(\R^n)$ on which $Q_u$ is negative definite. This supremum may be $+\infty$.
Since $W''(u)$ is bounded, by \cite[Lemma~1.1 and Theorems~1.1--1.2]{Devyver}
a solution has finite Morse index if and only if it is stable outside
a ball. Here the index is the same for $C_c^1$ and $C_c^\infty$
test functions by \cite[Section~1.3]{PartI}.

The energy density, the energy in an open set and the energy of a
one-dimensional transition are defined, respectively, by
\begin{align*}
    e_u=|\nabla u|^2/2+W(u),\qquad E_u(U)=\int_U e_u\,dx,\qquad
    \sigma=\int_{-1}^1\sqrt{2W(s)}\,ds.
\end{align*}
Notice that $0<\sigma<\infty$ by \eqref{eqn:1-1}. For $R>0$, the rescaled solution is defined by $u_R(X)=u(RX)$.
Let $\zeta$ be a continuous function with compact support on the space of
pairs consisting of a point and an unoriented $m$-plane. The rescaled
varifold is defined by
\begin{align*}
    V_R(\zeta)=\frac{1}{\sigma R^m}
    \int_{\R^n}\zeta(x/R,(\nabla u(x))^\perp)e_u(x)\,dx .
\end{align*}
At a critical point of $u$, we can choose the plane arbitrarily, provided
that the choice is measurable. A locally finite varifold $V$ is called
a blowdown if there exists a sequence $V_{R_j}$ with $R_j\longrightarrow\infty$ such that
$V_{R_j}(\zeta)\longrightarrow V(\zeta)$ for every such test function. The weight measure $\|V\|$ is
defined by taking test functions of the form $\zeta(x,S)=\psi(x)$. In particular,
if $P$ is a plane of multiplicity $k$, then we have
\begin{align*}
    (k|P|)(\zeta)=k\int_P\zeta(x,P)\,d\mathcal H^m(x),\qquad
    \|k|P|\|(B_r(z))=k\omega_m r^m\quad(z\in P).
\end{align*}
A point $z\in\operatorname{spt}\|V\|$ is said to be regular if the support of the weight measure
is a smooth embedded hypersurface in a neighborhood of $z$. For a
stationary integral varifold, the multiplicity at such a point is defined by
\begin{align*}
    N(V,z)=\lim_{r\downarrow0}\frac{\|V\|(B_r(z))}{\omega_m r^m},
    \qquad \omega_m=|B_1^m|.
\end{align*}
Indeed, by the constancy theorem \cite[Theorem~41.1]{Simon},
on a connected coordinate disk $M$ about $z$ we have $V=N|M|$
for an integer $N\geq1$. Since $M$ is smooth, for all sufficiently
small $r$ we have
\begin{align*}
   \frac{\|V\|(B_r(z))}{\omega_m r^m}
   =N\frac{\mathcal H^m(M\cap B_r(z))}{\omega_m r^m}
   \longrightarrow N\qquad\textnormal{as }r\downarrow0 .
\end{align*}
We recall below why the blowdowns under consideration are stationary
and integral.

Fix an integer $k\geq2$, a plane $P$ through the origin and a unit normal
$\nu_P$. The lower half-space is defined by $\{X:X\cdot\nu_P<0\}$. For either choice of $p\in\{-1,1\}$,
we introduce a matrix which describes the interaction of consecutive
layers. If $V_{R_j}\longrightarrow k|P|$ and $u_{R_j}$ converges locally uniformly to $-p$ in the lower
half-space, then we use the matrix corresponding to $p$. In fact,
if we start in the phase $-p$ and the first crossing is transverse,
then we enter the phase $p$. We will make this observation precise in
\textbf{Lemma~\ref{lem:5-1}}.

For $1\leq i<k$, the signs, the rates of decay and the second
difference operator are defined by
\begin{align*}
    \begin{gathered}
    p_i=(-1)^{i-1}p,\qquad \lambda_i=\sqrt{W''(p_i)},\\
    (Lh)_i=2h_i-h_{i-1}-h_{i+1},\quad h_0=h_k=0.
    \end{gathered}
\end{align*}
Since $\sum_{i=1}^{k-1}h_i(Lh)_i=\sum_{i=0}^{k-1}(h_{i+1}-h_i)^2$
and $h_0=h_k=0$, the matrix $L$ is positive definite.
We write $\lambda_+$ and $\lambda_-$ for the rates at the two wells.
A numerical subscript on $\lambda_i$ refers to the $i$th gap. In
particular, $\lambda_1=\lambda_-$ if $p=-1$.
The real symmetric $k\times k$ matrix $D_w$ and its largest eigenvalue
are defined by
\begin{equation}\label{eqn:1-2}
\begin{gathered}
 h=L^{-1}(1/\lambda_i)_{i=1}^{k-1},\qquad w_i=2\lambda_i h_i,\\
 v^TD_wv=\sum_{i=1}^{k-1} w_i(v_{i+1}-v_i)^2,\qquad
 \Lambda_k(p)=\lambda_{\max}(D_w).
\end{gathered}
\end{equation}
When there is no ambiguity we omit $p$ in $\Lambda_k(p)$.
Taking into account the two possible orders, let's define
\begin{align*}
    \Lambda_{k,W}=\min_{p=\pm1}\Lambda_k(p),\qquad
    n_{k,W}=3+\lceil4\Lambda_{k,W}\rceil.
\end{align*}

Our first result is a necessary condition for a plane of a given
multiplicity to occur as a blowdown.

\begin{theorem}[Multiplicity of a plane]\label{thm:1-1}
Let $n\geq11$ and let $u$ satisfy \eqref{eqn:1-1}. Suppose $u$ is stable outside a ball and
$V_{R_j}\to k|P|$ for some $R_j\to\infty$ and $k\geq2$.
\begin{enumerate}
\renewcommand{\theenumi}{\roman{enumi}}
\item For every subsequential limit $-p$ of $u(-R_j\nu_P)$, we have
\begin{equation}\label{eqn:1-3}
 n-3\geq4\Lambda_k(p).
\end{equation}
\item In particular, $n\geq3+4k(k-1)$ except possibly when
$(k,n)=(4,50)$. If $k\geq3$ is odd and the two wells have different curvatures, then
$n>3+4k(k-1)$.
\end{enumerate}
\end{theorem}

\Needspace{16\baselineskip}
It is natural to ask whether the above necessary condition is also
sufficient. Moreover, if the blowdown is not a plane, can we still
estimate the multiplicity at a regular point? The following theorem
answers the first question and, for regular points different from the
origin, the second one as well.

\begin{theorem}[Existence and the local multiplicity estimate]\label{thm:1-2}
Let $n\geq11$ and assume \eqref{eqn:1-1}.
\begin{enumerate}
\renewcommand{\theenumi}{\roman{enumi}}
\item Fix $k\geq2$ and $p=\pm1$. If $n-3\geq4\Lambda_k(p)$,
then there exists a globally stable entire solution whose zero set consists
of exactly $k$ ordered smooth graphs. The solution has sign $p$ between
the first two graphs, and $V_R\to k|P|$ as
$R\to\infty$ for the horizontal plane $P$. Consequently, there exists a globally stable entire solution with
a planar blowdown of multiplicity $k$ if and only if $n\geq n_{k,W}$.
\item If $u$ is stable outside a ball, then every nonzero
regular point of multiplicity $N\geq2$ of any blowdown satisfies
\begin{equation}\label{eqn:1-4}
 n\geq n_{N,W}.
\end{equation}
\end{enumerate}
\end{theorem}

\subsection{Convergence away from a plane}\label{subsec:1-1}

The assumptions on $W$ in \eqref{eqn:1-1} are precisely (W1) and (W2)
of Part~I. By \cite[Lemma~A.2(1)]{PartI}, we can choose a smooth
nonnegative extension, still denoted by $W$, such that
\begin{align*}
    sW'(s)>0\quad (|s|>1),\qquad
    \inf_{|s|\geq1}W''(s)>0 .
\end{align*}
Since $|u|\leq1$, this choice does not affect the equation, the energy
or the second variation. By \cite[Lemma~A.2(2)]{PartI}, every bounded
entire solution for the extended potential takes values in $[-1,1]$,
and if it is nonconstant, then $-1<u<1$. By the interior estimates in
\cite[Chapters~6 and~9]{GT}, we have $u\in C^\infty$.
In particular, by Modica's gradient estimate \cite[Theorem~II]{Modica}
and the monotonicity formula \cite[Appendix~A.3]{PartI}, we have
\begin{align*}
    |\nabla u|\leq q(u),\qquad q(v)=\sqrt{2W(v)},\qquad
    M_r(y):=r^{-m}E_u(B_r(y))\quad\textnormal{is nondecreasing in }r .
\end{align*}

Suppose that $u$ is stable outside a ball. By
\cite[Theorem~1.1]{PartI} with $N=n$, we have $E_u(B_r(y))\leq C_u r^m$
for all $y\in\R^n$ and $r>0$. We allow the center $y=y_R$ to vary
with $R$. For $\varepsilon=1/R$ and $v(X)=u(y+RX)$ we have
\begin{align*}
    -\varepsilon\Delta v+\varepsilon^{-1}W'(v)&=0,\\
    \int_{B_a(Z)}\left(\frac{\varepsilon}2|\nabla v|^2
                    +\frac{W(v)}{\varepsilon}\right)\,dX
      &=R^{-m}E_u(B_{aR}(y+RZ))\leq C_u a^m .
\end{align*}
Here $|v|\leq1$ and the extended potential has exactly two minima.
Since $W''(\pm1)>0$ and $\inf_{|s|\geq1}W''(s)>0$, we have
$\inf_{|s|\geq\alpha}W''(s)>0$ for some $\alpha<1$.
Thus on every bounded ball we can apply the compactness theorem of
Hutchinson and Tonegawa \cite[Theorem~1 and Proposition~4.3]{HT}
with zero forcing. In the normalization of
\cite[Section~1.3 and Appendix~A.4]{PartI}, along a subsequence
the varifolds with weight $\varepsilon|\nabla v|^2\,dX/\sigma$ and
plane $(\nabla v)^\perp$ converge to a stationary integral varifold.
Moreover, for any fixed $a>0$, by equipartition we have
\begin{equation}\label{eq:mov-equip}
 \frac{1}{2R^m}\int_{B_{aR}(y)}\big(q(u)^2-|\nabla u|^2\big)
 =\int_{B_a}\left|\frac{W(v)}{\varepsilon}
                 -\frac{\varepsilon}2|\nabla v|^2\right|\,dX
 \longrightarrow0 .
\end{equation}
Here the equality follows from Modica's estimate. The limit holds
for every choice of $y_R$, since every subsequence has a further
subsequence for which the right hand side tends to zero.
For $y=0$, the two choices of plane agree wherever $\nabla v\ne0$.
Thus on $B_a$ the total variation of the difference between $V_R$
and the above varifold is bounded by the right hand side of
\eqref{eq:mov-equip} divided by $\sigma$. Consequently every blowdown
is stationary and integral.

We will use the following observation both for the given plane and
for the tangent plane at a regular point.

\begin{lemma}\label{lem:wells}
Let $R_j\longrightarrow\infty$, $x_j\in\R^n$ and
$U_j(X)=u(x_j+R_jX)$. Suppose that in $B_l(0)$ the measures
\begin{align*}
    \mu_j(A)=\frac{E_u(x_j+R_jA)}{\sigma R_j^m}
\end{align*}
converge weakly to a measure supported on a plane $P$ through the
origin. Then $|U_j|\longrightarrow1$ locally uniformly in $B_l(0)\setminus P$.
If $U_j$ converges at one point of either half-ball, then it converges
locally uniformly to the same well in that half-ball.
\end{lemma}
\begin{proof}
Suppose that along a subsequence $X_j\longrightarrow X\in B_l(0)\setminus P$
and $|U_j(X_j)|\leq1-b$ for some $0<b<1$. Let's define
$z_j=x_j+R_jX_j$ and $h=b/(2\max_{[-1,1]}q)$. Since
$|\nabla u|\leq\max q$, we have $|u|\leq1-b/2$ in $B_h(z_j)$.
Choose $a>0$ so that $\overline B_{2a}(X)\subset B_l(0)\setminus P$.
Then for all large $j$, by monotonicity, we have
\begin{align*}
    0<\omega_n h\min_{|v|\leq1-b/2}W(v)
    \leq M_h(z_j)\leq M_{aR_j}(z_j)
    \leq \sigma a^{-m}\mu_j(\overline B_{2a}(X))\longrightarrow0 ,
\end{align*}
a contradiction. To prove the last assertion, join the given point
to each point of a compact subset of the same half-ball by a line
segment. Their union is compact and connected. By the first assertion
$U_j$ has no zero there for all large $j$, so its sign is determined
by its value at the given point.
\end{proof}

\subsection{Outline of the proofs}\label{subsec:1-2}
In \textbf{Sections~\ref{sec:2}--\ref{sec:5}} we prove
\textbf{Theorem~\ref{thm:1-1}} and \textbf{Theorem~\ref{thm:1-2}(ii)}
together. At a regular point of multiplicity $k$, we count groups of
$k$ consecutive crossings in a thin slab about the tangent plane.
By the distance and curvature estimates in
\textbf{Sections~\ref{sec:3} and~\ref{sec:4}}, we can test stability
on the corresponding layers. If $d<4\Lambda_k(p)$, then the resulting
upper bound contradicts the lower bound obtained by counting crossings.
The eigenvalue estimate in \textbf{Section~\ref{sec:2}} then implies
the second assertion of \textbf{Theorem~\ref{thm:1-1}}.

For the construction in \textbf{Theorem~\ref{thm:1-2}(i)}, we use
a Toda system to describe the interaction between consecutive layers,
as in \cite{DKPW}. In \textbf{Section~\ref{sec:6}} we find the heights
of the layers. In \textbf{Section~\ref{sec:7}} we perturb the sum of
the corresponding profiles and prove stability, including the case
$d=4\Lambda_k(p)$.

\section{An eigenvalue estimate}\label{sec:2}

For $1\leq i,j<k$, the entries of the Green matrix are defined by
\begin{align*}
    G_{ij}=\frac{\min(i,j)[k-\max(i,j)]}{k}.
\end{align*}
At the endpoints the entries are defined by $G_{0j}=G_{kj}=0$.
For any fixed $j$, we have
\begin{align*}
    G_{ij}-G_{i-1,j}=
    \begin{cases}(k-j)/k,&1\leq i\leq j,\\-j/k,&j<i\leq k.\end{cases}
\end{align*}
By subtracting the first difference at $i+1$ from that at $i$, we obtain
one when $i=j$ and zero otherwise. Hence we have $LG=I$ and
$h_i=\sum_jG_{ij}/\lambda_j>0$. In particular, $w_i>0$. By expanding
the quadratic form in \eqref{eqn:1-2}, we have
\begin{align*}
    (D_wv)_j=w_{j-1}(v_j-v_{j-1})+w_j(v_j-v_{j+1})
    \qquad\textnormal{for all }1\leq j\leq k,
\end{align*}
where we omit the term corresponding to the missing edge at each endpoint.

We will also use the vector $b$ defined by $b_j=h_{j-1}-h_j$.
Since $w_i=2\lambda_i h_i$, we have
\begin{equation}\label{eqn:2-1}
 \begin{aligned}
   b_{i+1}-b_i&=(Lh)_i=1/\lambda_i, \\
   (D_wb)_j&=w_{j-1}/\lambda_{j-1}-w_j/\lambda_j=2b_j .
 \end{aligned}
\end{equation}
Here and below the term corresponding to a missing edge is omitted.

\begin{lemma}\label{lem:2-1}
If $d$ is an integer and $d\geq4\Lambda_k(p)$, then
$d\geq4k(k-1)$ except possibly when $(k,d)=(4,47)$.
If $k\geq3$ is odd and the wells have different curvatures, then
$d>4k(k-1)$.
\end{lemma}
\begin{proof}
If $k=2$, then by \eqref{eqn:2-1} we have $\Lambda_2(p)\geq2$. Let $k\geq3$.
We use a test vector whose Rayleigh quotient for equal rates
attains the largest eigenvalue $k(k-1)$ computed in
\cite[Remark~1.3]{TodaWang}. See also \cite[proof of Proposition~5.6]{Liu}.
Let's define
\begin{align*}
    a_j=(-1)^{j-1}\binom{k-1}{j-1},\qquad
    c_i=\binom{k}{i},\qquad T_i=i(k-i),\qquad
    H=|a|^2.
\end{align*}
By Pascal's identity, $(a_{i+1}-a_i)^2=c_i^2$. Since
$T_i c_i^2=k^2\binom{k-1}{i}\binom{k-1}{k-i}$, by comparing the
coefficients of $x^{k-1}$ and $x^k$ in $(1+x)^{k-1}(1+x)^{k-1}$, we have
\begin{align*}
    H=\binom{2k-2}{k-1},\qquad
    \sum_{i=1}^{k-1}T_i c_i^2=k^2\binom{2k-2}{k}=k(k-1)H .
\end{align*}
If the rates are equal, then $w_i=T_i$ since $LT=2$.

For general rates, let's define $r=\lambda_1/\lambda_2$. Since the rates
alternate and $w_i=2\sum_j G_{ij}\lambda_i/\lambda_j$, by subtracting
the quotient at $r=1$, we have
\begin{align*}
    \Lambda_k(p)\geq\frac{a^TD_wa}{H}
       &=k(k-1)+B(r-1)+C(r^{-1}-1),\\
    B=\frac2H\sum_{\substack{i\ {\rm odd}\\j\ {\rm even}}}c_i^2G_{ij},
       &\qquad C=\frac2H\sum_{\substack{i\ {\rm even}\\j\ {\rm odd}}}c_i^2G_{ij}.
\end{align*}
Both coefficients are positive.

\proofcase{1} If $k$ is odd, then the change of indices
$(i,j)\mapsto(k-i,k-j)$ interchanges the two sums, since
$c_{k-i}=c_i$ and $G_{k-i,k-j}=G_{ij}$. Hence $B=C$ and
\begin{align*}
    \Lambda_k(p)\geq k(k-1)+B(r+r^{-1}-2).
\end{align*}
The last term is positive if $r\ne1$.

\proofcase{2} If $k$ is even, then by $Br+C/r\geq2\sqrt{BC}$ we have
\begin{align*}
    \Lambda_k(p)\geq k(k-1)-(\sqrt B-\sqrt C)^2.
\end{align*}
To estimate the last term, we divide all rates by $\lambda_2$, which
leaves the weights unchanged. Let's define $e_i=1$ for $i$ odd and
$e_i=0$ for $i$ even. Since $Le=2((-1)^{i-1})_i$ and $LT=2$, for
these normalized rates we have
\begin{align*}
    h_i&=\tfrac14\big[(1+1/r)T_i+(1/r-1)e_i\big], \\
      w_i&=\begin{cases}
    ((1+r)T_i+1-r)/2,&i\ \textnormal{odd},\\
    (1+1/r)T_i/2,&i\ \textnormal{even}.
    \end{cases}
\end{align*}
Comparing the coefficients of $r$ and $1/r$, we obtain
\begin{align*}
    2HB=\sum_{i\ {\rm odd}}(T_i-1)c_i^2,\qquad
    2HC=\sum_{i\ {\rm even}}T_ic_i^2 .
\end{align*}
If $k=4$, then $H=20$, $2HB=2\cdot2\cdot4^2$ and
$2HC=4\cdot6^2$. Thus
\begin{align*}
    d\geq4\Lambda_4(p)\geq4\big[12-(\sqrt{8/5}-\sqrt{18/5})^2\big]
       =\frac{232}5>46 .
\end{align*}
Hence $d\geq47$.

It remains to consider even $k\geq6$. Let's define $s=(-1)^{k/2}$,
$J=\binom{k}{k/2}$ and $F(k)=k^2J/H$. Comparing the coefficients of
$x^k$ in $(1-x^2)^{k-1}$, $(1+x)^{2k}$ and $(1-x^2)^k$, respectively,
and summing from $0$ to $k$, we have
\begin{align*}
    \sum_i(-1)^i T_ic_i^2&=s k^2\binom{k-1}{k/2}=s k^2 J/2,\\
    \sum_i c_i^2&=\binom{2k}{k}=(4-2/k)H,\qquad
    \sum_i(-1)^i c_i^2=sJ .
\end{align*} Since
$2H(C-B)=\sum_i(-1)^iT_ic_i^2+\sum_{i\ {\rm odd}}c_i^2$, we obtain
\begin{align*}
    4C=k(k-1)+sF(k)/2,\qquad
    4(C-B)=4-2/k+s(1-k^{-2})F(k).
\end{align*}
Since $F(6)=36\binom63/\binom{10}5=20/7$, it suffices to check
that $F(k)$ decreases. By cancelling the factorials, we have
\begin{align*}
    \frac{F(k+2)}{F(k)}=\frac{(k+2)(k+1)^2}{k(4k^2-1)}<1.
\end{align*}
Indeed, by subtracting the numerator from the denominator, we obtain
$3k^3-4k^2-6k-2=k^2(3k-4)-6k-2>0$ for $k\geq6$.
Consequently
\begin{align*}
    C\geq\tfrac14(30-10/7)>7,\qquad
    |C-B|\leq\tfrac14(4+20/7)=12/7<7/4,\qquad B>7-7/4>5 .
\end{align*}
Hence
\begin{align*}
    (\sqrt B-\sqrt C)^2=\frac{(B-C)^2}{(\sqrt B+\sqrt C)^2}
    <\frac{(7/4)^2}{20}<\frac14 .
\end{align*}
Since $d$ is an integer and $d\geq4\Lambda_k(p)>4k(k-1)-1$,
the assertion follows.
\end{proof}

\section{A lower bound for the distance between consecutive crossings}\label{sec:3}

\subsection{The one-dimensional solution}\label{subsec:3-1}
As in \cite[Section~2.1]{PartI}, let $g$ be the inverse of
$F(s)=\int_0^s q(v)^{-1}\,dv$ on $(-1,1)$. Since
$q(p(1-a))=\lambda_p a+O(a^2)$ as $a\downarrow0$, we have
$F(\pm1)=\pm\infty$ in the sense of one-sided limits. Thus $g$ is
defined on $\R$ and
\begin{align*}
    g(0)=0,\quad g'=q(g),\quad g''=W'(g),\quad
    g(\pm\infty)=\pm1,\quad \int_\R(g')^2\,dt=\sigma .
\end{align*}
The two orientations correspond to $g(t)$ and $g(-t)$.

By \textbf{Subsection~\ref{subsec:1-1}}, the extension is smooth
and nonnegative on $\R$, with zeros $\pm1$ and critical points
$-1,0,1$ only. Since $W''(\pm1)>0$ and $W''(0)<0$ by
\eqref{eqn:1-1}, these are precisely the hypotheses in \cite[(1.1)]{Liu},
which allows $W''(1)\ne W''(-1)$. By \cite[(4.34) and the paragraph
following it]{Liu}, with the same normalization $g(0)=0$, for each
$p=\pm1$ there is a constant $A_p^{(0)}>0$ such that, as
$t\longrightarrow\infty$, we have
\begin{align*}
    1-pg(pt)&=A_p^{(0)}e^{-\lambda_p t}+O(e^{-2\lambda_p t}),\\
    g'(pt)&=\lambda_p A_p^{(0)}e^{-\lambda_p t}+O(e^{-2\lambda_p t}).
\end{align*}
In particular, for every translate of $g$ we have
$g'(pT)\geq b_p e^{-\lambda_p T}$ for $T\geq0$, where $b_p>0$
depends on the translate. Indeed, $e^{\lambda_p T}g'(pT)$ is positive
and continuous and has a positive limit as $T\longrightarrow\infty$.

\subsection{A distance estimate}\label{subsec:3-2}

Let $u$ be nonconstant. Since $-1<u<1$, for any translate of the
profile we can define $s=g^{-1}(u)$. By Modica's estimate we have
\begin{align*}
    \nabla s=\nabla u/q(u),\qquad D=1-|\nabla s|^2\geq0 .
\end{align*}
Both $\nabla s$ and $D$ are independent of the translate.

\begin{lemma}[A directional gradient estimate]\label{lem:3-1}
Let $u$ be a nonconstant entire solution of \eqref{eqn:1-1},
and fix a unit vector $v$. The directional defect is defined by
\begin{align*}
    P=q(u)-\partial_vu.
\end{align*}
Either $u=g(v\cdot x+c)$ for a constant $c$, or $P>0$ everywhere.
In the latter case, we have $|\nabla\log P|\leq C(n,W)$. Moreover, for every
$\xi>0$ there is $\delta>0$, depending only on
$n,W,\xi$, such that
\begin{align*}
    |u(x)-p|<\delta\quad\Longrightarrow\quad
    |\nabla\log P(x)|\leq\lambda_p+\xi .
\end{align*}
\end{lemma}
\begin{proof}
Since $-1<u<1$, by \cite[Lemma~2.1(2) and Lemma~6.1, (6.2)]{PartI}
with $e=v$ and $N=n$, either $P\equiv0$ or $P>0$ with both of the stated
bounds. For the uniformity in $u$ and $v$ in (6.2), observe that
if $u_j(x_j)\to p$, then on each fixed $B_R(x_j)$ we have
$p\,g^{-1}(u_j)\geq p\,g^{-1}(u_j(x_j))-R\to\infty$ by Modica's estimate,
as required in the proof in Part~I. If $P\equiv0$, then $v\cdot\nabla s=1$
and $|\nabla s|\leq1$. Hence
$|\nabla s-v|^2\leq2(1-v\cdot\nabla s)=0$, that is,
$u=g(v\cdot x+c)$.
\end{proof}

We record a consequence used twice below. Suppose that $P>0$, $t_0\geq0$,
$|a|=1$ and $X(t)=z+ta$ for $0\leq t\leq l$. If
$|u(X(t))-p|<\delta$ for $t_0\leq t\leq l$, then by
\textbf{Lemma~\ref{lem:3-1}}, for $0\leq t\leq l$ we have
\begin{equation}\label{eq:logsegment}
    \log\frac{P(X(t))}{P(z)}
    \leq C\min(t,t_0)+(\lambda_p+\xi)(t-t_0)_+
    \leq Ct_0+(\lambda_p+\xi)t .
\end{equation}
Indeed, we integrate $a\cdot\nabla\log P$ on the two parts of
the segment, keeping $v$ fixed. Only the global bound is needed if $l<t_0$.

\begin{proposition}[Distance between two consecutive crossings]\label{prop:3-1}
Let $u$ be a nonconstant entire solution of
\eqref{eqn:1-1}. Fix $c\in(-1,1)$, translate $g$ so that $g(0)=c$, and
let $z_0,z_1$ be consecutive points of $\{u=c\}$ on a line, separated by $\ell$,
with $a=(z_1-z_0)/\ell$. Suppose both gradients are nonzero and
$|a\cdot\nabla u(z_j)|\geq\mu_0|\nabla u(z_j)|$ for some
$0<\mu_0\leq1$. On the open segment between the two points, the sign of the gap is defined by
$p=\operatorname{sgn}(u-c)$. Then for every $\varepsilon>0$, we have
\begin{align}\label{eqn:3-1}
 e^{-(\lambda_p+\varepsilon)\ell}
 \leq C(n,W,c,\mu_0,\varepsilon)\{D(z_0)+D(z_1)\}.
\end{align}
\end{proposition}
\begin{proof}
By Rolle's theorem, there is a point $y$ between the crossings
where the derivative along the line vanishes. Let $z$ be the nearer
endpoint and direct $a$ from $z$ towards $y$. Then
$|y-z|\leq\ell/2$. Let's define
\begin{align*}
    v=\frac{\nabla u(z)}{|\nabla u(z)|},\qquad
    P=q(u)-\partial_vu,\qquad B=\frac{P}{q(u)}=1-v\cdot\nabla s .
\end{align*}
A planar layer cannot have two transverse crossings on a line.
Hence $P>0$ by \textbf{Lemma~\ref{lem:3-1}}. Moreover,
\begin{align*}
    p\,a\cdot v\geq\mu_0,\qquad B(z)=1-\sqrt{1-D(z)}\leq D(z),
    \qquad |\nabla s-v|^2\leq2B .
\end{align*}
Choose $h=\mu_0^2/8$. If $B(z)\geq h$, then \eqref{eqn:3-1}
follows at once. Otherwise, as long as $B(z+ta)\leq h$, we have
\begin{align*}
    1\geq p\,\partial_a s(z+ta)\geq\mu_0-\sqrt{2h}=\mu_0/2 .
\end{align*}
Since $\partial_a s(y)=0$, there is a first $t_*\in(0,|y-z|)$
such that $B(z+t_*a)=h$. Integrating from $0$ to $t\leq t_*$, we have
\begin{align*}
    \mu_0 t/2\leq p\,s(z+ta)\leq t .
\end{align*}
Thus, for $T_0$ sufficiently large depending only on $n,W,c,\mu_0$
and $\varepsilon$, the part $T_0\leq t\leq t_*$ lies in the well
neighborhood of \textbf{Lemma~\ref{lem:3-1}} with $\xi=2\varepsilon$.
Thus by \eqref{eq:logsegment} with $t_0=T_0$ and the lower bound for
$g'$ in \textbf{Subsection~\ref{subsec:3-1}}, we have
\begin{align*}
    h b_p e^{-\lambda_p t_*}
      &\leq h g'(s(z+t_*a))=P(z+t_*a)\\
      &\leq C e^{(\lambda_p+2\varepsilon)t_*} P(z)
       \leq C q(c)e^{(\lambda_p+2\varepsilon)t_*}D(z).
\end{align*}
Since $2t_*\leq\ell$, this proves \eqref{eqn:3-1}.
\end{proof}

\section{Estimates on the centered level}\label{sec:4}

We next estimate the curvature of the centered level. In doing so
we will use the estimates of Part~I. We first explain how to apply
them when the density at infinity is finite.

\subsection{The density at infinity}\label{subsec:4-1}
Suppose that $u$ is stable outside a ball. By
\cite[Theorem~1.1 and (A.5)]{PartI}, we have
\begin{align*}
    M_\infty:=\lim_{R\longrightarrow\infty}M_R(0)
    =\sup_{y\in\R^n,\,s>0}M_s(y)<\infty .
\end{align*}
Let's define $\Theta_\infty=M_\infty/(\sigma\omega_m)$. If
$V_{R_j}\longrightarrow V$, then by weak convergence on open balls we have
\begin{align*}
    \|V\|(B_a(z))\leq\liminf_j\frac{a^m}{\sigma}M_{aR_j}(R_jz)
    \leq\omega_m\Theta_\infty a^m.
\end{align*}
At a regular point $z$, dividing by $\omega_m a^m$ and letting
$a\downarrow0$, we obtain $N(V,z)\leq\Theta_\infty$. In particular,
if $N(V,z)\geq2$, then $\Theta_\infty>1$.

For comparison, if $u(x)=g(a\cdot x+b)$ with $|a|=1$, then
$e_u=(g'(a\cdot x+b))^2$. Since $\int_{\R}(g')^2=\sigma$, by slicing the ball perpendicular
to $a$ and applying dominated convergence, we have
\begin{align}\label{eq:layer-density}
 M_R(0)=\omega_m\int_{-R}^R(g'(t+b))^2
       (1-t^2/R^2)^{m/2}\,dt
       \longrightarrow\omega_m\sigma .
\end{align}

\subsection{The centered level at finite density}\label{subsec:4-2}

In the rest of this section we assume that $n\geq11$, that $u$ is stable
outside $K_0=\overline B_{A_0}(0)$ and that $1<\Theta_\infty<\infty$.
By \textbf{Section~\ref{sec:1}}, $u$ has finite Morse index.
The constant solutions at the wells have zero energy, whereas
$M_R(0)=\omega_n W(0)R$ for $u\equiv0$. By \eqref{eq:layer-density},
a planar layer has density one. Thus $u$ is nonconstant, $-1<u<1$
and $u$ is not a planar layer.

Let $g_0$ be the increasing solution with $g_0(0)=0$ in
\textbf{Subsection~\ref{subsec:3-1}}. By the two expansions of $g_0'$ there,
for $p=\pm1$ and $t\geq0$ we have $0<g_0'(pt)\leq C e^{-\lambda_p t}$.
Consequently,
\begin{align*}
    \int_\R |t|g_0'(t)^2\,dt
    \leq C^2\sum_{p=\pm1}\int_0^\infty t e^{-2\lambda_p t}\,dt
    =\frac{C^2}{4}\sum_{p=\pm1}\lambda_p^{-2}<\infty .
\end{align*}
The centered profile is defined by
\begin{align*}
    b=\frac1\sigma\int_{\R}t g_0'(t)^2\,dt,\qquad
    g(t)=g_0(t+b),\qquad c=g(0).
\end{align*}
Since $\int_\R g_0'^2=\sigma$, by the change of variables $s=t+b$, we have
\begin{align*}
    \int_\R t g'(t)^2\,dt=\int_\R(s-b)g_0'(s)^2\,ds=0.
\end{align*}
Let's define $\Sigma=\{u=c\}$, $\varphi=g^{-1}(u)$ and $D=1-|\nabla\varphi|^2$.
Here $g'=q(g)$, where $q=\sqrt{2W}$. By Modica's inequality and
\cite[Lemma~2.1]{PartI}, we have $0<D\leq1$, since equality $D=0$
at one point would imply that $u$ is a planar layer.
On the regular part of $\Sigma$ we use the normal $\nu=\nabla u/|\nabla u|$,
the second fundamental form $A=D_\Sigma\nu$ and $H=\operatorname{tr}A$.

We first explain the change needed in the proof of the fourth moment
estimate of Part~I. In \cite[Lemma~4.1]{PartI}, the authors use
$M_R(0)\longrightarrow\infty$ to show that certain balls are contained
in the region of stability. Here we use the strict inequality
$M_\infty>\sigma\omega_m$ and compare two balls whose radii have
ratio tending to one.

For $c'=0,c$, let's define $\Sigma_{c'}=\{u=c'\}$ and
$\kappa=\min_p\lambda_p/(4\sqrt n)$. By \cite[(2.14)]{PartI}, if
$p(u(x)-c')>0$, then
\begin{align*}
    1-pu(x)\leq C e^{-\kappa\operatorname{dist}(x,\Sigma_{c'}\cup K_0)},
    \qquad e_u(x)\leq C e^{-2\kappa\operatorname{dist}(x,\Sigma_{c'}\cup K_0)} .
\end{align*}
If $\Sigma_{c'}$ were empty, then $E_u(\R^n)<\infty$ and $M_\infty=0$.
Choose $z_*\in\Sigma_{c'}$. Since
$\operatorname{dist}(x,\Sigma_{c'})\leq\operatorname{dist}(x,K_0)+A_0+|z_*|$,
we have
\begin{align*}
    1-pu(x)\leq C_u e^{-\kappa\operatorname{dist}(x,\Sigma_{c'})}
    \qquad\textnormal{if } p(u(x)-c')>0 .
\end{align*}
Thus the tangent-ball estimate in \cite[Theorem~2.1]{PartI} applies
at both levels.

At a regular point $z\in\Sigma$, let $\Gamma$ be the angular weight
of \cite[Section~4.1]{PartI}, with $1/s\leq\Gamma(s)\leq C_\Gamma/s$
and $G_1=\Gamma(1)$. The one-sided distances and their minimum are defined by
\begin{align*}
    D_p(z)=\inf_{\substack{x\in\Sigma\setminus\{z\}\\s>0}}
       |x-z|\Gamma(s),\qquad
    s=\frac{p\nu(z)\cdot(x-z)}{|x-z|},\qquad
    \rho=\min_p D_p(z).
\end{align*}
By \cite[Section~4.2, before Lemma~4.1]{PartI}, for a nonplanar solution
with the above clearing estimate, we have $0<D_p(z)<\infty$ for both
signs and $\rho\geq c_1\log(1/D(z))$ if $D(z)$ is sufficiently small.
We use the same scale as in Part~I,
\begin{align*}
    \varepsilon_*=\tfrac1{16}\min(\gamma_{\rm ball},1/2),
    \qquad h=\rho^{1-\varepsilon_*},
\end{align*}
where $\gamma_{\rm ball}$ is the exponent at level $c$.

\begin{lemma}\label{lem:4-1}
As $\rho\longrightarrow\infty$, we have
$\limsup M_{Lh}(z)\leq\sigma\omega_m$ for every fixed $L>0$.
Moreover, $B_h(z)\cap K_0=\varnothing$ for all sufficiently large $\rho$.
\end{lemma}
\begin{proof}
The estimate \cite[(4.5), proof of Lemma~4.1]{PartI} precedes the use
of stability on $B_h(z)$. It uses the two tangent balls of radius
$\rho/(4C_\Gamma)$, the clearing estimate at $c$ and the monotonicity
formula. More precisely, for $r\geq8\sqrt{\log\rho}$, we have
\begin{align*}
    M_r(z)&\leq M_{8\sqrt{\log\rho}}(z)+\frac{C_u}{\log\rho}
                       +C_u(r/\rho)^2M_{8r}(z),\\
    M_{8\sqrt{\log\rho}}(z)&\leq\sigma\omega_m+o(1).
\end{align*}
Take $r=\rho^{1-\varepsilon_*/2}$. Since $M_{8r}(z)\leq M_\infty$
by \textbf{Subsection~\ref{subsec:4-1}}, we obtain
\begin{align*}
    M_{Lh}(z)\leq M_r(z)
      \leq\sigma\omega_m+o(1)+C_u\rho^{-\varepsilon_*}M_\infty .
\end{align*}
If $B_h(z)$ met $K_0$ along a sequence with $\rho\longrightarrow\infty$,
then $|z|\leq A_0+h=o(r)$. By $B_{r-|z|}(0)\subset B_r(z)$, we would have
\begin{align*}
    M_\infty=\lim M_{r-|z|}(0)
       \leq\limsup (1-|z|/r)^{-m}M_r(z)\leq\sigma\omega_m ,
\end{align*}
which contradicts $\Theta_\infty>1$.
\end{proof}

\subsection{Fourth moments on the centered level}\label{subsec:4-3}

\begin{proposition}[Integral curvature estimates]\label{prop:4-1}
Under the assumptions of \textbf{Subsection~\ref{subsec:4-2}},
there exists $0<\delta=\delta(u,m,W)<1/4$ with the following property.
Let's define $S=\Sigma\cap\{D\leq\delta/2\}$ and let $\mathcal N$ be a
maximal unit-separated subset of $\Sigma\cap\{D\geq\delta/20\}$.
For every $B=B_r(y)$ with $r\geq1$, we have
\begin{enumerate}
\item $|S\cap B|\leq C_u r^m$.
\item $\displaystyle\int_{S\cap B}(D+|A|^2)\leq C_u r^{m-2}$.
\item $\displaystyle\int_{S\cap B}(D^2+|A|^4+|\nabla_\Sigma A|^2+H^2)
                    +\#(\mathcal N\cap B)\leq C_u r^{m-4}$.
\end{enumerate}
\end{proposition}
\begin{proof}
\proofstep{1} We verify that the proof of \cite[Proposition~4.1]{PartI}
applies at finite density. We use $D$ for the defect denoted by $r$ there.
For $0<\delta<1/4$, let's define
\begin{align*}
    S_\delta=\Sigma\cap\{D<\delta\},\qquad X=\Sigma\setminus S_\delta,
    \qquad E=\max_p e^{-\lambda_pD_p/G_1}.
\end{align*}
Let $\mathcal X$ be a maximal unit-separated subset of $X$. For $R\geq1$
and $y\in\R^n$, the weight is defined by
$w(z)=\exp(-2\sqrt{1+|z-y|^2/R^2})$. By \cite[(4.2) and Section~4.1]{PartI}
with a cutoff equal to one on $B_r(y)$, supported in $B_{r+1}(y)$
and with gradient bounded by two, we have
\begin{align*}
    |S_\delta\cap B_r(y)|&\leq C E_u(B_{r+1}(y))\leq C_u r^m\qquad(r\geq1),\\
    \int_{S_\delta} w&\leq C_u R^m\sum_{j\geq0}(1+j)^m e^{-2j}\leq C_u R^m .
\end{align*}
Here we used $|\nabla u|=q(c)\sqrt{1-D}\geq q(c)/\sqrt2$
on $S_\delta$, as required in (4.2) of Part~I. This local estimate
applies also at finite density. This proves (1).
In the notation of Part~I we have
$1\leq K(R)=1+\sup_x M_R(x)\leq1+M_\infty$. Thus
$1\leq \mathcal V_R=K(R)R^{m-4}\leq C_u R^{m-4}$.

In \cite[Section~4.1]{PartI}, the assumption $M_R(0)\to\infty$
is used to exclude one-dimensional solutions and obtain clearing at
both levels. Here clearing was proved in \textbf{Subsection~\ref{subsec:4-2}}.
If $u$ depended on one variable, then by translating any compactly
supported test in a perpendicular direction outside $K_0$, we would
have global stability. By the classification in that section of
Part~I, $u$ would be a planar layer, contrary to \eqref{eq:layer-density}.

By \textbf{Lemma~\ref{lem:4-1}}, both conclusions of
\cite[Lemma~4.1]{PartI} hold with the same $h$ and $\varepsilon_*$.
Indeed, in coordinates centered at $z$ with last axis $\nu(z)$, for
$v(Y)=u(z+hY)$ and $\varepsilon=1/h$ we have
\begin{align*}
    \int_{B_1}\left(\frac{\varepsilon}2|\nabla v|^2+
                      \frac{W(v)}{\varepsilon}\right)
         &= M_h(z)\leq\sigma\omega_m+o(1),\\
    \int_{B_1}\left(\varepsilon|\nabla\zeta|^2+
               \frac{W''(v)}{\varepsilon}\zeta^2\right)
         &=h^{-m}Q_u\big(\zeta((\cdot-z)/h)\big)\geq0
         \qquad(\zeta\in C_c^1(B_1)).
\end{align*}
For $z+hY\in\Sigma$ and $Y_n\ne0$, by choosing $p=\operatorname{sgn}Y_n$ in
the definition of $D_p$, we have
\begin{align*}
    \rho\leq D_p\leq h|Y|\Gamma(|Y_n|/|Y|)
            \leq C_\Gamma h|Y|^2/|Y_n|.
\end{align*}
In particular, if $|Y|\leq 1$ and $pY_n\geq a>0$, then the distance
of $z+hY$ to $\Sigma$ is at least $ah/2$ for large $\rho$. Indeed,
in $B_2$ the rescaled level lies in $|Y_n|\leq 4C_\Gamma h/\rho=o(1)$.
The cap is in phase $p$ by the two tangent balls. Thus $v\to p$
uniformly there. These are the energy, stability and phase bounds
used in the proof of \cite[Lemma~4.2]{PartI}. By that proof and
\cite[Lemmas~4.3 and~4.4]{PartI}, the zero and centered levels are
single graphs on a smaller cylinder of radius comparable to $h$,
and on the centered graph we have
\begin{align*}
  |A|\leq C/h,\qquad |H|\leq C/h^2,\qquad
  |\nabla_\Sigma H|+|\nabla_\Sigma^2H|\leq C/h^{7/2}.
\end{align*}

For the scalar test in \cite[Lemma~6.8]{PartI}, let's define
$k_p=\lambda_p/G_1$, $k=\min_p k_p$ and $t=\min_p h_p(D_p)$.
Since $h_p(0)=0$ and $k\leq h_p'\leq k_p$, if $p$ realizes this
minimum and $D_q=\rho$, then
\begin{align*}
    kc_1\log(1/\delta)\leq k\rho\leq kD_p\leq t
              \leq h_q(\rho)\leq(\max_j k_j)\rho
              \qquad\textnormal{on }S_\delta .
\end{align*}
Thus for $K_*=\max_j k_j$ we have $D_p\leq(K_*/k)\rho$,
independently of the cutoffs in the scalar test.
By \cite[Proposition~4.2]{PartI}, the finite distances $D_p$ are
locally Lipschitz and semiconcave, $|\nabla_\Sigma(1/D_p)|\leq C$
on $S_\delta$, and a minimizer can be chosen measurably. Write
$r=D_p(z)$ for the selected distance and $s$ for the incidence of
the minimizing chord, with $s=0$ in the limiting tangent case. In a tie we take $p=1$.
The phase contains tangent balls of radius $c_\Gamma r$ at $z$
and at each distinct minimizing endpoint $z'$. At either contact $x$,
by \cite[Theorem~2.1 and (6.18)]{PartI}, we have
\begin{align*}
  -m/(c_\Gamma r)\leq pH(x),\qquad
  pH(x)+b_{\rm ball}D(x)\leq C_u r^{-1-\gamma_{\rm ball}} .
\end{align*}

These bounds and the preceding graph estimates are the inputs in
the proof of \cite[Lemma~4.5]{PartI}. Thus for large $\rho$ there
is a smooth upper support $r_*$ for $D_p$ at $z$ satisfying
\begin{align*}
 \Delta_\Sigma r_*&\leq B+b_r|\nabla_\Sigma r_*|^2/r,\\
 B&=\begin{cases}
    (1+\eta_g+e_r)|A|^2r,&s<s_0,\\
    G_1p\big(sH(z)+H(z')\big),&s\geq s_0,
 \end{cases}
\end{align*}
with $e_r=C r^{-\gamma}$, $\gamma>0$, and $b_r=b_p+e_r$ in the first case
and $(1-s)/(1+s)$ in the second, in the notation of that lemma.
In the first case,
$|\nabla_\Sigma r_*|\geq\sqrt{1-s_0^2}$ if $r|A|\leq1/4$.
In the second case $|z-z'|=r/G_1$, the reversed chord has the
same cost, and on $\{pH(z')>0\}$ the image of surface measure
under $z\mapsto z'$ is bounded by $1.01\,dS_{z'}$ by
\cite[Lemma~4.6]{PartI}. The latter estimate requires only clearing
at $c$, $s_0^{-1}<1.005$ and $r$ sufficiently large.

\proofstep{2} We recall the three estimates to be combined. In this step
we integrate on $S_\delta$ with respect to surface measure. Let's define
\begin{align*}
    A_R=\int w|A|^4,\quad Z_R=\int w(D^2+E^2),\quad
    J_R=\int wDE,\quad N_R=\sum_{\xi\in\mathcal X}w(\xi).
\end{align*}
We choose the constants in the order of
\cite[Section~6.3 and the proof of Proposition~4.1]{PartI}.
Fix $\tau=10^{-4}$ and the tolerance $\eta$ there. First choose
the normal depth $T$ for \cite[Theorem~3.1 and Lemma~6.4]{PartI},
then the disk radius $S_d$ of that theorem and the angular weight
$\Gamma$ in \cite[Lemma~4.5]{PartI} with $\eta_g<10^{-4}$,
$s_0^{-1}<1.005$ and
$(\max_p\lambda_p)S_d\sqrt{1-s_0^2}<(\log2)/3$.
Here $s_0$ is the beginning of the constant part of $\Gamma$.
Since $|\nabla\log w|\leq 2/R$ and the clearing estimate with
$K_0$ holds, by \cite[Lemma~5.6]{PartI}, for $\delta\leq\delta_0$
and $R\geq 2/\Lambda_0$ we have
\begin{align*}
    Z_R\leq D_m(A_R+J_R+N_R)+C_u w(0).
\end{align*}
The constant $D_m$ is unchanged under further decreases of $\delta$.
For $\epsilon_0=1/[4(1+D_m)]$, choose the curvature disk radius
$S_a$ in \cite[Lemma~6.7]{PartI}. We take $t_m$ sufficiently large
for \cite[Lemma~6.8]{PartI} with $B=2$ and the function $\omega$
of \cite[Section~6.3]{PartI}, for the chord estimates of Step~1
and the disk comparison \cite[(6.20)]{PartI} whenever
$\rho\geq t_m/K_*$. Indeed, at an endpoint $x$ with $pH(x)>0$
we have $D(x)\leq C_u r^{-1-\gamma_{\rm ball}}$ by Step~1,
which is the decay used in that comparison. Now take $\delta$
sufficiently small for both disks, for $T$ and for
$kc_1\log(1/\delta)\geq t_m$. By \cite[Lemma~6.7]{PartI},
for large $R$ we have
\begin{align*}
    A_R+\int w|\nabla_\Sigma A|^2
         \leq\epsilon_0 Z_R+C_u(N_R+\mathcal V_R).
\end{align*}

We next check the stability estimate. For $p=\pm1$ and small
$h\geq0$, by \cite[Section~2.1]{PartI} we have
\begin{align*}
    q(p(1-h))=hB_p(h),\qquad
    B_p(h)=\left(2\int_0^1(1-s)W''(p(1-sh))\,ds\right)^{1/2}.
\end{align*}
Since $B_p(0)=\lambda_p>0$, $B_p$ is smooth near zero.
In particular $q\in C^\infty([-1,1])$. Following
\cite[Section~6.1]{PartI}, let's define
\begin{align*}
 I_T(z)=\frac1\sigma\int_{-T}^T[(-q''(u))q(u)^3D](z+a\nu)\,da.
\end{align*}
By \cite[Theorem~3.1]{PartI}, $I_T\geq c_I D$ and
$I_T\geq .999|A|^2$ on $S_\delta$. In the proof of
\cite[Lemma~6.2]{PartI}, $D>0$ and the clearing estimate are used
for the normal integrals. To check the gain in (J3), recall from
\cite[(2.9)]{PartI} that for every compactly supported Lipschitz
function $\zeta$ we have
\begin{align*}
    J_u&=|D^2u|^2-|\nabla|\nabla u||^2\geq0\quad\text{a.e.},\\
    Q_u(|\nabla u|\zeta)&=\int_{\R^n}|\nabla u|^2|\nabla\zeta|^2
                          -\int_{\R^n}J_u\zeta^2 .
\end{align*}
For $\xi\in\mathcal X$ we have $u(\xi)=c$ and $D(\xi)\geq\delta$.
Let $M_\delta,a_\delta$ be the constants in \cite[Lemma~2.3]{PartI}
and define $\mathcal X_*=\{\xi\in\mathcal X:|\xi|>A_0+M_\delta\}$.
If $\xi\in\mathcal X_*$, then $u$ is stable in $B_{M_\delta}(\xi)$.
Since $w(\xi)\leq e^{2/R}w(x)$ in $B_1(\xi)$, by that lemma we have
\begin{align*}
    \int_{B_1(\xi)}J_u&\geq a_\delta,\qquad
    a_\delta\sum_{\xi\in\mathcal X_*}w(\xi)
     \leq 3^n e^{2/R}\int_{\bigcup_{\xi\in\mathcal X_*}B_1(\xi)}wJ_u .
\end{align*}
Thus the gain uses only stability on these balls. By separation,
the remaining centers have total weight at most
$C_{u,\delta}w(0)$. For the truncated tests
$V_j$ in \cite[Lemma~6.4]{PartI}, by exterior stability and the
estimate following \cite[(6.6)]{PartI}, we have
\begin{align*}
 Q_u(V_j)\geq-C_u\int_{B_{A_0+2}} V_j^2
 \geq -C_u w(0)\sum_{l\geq0}(1+l)^{m+1}e^{-l\min_p\lambda_p}.
\end{align*}
This estimate uses only the unit area bound in Step~1 and decay
of $g'$. Also $\int w<\infty$ in the ambient space and on $S_\delta$,
so the truncation errors tend to zero for $\int w|\nabla_\Sigma F|^2<\infty$. Thus by (J3)--(J5) and the
proof of (J) in \cite[Section~6.1]{PartI}, we can fix $L,c_0>0$
so that, writing $s_X=\operatorname{dist}(\cdot,X)$,
$\Omega=\{s_X\geq4L\}$, we have
\begin{align*}
 \frac{1-\tau}{2}\int_\Omega w(|A|^2+I_T)F^2+c_0N_R
 &\leq (1+\tau)\int w|\nabla_\Sigma F|^2\\
 &\quad+C R^{-2}\int wF^2+C_{u,\delta}w(0)
\end{align*}
for locally Lipschitz $0\leq F\leq1$ equal to one on $\{s_X\leq10L\}$.

We explain why the scalar test in \cite[Lemmas~6.9 and~6.10]{PartI}
is admissible. If $s_X(x)<10L+10S_d+2$ at the base or at the other
endpoint when $s\geq s_0$, then by \cite[Lemma~2.1]{PartI} and Step~1,
\begin{align*}
 \delta e^{-C(10L+10S_d+3)}\leq D(x)\leq C_u/r.
\end{align*}
Thus $r\leq r_c$ with $r_c$ independent of the scalar cutoffs.
Take $t_*>\max(t_m,K_*r_c)$. For the functions $f,P,h_p$ of
\cite[Lemma~6.8]{PartI}, we then have $F=f(t)=1$ and $P(t)\leq\eta_c$
at all such bases. If $X=\varnothing$, the collar is empty.
Moreover $|\nabla_\Sigma t|\leq C K_*r^2\leq Ct^2$ by Step~1.
By the chain rule applied to the upper support $h_p(r_*)$ and
local semiconcavity, as in the proof of \cite[Lemma~6.9]{PartI},
we have in distributions
\begin{align*}
 \Delta_\Sigma t\leq h_p'(r)B+b|\nabla_\Sigma t|^2/t,\qquad
 b=\frac{b_r+rh_p''(r)/h_p'(r)}{rh_p'(r)/t}.
\end{align*}
Here the singular part is nonpositive. In testing this inequality
with $\mu^2wP(t)$, where $\mu$ is the collar cutoff of that lemma,
we use $-P'=f'^2+B_0P/t$ and $F=1$ where $\mu<1$. Thus
\begin{align*}
 \int w|\nabla_\Sigma F|^2
 &\leq\int\mu^2w P\left(h_p'(r)B-(B_0-b)|\nabla_\Sigma t|^2/t\right)\\
 &\quad+\int P\nabla_\Sigma t\cdot\nabla_\Sigma(\mu^2w).
\end{align*}
The densities on the right are bounded by $C_fw$, since
$|B|\leq Cr$, $P+f'^2\leq C_fe^{-t}$ and
$|\nabla_\Sigma t|\leq Ct^2$. The error from the cutoff at radius
$j$ is at most $C_f j^{-1}\int w\to0$ for fixed $R$.

For clarity, let $U=\int_\Omega w I_T F^2$. By the cutoff estimates of
\cite[Lemma~6.9]{PartI} and the two angular estimates in the proof
of \cite[Lemma~6.10]{PartI}, we have
\begin{align*}
 (1+\tau)\int w|\nabla_\Sigma F|^2
 &\leq (1+\tau)\int_\Omega w F^2\max\{.80|A|^2,.128 I_T\}\\
 &\quad+\big[(1+\tau)\cdot .131+.003\big]U+C\epsilon_c A_R
       +C_{\rm col}\eta_c N_R\\
 &\quad+C_f\left(R^{-1}(N_R+U)+R^{-2}\int wF^2+\mathcal V_R\right).
\end{align*}
For $s<s_0$, the bound $.80$ uses $tP\leq.79F^2$ up to $t_0$
and the term $C\epsilon_c A_R$ uses $t^3F^2\leq\epsilon_c$ thereafter.
For $s\geq s_0$ the endpoint coefficients use
$.251(.505)<.128$ and $.251(.505)(1.01)^2<.131$, by the area
comparison in Step~1 and the weight comparison in the proof of
\cite[Lemma~6.10]{PartI}. The disk error $.003$ uses
\cite[(6.20)]{PartI}. The term at the other endpoint for
$t>c'R$ is bounded by $C_f e^{-c'R}\int w\leq C_f\mathcal V_R$
for fixed $c'>0$. Thus only the upper area bound enters this step.

Let's define $c_*=\min(c_0/2,c_I/20)$. Given $\epsilon>0$,
choose $\eta_c,\epsilon_c$ so that $C_{\rm col}\eta_c\leq c_0/8$
and $C\epsilon_c\leq c_*\epsilon$. Construct the scalar functions
with these tolerances and then take $R$ so large that
$C_f/R\leq\min(.005,c_0/4)$. Since $I_T\geq.999|A|^2$, we have
\begin{align*}
 (1+\tau)\max\{.80|A|^2,.128 I_T\}-.49995|A|^2&\leq .301I_T,\\
 .49995-.301-(1+\tau)\cdot .131-.003-.005&>.05 .
\end{align*}
Consequently, by the stability estimate, $I_T\geq c_I D$ and
$w(0)\leq1\leq\mathcal V_R$, after division by $c_*$ we obtain
\begin{align*}
    N_R+\int_\Omega wDF^2
       &\leq \epsilon A_R+C_{u,\epsilon}
                  \left(R^{-2}\int wF^2+\mathcal V_R\right),\\
    E&\leq e^{-t}\leq F^2\leq C_{u,\epsilon} E .
\end{align*}
For the second line we used $0\leq k_ps-h_p(s)\leq d_p$ and
$e^{-t}\leq f(t)^2\leq C_f e^{-t}$ from \cite[Lemma~6.8]{PartI}.
On the collar, the balls $B_{4L+1}(\xi)$,
$\xi\in\mathcal X$, form a covering. Since $DE\leq1$, by the area bound
and $w(z)\leq e^{2(4L+1)/R}w(\xi)$ on these balls, we have
\begin{align*}
    J_R\leq C_LN_R+\int_\Omega wDF^2 .
\end{align*}
All the terms to be absorbed are finite. Indeed, since $D,E\leq1$
and $|A|^2\leq CD$ on $S_\delta$ by \cite[Lemma~2.1]{PartI},
the area bound implies $A_R+Z_R<\infty$. By disjointness of the balls
$B_{1/3}(\xi)$, $\xi\in\mathcal X$, we have $N_R\leq C\int_{\R^n}w<\infty$.
Adding $A_R+N_R$ to the estimate for $Z_R$ and using
$(1+D_m)\epsilon_0=1/4$, we have
\begin{align*}
    A_R+Z_R+N_R
       &\leq (1+D_m)(A_R+N_R)+D_mJ_R+C_uw(0)\\
       &\leq \tfrac14 Z_R+
          C_0\left(N_R+\int_\Omega wDF^2+\mathcal V_R\right)\\
       &\leq \tfrac14 Z_R+C_0\epsilon A_R+
                 C_{u,\epsilon}\left(R^{-2}\int wE+\mathcal V_R\right).
\end{align*}
Since $C_0$ is independent of $\epsilon$, we can take $C_0\epsilon\leq1/4$.
By Young's inequality,
\begin{align*}
    C_{u,\epsilon} R^{-2}\int wE
      \leq \tfrac14 Z_R+C'_{u,\epsilon}R^{-4}\int w
      \leq \tfrac14 Z_R+C_uR^{m-4}.
\end{align*}
By absorption and the curvature estimate above, we have
\begin{align*}
    \int_{S_\delta} w(D^2+|A|^4+|\nabla_\Sigma A|^2+H^2)+N_R
      \leq C_u R^{m-4},
\end{align*}
where $|H|\leq CD$ on $S_\delta$ by \cite[Lemma~6.1]{PartI}.

\proofstep{3} Since $w\geq e^{-2\sqrt2}$ on $B_R(y)$ and
$S\subset S_\delta$, we obtain the integral bound in (3).
The argument holds for every sufficiently small fixed threshold,
with $L$ and the scalar test chosen after this threshold. Applying it
with $\delta/20$ in place of $\delta$, we obtain the bound on
$\#(\mathcal N\cap B_R(y))$, since the exceptional set is now
$\Sigma\cap\{D\geq\delta/20\}$. For $1\leq R$ below the fixed lower
bound, we enlarge the ball to that radius. Finally, by (1), (3) and
the Cauchy--Schwarz inequality, we have
\begin{align*}
    \int_{S\cap B_R(y)}(D+|A|^2)
       \leq |S\cap B_R(y)|^{1/2}
            \left(2\int_{S\cap B_R(y)}(D^2+|A|^4)\right)^{1/2}
       \leq C_u R^{m-2}.
\end{align*}
\end{proof}

In the following lemma we collect the estimates we will use
along the normal and along a line making an angle with the normal.

\begin{lemma}\label{lem:4-2}
Under the assumptions of \textbf{Subsection~\ref{subsec:4-2}}, we have
the following estimates.
\begin{enumerate}
\item For every $j\geq0$,
\begin{align*}
    |\nabla^j D|\leq C_jD,\qquad
    |\nabla^j D^2\varphi|\leq C_j\sqrt D .
\end{align*}
In particular, on $B_P(z)$ we have $D\leq e^{CP}D(z)$. If $p=\pm1$ and
$p(u(x)-c)>0$, then we have
\begin{align*}
    1-pu(x)\leq C_u\exp[-\kappa\operatorname{dist}(x,\Sigma)].
\end{align*}
\item At a regular point $z\in\Sigma$, let's define
$\nu=\nabla\varphi(z)/|\nabla\varphi(z)|$ and
$K(x)=(-q''(u(x)))q(u(x))^3D(x)$. There exist $c_I>0$ and $P_*>0$
depending only on $n,W$ such that, for each fixed $P\geq P_*$,
there exists $\delta_P>0$ such that
\begin{align*}
    \int_{-P}^{P}K(z+t\nu)\,dt\geq\sigma c_I D(z)
    \qquad\textnormal{if }D(z)<\delta_P.
\end{align*}
\item Let $e$ be a unit vector, $s=\operatorname{sgn}(e\cdot\nu)$ and
$\mu=|e\cdot\nu|\geq3/4$. We consider a segment $z+\epsilon a e$,
$0\leq a\leq b$, where $\epsilon=\pm1$.
The corresponding well is $p=\epsilon s$. Suppose that $p(u-c)>0$ in its interior and
$q(u(z+\epsilon ae))\leq C_0e^{-\lambda_p\mu a}$. Keeping the increasing
normal $\nu(z)$ at the root fixed, let's define
$J_z(X)=q(u(X))-\partial_{\nu(z)}u(X)$ and
$\xi=\min(\lambda_+,\lambda_-)/8$. Then
\begin{align}\label{eq:directional-column-defect}
 0\leq q(u(X))D(X)\leq 2J_z(X)
 \leq C D(z)e^{(\lambda_p+\xi)a},\qquad X=z+\epsilon a e .
\end{align}
In particular,
\begin{align*}
    q(u(z+\epsilon ae))^3D(z+\epsilon ae)
     \leq C D(z)e^{-\kappa_0a},\qquad
     \kappa_0=3\min_{p=\pm1}\lambda_p/8 .
\end{align*}
Here $C$ depends on $n,W,C_0$, independently of $b$ and $p$.
\end{enumerate}
\end{lemma}
\begin{proof}
By \cite[Lemma~2.1(1)]{PartI}, we have the two derivative bounds in (1).
Integrating $|\nabla\log D|\leq C$ along a segment, we obtain the bound
on $B_P(z)$. The last estimate in (1) was proved in
\textbf{Subsection~\ref{subsec:4-2}}.

For the signed integral, the hypotheses in \cite[Theorem~3.1(1)]{PartI}
are $n\geq2$, the potential in \eqref{eqn:1-1} on $[-1,1]$, a nonconstant
entire solution, the centered translate of $g$, and a centered level
point with small $D(z)$. We fix $\eta=1/8$. We first choose
$P\geq P_*(n,W,\eta)$, then the radius of the graph $S=S(n,W,P,\eta)$,
and finally $\delta_P=\delta(n,W,P,S,\eta)$. In that theorem
$G(\varphi)=q(u)$, $F=G(\varphi)D$ and $\beta(\varphi)=q(u)q''(u)$, so
\begin{align*}
    \sigma I_P(z)=\int_{-P}^P[-\beta(\varphi)q(u)F](z+t\nu)\,dt
    =\int_{-P}^P K(z+t\nu)\,dt .
\end{align*}
The lower bound for the signed normal integral now follows from that theorem.

For (3), we take $v=\nu(z)$ in \textbf{Lemma~\ref{lem:3-1}}.
Since $u$ is not a planar layer, we have $J_z>0$ and
\begin{align*}
    2J_z-q(u)D&=q(u)|\nabla\varphi-\nu(z)|^2\geq0,\\
    J_z(z)&=q(c)(1-\sqrt{1-D(z)})\leq q(c)D(z).
\end{align*}
Take $\delta$ in that lemma for $\xi=\min_p\lambda_p/8$,
decreasing $\delta$ so that $\delta<1-|c|$. Choose $a_0$ so large that
\begin{align*}
    C_0e^{-3\lambda_p a_0/4}<
    \min\{q(v):p(v-c)\geq0,\ |v-p|\geq\delta,\ |v|\leq1\}
    \qquad(p=\pm1).
\end{align*}
The two minima are positive. Since $p(u-c)\geq0$ on the closed
segment and $\mu\geq3/4$, the assumed decay of $q(u)$ implies
$|u(z+\epsilon ae)-p|<\delta$ for $a_0\leq a\leq b$. By
\eqref{eq:logsegment} along $\epsilon e$ with $t_0=a_0$, we have
\begin{align*}
    J_z(z+\epsilon ae)&\leq C D(z)e^{(\lambda_p+\xi)a},\\
    q(u)^3D&\leq2q(u)^2J_z
       \leq C D(z)e^{-(2\mu\lambda_p-\lambda_p-\xi)a}
       \leq C D(z)e^{-\kappa_0 a}.
\end{align*}
This completes the proof.
\end{proof}

\subsection{Columns based at consecutive crossings}\label{subsec:4-4}

Fix a unit vector $e$. A window consists of $k$ points $z_i=x+r_i e$
of $\Sigma$ on the line $x+\R e$, $x\in e^\perp$, with
$r_1<\cdots<r_k$ and $u_e(z_i)\ne0$. We require that there be no other
point of $\Sigma$ between any two consecutive points of the window.
In particular, the signs of $u_e(z_i)$ alternate.

We use the same rule for choosing the ends of each column, also
when the next crossing is outside the window. Fix $2<C_1<C_2<C_3$ and
a smooth nondecreasing function $\xi_0$ with values in $[0,1]$, equal
to zero on $[0,C_1]$, strictly between zero and one on $(C_1,C_2)$ and
equal to one on $[C_2,\infty)$. For a crossing $z_i$ and a choice of
side $\epsilon=\pm1$, let $l$ be the distance to the first point of
$\{u=c\}$ on $z_i+(0,C_3T]\epsilon e$, where $T$ is defined below.
If there is no such point on this segment, then we take $l=+\infty$.
Let's define $\xi=\xi_0(l/T)$, where $\xi_0(+\infty)=1$. We assign to the cut at $z_i+\epsilon Te$ the
weight $\xi$ and to the turn, that is, the zero of $u_e$ on the
open segment between the two crossings, the weight $1-\xi$. We
consider only the choices with positive weight. The pressure at this end is defined by
$(1-\xi)e_u$ evaluated at the turn if $\xi<1$, and by zero otherwise.

For an interior gap we use the same $l,T,\xi$ on the two sides of
the gap. A pure column is obtained by choosing one active end
on each side of a root. In taking the average over the pure
columns, we use the product of the two weights.

Let's define $\mathcal P_+(v)=\sigma^{-1}\int_{-1}^v q(w)\,dw$
and $\mathcal P_-(v)=1-\mathcal P_+(v)$.

\begin{lemma}[Comparison on consecutive columns]\label{lem:4-3}
Under the assumptions of \textbf{Subsection~\ref{subsec:4-2}},
we consider a window of $k$ consecutive crossings in direction $e$.
For an observation point $x_0$, the scales are defined by
\begin{align*}
    \rho=(R^2+|z_1-x_0|^2)^{1/2},\quad s\leq\rho<2s,\quad
    T=M\log\rho,\quad L_0=(1+\log\rho)^2.
\end{align*}
Note that $T$ is the same for all the roots in this window. Assume
that at each selected root $z_i$,
\begin{align*}
    \sup_{\Sigma\cap B_{c_0H_s}(z_i)}D\leq C H_s^{-a_0},\qquad
     H_s=(1+\log s)^{b_{\rm col}}.
\end{align*}
This condition is imposed on the roots of every line in the support
of the horizontal test. Here $a_0>2$ and $b_{\rm col}>\max\{5,4/(a_0/2-1)\}$.
We assume $|\nu_i\cdot e|\geq3/4$ at each selected root,
where $\nu_i=\nabla u(z_i)/|\nabla u(z_i)|$. For the estimate involving
the signed integral we shall require the narrower cone
$|\nu_i-\operatorname{sgn}(u_e(z_i))e|\leq\alpha_*$, with $\alpha_*>0$
sufficiently small. We first fix $M$ sufficiently large and then take $R$
sufficiently large.
If the next crossing $z'$ is at line distance $l\leq C_3T$ from a selected
root, where $C_3$ is the fixed search constant in the end rule, then
$D(z')\leq C H_s^{-a_0}$ and $|e\cdot\nu(z')|\geq 2/3$, even if this crossing
lies outside the selected window. For the local graph $x\mapsto x+r'(x)e$ of
this root over $e^\perp$, we have
\begin{align*}
    |\nabla_x r'|=|\Pi_{e^\perp}\nu(z')|/|e\cdot\nu(z')|\leq\sqrt5/2.
\end{align*}
In the narrower cone we have $|e\cdot\nu(z')|\geq3/4$. If a
selected root and its next crossing bound a gap with a positive turn weight,
then its line length $l$ satisfies
\begin{align*}
    l\geq \frac{a_0\log H_s-C}{1+\max_p\lambda_p}.
\end{align*}
This estimate holds also for a neighbor outside the window. The turn
is unique and its distance from the midpoint of the gap, measured
along the line, is at most $C_W\gamma$ for any fixed sufficiently small
$\gamma>0$ and all sufficiently large $R$. More precisely, in the gap facing $p$, let $z$ be the
normal coordinate measured from the lower root into the gap and
$\mu=|e\cdot\nu_{\rm lower}|$. For any sufficiently small $\gamma>0$
and every fixed $h>0$, we can choose $Q$ large and then $R$ large
so that, at line distance at most $h$ from the midpoint,
\begin{align*}
    E(z)&=(1-pg(pQ))\big(e^{-\lambda_p(z-Q)}
                  +e^{-\lambda_p(\mu l-Q-z)}\big),\\
    |D^j(1-pu-E)|&\leq\gamma E\qquad\textnormal{for }j=0,1,2.
\end{align*}
This comparison and uniqueness of the turn hold also at $l=C_2T$.
At the turn we have
$-p u_{ee}\geq(\lambda_p^2\mu^2-\gamma)E>0$,
where $\mu\geq2/3$ in the original cone and $\mu\geq3/4$ in the
narrower cone. The turn extends as a smooth graph near $l=C_2T$,
and $|\nabla_x\xi_0(l/T)|\leq C/T$.
Let's define
$\lambda_*=\min_p\lambda_p$. At distances $l\geq j\geq0$ from a root
on the same active half, where $u(l),u(j)$ denote the corresponding values on
that half, we have
\begin{align*}
    q(u(l))^2/q(u(j))^2\leq C e^{-3\lambda_*(l-j)/2}.
\end{align*}
The slopes of the active ends are uniformly bounded. On every
pure column $[a,b]$ we have
\begin{align*}
    u_e(x+te)u_e(z_i)>0\quad(a<t<b),\qquad
    \int_a^b u_e(x+te)^2\,dt\leq\sigma .
\end{align*}
Here $\overline B_{A_0}(0)$ denotes the ball outside which $u$ is stable.
For fixed strip widths and all $R\geq R_{\rm ext}$, both column tests,
their end strips and the comparison boxes on shell $s$ have distance
at least $1+c_0H_s/2$ from this ball. Here $R_{\rm ext}$ is independent of the observation point and of the
radius of the outer cutoff.

For an open family of such windows, fix $e$ and the sign of
$u_e$ at the first crossing. The stability inequality \eqref{eqn:4-4}
holds for tests on the individual windows, even when two windows
share a crossing. We require that the tests agree on overlapping
charts of the same window and have compact support in the window
variables $(x,\mathbf r)$, with the closure of their physical supports
compactly contained in the region of stability. We allow piecewise
$H^1$ tests on finitely many Lipschitz pieces in each chart, with
matching traces on the internal faces and zero trace wherever we
extend the test by zero.

Fix $0<c_{\rm ph}<3\lambda_*/4$ and take $M$ sufficiently
large that $2c_{\rm ph}M>6$ and $(7/5)M\lambda_*>5$.
For a sufficiently large fixed constant $C$, the cap error in
the following estimate is defined by
\begin{align*}
    \varepsilon(\rho)=C e^{-2c_{\rm ph}T},\qquad
    e_{\rm cap}=(1+T)\varepsilon(\rho).
\end{align*}
On each cut strip, and between an active cut and the corresponding
turn, including their fixed strips, we have
\begin{align*}
    (1-pu)^2+|\nabla u|^2\leq\varepsilon(\rho)
\end{align*}
for the well $p$ on this side of the root.
At an end of the column through $z_i=x+r_i e$ let $\delta_j=1$
at the lower end and $\delta_j=-1$ at the upper end. Let $I_j$ be
the indicator of the inner side of the turn and let
$R_j=\beta(\delta_j(t-r_i)+T)$, where $\beta$ is smooth and
nondecreasing, zero on $(-\infty,0]$ and one on $[1,\infty)$,
with $|\beta'|\leq2$. The end factor is defined by
$B_j=(1-\xi_j)I_j+\xi_j R_j$, with inactive terms omitted.
For a Lipschitz horizontal amplitude $v$ compactly supported in
this family in the narrower cone we have
\begin{align*}
    vu_e B_-B_+\in H^1,\qquad
    \int_{\R}u_e^2|\nabla_{\rm reg}(B_-B_+)|^2\,dt\leq C\varepsilon(\rho),
\end{align*}
where $\nabla_{\rm reg}$ denotes the gradient away from the turn
graphs. Moreover, the two end pressures and the defect
satisfy \eqref{eqn:4-5}. In the original cone, the height of every pure column
and the height obtained by averaging the active choices both satisfy
\eqref{eq:column-affine-height}.
\end{lemma}
\begin{proof}
\proofstep{1} We first show that all the nearby sheets can be represented
as graphs over the tangent plane at the selected root. Choose
$0<c_{\rm ph}<3\lambda_*/4$ and $M$ as in the statement. Let's define
$H=c_0H_s/10$ and $\alpha=CH^{-a_0/2}$. On $\Sigma\cap B_{10H}(z_i)$
we have $D\leq CH^{-a_0}$, so $|\nabla u|=q(c)\sqrt{1-D}>0$ for large $R$.
Since $\nu=\nabla\varphi/|\nabla\varphi|$, by
\textbf{Lemma~\ref{lem:4-2}}(1), we have
\begin{align*}
    |A|\leq |D^2\varphi|/\sqrt{1-D}\leq C\sqrt D\leq\alpha .
\end{align*}
For $y\in\Sigma$ at distance $d_y=o(H)$ from $z_i$, let $\theta$ be
the angle between the two unoriented normal lines. We claim that
\begin{align*}
    \sin\theta\leq C(d_y/H+H\alpha)=o(1).
\end{align*}
Along an intrinsic path of length $h$,
the normal turns by at most $\alpha h$. We project the sheet through $z_i$
onto its tangent plane at this point and lift the radial segments of length
$cH$,
where $c>0$ is a fixed small constant. The inverse of the differential
of the projection has norm at most two as long as the normal turns by
less than $\pi/3$. Thus each lift has length at most $2cH$ and the
angle stays below $2cH\alpha=o(1)$. If a lift ended before reaching the
boundary of the disk, then the differential of the projection would still be
invertible at its limit point on the regular level surface. Hence we could
continue the lift. By uniqueness and smooth dependence of the lifted radial
paths on their initial directions, we obtain a graph $x_n=f(x')$ on the disk,
with
$Df(0)=0$ and $|D^2f|\leq C\alpha$.

Let $X$ be a unit speed geodesic starting at $y$ with arbitrary
unit tangent vector.
It extends for $|t|\leq c'H$ with $c'$ sufficiently small. Indeed, we have
$|X(t)-y|\leq |t|$ and $|X''|\leq\alpha$, so both its position and
velocity have limits inside the regular ball if the interval ends early.
The vertical distance with sign is defined by
$b(t)=X_n(t)-f(\pi X(t))$, where $\pi$ projects onto the initial
tangent plane. The geodesic either lies in this graph or
stays on one side, since branches of the same regular level meeting
in the interior agree locally. We have $|b(0)|\leq Cd_y$ and
$|b''|\leq C\alpha$. Hence, by Taylor's formula for $b(\pm c'H)$, we have
\begin{align*}
    |\dot b(0)|\leq |b(0)|/(c'H)+ C\alpha H .
\end{align*}
Since $|Df(\pi y)|\leq C\alpha d_y$, by taking the supremum over all
initial unit tangent vectors, we have
\begin{align*}
    \sin\theta
    =\sup_{\substack{v\in T_y\Sigma\\ |v|=1}} |v\cdot\nu(z_i)|
    \leq C(d_y/H+H\alpha).
\end{align*}
The same argument applies to every point of the level surface in
the enlarged comparison box, since $L_0+T=o(H)$. On each of the corresponding sheets, the inverse of the
projection onto $e^\perp$ has uniformly bounded differential. The radial
lifting argument extends
all these graphs over disks of radius $c''H$ in $e^\perp$, with
$|D^2f|\leq C\alpha$. On a common disk the graphs are ordered. Indeed, two of them
which agree at one point agree in a neighborhood of the point by
transversality. Their coincidence set is also closed in the disk.
In particular, if another graph lay strictly between two consecutive graphs at
some point of the smaller box, then it would also lie strictly between them on
the central ray. This contradicts the fact that the two crossings are
consecutive.
If $z'=z_i+\epsilon l e$ is the next point of $\Sigma$ and
$l\leq C_3T$, then $d_{z'}=l=o(H)$. Hence
$|e\cdot\nu(z')|\geq |e\cdot\nu(z_i)|-2\sin\theta
\geq2/3$ for large $R$. In the narrower cone, this lower bound improves to
$3/4$. By differentiating $u(x+r'(x)e)=c$ in $e^\perp$, we have
\begin{align*}
   \nabla_x r'=-\frac{\Pi_{e^\perp}\nu(z')}{e\cdot\nu(z')},\qquad
   |\nabla_x r'|^2=\frac1{|e\cdot\nu(z')|^2}-1\leq\frac54 .
\end{align*}
Thus both roots satisfy the hypotheses of
\textbf{Proposition~\ref{prop:3-1}} with $\mu_0=2/3$. For either gap
sign $p'$, if we allow a fixed loss of $1$ in the exponent, then we have
\begin{align*}
    e^{-(\lambda_{p'}+1)l}\leq C(D(z_i)+D(z'))\leq C'H^{-a_0},
    \qquad
    l\geq\frac{a_0\log H-\log C'}{1+\max_p\lambda_p}.
\end{align*}
We now estimate more precisely how much the two graphs differ
from the corresponding planes. The errors in the slopes and the
heights are bounded, respectively, by
\begin{align*}
    d_1=C\big[(1+T)/H+H\alpha+(L_0+T)\alpha\big],\qquad
    d_2=C(L_0+T)d_1 .
\end{align*}
Indeed, at either root the angle with the first normal line is
$O(T/H+H\alpha)$. Over the first tangent plane, along a segment
of length at most $C(L_0+T)$ the additional change of slope is at
most $C(L_0+T)\alpha$, by the Hessian bound. Integrating this slope
from the projection of the corresponding root, we see that each graph
differs by at most $d_2$ from the parallel plane through its root. To show that both errors tend to
zero, let's define $L=1+\log\rho$, $b=b_{\rm col}$. Then
$T=O(L)$, $L_0=L^2$, $H\asymp L^b$ and $L^2\leq H$ for large $R$. Thus
\begin{align*}
    Ld_1+d_2\leq C L^2d_1
      \leq C\big(L^{3-b}+L^{2-b(a_0/2-1)}\big)=o(1),
\end{align*}
since $b>5$ and $b(a_0/2-1)>4$.
For a true gap we use the tangent plane at the lower root, even
when this root lies outside the window. Indeed, the two normal lines
make an angle $O(T/H+H\alpha)$, so the same projection argument
applies to either tangent plane. In these coordinates the two graphs
lie within $d_2$ of the planes of normal heights $0$ and $\mu l$,
where $\mu$ is the absolute cosine at the lower root. There is no
level point strictly between them. To see this, write the graphs as
$z=f_\pm(Y)$ in the normal coordinates $(Y,z)$ and denote the unit
normal pointing into the gap at the lower root by $n$. Along a line
in direction $e$, the derivative of $z-f_\pm(Y)$ is
$\mu-Df_\pm(Y)\cdot(e-\mu n)\geq2/3-d_1>0$. Thus a point strictly
between these graphs is also between them in the ordering over
$e^\perp$, which we have already excluded. The graphs extend over
the enlarged box since its diameter is $O(L_0+T)=o(H)$.

At a cut we use $\epsilon e$ as the outward direction and
choose $2<C'<C''<C_1$. The next crossing, if it exists, is at
distance greater than $C_1T$. Suppose that there
is a point of the level surface in the enlarged box at normal height
$Q/2\leq z\leq\mu C''T$,
with $\mu=|e\cdot\nu(z_i)|$. Write $x\in e^\perp$ for its projection
relative to the central ray and $f_1,f_0$ for the heights along
$\epsilon e$ of its graph and the graph through $z_i$, respectively.
Since $|x|\leq C L_0$, the normal angle estimate above applies
along the segment $[0,x]$ on both graphs. By the slope formula,
\begin{align*}
    \sup_{[0,x]}|\nabla(f_1-f_0)|&\leq C(L_0/H+H\alpha),\\
    (f_1-f_0)(x)&=z/\mu+O(\alpha L_0^2).
\end{align*}
Indeed, the normal height of the graph through $z_i$ above its
tangent plane is at most $C\alpha|x|^2$. Since $f_0(0)=0$, we have
\begin{align*}
    |f_1(0)-z/\mu|
    \leq C(L_0^2/H+L_0 H\alpha+\alpha L_0^2)=o(1),
\end{align*}
by $b>5$ and $b(a_0/2-1)>4$. Thus $0<f_1(0)<C_1T$,
contrary to the definition of the cut.
We may use the preceding argument for $|Y|_\infty\leq 2L_0$ in the
tangent plane. Since $L_0\gg T\gg Q$ for fixed $Q$, the box
$|Y|_\infty\leq L_0$, $Q\leq z\leq\mu C'T$ has distance at least
$Q/3$ from $\Sigma$. Indeed, a ball of radius $Q/3$ about any of its
points lies in the enlarged box just considered. In a gap the same
argument applies for $Q\leq z\leq\mu l-Q$, since the two graphs
differ in height from their planes by at most $d_2=o(1)$.

\proofstep{2} We next determine the supports of the test functions. Fix
$e$. On a branch over $x\in e^\perp$, we write $z_i=x+r_i(x)e$.
If a neighboring root lies in the interior of the search segment,
then by Step~1 it is transverse and continues locally as a graph.
No level point can appear between the two continued roots. Indeed,
otherwise a sequence of such points would converge either to an
interior level point on the original segment or to one of the
two transverse roots, contrary to local uniqueness in the latter
case. Thus $\xi_0(l/T)$ is smooth on this chart.
If there is no other root in the open search segment at $x_*$,
then only the cut is used near $x_*$. Otherwise we could take
$x_j\to x_*$ with neighboring roots at distances
$0<l_j\leq C_2T(x_j)$. Passing to a subsequence we would have
$l_j\to l_*\leq C_2T(x_*)<C_3T(x_*)$. Local uniqueness at the selected
root excludes $l_*=0$, while $l_*>0$ would produce another root in
the open search segment. This also treats the case $l=C_3T$.

We choose $h_{\rm end}\geq1$ at least as large as the fixed widths of
the cap tapers, smooth end cutoffs and turn bumps, including the
support radius of the bumps in \textbf{Proposition~\ref{prop:5-1}}.
Over the support of a compact horizontal amplitude $v$, let's define
\begin{align*}
    J_i(x)=[r_i(x)-C_2T-h_{\rm end},\ r_i(x)+C_2T+h_{\rm end}].
\end{align*}
The lower end factor vanishes below $J_i(x)$, and the upper one
vanishes above it. Their product therefore vanishes off $J_i(x)$.
Each active turn bump satisfies $|t-\tau|\leq h_{\rm end}$ and
$|\tau-r_i|\leq C_2T$. With $j_0=\partial_e u$, the first stability
test is $j_0H+\Psi$, where $H$ is
$v$ times the two end factors and $\Psi$ is the sum of its weighted
turn bumps. The second test is $q(u)H_0$, where $H_0=vK_-K_+$
uses smooth end factors. On each branch, we have
\begin{align}\label{eqn:4-1}
 \operatorname{supp}(j_0H+\Psi)\cup\operatorname{supp}(q(u)H_0)
 \ \subseteq\!
 \bigcup_{x\in\operatorname{supp}v}\ \bigcup_{i=1}^k
             \{x+te:t\in J_i(x)\}.
\end{align}
The same inclusion holds for the weak derivatives once the
matching of traces has been verified in Step~7.

Fix $z_*\in\Sigma$. By \textbf{Subsection~\ref{subsec:4-2}},
$D(z_*)>0$. Since $s>R/2$, for all sufficiently large $R$ we
have $CH_s^{-a_0}<D(z_*)$. Thus by the collar assumption at $z_i$,
$|z_i-z_*|\geq c_0H_s$.
Let's define $L_s=1+\log s$. The searches, the boxes and the
supports in \eqref{eqn:4-1} lie within distance
$C_{\rm box}L_s^2$ of the corresponding root, since the transverse
widths are $O(L_0)$ and the depths are $O(T+Q+h_{\rm end})$.
For the fixed $M,Q$ and strip widths, choose $R_{\rm ext}$ so large
that the collar bound above excludes $z_*$ and
\begin{align*}
    |z_*|+A_0+1+C_{\rm box}L_s^2\leq \tfrac12 c_0 H_s
    \qquad (s\geq R_{\rm ext}/2).
\end{align*}
This is possible since $H_s=L_s^{b_{\rm col}}$ with $b_{\rm col}>2$.
Thus for every such point $X$ and $R\geq R_{\rm ext}$, uniformly
in $x_0$ and the outer cutoff, we have
\begin{equation}\label{eqn:4-2}
 \begin{aligned}
 |X|-A_0
 &\geq |z_i-z_*|-|z_*|-|X-z_i|-A_0\\
 &\geq c_0H_s-|z_*|-A_0-C_{\rm box}L_s^2
 \geq 1+\tfrac12 c_0H_s .
 \end{aligned}
\end{equation}
The last inequality holds on the closed supports as well.

\proofstep{3} In this step we compare the solution in the gap with the
sum of the two exponential tails. We make the comparison for
every pair of neighboring roots satisfying $l\leq C_2T$, including the
case of equality. Indeed, the estimates in Step~1 hold up to
$C_3T$, and we need only the two roots and the phase between them.
In particular, the comparison is independent of the weight
assigned to the turn.

By \textbf{Lemma~\ref{lem:4-2}}(1), if the distance to the level surface is at least
$cQ$ in phase $p$, then we have $1-pu\leq C_u e^{-c_u Q}$. We first fix the error $\gamma$,
then choose a common depth $Q$ for the two wells, and finally
take $R$ sufficiently large.
Let's define $w=1-pu$. For a face of normal depth $Q$, let $n$
be the unit normal pointing into the gap from this face and let
$X'$ be the point on the corresponding graph with the same tangential
coordinate as $X$ on the face. Thus $X=X'+(Q+O(d_2))n$.
By Step~1, $|p\nu(X')-n|\leq Cd_1$, so
\begin{align*}
   p\nabla\varphi(X')\cdot n
      =\sqrt{1-D(X')}\big(1-\tfrac12|p\nu(X')-n|^2\big)
      =1+O(H^{-a_0}+d_1^2).
\end{align*}
Since $\varphi(X')=0$, by \textbf{Lemma~\ref{lem:4-2}}(1) on
$B_{Q+1}(X')$ and Taylor's formula, with $B_p=1-pg(pQ)>0$ we have
\begin{align*}
   |\varphi(X)-pQ|&\leq C_Q(d_2+d_1^2+H^{-a_0/2}),\\
   |w(X)/B_p-1|&\leq \|g'\|_\infty|\varphi(X)-pQ|/B_p=o_R(1).
\end{align*}
The sign $p$ and the value $B_p$ are the same on both faces.
By \cite[Section~2.1, (2.2)]{PartI} for the centered translate,
$1-pg(pa)\asymp g'(pa)\asymp e^{-\lambda_p a}$ on $a\geq0$.
We measure the normal coordinate
$z$ from the lower root into the gap. Let's define $\mu=|e\cdot\nu_{\rm lower}|$.
In the original cone, both cosines of the angles of incidence are at least $2/3$,
by the angle estimate, even if the lower root is an unselected neighbor.
In the narrower cone, both are at least $3/4$. If $l$ is the length of the gap
along the line, then the comparison function is defined by
\begin{align*}
    E(z)=B_p\big(e^{-\lambda_p(z-Q)}+e^{-\lambda_p(\mu l-Q-z)}\big).
\end{align*}
At a cut we measure $z$ from the selected root along the normal
pointing to that end and take $\mu=|e\cdot\nu(z_i)|$. Thus $z=\mu a$
at outward line distance $a$ for either choice of end. We retain only
the first term of $E$ in this comparison. Let's define
$\lambda=\lambda_p$, $d_\perp=\mu l$ on a true gap, and use
coordinates $(Y,z)$ of the first tangent plane and its inward normal.
On $|Y|_\infty<L_0$ the normal interval is $[Q,d_\perp-Q]$ in a gap
and $[Q,U]$, $U=\mu C'T$, at a cut. Let's define $V(w)=W(p(1-w))$,
$L=-\Delta+\lambda^2$ and
$F(w)=\lambda^2w-V'(w)$. By Taylor's theorem, we have
\begin{align*}
    Lw=F(w),\qquad |F(w)|\leq Cw^2,\quad |F'(w)|\leq Cw
\end{align*}
when $w$ is small. On this entire box, both $w$ and $E$ are bounded by
$\eta_Q=C_u e^{-c_u Q}+2\max_p B_p\longrightarrow0$, after reducing $c_u>0$ if
necessary. We have no prescribed data on the lateral boundary. To estimate its
contribution, we use the auxiliary function defined by
\begin{align*}
    Z=4\eta_Q\sum_{j=1}^m
        \frac{\cosh(\lambda Y_j)}{\cosh(\lambda L_0)}
         +4\eta_Q {\bf1}_{\rm cut} e^{-\lambda(U-z)} .
\end{align*}
The last term occurs only at a cut. Note that $LE=LZ=0$. Choose
$0<\delta'<1/8$ and $K>4C/\lambda_*^2$. We take $Q$ sufficiently large so that
$K(2\|E\|_\infty+\|Z\|_\infty)\leq\delta'/8$ and
$V''>0$ throughout the range of the barriers and $w$. The barriers are
defined by
$Y_\pm=(1\pm\delta')E\pm Z$ and $v_+=Y_+-K Y_+^2$,
$v_-=Y_-+K Y_-^2$ where $Y_->0$. If $LY=0$, then
$L(Y^2)=-\lambda^2Y^2-2|\nabla Y|^2$. Consequently
\begin{align*}
    Lv_+\geq K\lambda^2Y_+^2\geq F(v_+),\qquad
    Lv_-\leq-K\lambda^2Y_-^2\leq F(v_-).
\end{align*}
On a prescribed face $w/B_p=1+o_R(1)$ and $E/B_p=1+o_R(1)$,
where the error is uniform at fixed $Q$ since $l\longrightarrow\infty$.
For large $R$ we have $|w/E-1|\leq\delta'/4$ there.
Since $Z\geq0$ and $KY_+\leq\delta'/8$, on the whole prescribed
face, including the part where $Y_-\leq0$, we have
\begin{align*}
    v_+\geq(1-\delta'/8)(1+\delta')E\geq(1+\delta'/2)E\geq w .
\end{align*}
Where $Y_->0$, we also have
$v_-\leq(1+\delta'/8)(1-\delta')E\leq(1-\delta'/2)E\leq w$.
On a lateral face or at the free top $Z\geq4\eta_Q$, so $Y_-\leq0$
and $v_+\geq(1-\delta'/8)Z\geq w$. On $Y_-=0$ the lower barrier
vanishes. By the comparison principle for $-\Delta+V'$, these inequalities
hold throughout the box.
For $|Y|_\infty\leq L_0/2$ the ratio of the lateral part of $Z$ to
$E$ is at most $C_Q e^{-\lambda L_0/2+C\lambda T}=o_R(1)$. At a cut
the free-top term divided by $E$ is at most
$C_{Q,h}e^{-\lambda\mu(C'-2)T}$ for $z\leq\mu(T+h)$, with any
fixed strip width $h$. It follows that $|w-E|\leq C\delta' E$
in the interior region under consideration, including the balls of radius two
centered on the ray at distance at least three from the prescribed faces.
On such a ball about $X$, the ratio $E/E(X)$ lies between
$e^{-2\lambda}$ and $e^{2\lambda}$. The interior gradient estimate
for $\Delta w=V'(w)$ bounds $|\nabla w|\leq CE(X)$ on the unit ball.
Thus $\|F(w)\|_{C^{0,1/2}}\leq CE(X)^2$ there. By the interior Schauder
estimate for $L(w-E)=F(w)$, we have
\begin{align*}
    |\nabla(w-E)(X)|+|D^2(w-E)(X)|
    \leq C(\delta' E(X)+E(X)^2).
\end{align*}
The constants here depend on the fixed wells and dimension. Given $\gamma$, we
first decrease $\delta'$, then increase $Q$ and finally increase $R$ so that
$|w-E|+|\nabla(w-E)|+|D^2(w-E)|\leq\gamma E$ at these points.
At a cut we use the preceding bound for the free top with $h$ enlarged
by $3$, since a ball of radius two increases $z$ by at most $2\leq3\mu$.

\proofstep{4} We are now in a position to locate the turn and estimate
the energy there. We first claim that in the direction from the
lower root to the upper one, $w_e$ is negative on the lower collar
and positive on the upper collar. Indeed, on the collars we have
$|D^2\varphi|\leq C_QH^{-a_0/2}$, whereas
$|\varphi_e|=|e\cdot\nu|\sqrt{1-D}\geq(2/3)\sqrt{1-D}$
at either root, including an unselected neighbor in the original cone.
On each fixed collar, the derivative has
the same sign as at the corresponding root since its variation
is at most $C_Q H^{-a_0/2}$. Here the normal depth of each collar is $Q+3$,
which corresponds to a distance of at most $3(Q+3)/2$ along the line.
Between the collars, we have
$w_{ee}\geq(\lambda^2\mu^2-\gamma)E\geq(4\lambda_*^2/9-\gamma)E>0$
for $\gamma<4\lambda_*^2/9$. Thus a true gap has exactly
one turn. Write $E=E_-+E_+$ in the order of the two terms above. Then
\begin{align*}
    E_z=\lambda_p(E_+-E_-),\qquad E_{zz}=\lambda_p^2E,\qquad
    |E_e|=\mu|E_z|,\quad E_{ee}=\mu^2\lambda_p^2 E .
\end{align*}
Since $w_e=0$ at a turn, we have $\mu|E_z|=|E_e-w_e|\leq\gamma E$.
We choose $0<\gamma<\min\{1/4,\lambda_*/4,2\lambda_*^2/9\}$.
Since $\mu\geq2/3$ on the original cone,
\begin{align*}
    w_{ee}&\geq (\mu^2\lambda_p^2-\gamma)E\geq c_W w, \\
      |\nabla u|&=|\nabla w|\leq(1+\mu^{-1})\gamma E\leq C\gamma w .
\end{align*}
By Taylor's formula at $p$, we have
$W(u)=\lambda_p^2w^2/2+O(w^3)$, hence $c_W w^2\leq e_u\leq C_W w^2$.
Near the turn, the same estimate for the second derivatives bounds
$|\nabla_xw_e|$ by $Cw$. Since $w_{ee}\geq c_Ww$, by implicit differentiation,
the graph of the turn has uniformly bounded slope wherever the comparison with
the two faces applies. In particular, $(u-p)u_{ee}=w w_{ee}\geq c e_u$ and
$|\nabla u|\leq C\gamma\sqrt{e_u}$ at every true turn. More precisely,
$E_z/E=\lambda_p\tanh(\lambda_p(z-\mu l/2))$, so at the turn
$|z-\mu l/2|\leq C_W\gamma$. Since $z$ increases at rate $\mu\geq2/3$ along the line,
the distance from the turn to the midpoint is at most $C_W\gamma$.
In particular,
\begin{align*}
    w=2(B_p e^{\lambda_p Q})e^{-\lambda_p\mu l/2}(1+O_W(\gamma)),
    \qquad e_u=\tfrac12\lambda_p^2 w^2(1+O_W(\gamma^2+w)).
\end{align*}
For fixed $Q$ we have $w=o_R(1)$ at the turn, since $\mu l\longrightarrow\infty$
uniformly. On each half the tail from the opposite face is bounded
by a fixed multiple of the nearer tail by the location of the turn.
On the root collar
$|p\varphi-\mu_i a|\leq C_Q(aD(z_i)+a^2H^{-a_0/2})=o_R(1)$, where
$a$ is the outward line distance from $z_i$ and
$\mu_i=|e\cdot\nu(z_i)|$ is the cosine at that root. The bound for $(\log g')'$ and
$g'(pa)\asymp e^{-\lambda_p a}$ therefore extend the comparison
to that collar. On any fixed end strip the comparison bounds $w$ by
a fixed multiple of its end value and the interior derivative estimates
bound $|\nabla w|+|D^2w|$ by the same multiple.
On each outward half-column, at distance $a$ along the
line from its own root, we have $q(u)\asymp e^{-\lambda_p\mu a}$.
For the upper root in a true gap,
$\lambda_p|\mu_{\rm upper}-\mu_{\rm lower}|l\leq C_Wd_1 T=o(1)$.
In the transition region $C_1T\leq l\leq C_2T$, the selected root
has cosine $\mu_i\geq3/4$. Since $|\mu-\mu_i|l\leq C d_1T=o(1)$,
at the turn we have
\begin{align*}
    e_u\leq C_W e^{-\lambda_p\mu l}
         \leq C_W e^{-3\lambda_* C_1T/4}
         \leq C_W e^{-2c_{\rm ph}T} .
\end{align*}
The last inequality follows from $C_1>2$ and $c_{\rm ph}<3\lambda_*/4$.

At a cut we have $\partial_a w<0$ on the fixed collar by the
same argument as at the ends of a gap. Between this collar and the
cut, by the comparison with one exponential, we have
\begin{align*}
   \partial_a w\leq\partial_a E+\gamma E
             =-(\lambda_p\mu-\gamma)E<0.
\end{align*}
Thus $u_e$ has the sign of $u_e(z_i)$ throughout the interior of
every pure column $[a,b]$. By Modica's estimate and a change of variables,
\begin{align*}
   \int_a^b u_e^2\,dt\leq\int_a^b q(u)|u_e|\,dt
   =\left|\int_{u(x+ae)}^{u(x+be)}q(v)\,dv\right|\leq\sigma .
\end{align*}

Every point of the cut strip has distance at least $T-O(1)$ from the nearer
root. In the transition region, the distance from any point between the cut
and the turn to the other root is at least $l/2-O(1)\geq C_1T/2-O(1)$. By the
one- or two-face comparison and its first derivative bounds on the
fixed end strips, we therefore have
\begin{align*}
    (1-pu)^2+|\nabla u|^2\leq C e^{-2c_{\rm ph}T}=:\varepsilon(\rho),
     \qquad e_{\rm cap}:=(1+T)\varepsilon(\rho)\leq C\rho^{-5}.
\end{align*}
Here $c_{\rm ph}<3\min_p\lambda_p/4$ and $2c_{\rm ph}M>6$ were
fixed above. By transversality at the first root, we have
$|\nabla_x\rho|\leq (1+|\nabla_xr_1|^2)^{1/2}\leq4/3$.
In the transition region $C_1\leq l/T\leq C_2$, the slopes of both root graphs
are bounded. Hence $|\nabla_xT|\leq 4M/(3\rho)$ and
$|\nabla_x\xi_0(l/T)|\leq C(|\nabla_x l|+C_2|\nabla_xT|)/T\leq C/T$.

\proofstep{5} We next show how to deduce a lower bound for the signed
integral along the column from the corresponding bound along the
normal. We apply \textbf{Lemma~\ref{lem:4-2}}(3) to each half-column, taking
$p=\epsilon\operatorname{sgn}(u_e)$ in the direction $\epsilon e$. On both sides of the selected root
we can use its own cosine $\mu_i=|e\cdot\nu(z_i)|\geq3/4$, since replacing the cosine at
the lower root changes the exponent by $O(d_1T)$. Consequently, the
decay rate in \textbf{Lemma~\ref{lem:4-2}}(3) is the same on both half-columns.
On the other hand, by \textbf{Lemma~\ref{lem:4-2}}(2), we have the required bound
for the signed integral along the normal.
Let $L_\epsilon$ be the length of the half-column in direction
$\epsilon e$. Since $q''$ and $q'''$ are bounded by the factorization
at the wells in \textbf{Subsection~\ref{subsec:4-3}}, we can choose
$P\geq P_*$ so large that
\begin{align*}
    \sum_{\epsilon=\pm1}\int_P^{L_\epsilon}
           |K(z_i+\epsilon ae)|\,da
    \leq \frac{2C\|q''\|_\infty}{\kappa_0}e^{-\kappa_0 P}D(z_i)
    \leq\tfrac14\sigma c_I D(z_i).
\end{align*}
On $B_{P+1}(z_i)$, by \textbf{Lemma~\ref{lem:4-2}}(1), we have
\begin{align*}
    |\nabla K|\leq C(D|\nabla u|+|\nabla D|)\leq C_P D(z_i).
\end{align*} If we replace $\nu(z_i)$ by
$\operatorname{sgn}(u_e)e$, then the resulting error is at most
$C_P P^2|\nu(z_i)-\operatorname{sgn}(u_e)e|D(z_i)$.
Here we used
$\int_{-P}^P |t|\,dt=P^2$. Choose $\alpha_*>0$ so small that
$C_P P^2\alpha_*\leq\sigma c_I/4$ and $1-\alpha_*^2/2>3/4$.
In the narrower cone the error is then at most $\sigma c_I D(z_i)/4$.
Since $D(z_i)\leq CH^{-a_0}\longrightarrow0$, for large $R$ we have
$D(z_i)<\delta_P$. Both $T$ and $l/2-C_W\gamma$ tend to infinity,
so the interval of radius $P$ is contained in each pure column.
For either sign of $u_e(z_i)$ the central interval is unchanged by
reversing the integration direction. Thus for each pure choice we have
\begin{align*}
    \int_{\rm column}(-q''(u))q^3D\,dt
    \geq \sigma c_I D(z_i)-\tfrac14\sigma c_I D(z_i)
                        -\tfrac14\sigma c_I D(z_i)
    =\tfrac12\sigma c_I D(z_i).
\end{align*}
By integrating
the half-column decay estimate, we also have $\int_{\rm column}q^3D\,dt\leq C D(z_i)$.
Hence the signed integral controls both the defect at the root and this
column integral.

\proofstep{6} We now prove the stability inequality for the whole family
of windows. Fix $e$ and the sign $p$ of $u_e$ at the first root.
For $x\in e^\perp$, let $\mathcal B_{e,p}(x)$ be the family of tested ordered tuples
$\mathbf r=(r_1,\ldots,r_k)$ of consecutive root heights on $x+\R e$ with the prescribed sign.
If two charts represent the same tuple, then we count it only
once. If two distinct tuples have a common root, then we use
the column at this root for each of the two tuples. In each
case we compute $T$ from the first root of the corresponding
tuple. For any function $f$ on the windows, the integral is
defined by
\begin{align}\label{eqn:4-3}
 \int_{\mathcal B} f\,dx
 :=\int_{e^\perp}\sum_{\mathbf r\in\mathcal B_{e,p}(x)}
                    f(x,\mathbf r)\,dx .
\end{align}
By exterior stability and \cite[Lemma~1.1]{Devyver}, there is a
positive solution $h$ of $-\Delta h+W''(u)h=0$ in $\R^n\setminus K_0$.
By interior regularity $h$ is smooth there. We will also use the
following ground state identity in \textbf{Sections~\ref{sec:5} and~\ref{sec:7}}.
For smooth $a,Z$ and $\psi\in H^1_{\rm loc}$, by the product rule
(see also \cite[(2.12)]{FS}), we have
\begin{align}\label{eq:ground-state}
 a|\nabla(Z\psi)|^2
 =aZ^2|\nabla\psi|^2-Z\psi^2\operatorname{div}(a\nabla Z)
       +\operatorname{div}(aZ\psi^2\nabla Z).
\end{align}
Let $\varphi_{\mathbf r}(x,t)$ be the test on the window $\mathbf r$.
Taking $a=1$, $Z=h(x+te)$ and $\psi=\varphi_{\mathbf r}/h$, we
have $-Z\psi^2\Delta Z=-W''(u)\varphi_{\mathbf r}^2$.
The last term in \eqref{eq:ground-state} integrates to zero after
summing over the windows. Indeed, the implicit function theorem
provides local graphs $\mathbf r=\mathbf r(x)$ since all the
crossings are transverse. Choose a finite smooth partition of unity
$\{\chi_\alpha\}$ on the compact support subordinate to these charts.
The traces of $\varphi_{\mathbf r}$ agree across each internal face
and vanish wherever we extend by zero. Thus the face integrals cancel.
The remaining terms sum to zero on each window since
$\sum_\alpha\nabla_x\chi_\alpha=0$. Consequently
\begin{align}\label{eqn:4-4}
 \int_{\mathcal B}\int_{\R}
 \bigl(|\nabla_{x,t}\varphi_{\mathbf r}|^2+
 W''(u)\varphi_{\mathbf r}^2\bigr)\,dt\,dx
 =\int_{\mathcal B}\int_{\R} h^2
      |\nabla_{x,t}(\varphi_{\mathbf r}/h)|^2\,dt\,dx\geq0 .
\end{align}
Here the derivatives in $x$ are taken along the local graphs.
The support condition for the column tests follows from
\eqref{eqn:4-1} and \eqref{eqn:4-2}.

\proofstep{7} We are going to use two test functions, one to estimate the
pressures at the two ends and the other to estimate the defect
at the root. Fix an index $i$, write $z=z_i$ and let $v$ be a Lipschitz amplitude
compactly supported in the narrower cone of Step~5.
We first verify the trace conditions in Step~6 for the two
test functions $j_0H+\Psi$ and $q(u)H_0$ on column $i$, where $j_0=u_e$.

Consider an end at which $l(x_*)=C_2T(x_*)$.
Since $C_2<C_3$, by Step~2 both roots continue smoothly near $x_*$.
By Steps~3 and~4 the intervening turn at $x_*$ is unique and
satisfies $u_e=0$, $u_{ee}\ne0$. By the implicit function theorem
its height $\tau(x)$ extends smoothly over a whole base ball about
$x_*$, including the part with $l>C_2T$. After shrinking this ball,
the graph stays between the roots and agrees with the active turn
wherever $l<C_2T$, by uniqueness. On this chart we use the same
formula throughout, with turn weight $A=1-\xi_0(l/T)$.
Since $A=\nabla_x A=0$ wherever $l\geq C_2T$, the weighted turn bump
and the weighted smooth turn cutoff extend by zero there with
bounded weak derivatives. The weighted jump factor can also be
written throughout the chart as
\begin{align*}
    A(x){\bf1}_{\{\delta(t-\tau(x))>0\}}+(1-A(x))R_{\rm cut}(x,t),
\end{align*}
where $\delta=1$ at a lower end and $-1$ at an upper end, and
$R_{\rm cut}$ is the smooth cut taper. In particular, no subdivision along
$\{l=C_2T\}$ is needed. At $l=C_1T$ the cut height $r_i\pm T$ is
smooth and its weight and first derivatives vanish, so the same
description applies. Near $l=C_3T$ or in the absence of a neighbor
in the search interval we use the pure cut of Step~2.

On each smaller chart the only jump faces are the graphs of at most
two turns. They lie on opposite sides of $r_i$, so they divide the
column into at most three Lipschitz pieces. The traces of $j_0H$
on either side of a turn are zero since $j_0(x,\tau(x))=0$.
The bump sum $\Psi$ and the second test $q(u)H_0$ are continuous
across each such graph. All factors on each piece are locally
Lipschitz up to its faces. The tapers and bumps vanish at their outer
edges. Horizontally we use $v$ on the whole chart, including its
zero set, and the tests vanish near the boundary of the open family
by compact support. By compactness of the support of $v$ and \eqref{eqn:4-1},
finitely many smaller charts suffice and the values and piecewise
gradients are square integrable. Thus \eqref{eqn:4-4} applies to both
tests, also when the switches at the two ends occur simultaneously.
In this step $Q_u$ denotes the quadratic form on the left of
\eqref{eqn:4-4}. We integrate by parts on the local graphs as in Step~6.
For a Lipschitz amplitude $v$, the quantity in the upper bound below
is defined by
\begin{align*}
    E_0(v)=\int\big[(1+e_{\rm cap})|\nabla v|^2+e_{\rm cap}v^2\big]\,dx .
\end{align*}
If $P_-,P_+$ denote the two end pressures, then the required estimate is
\begin{align}\label{eqn:4-5}
 \int\!\left(P_-+P_++D(z)+\int_{\rm column}q^3D\,dt\right)v^2\,dx
 \leq C E_0(v).
\end{align}
First we use the test involving the directional derivative to estimate
the pressures. For this fixed column $i$, all the integrals include
the sum over the windows in \eqref{eqn:4-3}. Let $t_j$ be an active turn and $p_j$ the
corresponding well. Let's define $A_j=1-\xi_j$, $\Pi_j=e_u(x,t_j)$ and
$\delta_j=+1$ at the lower face and $-1$ at the upper face.
If $A_j=0$, then we omit all terms involving the turn. With the end factors $B_j$ of the statement, let's define $H=vB_-B_+$.
We choose a smooth bump function $\chi$ of
fixed support with
$\chi(0)=1$ and a constant $\theta>0$. Let's define
\begin{align*}
    \Psi_j=\theta\delta_j A_jv(u-p_j)\chi(t-t_j),\qquad
    \Psi=\sum_j\Psi_j,\qquad
    S=\sum_j\int A_j^2\Pi_jv^2\,dx .
\end{align*}
The two turn strips are disjoint since the distance of each active
turn from the root tends uniformly to infinity. On such a strip
we have $H=A_jv$ on the inner side and $H=0$ on the outer side.
Indeed, the opposite end factor is one. If the cut at this end
is also active, then its taper vanishes throughout the strip since
\begin{align*}
    |t_j-r_i|-T\geq l/2-T-C_W\gamma
       \geq (C_1/2-1)T-C_W\gamma\longrightarrow\infty .
\end{align*}
At $t=t_j$ we have
$j_0=0$ and $\nabla j_0=u_{ee}(-\nabla_x t_j,1)$. The jump of $H$
from the outer to the inner side is $A_jv$. On each piece, since
$\Delta j_0=W''(u)j_0$, we have
\begin{align*}
    \nabla(j_0H)\cdot\nabla\Psi+W''(u)j_0H\Psi
    &=(j_0\nabla\Psi-\Psi\nabla j_0)\cdot\nabla H\\
        &\quad+\operatorname{div}(H\Psi\nabla j_0).
\end{align*}
By this identity and \eqref{eq:ground-state} on the two sides, we obtain
\begin{align*}
    Q_u(j_0H)&=\int j_0^2|\nabla_{\rm reg}H|^2,\\
    Q_u(j_0H,\Psi)&=\int(j_0\nabla\Psi-\Psi\nabla j_0)
                               \cdot\nabla_{\rm reg}H\\
    &\quad-\theta\sum_j\int A_j^2v^2(1+|\nabla_x t_j|^2)(u-p_j)u_{ee}\,dx .
\end{align*}
Here $\nabla_{\rm reg}$ is computed on each open side, and $Q_u(\cdot,\cdot)$
is the bilinear form. In the second line the outward area vector is
$-\delta_j(-\nabla_x t_j,1)\,dx$. This explains the sign of the boundary term
at each end. Since $(u-p_j)u_{ee}\geq c\Pi_j$, the face term is at most
$-c\theta S$. On a turn strip,
$|u-p_j|+|\nabla u|+|j_0|+|\nabla j_0|\leq C\sqrt{\Pi_j}$.
Let's define $v_j=A_jv$ and $Z_v=\sum_j\int\Pi_j|\nabla_xv_j|^2\,dx$.
Since $\Pi_j\leq C\varepsilon$ wherever $\nabla A_j\ne0$ and
$|\nabla A_j|\leq C/T$, we have
\begin{align*}
    Z_v&\leq 2\sum_j\int \Pi_j
        \big(A_j^2|\nabla_xv|^2+v^2|\nabla_x A_j|^2\big)\,dx\leq CE_0(v),\\
    |\Psi_j|+|\nabla\Psi_j|
    &\leq C\theta\sqrt{\Pi_j}(|v_j|+|\nabla_xv_j|).
\end{align*}
By the bounded strip widths, $Q_u(\Psi)\leq C\theta^2(S+Z_v)$.
Moreover, since $|\nabla_{\rm reg}H|\leq|\nabla_xv_j|$ on each strip,
by Cauchy's inequality we have
\begin{align*}
    \left|\int(j_0\nabla\Psi-\Psi\nabla j_0)\cdot\nabla_{\rm reg}H\right|
    &\leq C\theta\big(Z_v+\sqrt{SZ_v}\big)\\
    &\leq (c\theta/2)S+C_c\theta E_0(v).
\end{align*}
For $B_j=A_j I_j+\xi_jR_j$, off the jump face we have
\begin{align*}
    \nabla_{\rm reg} B_j
    =\xi_j\nabla R_j+(R_j-I_j)\nabla\xi_j .
\end{align*}
The first term is supported on an active cut strip of bounded
width. The second is supported in the transition between the cut
and the turn, including their strips, with $|\nabla\xi_j|\leq C/T$.
On both supports $j_0^2\leq C\varepsilon$. It follows that
\begin{align*}
    \int j_0^2|\nabla_{\rm reg}B_j|^2\,dt
    \leq C\varepsilon\big(1+(1+T)/T^2\big)\leq C'\varepsilon .
\end{align*}
On each side of the column the support of the end factor extends
at most to the farther active end. Thus by Step~4 the integral of
$j_0^2$ over the support of the product is at most $\sigma$.
By the product rule, we have
$Q_u(j_0H)\leq CE_0(v)$.
By \eqref{eqn:4-4}, for $0<\theta\leq1$ we have
\begin{align*}
    0\leq Q_u(j_0H)+2Q_u(j_0H,\Psi)+Q_u(\Psi)
    \leq CE_0(v)-(c\theta-C\theta^2)S .
\end{align*}
We choose $\theta$ such that $C\theta<c/2$.
Moreover, $(A_j-A_j^2)\Pi_j\leq C\varepsilon$ on the switch and is zero
elsewhere. Therefore $\sum_j\int P_jv^2\leq CE_0(v)$.

We next use the second test to estimate the defect. Let $I_j^t,I_j^c$ be the characteristic functions of the
inner sides of the turn and the cut, respectively, and let $R_j^t,R_j^c$ be
their smooth approximations with bounded slopes on the fixed end strips. Let's
define $m_j=A_jI_j^t+\xi_jI_j^c$, $K_j=A_jR_j^t+\xi_jR_j^c$ and
$H_0=vK_-K_+$. The averaged column indicator is $m_-m_+$, and
\begin{align*}
    m_j-K_j^2
    =A_j(I_j^t-(R_j^t)^2)+\xi_j(I_j^c-(R_j^c)^2)
          +A_j\xi_j(R_j^t-R_j^c)^2 .
\end{align*}
Let's define $J=(-q''(u))q^3D$. The first difference is supported on a turn
strip where $|J|+q^2\leq C\Pi_j$, and the second is supported on a cut strip
where $|J|+q^2\leq C\varepsilon$. The support of the last difference has length
$O(1+T)$ and
$|J|+q^2\leq C\varepsilon$ whenever its coefficient is positive.
By differentiating off the endpoints of the strips, we have
\begin{align*}
    \nabla K_j=A_j\nabla R_j^t+\xi_j\nabla R_j^c
                   +(R_j^c-R_j^t)\nabla\xi_j .
\end{align*}
The slopes of the ends are bounded and $|\nabla\xi_j|\leq C/T$.
Since $A_j\Pi_j\leq A_j^2\Pi_j+C\varepsilon$ and all the factors
lie in $[0,1]$, by the product rule we obtain
\begin{align*}
    \int \big(|J|\,|m_-m_+-K_-^2K_+^2|+
                q^2|\nabla(K_-K_+)|^2\big)\,dt
    \leq C\sum_j A_j^2\Pi_j+C e_{\rm cap}.
\end{align*}
By \cite[(2.9) and its proof]{PartI}, with $D$ denoting the defect $r$ there,
$(-\Delta+W''(u))q(u)=q''(u)q(u)^2D$.
Thus by \eqref{eq:ground-state} on the window charts as in
Step~6, with $a=1$, $Z=q(u)$ and $\psi=H_0$, and by
\eqref{eqn:4-4}, we have
\begin{align*}
    0\leq Q_u(q(u)H_0)
    =\int\big(q^2|\nabla H_0|^2-JH_0^2\big)\,dt\,dx .
\end{align*}
The support of $K_-K_+$ lies in the column with the farther
active end on each side, enlarged by the two strips of fixed
width. On each half of this column we apply the decay estimate
in the statement with initial distance zero. Since $0\leq K_\pm\leq1$
and $q$ is bounded on the strips, we have
\begin{align*}
   \int q^2 K_-^2K_+^2\,dt
     &\leq C+2C q(c)^2\int_0^\infty e^{-3\lambda_* a/2}\,da
       \leq C'.
\end{align*}
Combining these bounds, we obtain
\begin{align*}
    \int J m_-m_+v^2\,dt\,dx\leq CE_0(v)+CS\leq C' E_0(v).
\end{align*}
For each pure choice the signed integral on the left controls
$D(z)+\int q^3D\,dt$ by the estimates above. Taking the weighted average,
adding the pressure estimate and summing over the windows, we obtain
\eqref{eqn:4-5}.
The column integral in \eqref{eqn:4-5} averages the active end
choices. If we need all $k$ columns, then we sum over $i$.

\proofstep{8} Finally we compare the height of the column with the height
of the root. In this estimate and in the stress estimate below,
we use the fact that $\mu_{\rm aff}=\mu\sqrt{1-D(z_i)}\geq7/10$ for all sufficiently large $R$.
On this half-column, the decay exponent in the integral comparing
the solution with its affine profile is at least
\begin{align*}
    2\lambda_p\min(\mu,\mu_{\rm aff})
    -\tfrac12\big(\lambda_p(1+\mu)+\lambda_*/8\big)
    \geq(7/5-17/16)\lambda_p>0 .
\end{align*}
Denote the height of the root by $r$ and write
$s_r=\operatorname{sgn} u_e$ there, $V=s_r\varphi$,
$p_0=\nabla V(x+re)$ and $m_0=p_0\cdot e=\mu_{\rm aff}$.
On a pure interval $[a,b]$, the height is defined by
$h_{ab}=b-\int_a^b \mathcal P_{s_r}(u)\,dt$.
For the column averaged over its end choices, with height $h$, we claim
\begin{align}\label{eq:column-affine-height}
 |h-r|+|\nabla_xh-\nabla_xr|
       \leq C\big(\sqrt{D(z_i)}+\rho^{-5}\big).
\end{align}
The same estimate holds for every pure choice $h_{ab}$.
We first explain why we chose the centered level.
For this purpose let's define $G=g'$ and $\Phi(v)=\mathcal P_{s_r}(g(s_r v))$.
Since $\Phi'(v)=G(s_r v)^2/\sigma$, by integrating by parts on the two half-lines, we have
\begin{align*}
    \int_{\mathbb R}(\Phi(v)-{\bf1}_{\{v>0\}})\,dv
    =-\sigma^{-1}\int_{\mathbb R}vG(s_rv)^2\,dv=0
\end{align*}
by the choice of the centered translate of $g$. The boundary terms at infinity vanish
by exponential decay. On each active half-column, let's define $y=|t-r|$,
$\tau=\operatorname{sgn}(t-r)$, $p=s_r\tau$, $\mu=|e\cdot\nu(z_i)|$ and
$\beta_p=(\lambda_p(1+\mu)+\lambda_*/8)/2$. By Step~4 we have
$q(u)\asymp e^{-\lambda_p\mu y}$ on either half with the cosine
at its own root. Thus by \eqref{eq:directional-column-defect} with
the fixed normal $\nu(z_i)$ and \textbf{Lemma~\ref{lem:4-2}}(1), we have
\begin{align*}
    D\leq 2J_{z_i}/q\leq C D(z_i)e^{2\beta_p y},\qquad
    |D^2V|\leq C\sqrt{D(z_i)}e^{\beta_p y}.
\end{align*}
By integrating once and twice along the line, we have
\begin{align*}
    |\nabla V-p_0|&\leq C\sqrt{D(z_i)}(e^{\beta_p y}-1)/\beta_p,\\
    |V-m_0(t-r)|&\leq C\sqrt{D(z_i)}
                    (e^{\beta_p y}-1-\beta_p y)/\beta_p^2 .
\end{align*}
Both arguments $V$ and $m_0(t-r)$ have sign $\tau$. For any $v$ between them,
we have $|v|\geq\min(|V|,m_0y)$. Since $G(pz)\asymp e^{-\lambda_p z}$
for $z\geq0$ and $G(s_rV)=q(u)\asymp e^{-\lambda_p\mu y}$, we have
$\Phi'(v)\leq Ce^{-k_p' y}$, where $k_p'=2\lambda_p\min(\mu,m_0)>\beta_p$
by the displayed decay exponent. By the mean value theorem, we therefore have
\begin{align*}
    |\Phi(V)-\Phi(m_0(t-r))|
      \leq C\sqrt{D(z_i)}e^{-(k_p'-\beta_p)y}.
\end{align*}
If an end is at distance $y_i$ from $r$, then the omitted fraction
$|\Phi(V)-{\bf1}_{\{t>r\}}|$ and the omitted affine integral
$\int_{y_i}^\infty|\Phi(\tau m_0 y)-{\bf1}_{\{\tau>0\}}|\,dy$
are each bounded by $Ce^{-k_p'y_i}$, by integration of $G^2$.
At a cut, $y_i=T$ and $k_p'M>5$. At a turn, we have $V_e=0$, so
$7/10\leq m_0\leq C\sqrt{D(z_i)}e^{\beta_p y_i}$. In either case
$e^{-k_p' y_i}\leq C(\sqrt{D(z_i)}+\rho^{-5})$.
Integrating the estimate obtained by the mean value theorem, we can
now use the vanishing of the first moment on the whole line. Since
$h_{ab}-r=-\int_a^b(\Phi(V)-{\bf1}_{\{t>r\}})\,dt$,
this proves the value estimate.

To estimate the derivative, let's define $d_-=\Phi(V(a))$ and
$d_+=1-\Phi(V(b))$. By Leibniz's rule and the identity
$\int_a^b q^2V_e\,dt/\sigma=1-d_--d_+$, we have
\begin{align*}
    \nabla_x h_{ab}-\nabla_xr
    =d_-(\nabla_x a-\nabla_xr)+d_+(\nabla_x b-\nabla_xr)
    -\sigma^{-1}\int_a^b q^2(\nabla_x V+V_e\nabla_xr)\,dt .
\end{align*}
Since $V(x+r(x)e)=0$, we have $p_0^\perp+m_0\nabla_xr=0$. We subtract this
identity inside the last integral. On each half-column, the absolute value of
the resulting integral is bounded by
$C\sqrt{D(z_i)}\int_0^\infty e^{-(k_p'-\beta_p)y}\,dy$.
Since the slopes at both ends are uniformly bounded and $d_-+d_+$ satisfies
the above estimate for the omitted fractions, we obtain the derivative
estimate for each pure choice. Finally, we write
$h=\sum_\alpha\omega_\alpha h_\alpha$, where the sum contains at most four
terms. Since $\sum\omega_\alpha=1$ and $|\nabla_x\omega_\alpha|\leq C/T$,
\begin{align*}
    \nabla_x(h-r)=\sum_\alpha\omega_\alpha\nabla_x(h_\alpha-r)
                     +\sum_\alpha(h_\alpha-r)\nabla_x\omega_\alpha .
\end{align*}
By the estimates for the pure choices, we obtain
\eqref{eq:column-affine-height} uniformly throughout the transition region.
Further, for $a\geq b\geq0$ measured from the root on this same half,
\begin{align*}
    q(u(a))^2/q(u(b))^2\leq C e^{-2\lambda_p\mu(a-b)}
    \leq C e^{-(3\lambda_*/2)(a-b)} .
\end{align*}
We will use this one-sided decay of the weight in the stress
calculation below. This completes the proof of the lemma.
\end{proof}

\begin{lemma}\label{lem:4-4}
Under the hypotheses of \textbf{Lemma~\ref{lem:4-3}}, we fix a column with root
$x+r(x)e$, $x\in e^\perp$. At each end, we choose an active turn or cut. We
denote the resulting endpoints by $x+a(x)e$ and $x+b(x)e$, with $a<r<b$.
Let $s_0=\operatorname{sgn}u_e(x+re)$ and let $\mathcal P_\pm$ be as
defined before \textbf{Lemma~\ref{lem:4-3}}.
All the integrands are evaluated at $x+te$. The height, flux and
two boundary terms are defined by
\begin{align*}
    h_{ab}&=b-\int_a^b \mathcal P_{s_0}(u)\,dt,&
    \mathcal F_{ab}&=\int_a^b u_e\nabla_xu\,dt,\\
    d_-&=\mathcal P_{s_0}(u(x+ae)),&
    d_+&=1-\mathcal P_{s_0}(u(x+be)).
\end{align*}
Then for almost every $x$ we have
\begin{align}\label{eqn:4-6}
 \left|\frac{\nabla_x h_{ab}}{\sqrt{1+|\nabla_xh_{ab}|^2}}
             +\frac{\mathcal F_{ab}}{\sigma}\right|
 \leq C\left(\frac1\sigma\int_a^b q(u)^2D\,dt+d_-+d_+\right).
\end{align}
The constant is uniform in the root, sign, active choices, shell and
outer radius.
\end{lemma}
\begin{proof}
Since $u_e(x+r(x)e)\ne0$, by the implicit function theorem we know that $r$
is smooth locally. Moreover, the continuous function $u_e(x+r(x)e)$ has
constant sign there. Hence $s_0$ is constant when we differentiate
the height on this chart.

We first estimate the oscillation of the phase gradient about
its weighted mean. For this purpose let's define $V=s_0 g^{-1}(u)$,
$p=\nabla V=p^\perp+p_e e$, where $p^\perp\in
e^\perp$. The measure and the corresponding integrals are defined by
$d\mu=q(u)^2\,dt/\sigma$, $M=\int_a^b d\mu$,
$E=\int_a^b D\,d\mu$, and $\bar p=M^{-1}\int_a^b p\,d\mu$.
Here $M>0$ since $q(u)>0$ on the column.
Since $\nabla[\mathcal P_{s_0}(u)]=q(u)^2p/\sigma$, by integrating in $t$ and
differentiating the integral with moving endpoints, we have
\begin{align*}
    M\bar p_e=1-d_--d_+,\qquad
    \nabla_x h_{ab}=d_-\nabla_x a+d_+\nabla_x b-M\bar p^\perp .
\end{align*}
Along the interval $|\partial_t p|^2\leq CD$ by the relative
Hessian estimate in \textbf{Lemma~\ref{lem:4-2}}(1).
On either half, let $y$ be the outward distance from the root.
For $0\leq z\leq y$, by \textbf{Lemma~\ref{lem:4-3}} we have
$q(u(y))/q(u(z))\leq C e^{-3\lambda_*(y-z)/4}$. Hence
\begin{align*}
    q(u(y))|p(y)-p(0)|
    &\leq\int_0^y\frac{q(u(y))}{q(u(z))}
                    q(u(z))|\partial_z p|\,dz\\
    &\leq C\int_0^y e^{-3\lambda_*(y-z)/4}q(u(z))|\partial_z p|\,dz .
\end{align*}
Extending $q(u)|\partial_z p|$ by zero, we apply Young's convolution
inequality on each half. Since the mean minimizes the squared distance,
in the original coordinate $t$ we have
\begin{align*}
    \int_a^b |p-\bar p|^2d\mu
    \leq\int_a^b |p-p(r)|^2d\mu
    \leq C\int_a^b|\partial_t p|^2d\mu\leq CE .
\end{align*}
Since $1-|p|^2=D$, we have
$M(1-|\bar p|^2)=E+\int|p-\bar p|^2d\mu\leq CE$.
Let's define $w=e-\nabla_x h_{ab}$, $d_{\rm end}=d_-+d_+$. By the identities
for the two components, the uniform bounds on the end slopes in
\textbf{Lemma~\ref{lem:4-3}} and $|\bar p|\leq1$, we have
\begin{align*}
    |M\bar p-w|\leq Cd_{\rm end},\qquad
    |M-|w||\leq M(1-|\bar p|)+|M\bar p-w|\leq C(E+d_{\rm end}).
\end{align*}
Since $u_e\nabla_xu=q(u)^2p_ep^\perp$, subtracting the mean of each
factor we obtain
\begin{align*}
    \left|\mathcal F_{ab}/\sigma-M\bar p_e\bar p^\perp\right|
    =\left|\int(p_e-\bar p_e)(p^\perp-\bar p^\perp)\,d\mu\right|
    \leq CE .
\end{align*}
Since $M\bar p_e=1-d_{\rm end}$ and $|\bar p|\leq1$, we obtain
\begin{align*}
    |\mathcal F_{ab}/\sigma-\bar p^\perp|&\leq CE+d_{\rm end},\\
    \left|\bar p-\frac{w}{|w|}\right|
    &\leq \frac{|M\bar p-w|+|M-|w||}{|w|}
      \leq C(E+d_{\rm end}).
\end{align*}
Here $|w|^2=1+|\nabla_xh_{ab}|^2\geq1$ and $w^\perp=-\nabla_xh_{ab}$.
Projecting the second estimate onto $e^\perp$ and adding the first,
we obtain \eqref{eqn:4-6}.
This completes the proof of the lemma.
\end{proof}

\section{The multiplicity at a regular point}\label{sec:5}

In this section we prove the necessary condition on the dimension.
At a regular point of multiplicity $k$, we first find sufficiently
many groups of $k$ consecutive crossings with the prescribed first
well. We then combine the stability inequality with the equations
for the $k-1$ gaps.

\subsection{The stability inequality for adjacent layers}\label{subsec:5-1}

In this subsection, we derive the stability inequality for two or more
adjacent layers. The bilinear form associated with the second variation is
defined by $Q(v,z)=\int(\nabla
v\cdot\nabla z+W''(u)vz)$. In applying the stability inequality we use the sum of two
test functions. The first one is a multiple of $u_e$ on each column. The
second one is supported in a neighborhood of the turns between adjacent
columns. If a turn faces the well $p$, then the coefficient of the second
function at this turn depends on $W''(p)$.

We use the notation and hypotheses of \textbf{Lemma~\ref{lem:4-3}}.
In particular, $c=g(0)$ for the centered profile, and we consider an open
family of windows of $k$ consecutive transverse crossings in the narrower
cone. The roots are denoted by $x+r_i(x)e$, $1\leq i\leq k$, with
$x\in e^\perp$. We use the same $T=M\log\rho$ at every root of a window
and the same rule for choosing the ends, including the two outer ends.
If the next crossing is at distance $l$, then the cut at distance
$T$ has weight $\xi=\xi_0(l/T)$ and the turn has weight $1-\xi$.
As in that lemma, we write $\varepsilon=C e^{-2c_{\rm ph}T}$ and
$e_{\rm cap}=(1+T)\varepsilon$.

\begin{proposition}[Stability inequality for adjacent layers]\label{prop:5-1}
Under the above assumptions, if the gap $i$ faces the well $p_i$, then the
cutoff weight and the two pressures are defined by
\begin{align*}
    A_i=1-\xi_i,\qquad \Pi_i=e_u(x,\tau_i),\qquad P_i=A_i\Pi_i.
\end{align*}
For a pure cut we take $P_i=0$ and omit $\Pi_i$. Given $s>0$, choose the aperture
sufficiently small and then $R$ sufficiently large. Fix the sign $p$ of the
first well. Let $\eta$ be a Lipschitz function of the horizontal
variables with the same values on overlapping charts of the same window and with
compact support in the open family of windows on which we test stability. Then
for any $a\in\R^k$, we have
\begin{equation}\label{eqn:5-1}
 \begin{aligned}
 \sum_{i=1}^{k-1}\lambda_{p_i}(a_{i+1}-a_i)^2
         \int_{\mathcal B}\frac{P_i}{\sigma}\eta^2\,dx
 &\leq (1+s)|a|^2\int_{\mathcal B}|\nabla_x\eta|^2\,dx\\
 &\quad +C_{s,k,W}|a|^2\int_{\mathcal B} e_{\rm cap}\eta^2\,dx .
 \end{aligned}
\end{equation}
Here we integrate both sides according to \eqref{eqn:4-3}, with
$p_i=(-1)^{i-1}p$. We can choose the same aperture and the same constants for
both values of $p$.
\end{proposition}
\begin{proof}
We divide the proof into four steps. Let's define
\begin{align*}
    j=\partial_e u,\qquad b_i=a_{i+1}-a_i,\qquad
    X=|a|^2\int|\nabla\eta|^2,\qquad Y=|a|^2\int\varepsilon\eta^2 .
\end{align*}
The constants in the proof may depend on the fixed bounds in
\textbf{Lemma~\ref{lem:4-3}}. We shall absorb these constants in the factor
$1+T$ in the last step.
Throughout the proof, horizontal integrals are understood in the sense of \eqref{eqn:4-3}. In
the definition of $Q$, we also integrate with respect to the vertical variable,
using the same sum over the windows and the measure $dt$. On a single window
these reduce to the usual integrals in local coordinates.

\proofstep{1} We first estimate the solution near an interior turn.
We choose the aperture so that $\mu=n\cdot e\geq1-\alpha$, where $n$
is the normal to the lower sheet pointing into the gap. Let's define
$w=1-p_i u$, $d_i=u(x,\tau_i)-p_i$ and $\lambda=\lambda_{p_i}$.
By \textbf{Lemma~\ref{lem:4-3}}, for every sufficiently small
$\gamma_{\rm col}>0$ we can first choose $Q$ and then $R$ so that
\begin{align*}
    |D^h(w-E)|\leq\gamma_{\rm col}E\qquad(0\leq h\leq2)
\end{align*}
near the midpoint, where $E$ is the sum of the two exponential tails
in that lemma. The normal coordinate is measured along $n$.
Since $w_t=0$ at the turn, we have $|E'|\leq\gamma_{\rm col}E/\mu$.
By $D^2E=\lambda^2E n\otimes n$, we have
\begin{align*}
    \begin{gathered}
    |\nabla w|\leq C\gamma_{\rm col} w,\qquad
    \frac{D^2w}{w}=\lambda^2 n\otimes n+O(\gamma_{\rm col}),\\
    \nabla\tau_i=-\frac{\nabla_xw_t}{w_{tt}}=-\frac{n_{e^\perp}}{\mu}+O(\gamma_{\rm col}).
    \end{gathered}
\end{align*}
Since the distance from the turn to either root tends to infinity and $Q$ is
fixed, both exponentials in $E$ tend to zero at the turn. In particular, we
have $\sup_i|d_i|=o_R(1)$. Hence, by Taylor's formula, we obtain
\begin{equation}\label{eqn:5-2}
 \begin{aligned}
 \Pi_i&=\left(\frac{\lambda^2}{2}+O(\gamma_{\rm col}^2+|d_i|)\right)d_i^2,\\
 (1+|\nabla\tau_i|^2)d_i u_{tt}&=(2+O(\gamma_{\rm col}+|d_i|))\Pi_i,\\
 |\nabla_x d_i|&\leq C\gamma_{\rm col}\sqrt{\Pi_i}.
 \end{aligned}
\end{equation}

Here we have used the fact that $\nabla_xd_i=\nabla_xu+u_t\nabla\tau_i=\nabla_xu$ at the turn. To verify the sign and the
factor $2$ in the second identity, we observe that $u=p_i(1-w)$, $d_i=-p_iw$ and $1+|n_{e^\perp}|^2/\mu^2=1/\mu^2$. Hence,
for either choice of $p_i$, we have
\begin{align*}
    (1+|\nabla\tau_i|^2)d_i u_{tt}
    =\big(\mu^{-2}+O(\gamma_{\rm col})\big)
          \big(\lambda_{p_i}^2\mu^2+O(\gamma_{\rm col})\big) w^2
    =\big(\lambda_{p_i}^2+O(\gamma_{\rm col})\big) w^2 .
\end{align*}
The quantity $h_R=\sup_i\Pi_i=o_R(1)$ is defined by taking the supremum over all
active inner turns, with $h_R=0$ if there are none.
For fixed $H$ and $|t-\tau_i|\leq H+1$, the distance to the
midpoint is at most $H+2$ if $C_W\gamma_{\rm col}<1$.
By \textbf{Lemma~\ref{lem:4-3}} with $h=H+2$, we have
$E(x,t)\leq e^{\lambda(H+1)}E(x,\tau_i)$ and
$|w|+|\nabla w|+|D^2w|\leq C_HE(x,\tau_i)$.
By \eqref{eqn:5-2}, $E(x,\tau_i)\leq C|d_i|\leq C\sqrt{\Pi_i}$.
Since $j=-p_iw_e$, by the mean value theorem for $W''$ we have
\begin{align}\label{eqn:5-3}
 |j|+|\nabla j|\leq C_H\sqrt{\Pi_i},\qquad
 |W''(u)-\lambda^2|\leq C_H\sqrt{h_R}.
\end{align}
At a switching turn, by the cut estimate in
\textbf{Lemma~\ref{lem:4-3}} and $W(u)\leq C(1-p_i u)^2$, we have
$\Pi_i\leq C\varepsilon$. Thus on its fixed strip
$|j|+|\nabla j|\leq C_H\sqrt\varepsilon$.

\proofstep{2} We now construct the first test function and estimate its
second variation. On column $j_0$, let $K_{j_0}$ denote the product
of the two end factors in \textbf{Lemma~\ref{lem:4-3}}.
Fix $H$ and take $R$ sufficiently large. The column interiors
are disjoint. Indeed, the cut tapers have disjoint supports
whenever they are active, since $l>C_1T>2T$. On each side of
a common turn the corresponding factor $K_{j_0}$ equals $A_i$
throughout $|t-\tau_i|\leq H+1$, as in Step~7 of the proof of
\textbf{Lemma~\ref{lem:4-3}}. In fact, the distance from the
turn to either active cut is at least $(C_1/2-1)T-C_W\gamma_{\rm col}>H+1$,
and the opposite end factor is one. The turn strips are disjoint
since their distances from the roots tend uniformly to infinity.

Let's define $V=j\sum_{j_0=1}^k a_{j_0}\eta K_{j_0}$.
By \textbf{Lemma~\ref{lem:4-3}}, each summand belongs to
$H^1$, and by disjointness there are no cross terms. Applying
\eqref{eq:ground-state} on each piece as in Step~7 of that lemma,
since $\Delta j=W''(u)j$ and $j=0$ on the jump faces, we have
\begin{align*}
    Q(V,V)=\sum_{j_0} a_{j_0}^2\int j^2
          |\nabla_{\rm reg}(\eta K_{j_0})|^2 .
\end{align*}
The support of $K_{j_0}$ lies in the pure column obtained by
choosing the farther active end on each side. By Steps~4 and~7
of \textbf{Lemma~\ref{lem:4-3}}, we have
\begin{align*}
    \int j^2K_{j_0}^2\,dt&\leq \sigma,\\
    \int j^2|\nabla_{\rm reg}K_{j_0}|^2\,dt
        &\leq C\varepsilon\big(1+(1+T)/T^2\big)
         \leq C'\varepsilon.
\end{align*}
For $0<\alpha<1/4$, by applying
$|v+z|^2\leq(1+\alpha)|v|^2+(1+\alpha^{-1})|z|^2$
to $v=K_{j_0}\nabla\eta$ and $z=\eta\nabla_{\rm reg} K_{j_0}$, we have
\begin{align}\label{eqn:5-4}
 Q(V,V)\leq (1+\alpha)\sigma X+C_\alpha Y.
\end{align}

\proofstep{3} We next construct the second test function and estimate its
contribution to the second variation, including the mixed term. For $p=\pm1$,
let's define $\beta_p(s)=e^{-\lambda_p|s|}\chi_H(s)$, where
$0\leq\chi_H\leq1$, $\chi_H=1$ on $[-H,H]$, the cutoff vanishes
outside $[-H-1,H+1]$ and $|\chi'_H|\leq2$. On the two end strips
we have $|\beta_p'|\leq(2+\lambda_p)e^{-\lambda_p H}$ almost
everywhere. Hence
\begin{align*}
    \int_\R(\beta_p'^2+\lambda_p^2\beta_p^2)\,ds
    &\leq4\lambda_p^2\int_0^H e^{-2\lambda_p s}\,ds
         +2\big[(2+\lambda_p)^2+\lambda_p^2\big]e^{-2\lambda_p H}\\
    &=2\lambda_p(1-e^{-2\lambda_p H})+O(e^{-2\lambda_p H})\\
    &\leq 2\lambda_p+Ce^{-2\lambda_p H}.
\end{align*}
Let's define $\theta_i=\lambda_{p_i}/2$ and
\begin{align*}
    \Psi=\sum_i\theta_i b_i A_i\eta d_i\beta_{p_i}(t-\tau_i),
    \qquad S_i=b_i^2\int A_i^2\Pi_i\eta^2,\qquad S=\sum_iS_i.
\end{align*}
By Step~7 in the proof of \textbf{Lemma~\ref{lem:4-3}}, both $d_i$ and
$\tau_i$ extend smoothly near $l=C_2T$, where $A_i=\nabla A_i=0$.
Thus $A_i d_i\beta_{p_i}(t-\tau_i)$ is locally Lipschitz when
extended by zero to $\{A_i=0\}$. Its two traces at the turn
coincide, so $V+\Psi$ satisfies the trace conditions
of \textbf{Lemma~\ref{lem:4-3}}.
Note that on the common face the outward normal derivative of $j$ on the lower
column multiplied by the surface element is $(1+|\nabla\tau_i|^2)u_{tt}\,dx$,
since
$\nabla_x j=-j_t\nabla\tau_i$ on $j=0$. For the upper column the outward normal
has the opposite sign. The difference between the lower and upper traces of
the coefficient of $j$ is $-b_i A_i\eta$. By the mixed term identity
in Step~7 of the proof of \textbf{Lemma~\ref{lem:4-3}}, or equivalently
by Green's formula on the two columns, we have
\begin{align*}
    2Q(V,\Psi)&=-2\sum_i\theta_i b_i^2\int A_i^2\eta^2
                     (1+|\nabla\tau_i|^2)d_i u_{tt} + 2B,\\
    B&=\sum_{j_0} a_{j_0}\int(j\nabla\Psi-\Psi\nabla j)
                             \cdot\nabla_{\rm reg}(\eta K_{j_0}).
\end{align*}
On the strip of turn $i$ only the adjacent columns contribute,
with $\eta K_{j_0}=v_i:=A_i\eta$ on their respective sides. By
\eqref{eqn:5-2}, $|\Psi_i|+|\nabla\Psi_i|\leq
C_H|b_i|\sqrt{\Pi_i}(|v_i|+|\nabla v_i|)$.
Since $\Pi_i\leq h_R$, $\Pi_i\leq C\varepsilon$ wherever
$\nabla A_i\ne0$ and $|\nabla A_i|\leq C/T$, we have
\begin{align*}
    Z&:=|a|^2\sum_i\int\Pi_i|\nabla v_i|^2\\
    &\leq2|a|^2\sum_i\int\Pi_i
         \big(A_i^2|\nabla\eta|^2+\eta^2|\nabla A_i|^2\big)
      \leq C_k(h_R X+Y).
\end{align*}
Using \eqref{eqn:5-3}, the bounded strip widths and
$|b_i|\leq2|a|$, we obtain
\begin{align*}
  |B|&\leq C_H Z+C_H\sum_i|a||b_i|\int \Pi_i|v_i||\nabla v_i|\\
     &\leq C_{H,k}\big(Z+\sqrt{h_R SX}+Y\big).
\end{align*}
Indeed, for the term with $A_i\nabla\eta$ we apply Cauchy's
inequality, since
\begin{align*}
    \sum_i b_i^2\int\Pi_i v_i^2=S,\qquad
    |a|^2\sum_i\int\Pi_i A_i^2|\nabla\eta|^2\leq k h_R X.
\end{align*}
For the term with $\eta\nabla A_i$ we use
$\Pi_i A_i|\nabla A_i|\leq C\varepsilon/T$. Hence by
$2\sqrt{SX}\leq S+X$ and \eqref{eqn:5-2}, we have
\begin{align}\label{eqn:5-5}
 2Q(V,\Psi)\leq-4\sum_i\theta_i S_i
       +C_{H,k}(\gamma_{\rm col}+o_R(1))S+o_R(1)X+C_{H,k}Y.
\end{align}
In $Q(\Psi,\Psi)$ the principal term of the gradient on strip $i$
is $\theta_i b_i v_i d_i\beta'_{p_i}(-\nabla\tau_i,1)$.
By \eqref{eqn:5-2}, $d_i^2\leq C\Pi_i$ and
$\int\beta_{p_i}^2\leq C_W$. Thus the squared $L^2$ norm of
the remaining terms is at most
\begin{align*}
   C\sum_i b_i^2\int
   \big(d_i^2|\nabla v_i|^2+v_i^2|\nabla d_i|^2\big)
   &\leq C\big(Z+\gamma_{\rm col}^2 S\big)\\
   &\leq C_k\big(h_R X+Y+\gamma_{\rm col}^2 S\big).
\end{align*}
To compute the coefficient of $S_i$, write $\lambda=\lambda_{p_i}$
and $\beta(t)=\beta_{p_i}(t-\tau_i)$. By
$1+|\nabla\tau_i|^2\leq (1-\alpha)^{-2}+O(\gamma_{\rm col})$,
\eqref{eqn:5-2} and \eqref{eqn:5-3}, we have
\begin{align*}
   &d_i^2\int\big[(1+\alpha)(1+|\nabla\tau_i|^2)\beta'^2
                                  +W''(u)\beta^2\big]\,dt\\
   &\quad\leq
      \big(2/\lambda^2+O(\gamma_{\rm col}^2+\sqrt{h_R})\big)\Pi_i\\
   &\qquad{}\times \big[2\lambda+C(\alpha+e^{-2\lambda H})+
                   C_H(\gamma_{\rm col}+\sqrt{h_R})\big].
\end{align*}
Applying the inequality of Step~2 to the principal gradient and
the remaining terms, and recalling $\lambda_*=\min_p\lambda_p$, we obtain
\begin{equation}\label{eqn:5-6}
 \begin{aligned}
 Q(\Psi,\Psi)&\leq \sum_i\frac{4\theta_i^2}{\lambda_{p_i}}S_i
                 +o_R(1)X+C_{\alpha,H,k}Y\\
 &\quad+\big[C(\alpha+e^{-2\lambda_* H})
       +C_{\alpha,H,k}(\gamma_{\rm col}+o_R(1))\big]S .
 \end{aligned}
\end{equation}
Here $4/\lambda$ comes from $(2/\lambda^2)(2\lambda)$.

By \eqref{eqn:4-1} and \eqref{eqn:4-2} with $h_{\rm end}\geq H+1$,
the supports of $V$ and $\Psi$ are contained in the region of
stability for large $R$. They are bounded since all the roots
and $T$ are continuous on the compact support of $\eta$.

\proofstep{4} The tests on overlapping charts of the same window
agree, since the roots, weights and amplitudes agree. By the support
and trace properties verified in Steps~2 and~3, we can take
$\varphi_{\mathbf r}=V_{\mathbf r}+\Psi_{\mathbf r}$
in \eqref{eqn:4-4}. Hence
\begin{align*}
    0\leq Q(V,V)+2Q(V,\Psi)+Q(\Psi,\Psi).
\end{align*}
We compute the mixed term on each window separately, even if the same turn
belongs to two windows. By \eqref{eqn:5-5} and \eqref{eqn:5-6}, we know that the leading coefficient
of $S_i$ is
\begin{align*}
    -4\theta_i+\frac{4\theta_i^2}{\lambda_{p_i}}
    =\frac4{\lambda_{p_i}}\left(\theta_i-\frac{\lambda_{p_i}}2\right)^2
      -\lambda_{p_i}.
\end{align*}
Since $\theta_i=\lambda_{p_i}/2$, the coefficient on each face is equal to $-\lambda_{p_i}$. On the other hand,
we have $P_i-A_i^2\Pi_i=A_i(1-A_i)\Pi_i$. This difference is zero outside the transition region and is
bounded by $C\varepsilon$ in the transition region. Since $\sum_i b_i^2\leq4|a|^2$ on each window, we obtain
\begin{align*}
    0\leq\sum_i\lambda_{p_i}b_i^2\int_{\mathcal B}P_i\eta^2\,dx
          -\sum_i\lambda_{p_i}S_i
    \leq 4C\max_{p'=\pm1}\lambda_{p'}\,Y .
\end{align*}
It remains to choose the constants. Given $s>0$, let's define
$\delta=s/(2(2+s))$. For fixed $k,n,W$, we first
choose $\alpha<\delta/2$ sufficiently small and $H$ sufficiently large so that
$C(\alpha+e^{-2\lambda_*H})$ is at most $\delta\lambda_*/3$. Next we choose
$\gamma_{\rm col}$ so that $C_{\alpha,H,k}\gamma_{\rm col}$ is at
most $\delta\lambda_*/3$, and then the common depth $Q$ at the two
faces. With these choices fixed, we take $R$ sufficiently
large so that the remaining coefficients of $S$ and $X$ are at most
$\delta\lambda_*/3$ and $\delta\sigma/2$, respectively.
Since $\lambda_*S\leq\sum_i\lambda_{p_i}S_i$, by stability and
\eqref{eqn:5-4}--\eqref{eqn:5-6}, we have
\begin{align*}
    (1-\delta)\sum_i\lambda_{p_i}S_i
    \leq (1+\delta)\sigma X+C'Y .
\end{align*}
By the estimate for the transition region and
$(1+\delta)/(1-\delta)\leq1+s$, we obtain
\begin{align*}
    \sum_i\lambda_{p_i} b_i^2 \int_{\mathcal B}(P_i/\sigma)\eta^2\,dx
    \leq (1+s)X+C''Y,\qquad
    C''=\frac{C'}{(1-\delta)\sigma}
           +\frac{4C\max_{p'=\pm1}\lambda_{p'}}{\sigma}.
\end{align*}
Since $C''$ is independent of $R$ and the window, for large $R$
we have $C''\leq 1+M\log R\leq1+T$. Hence
$C''Y\leq|a|^2\int_{\mathcal B} e_{\rm cap}\eta^2\,dx$.
Taking the larger of the two lower bounds for $R$, we obtain
\eqref{eqn:5-1} for both choices of the first well.
\end{proof}

\subsection{Counting crossings on a plane}\label{subsec:5-2}

Throughout the remainder of \textbf{Section~\ref{sec:5}} we assume that
$m=n-1\geq10$, $d=m-2$ and that $u$ satisfies \eqref{eqn:1-1} and is stable
outside a ball. Suppose that $V_{S_i}\longrightarrow V$ as
$S_i\longrightarrow\infty$ and that $z_0\ne0$ is a regular point of $V$
of multiplicity $N\geq2$. We shall count blocks of length $k=N$.
When $V=N|P|$ and $u(-S_i\nu_P)\longrightarrow-p$ for a fixed normal
$\nu_P$, we shall keep this choice of $p$.

By \textbf{Subsections~\ref{subsec:1-1} and~\ref{subsec:4-1}},
$V$ is stationary and integral, and we have
\begin{align*}
    M_a(y)\leq M_\infty,\qquad
    2\leq N\leq\Theta_\infty=M_\infty/(\sigma\omega_m)<\infty .
\end{align*}
Since $\Theta_\infty>1$, by \textbf{Subsection~\ref{subsec:4-2}}
we have $-1<u<1$ and $D>0$. We use the centered level
$\Sigma=\{u=c\}$ defined there.

We first show how to reduce the case of a regular point to that of a plane.
Since $V$ is stationary and integral, by the constancy theorem \cite[Theorem~41.1]{Simon} we have
$V=N|M|$ in a neighborhood of $z_0$, where $M$ is the smooth sheet passing through
$z_0$ and $N=N(V,z_0)$ as in \textbf{Section~\ref{sec:1}}.
The surfaces $(M-z_0)/r$ converge in $C^1$ on compact sets to the
tangent plane $P$ as $r\downarrow0$. Hence their area elements and tangent
planes converge to those of $P$, and the multiplicity remains equal to $N$. For
each compactly supported varifold test function $\zeta$ in $B_4$,
the rescaled test is defined by
\begin{align*}
    \zeta_{z_0,r}(X,T)=r^{-m}\zeta((X-z_0)/r,T).
\end{align*}
For each fixed $r>0$, we have $V_{S_i}(\zeta_{z_0,r})\longrightarrow V(\zeta_{z_0,r})$.
Take $r_j\downarrow0$ and a countable family of compactly supported test
functions on $B_4$ which is dense in the uniform norm. We choose $i(j)>i(j-1)$
such that $S_{i(j)}r_j\geq j$ and the errors for the first $j$ test functions at
scale $r_j$ are at most $1/j$. The normalized masses on $B_4$ are bounded by
$4^m M_\infty/\sigma$ by the translated-ball estimate in
\textbf{Section~\ref{sec:4}}. By uniform approximation this implies convergence to
$N|P|$ for every compactly supported test function in this ball. The centers and
radii are defined by
\begin{align*}
    x_j=S_{i(j)}z_0,\qquad R=R_j=S_{i(j)}r_j\longrightarrow\infty,\qquad
    \frac{R_j}{|x_j|}=\frac{r_j}{|z_0|}\longrightarrow0 .
\end{align*}
Write $T_u=(\nabla u)^\perp$ with the convention in \textbf{Section~\ref{sec:1}}.
By a change of variables, we have
\begin{align*}
    \frac{1}{\sigma R_j^m}\int e_u(X)
     \zeta\big((X-x_j)/R_j,T_u(X)\big)\,dX
    =V_{S_{i(j)}}(\zeta_{z_0,r_j})\longrightarrow (N|P|)(\zeta).
\end{align*}
In the planar case, we take $R_j$ from the given sequence and choose $x_j=5R_jv$
for a fixed unit vector $v\in P$. Since translation by $5v$ preserves $N|P|$, we
have the same limit on $B_4$. Note that in either case, since $|x_j|-4R_j\longrightarrow\infty$, the
ball $B_{4R_j}(x_j)$ lies in the region of stability for all sufficiently large
indices.

Let's define $U_j(Y)=u(x_j+R_jY)$. By \eqref{eq:mov-equip}
with $y=x_j$, $R=R_j$ and $a=1$, we have
\begin{align*}
    R_j^{-m}\int_{B_{R_j}(x_j)}(q(u)^2-|\nabla u|^2)=o(1).
\end{align*}
By \textbf{Lemma~\ref{lem:wells}}, $|U_j|\longrightarrow1$ locally
uniformly in $B_4\setminus P$. Since $|c|<1$, we have
\begin{align*}
    \Sigma\cap B_{R_j}(x_j)
    \subset\{X: |(X-x_j)\cdot\nu_P|\leq w_j\},\qquad w_j=o(R_j).
\end{align*}
Let $\nu_P$ be the prescribed normal in the planar case and either unit
normal otherwise. Let's define $Y_*=-\nu_P/2$.
After passing to a subsequence, $U_j(Y_*)\longrightarrow-p$ for some
$p=\pm1$. In the prescribed planar case, $U_j(Y_*)=u(R_j(5v-\nu_P/2))$,
so this limit is the prescribed one by \textbf{Lemma~\ref{lem:wells}}
applied at the original center. Applying the same lemma at $x_j$,
we obtain
\begin{equation}\label{eqn:5-8}
 \begin{gathered}
   U_j(Y_*)\longrightarrow-p, \\
   U_j\longrightarrow-p\quad\textnormal{locally uniformly in }
 B_1\cap\{Y\cdot\nu_P<0\}.
 \end{gathered}
\end{equation}
We emphasize that the choice of $p$ is independent of the direction of the
chord.
Let $T$ denote an unoriented tangent plane and let $\nu_T$ be either of its two
unit normals. For any continuous function $\varphi\geq0$ with compact support in
$B_2$, the rescaled cutoff is defined by $\varphi_j(X)=\varphi((X-x_j)/R)$.
Since $|\nabla u|^2\leq2e_u$, by convergence to the plane we have
\begin{align*}
    R^{-m}\int\varphi_j|\Pi_P\nabla u|^2
    \leq 2R^{-m}\int\varphi_j e_u
           \big[1-(\nu_T\cdot\nu_P)^2\big]\longrightarrow0,
    \qquad T=(\nabla u)^\perp .
\end{align*}
Indeed, the expression in brackets vanishes on the limiting plane. At each
critical point we use the plane chosen in the definition of $V_R$.
Let's define $\alpha_e=|e\cdot\nu_P|$, $a=|\partial_{\nu_P}u|$ and
$F=q(u)^2-a^2$. By the preceding tilt estimate and equipartition, we have
\begin{align*}
    \int_{B_R(x_j)}F
     =\int_{B_R(x_j)}\big(q(u)^2-|\nabla u|^2+|\Pi_P\nabla u|^2\big)
     =o(R^m).
\end{align*}
Since $a\leq q(u)$, by the triangle inequality we have
\begin{align*}
    \big||u_e|-\alpha_e q(u)\big|
    \leq |\Pi_P\nabla u|+\alpha_e(q(u)-a)
    \leq 2\sqrt F .
\end{align*}
Take $d_0=\delta/20$ as in \textbf{Proposition~\ref{prop:4-1}} and choose a
sufficiently small aperture $r_0>0$ at the first root. For either choice of the
first well, we use the same aperture in counting the crossings and in the radial
test. Let's define $\mu_0=(1+r_0^2)^{-1/2}$ and $\mu_{\rm in}=(1+\mu_0)/2$, and
choose $3/4<\mu_{\rm out}<\mu_0$.
For any two normal lines, the angle between them is defined by
$\angle(\ell_1,\ell_2)=\arccos|\nu_1\cdot\nu_2|$, where $\nu_1,\nu_2$ are unit
vectors along the lines. We take $\theta_{\rm rel}>0$ sufficiently small
as in Step~2 of the proof of \textbf{Lemma~\ref{lem:5-2}} below.
In counting the crossings we require $|\nu_1\cdot e|>\mu_{\rm in}$,
$|\nu_i\cdot e|>\mu_{\rm out}$ and $\angle(\ell_i,\ell_1)<\theta_{\rm rel}$ at
every root. We choose
\begin{align*}
    \max\{\mu_{\rm in},\sqrt{1-d_0/2},1/\sqrt2,\cos(\theta_{\rm rel}/2)\}
        <\beta_0<\beta_1<\beta_2<1 .
\end{align*}
Such a choice is possible since all four entries in the maximum
are strictly less than one. For each such choice the cap
$\{e:e\cdot\nu_P>\beta_2\}$ is open and contains $\nu_P$, hence
has positive measure. For directions with $\alpha_e>\beta_2$, let's define $c_i=\beta_i q(c)$ for $i=0,1$.
By Modica's estimate and the interior Schauder estimate
\cite[Chapter~6]{GT}, we have
\begin{align*}
    \|D^2u\|_{L^\infty(B_1(y))}
    &\leq C_n\big(\|u\|_{L^\infty(B_2(y))}
               +\|W'(u)\|_{C^{0,1/2}(B_2(y))}\big)\leq C(n,W)
\end{align*}
uniformly in $y$, since $|\nabla W'(u)|\leq\max|W''|\max q$.
If the normal lines at two roots both
satisfy $|\nu_i\cdot e|>\beta_0$, then each makes an angle less than
$\theta_{\rm rel}/2$ with the line spanned by $e$. Thus the angle between the
two normal lines is smaller than the prescribed angle. Let's define
$K=1+\|D^2u\|_\infty$ and choose $0<h<1-|c|$ sufficiently small so that
$4h/c_1<c_1/K$, $\beta_2\min_{|s-c|\leq h}q(s)>c_1$,
and the oscillation of $u_e$ on every line segment of radius $2h/c_1$ is less
than $\min(c_1/2,c_1-c_0)$. This is possible since $\|D^2u\|_\infty<\infty$.

In the following we use the coordinates $X=x_j+x+te$, where $x\in e^\perp$. Let's define
$A=B^m_{R/4}(0)\subset e^\perp$ and $C=A+(-R/4,R/4)e$.
We say that a crossing of $u=c$ is strong if $|u_e|>c_0$. On the chord over $x$, let
$B_p(x)$ denote the number of blocks of $k$ strong crossings such that $\operatorname{sgn}(u_e)=p$ at the
first crossing and the crossings are consecutive among all the points where
$u=c$. In particular, if the chord is tangent to $\{u=c\}$ between two crossings of
a block, then we do not count this block.

\begin{lemma}[Counting consecutive crossings]\label{lem:5-1}
Assume $m=n-1\geq10$, \eqref{eqn:1-1} and stability outside a ball.
Let $k=N$. Suppose either that some blowdown has a regular
point $z_0\ne0$ of multiplicity $N$, or that the given sequence
converges to $N|P|$ with a prescribed lower well as above.
In the first case let $P$ be the tangent plane at $z_0$ translated
to the origin. In either case there exist centers $x_j$, radii
$R_j\longrightarrow\infty$ and numbers $w_j=o(R_j)$ such that
$|x_j|-4R_j\longrightarrow\infty$, the translated rescalings at $(x_j,R_j)$
converge as varifolds in $B_4$ to $N|P|$, and
\begin{align*}
    \Sigma\cap B_{R_j}(x_j)\subset
    \{X: |(X-x_j)\cdot\nu_P|\leq w_j\}.
\end{align*}
After passing to a subsequence, we have $\operatorname{sgn}(u-c)=-p$ below
the slab in $B_R(x_j)$, where $R=R_j$. In the planar case this is the
prescribed sign. Each first crossing $y$ of a counted block satisfies
\begin{align*}
    |y-x_j|\leq R/\sqrt8,\qquad
    \frac{p\nabla u(y)}{|\nabla u(y)|}\cdot e
       =\frac{|u_e(y)|}{|\nabla u(y)|}>\beta_0>\mu_{\rm in}.
\end{align*}
For each direction such that $e\cdot\nu_P>\beta_2$, we have
\begin{align*}
    \int_A B_p(x)\,dx\geq\tfrac12|A|-o(R^m).
\end{align*}
The span of each counted block is at most $2w_j/\beta_2$, and its $i$th gap
faces the well $(-1)^{i-1}p$.

Let's define $\Gamma=\{e:e\cdot\nu_P>\beta_2\}$, and let $\gamma$ denote the
normalized surface measure on the unit sphere. Let
$\mathcal A_{j,p}$ be the family of all pairs $(y,e)$ such that $e\in\Gamma$ and
$y$ is the first crossing of a counted block on a chord of the cylinder $x_j+C$.
The measure and the constant below are defined by $d\mathfrak a=dS_y\,d\gamma(e)$ and
$c_\Gamma=\omega_m\gamma(\Gamma)/(4\cdot4^m)$. For all sufficiently large $j$,
we have
\begin{align}\label{eqn:5-9}
 \mathfrak a(\mathcal A_{j,p})\geq c_\Gamma R_j^m .
\end{align}
\end{lemma}
\begin{proof}
We divide the proof into three steps.

\proofstep{1} We first estimate the number of strong crossings at the
prescribed level. Since the coarea formula involves an average over
neighboring levels, we shall use the uniform estimate for the oscillation of
the directional derivative to pass from these levels to the prescribed one.

Take a smooth function $\psi\geq0$ supported in $(c-h,c+h)$ such that
$J=\int q\psi>0$. Let's define $b=J/\sigma$ and
$H(v)=q(v)^{-1}\int_{-1}^v q(s)(\psi(s)-b)\,ds$. Near either endpoint $p$, we
have $q(v)=\lambda_p|v-p|+O(|v-p|^2)$.
Since $\int_{-1}^1q(\psi-b)=0$, the numerator of $H$ is
$O(|v-p|^2)$ there. Hence we have $|H|\leq Cq$ and $|Hq'/q|\leq C$.
By differentiating, we have
\begin{align*}
    \operatorname{div}(H(u)\nabla u)
     =(\psi-b)|\nabla u|^2+(Hq'/q)(q^2-|\nabla u|^2).
\end{align*}
Here $H'=\psi-b-Hq'/q$ and $\Delta u=W'(u)=q q'$.
For $\varphi\in C_c^1(B_1)$, the rescaled test function is defined by
$\varphi_j(X)=\varphi((X-x_j)/R)$. By integration by parts, we have
\begin{align*}
    \left|R^{-m}\int\varphi_j(\psi(u)-b)|\nabla u|^2\right|
    &\leq C\|\nabla\varphi\|_\infty R^{-m-1}
          \int_{B_R(x_j)}q(u)^2\\
    &\quad+C\|\varphi\|_\infty R^{-m}
          \int_{B_R(x_j)}(q(u)^2-|\nabla u|^2)=o(1).
\end{align*}
The first integral is bounded by $2E_u(B_R(x_j))\leq 2M_\infty R^m$. By
equipartition, the second normalized integral tends to zero.
In particular, for any such $\varphi$, we have
\begin{align*}
    R^{-m}\int\varphi_j\psi(u)|\nabla u|^2
     &= bR^{-m}\int\varphi_j e_u
         -\tfrac b2 R^{-m}\int\varphi_j(q^2-|\nabla u|^2)+o(1)\\
     &\longrightarrow bN\sigma\int_P\varphi\,d\mathcal H^m
        =NJ\int_P\varphi\,d\mathcal H^m .
\end{align*}
Write $b_e=\big||u_e|-\alpha_e q\big|$. Integrating over $B_R(x_j)$, we
have
\begin{align*}
    \big|q\,|u_e|-\alpha_e|\nabla u|^2\big|
    &\leq q b_e+q^2-|\nabla u|^2,\\
    R^{-m}\int q b_e
    &\leq \left(R^{-m}\int q^2\right)^{1/2}
          \left(R^{-m}\int b_e^2\right)^{1/2}=o(1).
\end{align*}
Since $q^2\leq2e_u$, the first factor is bounded. Thus, for fixed $e$ and
every $\varphi\in C_c(B_1)$, we have
\begin{align*}
    R^{-m}\int\varphi((X-x_j)/R)\psi(u)q(u)|u_e|\,dX
        \longrightarrow NJ\alpha_e\int_P\varphi\,d\mathcal H^m .
\end{align*}
Here we pass from smooth to continuous functions by uniform approximation,
since $R^{-m}\int_{B_R(x_j)}q|u_e|\leq2M_\infty$.
Let's define $\beta=\beta_2\min_{|s-c|\leq h}q(s)-c_1>0$. If $|u-c|<h$ and
$|u_e|<c_1$, then $\alpha_e q-|u_e|$ is at least $\beta$. Since the integral of
the square of this difference is $o(R^m)$, the measure of the region where both
inequalities hold is $o(R^m)$ in $B_{R/2}(x_j)$.
At each crossing of $s\in(c-h,c+h)$ with $|u_e|\geq c_1$, we have
$|u_e|>\max(c_0,c_1/2)$ on the interval of radius $2h/c_1$ about
the crossing. Thus $u$ is monotone and changes by at least $h$ on either
half of this interval, so it contains exactly one strong $c$-crossing. Distinct such crossings of the same level
$s$ are at least $c_1/K>4h/c_1$ apart by Rolle's theorem, so the
corresponding $c$-crossings are distinct. Since $|\nabla u|\leq q(c)$, at each strong crossing
$|\nu\cdot e|\geq|u_e|/q(c)>\beta_0$.
If a point belongs to $x_j+C$ and we move
it along the chord by a distance at most $2h/c_1$, then both points belong to
$B_{R/2}(x_j)$ for all sufficiently large $R$. The resulting $c$-crossing
is in the slab on that same line. Since $|x\cdot\nu_P|\leq
|x|\sqrt{1-\alpha_e^2}$ for $x\in A$, its height is at most
$R\sqrt{1-\beta_2^2}/(4\beta_2)+w_j/\beta_2<R/4$ in absolute value.
The boundary of the fixed rescaled cylinder $R^{-1}C$ has zero
$\mathcal H^m$-measure on $P$. In coordinates centered at $x_j$, the height
of the plane over $x\in A$ is
$t_P(x)=-x\cdot\nu_P/(e\cdot\nu_P)$. Hence we have
\begin{align*}
    |t_P(x)|\leq \frac{R\sqrt{1-\alpha_e^2}}{4\alpha_e}<R/4,
    \qquad
    \sqrt{1+|\nabla_x t_P|^2}
    =\sqrt{1+\frac{1-\alpha_e^2}{\alpha_e^2}}=\alpha_e^{-1}.
\end{align*}
In particular, $\alpha_e\mathcal H^m(P\cap C)=|A|$. Let $n_c(x)$ denote the
number of strong crossings on the chord, and $n_s^{\rm good}(x)$ the
number of $s$-crossings in $x_j+C$ for which $|u_e|\geq c_1$. By the
disjointness of the intervals constructed above, we have
$n_s^{\rm good}(x)\leq n_c(x)$. Hence by the one-dimensional coarea formula,
\begin{align*}
    J\int_A n_c(x)\,dx
    &\geq \int_A\int_{c-h}^{c+h}q(s)\psi(s)n_s^{\rm good}(x)\,ds\,dx\\
    &=\int_{x_j+C}q(u)\psi(u)|u_e|\,{\bf1}_{\{|u_e|\geq c_1\}}\,dX\\
    &=NJ|A|+o(R^m).
\end{align*}
In the last equality we used convergence on the cylinder and
the fact that the excluded region has volume $o(R^m)$.

\proofstep{2} We now count the blocks for which the first well is
prescribed. To this end, we first determine the sign at the lower endpoint
of each chord.
Let's define $a=(\beta_2-\sqrt{1-\beta_2^2})/4>0$. For every
$e\cdot\nu_P>\beta_2$ and $x\in A\subset e^\perp$, the lower endpoint
in the rescaled coordinates is $Y_-=x/R-e/4$. By the choice of the direction, we
have
\begin{align*}
    |Y_-|^2=|x|^2/R^2+1/16\leq1/8,\qquad
    Y_-\cdot\nu_P\leq\tfrac14\sqrt{1-(e\cdot\nu_P)^2}
                           -\tfrac14 e\cdot\nu_P\leq-a .
\end{align*}
Since $w_j=o(R)$, all these endpoints and $Y_*$ lie below the slab
in the rescaled unit ball for large $j$. This part of the ball is
connected and contains no $c$-point. Thus by \eqref{eqn:5-8},
$\operatorname{sgn}(U_j-c)=-p$ throughout it.

At a $c$-crossing with $|u_e|\leq c_0$, by the pointwise estimate
for $F$ above, we have
\begin{align*}
    F\geq\tfrac14[(\beta_2-\beta_0)q(c)]^2=:\delta_*^2 .
\end{align*}
We estimate directly on each chord the number of gaps containing
such a weak crossing. List the strong crossings in increasing order
$t_1<\cdots<t_{n_c(x)}$ and let $t_0=-R/4$. Mark the interval
$(t_{i-1},t_i)$ if it contains a weak crossing. By Rolle's theorem
$t_i-t_{i-1}\geq c_0/K$ for $i\geq2$. The same bound holds for $i=1$
when there is a strong crossing, since the lower endpoint has distance
at least $aR-w_j$ from the slab.

Since $F$ is uniformly Lipschitz, we can fix $0<r<c_0/(2K)$ so
that $F\geq\delta_*^2/2$ within distance $r$ of a weak crossing.
Each marked interval therefore contains a subinterval of length $r$
on which this lower bound holds. If $b$ intervals are marked, then
\begin{align*}
    b\,r\delta_*^2/2\leq \int_{-R/4}^{R/4}F(x_j+x+te)\,dt .
\end{align*}
Start a new group at the right endpoint of each marked interval.
Let $h_0$ count the strong crossings before the first such group
and let $h_1,\ldots,h_b$ be the sizes of the new groups. If $b=0$,
then $h_0=n_c(x)$. Thus $\sum_{i=0}^b h_i=n_c(x)$. In each group the
crossings are consecutive and their signs alternate. In the initial
group the first sign, if present, is $p$. Hence the number of
blocks with first sign $p$ is at least $\lceil(h_0-k+1)_+/2\rceil$
in that group and at least $\lfloor(h_i-k+1)_+/2\rfloor$ in group
$i\geq1$. Consequently
\begin{align*}
    2B_p(x)&\geq h_0-k+1+\sum_{i=1}^b(h_i-k)
              =n_c(x)-k+1-kb,\\
    2\int_A B_p(x)\,dx
        &\geq \int_A n_c(x)\,dx-(k-1)|A|
               -\frac{2k}{r\delta_*^2}\int_{x_j+C}F
          \geq |A|-o(R^m).
\end{align*}
Here we used Step~1, $k=N$ and $\int_{B_R(x_j)}F=o(R^m)$.
Since each counted block lies in the slab and the sign
changes at each crossing, its span is at most $2w_j/\beta_2$ and its
$i$th gap faces the well $(-1)^{i-1}p$.

\proofstep{3} Finally we integrate with respect to the direction. We first
verify joint measurability. In local orthonormal coordinates on $e^\perp$,
take any finite collection of distinct starting points of counted blocks.
Around the distinct root heights
we choose
disjoint closed intervals strictly inside the chord, with $|u_e|>c_0$
and opposite signs of $u-c$ at the ends. Under small changes of
$(e,x)$, each interval still contains exactly one such root. On the closed
segment between the intervals about two successive roots of a counted block,
$|u-c|$ has a strictly positive minimum. This minimum remains positive under
small perturbations. Thus no new zero can occur between the two roots, even if
we allow degenerate zeros. Hence the starting points remain distinct and the
corresponding blocks are still counted. Consequently, the set
$\{(e,x): B_p(x)\geq h\}$ is open for each integer $h\geq1$.
The same argument shows that $\mathcal A_{j,p}$ is relatively open
in $\Sigma_{\rm reg}\times\Gamma$, where
$\Sigma_{\rm reg}=\Sigma\cap\{|\nabla u|>0\}$. Indeed, the base
$\Pi_{e^\perp}(y-x_j)$ and height $(y-x_j)\cdot e$ vary continuously
with $(y,e)$. For a nearby pair $(y',e')$ the point $y'$
is the continued first root by uniqueness in the first interval.
Thus $\mathcal A_{j,p}$ is Borel measurable.
By Fatou's lemma on $\Gamma$, we have
\begin{align*}
    \liminf_{j\longrightarrow\infty}\int_\Gamma R_j^{-m}\int_A B_p(x)\,dx\,d\gamma(e)
    \geq \frac{\omega_m}{2\cdot4^m}\,\gamma(\Gamma)>0 .
\end{align*}
For each fixed $(y,e)$, the next $k-1$ consecutive roots determine the block
uniquely. Let's define $\mu=|\nu(y)\cdot e|$. The Jacobian of the projection
onto $e^\perp$ is $\mu$ at $y$. Since the projection counts each initial root on
its chord, by the area formula we have
\begin{align*}
    \int_\Gamma\!\int_A B_p(x)\,dx\,d\gamma(e)
      =\int_{\mathcal A_{j,p}}\mu\,d\mathfrak a
      \leq \mathfrak a(\mathcal A_{j,p}).
\end{align*}
All these roots lie in $S\cap B_{R/2}(x_j)$, since
$D<1-\beta_0^2<d_0/2$. Thus their measure is finite by
\textbf{Proposition~\ref{prop:4-1}}(1).
Taking one half of the lower bound for the limit inferior, we obtain \eqref{eqn:5-9} for
the sign $p$ selected in \eqref{eqn:5-8}. Since the same argument applies to either
limit along the corresponding subsequence, the proof is complete.
\end{proof}

\subsection{Cutoffs and estimates on each shell}\label{subsec:5-3}

In this subsection, we are going to construct a cutoff on the family of
blocks. There are two difficulties in this construction. First, between two
consecutive transverse crossings there may be a point of tangency. Second,
if we vary the direction of the line, then the choice of the block may also
change. Thus we have to estimate the derivatives of the cutoff with respect
to both the position and the direction of the line.

Let $y$ be the first crossing of a block in the direction $e$. The
consecutive crossings are denoted by $z_i=y+t_i e$, where $0=t_1<t_2<\cdots<t_k=t$. In particular, $t_i$ is
the distance from the first crossing to the corresponding crossing. Let's
define $\rho=(R^2+|y-x_j|^2)^{1/2}$. In what follows we sum over all the blocks. For a fixed
direction we first integrate over the first crossings with respect to
surface measure and then integrate in $e$ with respect to the probability
measure on the sphere.

\begin{lemma}[Construction of the cutoffs]\label{lem:5-2}
Let $u$ be stable outside a ball. For either of the two sequences in
\textbf{Lemma~\ref{lem:5-1}} with $k=N$, there exist cutoffs
$0\leq\zeta\leq1$ satisfying the following properties.
\begin{enumerate}
\item For every finite $B\geq2R$, the closure of $\{\zeta>0\}$ over the closed cap
at the first root is compactly contained in the open charts on which the
crossings are consecutive among all the roots. In particular, $\chi\zeta$ has
compact support in these charts, where $\chi$ is the cutoff on the cap at the
first root. On this closure we have the following estimates for each line and
each of the selected roots. Let's define $D_i=D(z_i)$,
$d_i=t_{i+1}-t_i$, $H_s=(1+\log s)^{b_{\rm col}}$ for
$s=2^\ell R\leq\rho<2s$, and
$\Delta=(\sum_iD_i)^{1/2}+\rho^{-5}$. We choose the half-angle
$0<\alpha_{\rm col}<\arccos(3/4)$ of the column so that the estimates for the
signed column and the pressure hold, with
$2\sin(\alpha_{\rm col}/2)<\alpha_*$ as in \textbf{Lemma~\ref{lem:4-3}}.
We also choose the cap at the first root
and the relative angle sufficiently small so that
$\arctan r_0+2\theta_{\rm rel}<\alpha_{\rm col}$. Let's define $\ell_i=\R\nabla u(z_i)$
and choose $n_i\in\ell_i$ to be the unit normal such that $n_i\cdot e>0$. Then we have
\begin{equation}\label{eqn:5-10}
 \begin{gathered}
 \sup_{z\in\Sigma\cap\overline B_{c_0H_s}(z_i)}D(z)
       \leq C H_s^{-a_0},\qquad
 \angle(\ell_i,\ell_1)<\theta_{\rm rel},\qquad
 n_i\cdot e\geq\cos(\arctan r_0+\theta_{\rm rel})>\cos\alpha_{\rm col},\\
 \Delta\leq\sqrt{kC}\,H_R^{-a_0/2}+R^{-5},\qquad
 \min_{i<k}d_i\geq
 \frac{a_0\log H_R-C_{\delta'}}{\max(\lambda_-,\lambda_+)+\delta'}
 \qquad(\delta'>0).
 \end{gathered}
\end{equation}
Here $c_0>0$ is the collar constant of \textbf{Lemma~\ref{lem:4-3}},
and $a_0>2$ and $b_{\rm col}>\max\{5,4/(a_0/2-1)\}$ are chosen as in
\textbf{Lemma~\ref{lem:4-3}}. The last inequality holds for all sufficiently large $R$.
In particular, we have $\sup\Delta\longrightarrow0$ and $\inf\min_i d_i\longrightarrow\infty$ uniformly
in $B\geq2R$, in the choice of the line and in the sign of the first gap. These
estimates also hold almost everywhere in the closed cap where we differentiate
$\chi\zeta$ or $\zeta$.
\item On each shell $s\leq\rho<2s$, we have the moment estimates
\eqref{eqn:5-14} and \eqref{eqn:5-15} on the sets defined in (4).
In \eqref{eqn:5-15} we take any $\kappa>1$ and
$\kappa_i^0=\sqrt{W''(p_i)}$, where $p_i=(-1)^{i-1}p$. We choose
the buffered radius $r_1>r_0$ with
$\arctan r_1+2\theta_{\rm rel}<\alpha_{\rm col}$.
On $\mathcal T_s$ in the buffered cap $r\leq r_1$, even when the outer
cutoff is omitted, the selected crossings are consecutive among all roots.
For each selected root and each interior gap we have
\begin{align*}
    \begin{gathered}
    \angle(\ell_i,\ell_1)<\theta_{\rm rel},\qquad
    n_i\cdot e\geq\cos(\arctan r_1+\theta_{\rm rel})
        >\cos\alpha_{\rm col}>3/4,\\
    \sup_{\Sigma\cap\overline B_{c_0H_s}(z_i)}D\leq CH_s^{-a_0},\qquad
    e^{-(\lambda_{p_i}+\delta')d_i}\leq C_{\delta'}(D_i+D_{i+1})
    \leq C'_{\delta'}H_s^{-a_0}\qquad(\delta'>0).
    \end{gathered}
\end{align*}
The closure in (1) and all the blocks in (2) lie in a common open
family $\mathcal O$ of charts of consecutive roots satisfying the
collar and narrower cone hypotheses of \textbf{Lemma~\ref{lem:4-3}},
with $\max_i\angle(\ell_i,\ell_1)<\theta_{\rm rel}$ and constants
independent of $B$.
\item There exists a set $\mathcal G_{j,p}\subset\mathcal A_{j,p}$ such that
$\zeta=1$ on this set for every $B\geq2R$ and
$\mathfrak a(\mathcal A_{j,p}\setminus\mathcal G_{j,p})\leq
\delta_j R^m$ for
some $\delta_j\longrightarrow0$. Here $p$ is fixed by \eqref{eqn:5-8}. For either
possible value of this sign and all sufficiently large $j$ on the
corresponding subsequence, we have
\begin{align}\label{eqn:5-11}
 \frac{\mathfrak a(\mathcal G_{j,p})}{\mathfrak a(\mathcal A_{j,p})}
 \geq 1-\frac{\delta_j}{c_\Gamma}
 \geq \frac12 .
\end{align}
\item Let the aperture, the relative angle and $0<\epsilon_s<1/8$ be fixed. The
following estimates for $\zeta$ hold for either choice of the sign of the first
gap. As above, we sum over the blocks and integrate with respect to surface
measure at the first root and the probability measure on the sphere. Let's
define
$s=2^\ell R$, $\ell\geq0$,
$\Lambda_s=1+\log(2s)$ and $A_s=\{s\leq\rho<2s\}$.
At the first root let $n_1$ be the unit normal oriented towards $e$.
The slope coordinates and the part of the shell in the closed test cap
are defined by
\begin{align*}
    \begin{gathered}
    \mu=n_1\cdot e,\qquad \xi=e/\mu-n_1,\qquad r=|\xi|,\\
    A_s^{\rm cap}=A_s\cap\{r\leq r_0\}=A_s\cap\{\mu\geq\mu_0\}.
    \end{gathered}
\end{align*}
For a locally Lipschitz function on a chart, let's define
\begin{align*}
    D_*f=|\nabla_\Sigma^e f|+t^{-1}|d_\xi f|.
\end{align*}
In taking the first derivative we fix the direction. In taking the second
one we fix the first root and differentiate with respect to the slope
coordinates. We take both derivatives on the open charts and then restrict
them to the closed cap. The cutoff is a smooth function of the product $P$
of the five factors in $\mathcal F=\{f_{\rm ang},f_{\rm curv},f_{\rm col},
f_{\rm span},f_B\}$. Each factor takes values in $[0,1]$ and
is locally Lipschitz on the open charts where it is used. More precisely,
$\zeta=\vartheta(P)$, where $\vartheta=0$ on $[0,1/4]$ and
$\vartheta=1$ on $[3/4,1]$.
On the family of consecutive eligible roots let's define
$A'_s=\{s\leq\rho<2s,\ t\leq2s\}$ and
\begin{align*}
 \mathcal T_s=A'_s\cap\{r\leq r_1,\ 
       f_{\rm ang}f_{\rm curv}f_{\rm col}f_{\rm span}>1/4\}.
\end{align*}
We take this product to be zero when
$t/\rho\geq\lambda_b:=3\epsilon_s/2$.
For $K_s=A_s^{\rm cap}\cap\{P>1/4\}$ we have, up to a null set,
\begin{align*}
    A_s^{\rm cap}\cap(\{\zeta>0\}\cup\{D_*\zeta\ne0\})
       \subseteq K_s\subseteq\mathcal T_s\subseteq A'_s .
\end{align*}
On $K_s$ we have
$t\leq\epsilon_s\rho$ and $|A_1|(t+C_0(1+\log\rho))\leq C$, and the roots belong
to the open charts in (1). For $j=1,2$, we have
\begin{equation}\label{eqn:5-12}
 \begin{aligned}
 (D_*\zeta)^j&\leq C{\bf1}_{K_s}\sum_{f\in\mathcal F}(D_*f)^j
       &&\textnormal{a.e. on }A_s^{\rm cap},\\
 \int_{K_s\cap\{h\leq t<2h\}}(D_*f)^j
   &\leq C(h+\Lambda_s)^{4-j}s^{m-4}
       &&(f=f_{\rm ang},f_{\rm curv}),\\
 \int_{K_s}(D_* f_{\rm col})^j
   &\leq C\Lambda_s^{P_0}s^{m-4},
       &&P_0=b_{\rm col}(2a_0+m),\\
 D_*f_{\rm span}
   &\leq C s^{-1}{\bf1}_{\{\epsilon_s\rho/2\leq t\leq\epsilon_s\rho\}},\\
 D_*f_B&\leq C s^{-1}{\bf1}_{\{B\leq\rho\leq2B\}} .
 \end{aligned}
\end{equation}
Here $h=2^i$, $i\geq0$, and we include $t<1$ in the first band.
We take the right side of the first bound to be zero off $K_s$.
The last two bounds hold almost everywhere on $K_s$. The constants
are independent of $s,R,B$ and of the sign of the first gap. Within
$A_s^{\rm cap}$ we extend $\zeta$ by zero off the charts of consecutive
crossings. At $r=r_0$ we allow a nonzero trace of $\zeta$.
\end{enumerate}
\end{lemma}
\begin{proof}
We divide the proof into eight steps. The main point is to ensure that, as
the line varies, the crossings of every block which we retain are
consecutive among all the roots. We shall first construct the cutoffs, then
estimate the measure of the excluded blocks and finally verify the
assertions concerning the support and regularity of the cutoffs.

\proofstep{1} By \textbf{Lemma~\ref{lem:5-1}} and \eqref{eqn:5-9},
we have $2\leq N\leq\Theta_\infty<\infty$ and $\Sigma\ne\varnothing$.
Recall that $D=1-|\nabla u|^2/q(c)^2$ on $\Sigma$.
Let $A_i$ denote the second fundamental form at the $i$th root. We use
the global unit-separated net $\mathcal N$ of
\textbf{Proposition~\ref{prop:4-1}}, with $d_0=\delta/20$ and
$S=\Sigma\cap\{D\leq\delta/2\}$. By that proposition, for fixed $C_*>1$, we have
\begin{align*}
    \int_{S\cap B_{C_*s}(x_j)}(D^2+|A|^4+|\nabla_\Sigma A|^2+H^2)\,dS
    +\#(\mathcal N\cap B_{C_*s}(x_j))
    \leq C_u(C_*s)^{m-4}\qquad\textnormal{for all }s\geq1.
\end{align*}
The area and the second moment on the same ball are bounded by $C_u(C_*s)^m$ and
$C_u(C_*s)^{m-2}$, respectively. By the maximality of the net, each point where
$D\geq d_0$ lies at distance at most one from a point of the net. Hence the unit
balls centered at the points of the net cover the rough points in
$B_{C_*s}(x_j)$, and it suffices to take the centers in
$\mathcal N\cap B_{C_*s+1}(x_j)$. Let's define
$g_0=q(c)\sqrt{1-7d_0}$ and $K=1+\|D^2u\|_\infty$. Since
$\Sigma\cap\{D\leq7d_0\}$ is closed and $|\nabla u|\geq g_0$ there,
its intersection with any compact ambient set is compact in the
regular part of $\Sigma$.
For the phase $\varphi=g^{-1}(u)$, by \textbf{Lemma~\ref{lem:4-2}}(1) we
have $|\nabla D|\leq CD$ and $|D^2\varphi|\leq C\sqrt D$. Since
$A(v,w)=D^2\varphi(v,w)/|\nabla\varphi|$ for tangent vectors $v,w$ and
the normal $\nabla\varphi/|\nabla\varphi|$, on $D<\delta<1/4$ we have
\begin{align*}
    |\nabla_\Sigma D|+|A|^2
    \leq |\nabla D|+|D^2\varphi|^2/(1-D)\leq CD .
\end{align*}
We shall use a uniform lower bound on the area near $z\in\Sigma$
with $D(z)<d_0$. Choose $0<r_c\leq\min\{1/10,g_0/(8K)\}$ so that
$e^{2Cr_c}\leq2$, where $C$ is the constant in $|\nabla D|\leq CD$.
For $x\in T_z\Sigma$ and $|x|,|t|\leq r_c$, by Taylor's formula we have
\begin{align*}
    \partial_tu(z+x+t\nu(z))&\geq g_0-2Kr_c\geq 3g_0/4,\\
    |u(z+x)-c|&\leq K|x|^2/2\leq g_0r_c/16 .
\end{align*}
Thus $u=c$ has a unique solution $t=t(x)$ on each such segment,
and the graph over $|x|\leq r_c$ lies in $B_{2r_c}(z)$. Since
$D>0$ and $|\nabla\log D|\leq C$ in the ambient space, on this ball
we have $D(z)/2\leq D\leq 2D(z)<\delta/2$. Consequently,
\begin{align*}
    \int_{S\cap B_{2r_c}(z)}D^2\,dS
          \geq \tfrac14\omega_m r_c^m D(z)^2 .
\end{align*}

\proofstep{2} We next specify the family of blocks on which we shall define
the cutoff. On each oriented line we arrange in increasing order all the
roots satisfying $D<d_0$ and $|\nu\cdot e|>\mu_{\rm out}$. We call such roots eligible. Since each
eligible root is transverse, its height depends smoothly on the local
coordinates of the line. We may cover all these roots by countably many
charts. Given two
heights $r_i<r_{i+1}$, there is an eligible root between them if and only if the
height function $h$ in one of these charts satisfies $r_i<h<r_{i+1}$. Since this
condition defines a countable union of Borel sets, the blocks of consecutive
eligible roots are jointly measurable in the line and direction variables.
At a strong crossing, $|u_e|>\beta_0 q(c)$. Since
$|u_e|\leq|\nabla u|\leq q(c)$, we have
$D<1-\beta_0^2<d_0/2$ and $|\nu\cdot e|>\beta_0>\mu_{\rm in}>\mu_0$.
Hence every counted block is a block of consecutive eligible roots with
first root strictly inside the test cap. For fixed $e$, each eligible
root occurs at most once in any given position. Each point of the line
which is not an eligible root
belongs to the interior of at most $k-1$ blocks. Since $z_i=y+t_i e$, by
implicit differentiation we have
\begin{align*}
    d_y^et_i[v]=-\frac{\nu_i\cdot v}{\nu_i\cdot e},\quad
    d_\xi t_i[v]=-t_i\frac{\nu_i\cdot d_\xi e[v]}{\nu_i\cdot e},\quad
    d x=|\nu_i\cdot e|\,dS_i .
\end{align*}
Hence the Jacobian of the map between the endpoints and that of its inverse are
bounded. Moreover, we have $|d_y^e z_i|+t^{-1}|d_\xi z_i|\leq C_k$ for $t=t_k$.
We fix $0<\epsilon_s<1/8$ independently of the shell and define
$\lambda_b=3\epsilon_s/2$. Then $\epsilon_s<\lambda_b<\min(2\epsilon_s,1/4)$. We
construct the cutoff in the direction variable on $t/\rho<\lambda_b$. We choose
a smooth cutoff in the span which is equal to one up to $\epsilon_s/2$ and
vanishes from $\epsilon_s$ onwards.
In the slope coordinates at the first root the radial variable is defined by $r=|\xi|$, so
$|\nu_1\cdot e|=(1+r^2)^{-1/2}$. We first choose $\alpha_{\rm col}$
within the aperture of \textbf{Proposition~\ref{prop:5-1}} and with
$2\sin(\alpha_{\rm col}/2)<\alpha_*$ for the narrower cone of
\textbf{Lemma~\ref{lem:4-3}}. We take $\arctan r_0<\alpha_{\rm col}$ and
$3/4<\mu_{\rm out}<(1+r_0^2)^{-1/2}$. By these strict inequalities
we can choose $r_0<r_1<r_2$ and then $\theta_{\rm rel}>0$ so small that
\begin{align*}
    \arctan r_2+2\theta_{\rm rel}
    <\min\{\alpha_{\rm col},\arccos\mu_{\rm out}\}.
\end{align*}
We make these choices before fixing the constants $\beta_i$ in the
counting argument. We construct the cutoffs on $r<r_2$ and require
the angle estimates on $r\leq r_1$.

For two transverse intersections, we use the cutoffs of
\cite[Sections~8.1--8.3, (H1), (E1) and (E2)]{PartI}. There we take
$Z=\Sigma$, the closed set $\{D\leq d_0\}\cap Z$ and the regular surface
$\{D<\delta\}\cap Z$. By Step~1, the compactness and derivative
hypotheses hold, and we have $d_0=\delta/20<\delta/10$, $m>2$ and
$7d_0<\delta/2$ on the projected patches. If $t<\rho/4$, then we have
\begin{align*}
    |z_i-x_j|\leq |y-x_j|+t\leq5\rho/4<5s/2 .
\end{align*}
The radii of the enlarged balls covering the patches are $O(1+t)$, and the radii
of the balls used for the collars are $O((1+\log s)^{b_{\rm col}})=O(s)$. Hence
we can use the same bound $M_s=C_us^{m-4}$ for the moments and the net on a
fixed larger ball $B_{Cs}(x_j)$.

For this purpose we divide the range of the span into dyadic bands indexed by $G\geq1$ and
include $t<2$ in the band $G=1$. Indeed, if $z$ and $z'$ are two distinct eligible roots on the same line,
then by Rolle's theorem and the definition of $K$, we have
\begin{align*}
    K|z-z'|\geq|u_e(z)|>\mu_{\rm out} q(c)\sqrt{1-d_0}.
\end{align*}
In particular, $c_kG\leq t\leq C_kG$ on each band, including the first one. We cover the first roots by balls whose centers $y_P$ lie on a
lattice of spacing $G$. Enlarging each ball by a fixed factor, we may assume
that it contains $[y,y+te]$. For the directions we use finitely many charts
$e=O(\eta)e_{m+1}$, where $O(\eta)$ is a smooth rotation with bounded first and
second derivatives. On a smaller closed chart, the metric on the sphere is
comparable to $d\eta^2$. Let's define
\begin{align*}
    \pi_\eta(z)=\big(O(\eta)^{-1}(z-y_P)\big)',\qquad
    J_P=\int_{\Sigma\cap B_{C G}(y_P)\cap\{D<7d_0\}}
    (D^2+|A|^4+|\nabla_\Sigma A|^2)\,dS ,
\end{align*}
where the prime denotes the first $m$ coordinates. Let $N_P$ be the number of
centers of the net of rough points in $B_{CG+4}(y_P)$. We take $C$
large enough to include the enlarged balls in \cite[(H1)]{PartI}
and the flow segments constructed below. The additional difficulty here
is that an intervening root need not be transverse.

\proofstep{3} We now consider the case in which there is another root
between two consecutive eligible roots. We have to detect such a root even
if the line is tangent to the level surface there. Let's define $\beta=\arctan r_1$ and
choose $\beta<\theta<\alpha<\arccos\mu_{\rm out}$. If the block skips a root $z=y+he$ with $0<h<t$, then either $D(z)\geq d_0$ or the
acute angle between the normal line and $e$ is at least $\arccos\mu_{\rm out}$ at $z$ and at
most $\beta$ at $y$. We first consider the latter case, which includes
tangencies.
Write $x_1=y$ and $x_2=z$. In the preceding direction chart, we rotate a
fixed finite net to obtain a net of unit vectors $v$ in $e^\perp$. For some $v$
in this net, the projection of the normal at $x_2$ onto
$\operatorname{span}(e,v)$ makes an angle of at least $(\theta+\alpha)/2$ with
$e$. Indeed, if $s_2$ denotes the original acute angle and $b$ is the absolute
value of the cosine of the angle between $v$ and the horizontal component of the
normal, then the angle after projection is $\arctan(b\tan s_2)$, with limiting
value $\pi/2$ when $s_2=\pi/2$.
We choose the net sufficiently fine so that $b\geq b_*>0$ and
$\arctan(b_*\tan\alpha)>(\theta+\alpha)/2$. Since projection can only decrease
the angle at $x_1$, the acute angle between the tangent lines to the two slices
is at least $\delta_*=(\alpha-\theta)/2$. Let's define
$j_v=((\nu\cdot e)^2+(\nu\cdot v)^2)^{1/2}$. Then we have
$j_v(x_1)\geq\cos\beta$ and $j_v(x_2)\geq b_*$. We choose
$2j_*<\min(\cos\beta,b_*)$.

We choose a smooth cutoff $\theta_1(j_v)\theta_2(D)$ equal to one if
$j_v\geq j_*$ and $D\leq 3d_0$, and equal to zero if $j_v\leq j_*/2$ or
$D\geq4d_0$. On the regular part of the level surface we take the normal
$\nu=\nabla u/|\nabla u|$. Let's define the two vector fields
\begin{align*}
    X=\pm\theta_1(j_v)\theta_2(D)
          \frac{(\nu\cdot e)v-(\nu\cdot v)e}{j_v},
\end{align*}
which we extend by zero on $j_v\leq j_*/2$. Their integral curves remain in a
translate of $\operatorname{span}(e,v)$. Since $|X|\leq1$ and each nonconstant
integral curve remains in the closed regular sublevel set $D\leq4d_0$, the flow
exists for every finite time. Denote the flow by $z_s=\Phi_s(z)$. Fix
$T_*=C_*G$, where $C_*$ will be chosen below. On $D\leq4d_0$, let's define
$q_*=|A|+D$ and multiply it by a smooth cutoff equal to one on this set and zero
from $5d_0$ onwards. For $\varepsilon_*>0$ sufficiently small, the mark
associated with each vector field is defined by
\begin{align*}
    I_s=\int_0^s q_*(z_h)\,dh,\qquad
    B_X=\min\{1,(I_{T_*}/\varepsilon_*)^2\}.
\end{align*}
As long as $I_s$ is less than $\varepsilon_*$, for each initial point satisfying
$D\leq d_0$ we have $|\nu(z_s)-\nu(z)|+|D(z_s)-D(z)|\leq C\varepsilon_*$, since
$|D_\Sigma\nu|=|A|$ and $|\nabla_\Sigma D|\leq CD$. In particular, for the
initial points $x_1,x_2$, we have $j_v>j_*$ and $D<3d_0$. Thus the unit tangent
to the slice turns through an angle of at most $C\varepsilon_*/j_*$.
We choose $\varepsilon_*$ sufficiently small so that this angle is less than
$\delta_*/4$ and the absolute value of the horizontal component of the first
tangent is at least $c=\cos\beta/2$.

Suppose that all four marks corresponding to this $v$ are less than one. Then
the forward and backward integral curves from each initial point form a single
arc parametrized by arc length up to distance $T_*$ in either direction. In the
common affine plane, we take the horizontal coordinate $h$ along $v$ and the
vertical coordinate along $e$. After translating the common horizontal
coordinate of the two initial points to zero, we can write the first arc as a
graph $f$ over $|h|\leq cT_*$. Along the second arc $(h(s),t(s))$, if
$|s|\leq cT_*/2$, then $|h(s)|\leq cT_*/2$. Denoting by $\gamma_1,\gamma_2$ the
angles of the two tangents with the horizontal axis at the same horizontal
coordinate, we have
\begin{align*}
    \frac{d}{ds}\{t(s)-f(h(s))\}
      =\frac{\sin(\gamma_2-\gamma_1)}{\cos\gamma_1}.
\end{align*}
Since the derivative has a fixed sign and its absolute value is at least
$\sin(\delta_*/2)$, the difference of the two heights is strictly monotone. At
the initial points this difference is at most $C_kG$ in absolute value. We
choose $C_*c\sin(\delta_*/2)>2C_k$. Then the arcs must intersect, and their
tangent lines at the intersection are distinct. This is impossible since $j_v>0$
and hence the intersection of the level surface with the plane is a regular
curve near this point. Thus at least one of the marks is equal to one.

Next we estimate the marks and their derivatives. The initial points lie in
a fixed enlargement of the patch with $D\leq2d_0$.
Let $s_*$ be the
first time at which $I_s=\varepsilon_*$, or $T_*$ if this value is never
attained. Up to this time we have $|\nabla_\Sigma X|\leq Cq_*$ and
$|\partial_\eta X|\leq C$. Indeed, the derivatives of the cutoff in $D$ satisfy
these bounds since $|\nabla_\Sigma D|\leq CD$. By the variational equations for
the flow and its inverse, we have
\begin{align*}
    |d_z\Phi_s|+|(d_z\Phi_s)^{-1}|\leq C e^{C I_s},\qquad
    |\partial_\eta\Phi_s|
     \leq C\int_0^s |d_z\Phi_s(d_z\Phi_h)^{-1}|\,dh\leq C s
     \quad(s\leq s_*).
\end{align*}
To estimate $B_X^2$, we use the inequality
\begin{align*}
    I_{s_*}^4\leq T_*^3\int_0^{s_*}q_*^4(z_h)\,dh.
\end{align*}
The derivative of $B_X$
vanishes almost everywhere on the set where the mark is equal to one. At the
remaining points we have $s_*=T_*$ and
\begin{align*}
    |\nabla_\Sigma B_X|^2+T_*^{-2}|\partial_\eta B_X|^2
          \leq C T_*\int_0^{T_*}|\nabla_\Sigma q_*|^2(z_h)\,dh.
\end{align*}
Indeed, since $I_{T_*}<\varepsilon_*$ at these points, the preceding estimates
for the derivatives of the flow hold throughout the interval of integration. The
integrands are locally Lipschitz continuous. Hence by Fubini's theorem and the
change of variables under the flow, we may apply the chain rule almost
everywhere. For $0\leq h\leq T_*$, the change of variables
$z\mapsto\Phi_h(z)$ on $\{s_*\geq h\}$ has bounded inverse Jacobian.
The image lies in $B_{CG}(y_P)\cap\{D\leq4d_0\}$. Since
$q_*^4\leq C(|A|^4+D^2)$ and
$|\nabla_\Sigma q_*|^2\leq C(|\nabla_\Sigma A|^2+D^2)$ there, for
a.e. $\eta$ we have
\begin{align*}
    \int B_X^2\,dS
    &\leq C T_*^3\int_0^{T_*}\int_{\{s_*\geq h\}}
           q_*^4(\Phi_h(z))\,dS_z\,dh \leq CG^4J_P,\\
    \int (|\nabla_\Sigma B_X|^2+T_*^{-2}|\partial_\eta B_X|^2)\,dS
    &\leq C T_*\int_0^{T_*}\int_{\{s_*\geq h\}}
           |\nabla_\Sigma q_*|^2(\Phi_h(z))\,dS_z\,dh \leq CG^2J_P .
\end{align*}
For the marks corresponding to skipped roots, we multiply by cutoffs in the
spatial variable, the direction and $D$. Their product is equal to one on the
smaller closed patch where $D\leq d_0$, and is supported in a fixed enlargement
of the patch where $D\leq2d_0$. The derivatives of the spatial and angular
cutoffs are bounded by $C/G$ and $C$, respectively, and that of the cutoff in
$D$ is bounded by $CD$. If $\psi$ is this product, since $0\leq B_X\leq1$,
by the mass estimate we have
\begin{align*}
    \int B_X^2\bigl(|\nabla_\Sigma\psi|^2+G^{-2}|\partial_\eta\psi|^2\bigr)
    \,dS\,d\eta\leq C G^{-2}\int B_X^2\,dS\,d\eta+C J_P\leq CG^2J_P .
\end{align*}
Let's define $b_{\max}$ to be the maximum of these finitely many functions
$\psi B_X$ and $b=\min(1,2b_{\max})$. The set $E_P=\{b_{\max}=1\}$ is compact,
and $b=1$ in a neighborhood of $E_P$. In the case of a skipped root
with $D<d_0$, at least one of the two points $x_1,x_2$ together with the
direction parameter belongs to $E_P$. Here the spatial cutoff is equal
to one on the whole segment. Since the gradient of a finite maximum
agrees almost everywhere with that of a maximizing function, the
preceding bounds hold also for $b$, up to a fixed factor. Since $2|A|^2b^2\leq G^2|A|^4+G^{-2}b^4$, we have
\begin{align*}
    \int\bigl(|\nabla_\Sigma b|^2+G^{-2}|\partial_\eta b|^2+
             (G^{-2}+|A|^2)b^2\bigr)\,dS\,d\eta\leq CG^2J_P .
\end{align*}

\proofstep{4} We project the marks onto the space of lines. For two selected
roots with $\angle(\ell_i,\ell_1)\geq\theta_{\rm rel}$, we apply
\cite[Sections~8.1--8.3, (H1), (E1) and (E2)]{PartI} with
$\mu_*=\mu_{\rm out}$, $\omega=\theta_{\rm rel}$ and a ball of radius $C_kG$
containing the whole segment and of radius at least $t$. Indeed, both roots
satisfy $D\leq d_0$ and $|\nu\cdot e|\geq\mu_{\rm out}$, even at a limit
of eligible blocks. The angle condition in \cite[Section~8.1]{PartI}
includes equality. Hence the cutoff of (H1), denoted here by $b_T$,
equals one near at least one of the two endpoints in the product of
the surface and the direction chart. On its support we have
$|\nu\cdot e|\geq\mu_{\rm out}/2$. Thus
$(z,\eta)\mapsto(\pi_\eta(z),\eta)$ is locally invertible there,
and the maximum $v_T$ of $b_T$ on each fiber, extended by zero on
empty fibers, is one in a neighborhood of the projected line.
By (E1) and (H1) of Part~I, since $C_kG\asymp G$, we have
\begin{align*}
    &\int\big(|\nabla_\pi v_T|^2+
          G^{-2}|\partial_\eta v_T|^2+G^{-2}v_T^2\big)\,d\pi\,d\eta\\
    &\qquad\leq C\int\big(|\nabla_\Sigma b_T|^2+
          G^{-2}|\partial_\eta b_T|^2+G^{-2}b_T^2\big)\,dS\,d\eta
          \leq CG^2J_P .
\end{align*}

On the other hand, the projection of $E_P$ may be singular. For this reason we
first prove a capacity estimate which applies even at a point of tangency.
In this calculation alone we use $d$ to denote the dimension of the
hypersurface. Let $S^d$ be a smooth embedded hypersurface without boundary in
$\R^{d+1}$, $d>2$. Let $E\subset S$ be compact and let $\pi$ be the orthogonal projection onto a
$d$-plane. Suppose that $b\in[0,1]$ is a compactly supported Lipschitz function
equal to one in a neighborhood of $E$. We claim that the Dirichlet capacity
satisfies
\begin{align*}
    \operatorname{Cap}_2(\pi E)\leq C_d
              \int_S (|\nabla_S b|^2+|\mathbf H|^2 b^2),
    \qquad \mathbf H=\Delta_S z .
\end{align*}
To prove the claim we may assume that the capacity is positive. By the
Newtonian equilibrium measure theorem
\cite[Chapter~II]{Landkof}, there exists a measure $\nu$ on $\pi E$ whose
potential with respect to the kernel $|x-y|^{2-d}$ is bounded by one and whose
mass is $\operatorname{Cap}_2(\pi E)/[(d-2)|\mathbb S^{d-1}|]$.
Here the capacity is defined as the infimum of $\int|\nabla v|^2$ over all
smooth compactly supported functions satisfying $v\geq1$ in a neighborhood of
$\pi E$. We lift $\nu$ to a measure $\lambda$ on $E$ by choosing the lowest
point in each fiber. This choice is Borel measurable since the projection of the
part of $E$ at or below any given height is compact. For $y\in E$, let's define
$r=z-y$, $S_\epsilon=|r|^2+\epsilon^2$ and $k_\epsilon=S_\epsilon^{(2-d)/2}$.
Since $\Delta_S|r|^2=2d+2r\cdot\mathbf H$, by direct differentiation we have
\begin{align*}
    \frac{(-\Delta_S+C_d|\mathbf H|^2)k_\epsilon}
         {(d-2) S_\epsilon^{-d/2-1}}
    =d\epsilon^2+d|r^\perp|^2+
    S_\epsilon r^\perp\cdot\mathbf H+
    \frac{C_d}{d-2}|\mathbf H|^2 S_\epsilon^2
    \geq d\epsilon^2
\end{align*}
where in the last inequality we have completed the square with
$C_d\geq(d-2)/(4d)$. Let's define $U=\int k_\epsilon\,d\lambda$. Since
$|z-y|\geq|\pi z-\pi y|$, we have $0<U\leq1$. We integrate the differential
inequality with respect to the lifted measure and multiply both sides by
$b^2/(U+\delta)$, where $\delta>0$. Integrating by parts on the surface and
using the identity
\begin{align*}
    \nabla U\cdot\nabla(b^2/(U+\delta))
    =|\nabla b|^2-|\nabla b-(b/(U+\delta))\nabla U|^2
\end{align*}
and $U/(U+\delta)\leq1$, we have
\begin{align*}
    \frac{d(d-2)}{1+\delta}\int_E\!\int_S
    b^2\epsilon^2S_\epsilon^{-d/2-1}\,dS\,d\lambda(y)
    \leq\int_S\big(|\nabla_S b|^2+C_d|\mathbf H|^2b^2\big)\,dS .
\end{align*}
For each $y\in E$, we can
represent the surface near $y$ as a graph with slope at most one on which $b=1$.
Over a sufficiently small tangent disk of radius $\epsilon$, the area of this
graph is at least $\omega_d\epsilon^d$ and $S_\epsilon\leq3\epsilon^2$. Thus we
have
\begin{align*}
    \liminf_{\epsilon\downarrow0}\int_S
    b^2\epsilon^2S_\epsilon^{-d/2-1}\geq3^{-d/2-1}\omega_d.
\end{align*}
By Fatou's lemma, the left-hand side of the previous inequality has
limit inferior at least $c_d\lambda(E)/(1+\delta)$. Since
$\lambda(E)=\nu(\pi E)$, letting $\delta\downarrow0$ proves the claim.
If $\pi E$ lies in a ball of radius $CG$, we choose a test function whose energy
is arbitrarily close to the capacity. We truncate it between zero and one and
multiply it by a cutoff equal to one on the ball and supported in the ball of
twice the radius. By the Euclidean Sobolev inequality and H\"older's inequality,
we have $G^{-2}\int_{B_{2CG}}v^2\leq C\int|\nabla v|^2$. Thus the resulting
function is equal to one in a neighborhood of $\pi E$ and its energy, including
the term $G^{-2}\int v^2$, is bounded by $C\operatorname{Cap}_2(\pi E)$ up to an
arbitrarily small positive error.

We apply the claim with $d=2m$ to the product of
$\Sigma\cap\{D<\delta\}$ and the open direction chart. In the coordinates
$(z,w)$, where $w=G\eta$, we first make the change of variables
\begin{align*}
    (z,w)\longmapsto\big(O(w/G)^{-1}(z-y_P),w\big).
\end{align*}
On $|z-y_P|\leq CG$, the differentials of this map and its inverse are bounded,
and the second differential of the map is bounded by $C/G$. Hence the induced
area measure is comparable to $G^m\,dS\,d\eta$ and the induced metric is
comparable to $g_\Sigma+G^2d\eta^2$. The mean curvature is bounded by
$C(|A|+G^{-1})$. Indeed, when we differentiate the transformed immersion twice
and project onto its normal, the image of the tangential part of the second
derivative of the original immersion vanishes under this projection. In the new
coordinates, omitting the last rotated spatial coordinate amounts to an
orthogonal projection. For $E$ we take the image of $E_P$ under
this change of variables, so that $\pi E$ is the image of $E_P$ under
$(z,\eta)\mapsto(\pi_\eta(z),G\eta)$. We transport $b$ by the same
change of variables. By Step~3 the right-hand side of the capacity
estimate is at most
\begin{align*}
    CG^m\int\bigl(|\nabla_\Sigma b|^2+G^{-2}|\partial_\eta b|^2+
        (|A|^2+G^{-2})b^2\bigr)\,dS\,d\eta\leq C G^{m+2}J_P .
\end{align*}
Writing the Euclidean cutoff as $\widetilde v(\pi,w)$ and
$v(\pi,\eta)=\widetilde v(\pi,G\eta)$, we have
\begin{align*}
  \int\big(|\nabla_\pi v|^2+G^{-2}|\partial_\eta v|^2+G^{-2}v^2\big)\,d\pi\,d\eta
    &=G^{-m}\int\big(|\nabla\widetilde v|^2+G^{-2}\widetilde v^2\big)\,d\pi\,dw\\
    &\leq CG^2J_P
\end{align*}
up to an arbitrarily small error. Since the projection of $E_P$ is compact,
we may mollify on a sufficiently small scale and multiply by a direction
cutoff equal to one near the direction support of $b$ and compactly supported
in the chart. This adds at most $CG^{-2}\int v^2$ to the bound, up to a fixed
factor. Since $\pi_\eta(y+he)=\pi_\eta(y)$, the resulting function equals
one near the line through any marked point.
We choose the error to be $G^2J_P$ if $J_P>0$. If
$J_P=0$, then by the mass estimate and continuity the mark vanishes, and we take
the cutoff to be identically zero.

It remains to consider the case in which the skipped root satisfies $D(z)\geq d_0$. In
this case there exists a point of the net of rough points within distance
one of $z$. At the projection of each such point we choose a smooth cutoff
equal to one in the ball of radius two and zero outside the ball of radius
three. We multiply it by a smooth cutoff in the direction
variable equal to one on the smaller chart. For a center $w$ the resulting
function is the product of a fixed smooth function of $\pi-\pi_\eta(w)$ and the
direction cutoff. The volume of its support in $\pi$ is bounded independently of
$\eta$. On the patch we have
$|\partial_\eta\pi_\eta(w)|\leq C|w-y_P|\leq C(G+1)\leq C'G$.
Thus the integrals of the squared spatial derivative, the squared angular
derivative multiplied by $G^{-2}$ and the square of the function multiplied by
$G^{-2}$ have sum at most $C$ for each center. Let's define $v_P$ to be the
maximum of these functions and the two preceding projected cutoffs. It is supported
in the enlarged patch in the space of lines and satisfies
\begin{align*}
    \int\big(|\nabla_{\pi}v_P|^2+G^{-2}|\partial_\eta v_P|^2+
                    G^{-2}v_P^2\big)\,d\pi\,d\eta\leq C(G^2J_P+N_P).
\end{align*}

Fix a shell $A_s$ and a band $G$ for the span. We also include the
adjacent bands whose partition functions have support meeting this band. Their
spans are comparable and their number is bounded independently of the shell.
Summing over all the corresponding patches, let's define $J_{s,G}=\sum_P J_P$
and $N_{s,G}=\sum_P N_P$.
Each enlarged ball lies in $B_{C's}(x_j)$ since $G\leq Cs$, $|y_P-x_j|\leq Cs$
and $s\geq1$. At each lattice scale, there are at most
$C_n(1+(CG+4)/G)^n\leq C'$ centers within distance $CG+4$ of any given point.
Since we use finitely many direction charts, we only need to increase $C'$ by a
fixed factor. Hence we have
\begin{align*}
    N_{s,G}
    &=\sum_{w\in\mathcal N\cap B_{C's}(x_j)}
          \sum_P{\bf1}_{B_{CG_P+4}(y_P)}(w)
      \leq C\,\#(\mathcal N\cap B_{C's}(x_j)),\\
    J_{s,G}
    &\leq C\int_{S\cap B_{C's}(x_j)}
             (D^2+|A|^4+|\nabla_\Sigma A|^2)\,dS .
\end{align*}
Here $G_P\asymp G$ is the scale of the patch $P$ and $7d_0<\delta/2$. By the
estimate on moving balls, we have $J_{s,G}+N_{s,G}\leq M_s=C_us^{m-4}$ after
increasing $C_u$ to account for the fixed enlargement. Note that this estimate
holds for each $G$ separately.

\proofstep{5} We combine the cutoffs as in
\cite[Sections~8.3 and~8.4]{PartI}. We first work on the local branches of
any $k$ ordered transverse roots. The estimates are integrated over the
measurable family of blocks of consecutive eligible roots. In Step~8 we verify
that the final cutoff is supported on open charts of consecutive crossings.

For a patch $P$ of scale $G_P=2^i$, center $y_P$ and direction chart $a$,
the partition of unity is defined by
\begin{align*}
    b_P^0=\psi_i(t)\eta((y-y_P)/G_P)\theta_a(e),\qquad
    \lambda_P=b_P^0\Big/\sum_{P'}b_{P'}^0 .
\end{align*}
For $i\geq1$, take $\psi_i(t)=\psi(t/G_P)$ with $\psi=1$ on $[1,2]$
and $\operatorname{supp}\psi\subset(1/2,4)$. Here we allow $t<1$ by
taking $\psi_0=1$ on $[0,2]$ and $\psi_0=0$ on $[4,\infty)$. The
spatial and direction cutoffs are supported in the smaller patches, and
the sets where they equal one cover all $(y,e)$ at each scale. Thus
$1\leq\sum_P b_P^0\leq C$. By Step~2, $D_*t\leq C$ and $t\asymp G_P$
on each contributing patch, including the lowest band. Hence
\begin{align*}
 D_* b_P^0\leq C(G_P^{-1}D_*t+G_P^{-1}+t^{-1})\leq C/G_P,
 \qquad D_*\lambda_P\leq C/G_P .
\end{align*}
For the last bound we used the bounded overlap and the quotient rule.
The angular cutoff is defined by
$1-b_f=\sum_P\lambda_P v_P(\pi_\eta(y),\eta)$ on $t/\rho<\lambda_b$.
Here the same collection of patches is used on all the shells. The
choice of a shell only restricts the domain of integration.
If a block in $r\leq r_1$ skips an ineligible root or violates the relative
angle condition, then $v_P=1$ near its line for every patch whose closed
support contains the block. By local finiteness $b_f=0$ near this block.
For each fixed line, the intervals $I$ of the blocks in one patch lie in
a segment of length $CG$ and have multiplicity at most $k-1$ by Step~2.
Thus $c_kG\,\#\{I\}\leq\sum_I|I|\leq C(k-1)G$.
Since $d\pi=|\nu(y)\cdot e|\,dS_y$, for every nonnegative function $f$
of the line we have on this patch
\begin{align*}
    \int f(\pi_\eta(y),\eta)\,dS_y\,d\gamma(e)
    &\leq C\int f(\pi,\eta)
          \sum_{I}\frac1{|\nu(y_I)\cdot e|}\,d\pi\,d\eta\\
    &\leq C_k\mu_{\rm out}^{-1}\int f(\pi,\eta)\,d\pi\,d\eta .
\end{align*}
Here $y_I$ is the first root of $I$. Since
$|d_\xi\eta|\leq C$ and
$|d_\xi\pi_\eta(y)|\leq C|y-y_P|\leq CG$ at fixed $y$, we have
\begin{align*}
    D_*\big[v_P(\pi_\eta(y),\eta)\big]
    \leq C\big(|\nabla_\pi v_P|+G^{-1}|\partial_\eta v_P|\big).
\end{align*}
Let's define $Q_{s,G}=G^2J_{s,G}+N_{s,G}$. In $\int_{s,G}$ we integrate
over the eligible blocks on shell $s$ and band $G$ with $t/\rho\leq\epsilon_s$.
By the preceding bounds, the product rule and Step~4, we have
\begin{equation}\label{eqn:5-13}
 \begin{aligned}
 \int_{s,G}(1-b_f)^2&\leq CG^2Q_{s,G},&
 \int_{s,G}(D_*b_f)^2&\leq C Q_{s,G},\\
 \int_{s,G}D_*[1-(1-b_f)^2]
 &\leq2\|1-b_f\|_2\|D_*b_f\|_2\leq CG Q_{s,G}.
 \end{aligned}
\end{equation}
Since $G\geq1$ and $J_{s,G}+N_{s,G}\leq M_s$, the three bounds are
at most $CG^4M_s$, $CG^2M_s$ and $CG^3M_s$, respectively.

\proofstep{6} We next construct a collar at each root. We use $H_s$ as in
(1), with the same scale $\rho$ for all the roots. To avoid discontinuities
at the boundaries of the shells, we use smooth nonnegative weights
$\lambda_j(\rho)$ with sum one for $\rho\geq R$ and supports contained in
$s_j/2<\rho<4s_j$, where $s_j=2^j R$ and $j\geq0$.
We rescale a smooth cutoff equal to one on $[1,2]$ and
divide each rescaled function by the sum of all the rescaled functions. Thus on
$s\leq\rho<2s$ at most four weights are nonzero and $|\lambda'_j|\leq C/s$. We
choose $A\geq1$ such that $A^{-1}H_s\leq H_{s_j}\leq AH_s$ for each scale which
occurs in the sum.
For each $j$, let $\mathcal M_j$ be a maximal unit-separated net in
$\{z\in\Sigma:D(z)\geq H_{s_j}^{-a_0}/(2A^{a_0})\}$. We choose $L>A(2c_0+2)$ and
a smooth cutoff $\vartheta_c$ which vanishes up to $L$, is equal to one from
$2L$ onwards and takes values in $[0,1]$. The collar function is defined by
\begin{align*}
    b_c(\rho,z)=\sum_j\lambda_j(\rho)\,
    \vartheta_c\big(\operatorname{dist}(z,\mathcal M_j)/H_{s_j}\big),
\end{align*}
where we take the factor corresponding to an empty net to be one. If
$z'\in\Sigma\cap\overline B_{c_0H_s}(z)$ satisfies $D(z')\geq H_s^{-a_0}$, then
each net with nonzero weight has a point at distance at most one from $z'$.
Since $c_0H_s+1<LH_{s_j}$, all the terms vanish at $z$. Thus the same conclusion
holds for the closed ball even at the boundary of a dyadic shell. Moreover, if
$b_c<1$, then the distance to a point of one of these nets is at most $2LAH_s$.
Since the distance functions are Lipschitz continuous with constant one, the
Lipschitz constant in $z$ is bounded by $C/H_s$. Differentiating the weights, we
see that $|\partial_\rho b_c|$ is bounded by $C/s$.
For the collar factors $b_i=b_c(\rho,z_i)$, let's define
$b_c^I=\prod_{i=1}^k b_i$. Then we have
\begin{align*}
    \int_s{\bf1}_{b_c^I<1}|D_*b_c^I|^j
        \leq C H_s^{2a_0+m-j}M_s\qquad\textnormal{for }j=0,1,2
\end{align*}
on $t\leq2s$, where for $j=0$ the integral on the left denotes the area. We
first estimate the number of centers. A ball of fixed radius around a point of
the net of rough points contains at most $C$ collar centers by their uniform
separation. Any remaining center $z$ satisfies
$cH_s^{-a_0}\leq D(z)<d_0$ by the definition of $\mathcal M_j$
and the covering property of $\mathcal N$. By Step~1 we have
\begin{align*}
    1\leq C H_s^{2a_0}\int_{S\cap B_{2r_c}(z)}D^2\,dS .
\end{align*}
At each scale these balls are disjoint since $4r_c<1$.
All these balls and the relevant
centers lie in $B_{C's}(x_j)$ since $H_s\leq C s$. Hence the number of marked
centers is bounded by
\begin{align*}
    C\,\#(\mathcal N\cap B_{C's}(x_j))
      +C H_s^{2a_0}\int_{S\cap B_{C's}(x_j)}D^2\,dS
    \leq C H_s^{2a_0}M_s .
\end{align*}
Only a bounded number of scales occur. Since $d_0<\delta/2$ and
$H_s\geq1$, by \textbf{Proposition~\ref{prop:4-1}}(1) we have
\begin{align*}
    |\Sigma\cap\{D<d_0\}\cap B_{CH_s}(z)|
      \leq |S\cap B_{CH_s}(z)|\leq C_u H_s^m
\end{align*}
at each marked center $z$. For fixed $e$ and $i$, each
eligible root occurs at most once as $z_i$ and $dS_y/dS_i\leq1/\mu_{\rm out}$.
Summing these areas over the marked balls and over $i$, we obtain the estimate
for $j=0$.
Since $d_\xi\rho=0$, $D_*\rho\leq1$ and $D_*z_i\leq C_k$, the
derivative bounds on $b_c$ imply
$D_*b_c^I\leq C_k(H_s^{-1}+s^{-1})\leq C'_k/H_s$.
This proves the estimates for $j=1,2$.

For a fixed $C_0\geq1$ the curvature cutoff is defined by
$b_a=\eta_a(|A_1|(t+C_0(1+\log\rho)))$, where
$0\leq\eta_a\leq1$ is smooth, equal to one on $[0,1]$ and zero on
$[2,\infty)$.

Let $f_{\rm span}$ be the span cutoff of Step~2. The other four factors
and the product $P$ are defined by
\begin{align*}
 f_{\rm ang}&=1-(1-b_f)^2,\quad f_{\rm curv}=b_a,\qquad f_{\rm col}=b_c^I,\\
 f_B&=\eta_a(\rho/B),\quad
 P=\prod_{f\in\mathcal F}f .
\end{align*}
We extend $P$ by zero for $t/\rho\geq\lambda_b$, since $f_{\rm span}=0$
for $t/\rho\geq\epsilon_s$ and $\epsilon_s<\lambda_b$. We choose
the smooth function $\vartheta$ in (4) so that $0<\vartheta<1$
on $(1/4,3/4)$.
Since $|\vartheta'|\leq C$ and each factor is bounded by one, we have
\begin{align*}
    D_*\zeta\leq C{\bf1}_{\{1/4<P<3/4\}}\sum_f D_*f,\qquad
    \left(\sum_f D_*f\right)^2\leq5\sum_f(D_*f)^2.
\end{align*}
On $A_s^{\rm cap}$ the region $1/4<P<3/4$ lies in $K_s$.
This proves the first bound in \eqref{eqn:5-12} on the charts in the
closed test cap. The factors are defined on a larger cap to permit
differentiation at $r=r_0$. We estimate their derivatives on $K_s$.
For the angular factor, by the two preceding bounds on the bands, we have
$\int D_*f_{\rm ang}\leq Ch^3 M_s$ and
$\int(D_*f_{\rm ang})^2\leq4\int(D_*b_f)^2\leq Ch^2M_s$.
On the region where the curvature cutoff varies, we have
$t+C_0(1+\log\rho)\asymp h+\Lambda_s=:\Gamma$. By the chain rule,
$D_*b_a\leq C(\Gamma|\nabla_\Sigma A_1|+|A_1|)$. On this region
$c_a/\Gamma\leq |A_1|\leq C/\Gamma$ for some $c_a>0$. Thus the area
is bounded by $C\Gamma^4\int |A_1|^4\leq C\Gamma^4M_s$, and we have
\begin{align*}
    \int(D_*b_a)^2\leq
    C\Gamma^2\int|\nabla_\Sigma A_1|^2+
    C\Gamma^{-2}(\Gamma^4 M_s)\leq C\Gamma^2 M_s.
\end{align*}
By the Cauchy--Schwarz inequality, $C\Gamma^3M_s$ is an upper bound for
$\int D_*b_a$. For the collar factor, we use the preceding estimate with
$H_s=(1+\log s)^{b_{\rm col}}$. By the formulas for the derivatives of the
heights, we have $D_*t\leq C$ and $D_*\rho\leq1$. On the region where the cutoff
in the span varies, we have
\begin{align*}
    D_*(t/\rho)\leq C/\rho+t/\rho^2\leq C/s .
\end{align*}
On the region where the outer cutoff varies, we have $D_*f_B\leq C/B\leq 2C/s$
on $A_s$. If $P\geq1/4$, then each factor is at least $1/4$. In particular,
since $b_a\geq1/4$, we have a uniform bound for $|A_1|(t+C_0(1+\log\rho))$, and
by the definition of the cutoff in the span we have $t\leq\epsilon_s\rho$. This
proves \eqref{eqn:5-12}. Since the integrands are nonnegative, all these
estimates hold for either sign separately.

\proofstep{7} We next estimate the measure of the blocks excluded by the
cutoffs. Since on $\mathcal A_{j,p}$ the first root lies in the observation cylinder and
the span satisfies $t\leq2w_j/\beta_2$, we have
\begin{align*}
    |y-x_j|^2\leq R^2/8,\qquad
    R\leq\rho\leq\sqrt{9/8}\,R<2R\leq B,\qquad
    t/\rho\leq\frac{2w_j}{\beta_2 R}\leq\epsilon_s/2
\end{align*}
for all sufficiently large $j$ and every $B\geq2R$. In particular, we have
$f_{\rm span}=f_B=1$ on this set. We write $\zeta_B$ for $\zeta$ to indicate the
dependence on the outer radius. Since the other three factors are independent of
this radius, let's define $\mathcal G_{j,p}$ to be the set of first roots and
directions in $\mathcal A_{j,p}$ for which
$f_{\rm ang}f_{\rm curv}f_{\rm col}\geq3/4$. Then $\zeta_B=1$ on
$\mathcal G_{j,p}$ for every $B\geq2R$.

Let's define $H=1+w_j+\log R$ and $\Lambda_R=1+\log(2R)$. All the first roots
under consideration lie in the shell $s=R$. We estimate the measure of the
excluded blocks before restricting to either sign. For the angular factor we
have $1-f_{\rm ang}=(1-b_f)^2$. By the first inequality in \eqref{eqn:5-13},
summing over the possible dyadic spans, we have
\begin{align*}
    \int_{\mathcal A_{j,p}}(1-f_{\rm ang})\,d\mathfrak a
    \leq C R^{m-4}\!\sum_{2^i\leq C(1+w_j),\ i\geq0}2^{4i}
    \leq C R^{m-4}(1+w_j)^4 .
\end{align*}
Here we have used the bound for all eligible tuples in each band. If
$f_{\rm curv}<1$, then $|A_1|(t+C_0(1+\log\rho))\geq c_a>0$. Hence at each of
the first roots under consideration we have $1-f_{\rm
curv}\leq C H^4|A_1|^4$.
We integrate first in $y$, using the fourth moment estimate and the uniqueness
of the block starting at $(y,e)$, and then in $e$. For the collar factor we use
the preceding area estimate with $j=0$. Thus we have
\begin{align*}
    \int_{\mathcal A_{j,p}}(1-f_{\rm curv})\,d\mathfrak a
          &\leq C H^4R^{m-4}, \\
      \int_{\mathcal A_{j,p}}(1-f_{\rm col})\,d\mathfrak a
          &\leq C\Lambda_R^{P_0}R^{m-4}.
\end{align*}
On the complement of $\mathcal G_{j,p}$ in $\mathcal A_{j,p}$ we have
\begin{align*}
    1\leq4(1-f_{\rm ang}f_{\rm curv}f_{\rm col})
    \leq4\sum_{f\in\{f_{\rm ang},f_{\rm curv},f_{\rm col}\}}(1-f).
\end{align*}

Consequently
\begin{align*}
    \mathfrak a(\mathcal A_{j,p}\setminus\mathcal G_{j,p})
       \leq\delta_jR^m,\qquad
    \delta_j=C\left[(H/R)^4+\Lambda_R^{P_0}/R^4\right]\longrightarrow0 .
\end{align*}
By \eqref{eqn:5-9}, if $\delta_j\leq c_\Gamma/2$, then we have
\eqref{eqn:5-11}. These bounds hold for either sign and all $B\geq2R$,
since the three factors used to define $\mathcal G_{j,p}$ are independent
of $B$. This proves (3).

\proofstep{8} Finally we verify the assertions concerning the support and
the regularity of the cutoff. Fix $B$ and consider a sequence of tuples with
$\zeta>0$ and $r\leq r_0$. By passing to a subsequence, we may assume that the tuples
converge, since $\rho\leq2B$, $t\leq\epsilon_s\rho$ and the directions belong to a compact sphere. By
Step~2 the spacing is bounded below by a positive constant. Since this
estimate and the inequality $|u_e(z_i)|\geq\mu_{\rm out}q(c)\sqrt{1-d_0}$ hold also in the limit, the limiting roots
are distinct and simple.

We first continue just these $k$ roots by the implicit function
theorem. The formula for each factor in the product $P$ is continuous
on these local branches, whether or not there are intervening roots.
In particular $P\geq1/4$ and $\min_i b_i\geq1/4$ at the limit.
By Step~6, with the scale $\rho$ of the first root, the estimate for
$D$ holds on the whole closed ball in \eqref{eqn:5-10} at each root,
including the points off the line. At a dyadic boundary we apply
Step~6 directly to the limiting value of $\rho$. Since $s\geq R$,
we have $C H_s^{-a_0}<d_0$ for large $R$.

If $\angle(\ell_i,\ell_1)\geq\theta_{\rm rel}$ at the limit, then
the projected cutoff for the transverse pair equals one on every patch
with positive weight at this tuple. Hence $b_f=0$, contrary to
$P\geq1/4$. It follows that
\begin{align*}
    \angle(\ell_i,\R e)\leq\arctan r_0+\theta_{\rm rel}
    <\arccos\mu_{\rm out}.
\end{align*}
Thus all the selected roots are still eligible. We claim that there is no
intervening root. Indeed, if there were another eligible root strictly
between two successive selected roots, then, by transversality and the
openness of the eligibility condition, it would persist along the sequence.
This is a contradiction. Any other intervening point of $\{u=c\}$ satisfies either
$D\geq d_0$, or $D<d_0$ and $|\nu\cdot e|\leq\mu_{\rm out}$. In the first case the projected cutoff for the net of
rough points is one. In the second case the cutoff of Step~4 covers the
projection of $E_P$. In either case we have $b_f=0$, which is again a
contradiction.

Consider now any block of consecutive eligible roots with $r\leq r_1$
for which the product of the four factors other than $f_B$ exceeds
$1/4$. Then $t/\rho<\epsilon_s$, $b_f>0$ and each $b_i>1/4$.
Step~6 yields the same collar bounds. The marks of Steps~3--5 apply
throughout $r\leq r_1$, since the angle at the first root is at most
$\beta=\arctan r_1$. An intervening ineligible root or a pair
$(z_1,z_i)$ with $\angle(\ell_i,\ell_1)\geq\theta_{\rm rel}$ would
force $b_f=0$ as above. Hence the roots are consecutive among all
roots, and by the triangle inequality for the angles of normal lines,
\begin{align*}
    \arccos(n_i\cdot e)=\angle(\ell_i,\R e)
    \leq\angle(\ell_i,\ell_1)+\arctan r
    <\theta_{\rm rel}+\arctan r_1
    <\min\{\alpha_{\rm col},\arccos\mu_{\rm out}\}.
\end{align*}
This proves the angle bounds in (2) independently of $B$.

Choose disjoint intervals about these simple roots on which $u_e$ has
a fixed nonzero sign. On each closed segment between two successive
intervals, $|u-c|$ has a positive minimum. Both properties persist for
nearby lines. Thus in both cases the roots continue as consecutive roots on
an open chart, on which the cutoff is locally Lipschitz.
If we orient each $n_i$ towards $e$, then the stated bounds for the cosines hold
for either sign of $u_e(y)$. In particular, the support is compactly contained
in the open set $\mathcal O$ of charts of consecutive crossings on which
\begin{align*}
    \min_i b_i>1/8,\qquad r<r_2,\qquad
    \max_i\angle(\ell_i,\ell_1)<\theta_{\rm rel},\qquad
    \min_i n_i\cdot e>\cos\alpha_{\rm col}.
\end{align*}
This open set also contains the blocks in (2), including those with
$r=r_1$. On it the collar estimate still holds by Step~6. Moreover,
with $\nu_i=\nabla u(z_i)/|\nabla u(z_i)|$ we have
\begin{align*}
    |\nu_i-\operatorname{sgn}(u_e(z_i))e|
    =|n_i-e|<2\sin(\alpha_{\rm col}/2)<\alpha_*.
\end{align*}
Restricting the test functions to $\mathcal O$ does not change their spatial or
angular derivatives. For finite $B$, this applies to every horizontal point of
the support, including those obtained by varying the direction within the closed
test cap. Here we also use the fact that the derivative of a Lipschitz function
vanishes almost everywhere on its zero set.

Since $f_B\leq1$ and $t\leq\epsilon_s\rho<2s$ on $K_s$, we have
$K_s\subseteq\mathcal T_s$. If $P\leq1/4$, then
$\vartheta(P)=\vartheta'(P)=0$. This proves the support inclusions
in (4), since the extension is locally zero near the boundary of
the open charts.
For each $i$ we have $|z_i-x_j|<4s$ on $A'_s$.
For fixed $e$ let $S_i(e)$ denote the set of roots occurring in position $i$
on this family. Since each such root occurs only once in that position,
by Step~2, for any nonnegative $F$ on $S$ we have
\begin{align*}
 \int_{A'_s} F(z_i)\,d\mathfrak a
   &=\int\!\!\int_{S_i(e)}
       F(z_i)\frac{|\nu_i\cdot e|}{|\nu_1\cdot e|}\,dS_i\,d\gamma(e)\\
   &\leq \mu_{\rm out}^{-1}\int_{S\cap B_{4s}(x_j)}F\,dS .
\end{align*}
By Step~1, with $H_i$ the mean curvature at $z_i$, we have
\begin{equation}\label{eqn:5-14}
 \begin{gathered}
 |A'_s|\leq Cs^m,\qquad
 \int_{A'_s}(D_i+|A_i|^2)\leq Cs^{m-2},\\
 \int_{A'_s}(D_i^2+|A_i|^4+|\nabla A_i|^2+H_i^2)\leq Cs^{m-4}.
 \end{gathered}
\end{equation}
On $\mathcal T_s$, let $r_i$ denote the heights of the roots in increasing
order. The gap $d_i=r_{i+1}-r_i$ faces the well $p_i$, and the corresponding
rate is defined by $\kappa_i^0=\lambda_{p_i}$. By \textbf{Proposition~\ref{prop:3-1}}, we
have the one-sided estimate
$e^{-(\lambda_{p_i}+\delta')d_i}\leq C_{\delta'}(D_i+D_{i+1})$ on the line
between the two consecutive $c$-crossings. For $\kappa>1$, taking
$\delta'=(\kappa-1)\min(\lambda_-,\lambda_+)$ and using \eqref{eqn:5-14}
on each family of orientations, we have
\begin{align}\label{eqn:5-15}
 \int_{\mathcal T_s}e^{-\kappa\kappa_i^0 d_i}
 \leq C_\kappa\int_{\mathcal T_s}(D_i+D_{i+1})
 \leq C_{\kappa,u}s^{m-2}.
\end{align}
The same one-sided estimate holds on the closure in (1), since its
roots remain consecutive. On both families, taking logarithms and
using $\sum_i D_i\leq k C H_s^{-a_0}$, we obtain
\begin{align*}
    d_i\geq\frac{a_0\log H_s-\log C'_{\delta'}}{\lambda_{p_i}+\delta'},
    \qquad
    \Delta\leq \sqrt{kC}\,H_s^{-a_0/2}+\rho^{-5}.
\end{align*}
Since $s\geq R$, this proves the remaining estimates in \eqref{eqn:5-10}.
Finally, since the sign $p_1$ of the first gap is the sign of $u_e$ at the first
root, it is locally constant on each transverse chart, even when the
direction varies. Hence the two families have disjoint open charts. In
particular, no boundary term arises from a change of sign when we integrate
over either family. This completes the proof.
\end{proof}

\subsection{A weighted sum of the gap equations}\label{subsec:5-4}

In this subsection, we are going to derive an inequality for a weighted sum
of the gaps between consecutive crossings. For this purpose we first
consider the average of the height over each column. The advantage of using
this average is that the equation it satisfies can be written in divergence
form.

Fix the sign of the first gap, the cap and $B\geq2R$ as in
\textbf{Lemma~\ref{lem:5-2}}, where $R=R_j$. By
\textbf{Lemma~\ref{lem:5-1}}, we have $2\leq N\leq\Theta_\infty<\infty$.
On the open family $\mathcal O$ of \textbf{Lemma~\ref{lem:5-2}}(2),
we apply \textbf{Lemma~\ref{lem:4-3}} with $x_0=x_j$, $z_1=y$ and
$\rho=(R^2+|y-x_j|^2)^{1/2}$. In the integral estimates below, $v$ is
Lipschitz in the horizontal variables and agrees on overlapping charts
of the same window. Its support lies in the closure of $\{\zeta>0\}$
in the closed cap, which is compact in $\mathcal O$ by
\textbf{Lemma~\ref{lem:5-2}}(1). We sum over distinct windows as in
\eqref{eqn:4-3}.

For each choice of the lower and upper ends $a,b$ we use the notation
$h_{ab},\mathcal F_{ab},d_-,d_+$ of \textbf{Lemma~\ref{lem:4-4}}.
The height $h_i$ and flux $\mathcal F_i$ are the averages of $h_{ab}$
and $\mathcal F_{ab}$ with the product of the end weights in
\textbf{Lemma~\ref{lem:4-3}}. These averages are locally $C^1$ in both the line and the direction.
Indeed, in a smooth rotation chart for $e$ we use a moving orthonormal
basis of $e^\perp$ for $x$. The implicit function theorem applies to
$u(x+te)=c$ since $u_e\ne0$ at the selected roots and at every
neighbor with $l\leq C_3T$. If $l<C_3T$, then the neighbor remains
the first one. Otherwise an intervening root along a sequence of
nearby lines would converge to an interior root of the original
segment or to one of its endpoints. The first case contradicts
consecutiveness and the second contradicts local uniqueness.
If $l\geq C_3T$ or $l=\infty$, the same argument on the shorter
segment of length $C_2T$ excludes any turn weight on nearby
lines, since $C_2<C_3$ and $T$ is continuous.
At an active turn $u_{ee}\ne0$ by \textbf{Lemma~\ref{lem:4-3}},
so its height is smooth in these coordinates. At $l=C_2T$ the turn
extends smoothly and $1-\xi$ and its first derivatives vanish. Likewise
at $l=C_1T$ the cut height $r_i\pm T$ is smooth and $\xi$ and its first
derivatives vanish. Hence each weighted term is $C^1$ across both
thresholds, even when the two ends switch simultaneously. The definitions
agree on overlapping charts by uniqueness of the consecutive roots and
of the active turns.

Let's define
\begin{align*}
    \mathbf B(v)=\frac{v}{\sqrt{1+|v|^2}},\qquad
    R_i=\mathbf B(\nabla h_i)+\mathcal F_i/\sigma .
\end{align*}
For fixed choices of the two ends, let's define
$R_{ab}=\mathbf B(\nabla h_{ab})+\mathcal F_{ab}/\sigma$ and
$d_{\rm end}=d_-+d_+$.
By \textbf{Lemma~\ref{lem:4-4}}, \eqref{eqn:4-6}, we have
\begin{align*}
    |R_{ab}|\leq C(\sigma^{-1}\int_a^b q(u)^2D\,dt+d_{\rm end}).
\end{align*}
At an end facing $p$, write $w=1-pu$. Since
$q(p(1-w))=\lambda_p w+O(w^2)$ near $p$ and $q>0$ between $c$ and $p$,
the omitted fraction at this end satisfies
\begin{align*}
    \sigma^{-1}\int_0^w q(p(1-h))\,dh\leq C q(u)^2 .
\end{align*}
At a turn $q^2=2W\leq2\Pi$, and at a cut $q^2\leq C\varepsilon$. By
\textbf{Lemma~\ref{lem:4-3}}, the distances from the root to both active
ends tend uniformly to infinity, also for the exterior ends. Since
$q(u)^2\leq C e^{-3\lambda_*|t-r_i|/2}$ on either half-column, we have
$\sup d_{\rm end}=o_R(1)$.

By \textbf{Lemma~\ref{lem:4-2}}(1), we have $D\leq e^{CL}D_i$ for
$|t-r_i|\leq L$. Using $D\leq1$ outside this interval, we obtain
\begin{align*}
    \int_a^b qD\,dt &\leq C_L D_i+C e^{-3\lambda_* L/4},\\
    \left(\int_a^b q^2D\,dt\right)^2
    &\leq \int_a^b q^3D\,dt\int_a^b qD\,dt .
\end{align*}
Since $\sup D_i\leq C H_R^{-a_0}$, by letting $R\longrightarrow\infty$
and then $L\longrightarrow\infty$, we can choose $\eta_R=o(1)$ such
that $\int_a^b qD\,dt+d_{\rm end}\leq\eta_R$ for every active choice.

We now pass from fixed ends to the averaged quantities. There are at most four
choices for the two ends. Denote each choice by $a$, its product weight by
$\omega_a$, and the corresponding
quantities before averaging by $h_a,\mathcal F_a,R_a$. For choices
differing at one end, the interval between the cut and the turn has
length at most $C_2T$. Let $p$ be the well on this side of the
root. Since $W(p)=W'(p)=0$, by the cut estimate in
\textbf{Lemma~\ref{lem:4-3}} we have
\begin{align*}
   q(u)^2=2W(u)\leq\|W''\|_{L^\infty([-1,1])}(1-pu)^2
       \leq C\varepsilon .
\end{align*}
The omitted fraction is bounded by $Cq(u)^2$ as above.
At a fixed height, its horizontal derivative is bounded by
$q(u)|\nabla_xu|/\sigma\leq q(u)^2/\sigma$, and the flux has size
$|u_e\nabla_xu|\leq q(u)^2$ by Modica's bound. In fact, when the upper
end changes from $b_t$ to $b_c$, the height changes by
$\int_{b_t}^{b_c}(1-\mathcal P_{s_i}(u))\,dt$, where $s_i=\operatorname{sgn}u_e(z_i)$.
At the lower end the analogous difference is
$\int_{a_t}^{a_c}\mathcal P_{s_i}(u)\,dt$. Thus by Leibniz's rule and the
uniform slope bounds at the ends, for any two active choices we have
\begin{align*}
    |h_a-h_b|+|\nabla h_a-\nabla h_b|
       \leq CT\varepsilon+C\varepsilon=C e_{\rm cap}.
\end{align*}
Fix a choice $b$ with positive weight. By \textbf{Lemma~\ref{lem:4-3}}
we have $|\nabla_x\xi|\leq C/T$. Since $\sum_a\omega_a=1$ and
$\nabla\omega_a=0$ wherever $\omega_a=0$, we have
\begin{align*}
    \nabla h_i=\sum_a\omega_a\nabla h_a+
                \sum_a(h_a-h_b)\nabla\omega_a,\qquad
    |\nabla h_i-\nabla h_b|\leq C e_{\rm cap}.
\end{align*}
As $\|D\mathbf B\|\leq1$ and $\mathcal F_i=\sum_a\omega_a\mathcal F_a$,
we have $|R_i-\sum_a\omega_a R_a|\leq C e_{\rm cap}$.
Let's define $d_a=d_{{\rm end},a}$.
By the estimate for each fixed choice of the ends and the bound
$d_a^2\leq\eta_R d_a$, we have
\begin{align*}
    |R_i|^2\leq C\eta_R\sum_a\omega_a
                \left(\int_{a}q^3D+d_a\right)+C e_{\rm cap}^2,
\end{align*}
where $\int_a$ denotes integration along the corresponding pure column.
The weighted sum of $d_a$ is at most
$C(P_{i-1}+P_i+\varepsilon)$. Indeed, if $d^{\rm turn}$ and
$d^{\rm cut}$ denote the two possible omitted fractions at end $j$,
then, omitting inactive choices, we have
\begin{align*}
    (1-\xi_j)d^{\rm turn}+\xi_j d^{\rm cut}
    \leq C\big((1-\xi_j)\Pi_j+\xi_j\varepsilon\big)
    \leq C(P_j+\varepsilon).
\end{align*}
The weights at the opposite end sum to one.
We now apply \eqref{eqn:4-5} at root $i$ with amplitude $v$.
The support lies in the narrower cone as verified above. Dropping
the nonnegative term involving $D_i$ in that estimate, we have
\begin{align*}
    \int\!\left(P_{i-1}+P_i+
        \sum_a\omega_a\int_a q(u)^3D\,dt\right)v^2\,dx
    \leq C\int\!\left[(1+e_{\rm cap})|\nabla_x v|^2+
              e_{\rm cap}v^2\right]dx .
\end{align*}
Here the sum uses the product weights at the two ends. Since
$e_{\rm cap}^2\leq e_{\rm cap}\leq1$ for large $R$, after summing over the roots we have
\begin{align*}
    \int\sum_i|R_i|^2v^2\leq C_k\eta_R\int|\nabla v|^2+
                             C_k\int e_{\rm cap}v^2 .
\end{align*}
We next derive the equation for each averaged height. We claim that
\begin{align*}
    \operatorname{div}_x(\mathbf B(\nabla h_i)-R_i)
        =(P_{i-1}-P_i)/\sigma+O(e_{\rm cap}).
\end{align*}
Let's define $u_t=\partial_eu$, $L=u_t\nabla_xu$ and
$J=e_u-u_t^2=(|\nabla_xu|^2-u_t^2)/2+W(u)$. Since
$u_{tt}+\Delta_xu=W'(u)$, by direct differentiation, we have
\begin{align*}
    \partial_tJ=\nabla_xu\cdot\nabla_xu_t+(W'(u)-u_{tt})u_t
                =\operatorname{div}_x L.
\end{align*}
For an end at height $b(x)$, the boundary term is defined by
$K(b)=J(x,b(x))+L(x,b(x))\cdot\nabla_x b(x)$. For a fixed choice of the two ends, we have
\begin{align*}
    \operatorname{div}_x\mathcal F_{ab}
    =\int_a^b\partial_t J\,dt+L(x,b)\cdot\nabla_xb-L(x,a)\cdot\nabla_xa
    =K(b)-K(a).
\end{align*}
If the end is a turn $\tau$, then $u_t(x,\tau)=0$. Hence $L(x,\tau)=0$ and $K(\tau)=e_u(x,\tau)=\Pi$. On the other hand, if
the end is a cut $b=r_i\pm T$, then $|\nabla_x b|$ is bounded and, by the cap estimate, $|J|+|L|\leq C\varepsilon$.
Consequently $|K(b)|\leq C\varepsilon$.

Denote the two lower weights by $w_a^-$ and the two upper weights
by $w_b^+$. Since each pair of weights sums to one, the sum of the
endpoint terms in $\operatorname{div}_x\mathcal F_i$ is
\begin{align*}
    \sum_{a,b}w_a^-w_b^+[K(b)-K(a)]
    =\sum_b w_b^+K(b)-\sum_a w_a^-K(a)
    =P_i-P_{i-1}+O(\varepsilon).
\end{align*}
Here $P_j=(1-\xi_j)\Pi_j$ when a turn is active and $P_j=0$ on a pure
cut. In a given gap we use the same $\xi_j$ and $\Pi_j$ at both roots.
For a switching upper end, we write $b_c,b_t$ for its cut and turn.
By differentiating the upper weights, we obtain the term
\begin{align*}
    \sum_a w_a^-\,\nabla_x\xi_i\cdot
        (\mathcal F_{a b_c}-\mathcal F_{a b_t})
    =\nabla_x\xi_i\cdot\int_{b_t}^{b_c}L\,dt .
\end{align*}
The lower weights contribute
$-\nabla_x\xi_{i-1}\cdot\int_{a_t}^{a_c}L\,dt$ at a switching lower
end. A constant weight has zero derivative. On each switching interval
$|L|\leq C\varepsilon$, the length is at most $CT$, and
$|\nabla_x\xi_j|\leq C/T$. The two contributions are thus
$O(\varepsilon)$, also when both ends switch. All formulas hold weakly
on each chart by the differentiation rule for integrals with Lipschitz
ends. Finally, since $\mathbf B(\nabla h_i)-R_i=-\mathcal F_i/\sigma$ and
$\varepsilon\leq e_{\rm cap}$, we obtain the asserted sign and error estimate for each $i$
and for either choice of well in the first gap.

We are now in a position to choose the weights in the sum of the gap
equations. Fix the sign $p$ in the first gap. For $1\leq i<k$, let's define
$\kappa_i^0=\lambda_{(-1)^{i-1}p}$, $q^*=L^{-1}(1/\kappa_i^0)_i$ and
$\Lambda=\Lambda_k(p)$ as in \eqref{eqn:1-2}. By the formula for the
Green matrix in \textbf{Section~\ref{sec:2}}, $L^{-1}$ has positive
entries and $q_i^*>0$.
Let $a$ be a unit eigenvector for $\Lambda$. Conjugating the path matrix
by $\operatorname{diag}((-1)^j)$ makes its off-diagonal entries on
the two adjacent diagonals positive. The conjugate matrix is nonnegative
and irreducible. By the Perron--Frobenius theorem, the signs of $a_j$
alternate, so $b_i=a_{i+1}-a_i\ne0$.
The weight $\omega_i$ is defined by
\begin{align*}
    \omega_i=\frac{2}{\Lambda}\sum_{j=1}^{k-1}
              (L^{-1})_{ij}\kappa_j^0 b_j^2 .
\end{align*}
Every summand is positive. By multiplying by $L$ and using $L=L^T$, we have
\begin{align*}
    (L\omega)_i=2\kappa_i^0 b_i^2/\Lambda,\qquad
    \omega_i>0,\quad \sum_i\frac{\omega_i}{\kappa_i^0}
      =\langle Lq^*,\omega\rangle
      =\frac{\sum_i2q_i^*\kappa_i^0 b_i^2}{\Lambda}=1.
\end{align*}
The minima of $\omega_i$ and $\kappa_i^0 b_i^2$ over the two orders
and all $i$ are positive. We use these minima in the error bounds
and keep the value $\Lambda_k(p)$ for the chosen order. Let's define
$\nu=p\nabla u(y)/|\nabla u(y)|$ at the first root. For every
$\xi\in T_y\Sigma$ in the slope disk and $e=(\nu+\xi)/\sqrt{1+|\xi|^2}$,
\begin{align*}
    u_e(y)=p\,|\nabla u(y)|/\sqrt{1+|\xi|^2}.
\end{align*}
Thus, for this choice of sign, we integrate over the whole slope disk.
On the first sheet, let's define $A_1=D_\Sigma\nu$ and
$H_\Sigma=\operatorname{tr}A_1$. Reversing $\nu$ reverses $A_1$
and $H_\Sigma$. Thus $H_\Sigma\nu$, $|A_1|^2$, $|\nabla_\Sigma A_1|^2$
and $H_\Sigma^2$ in the radial and angular estimates are the same
for either orientation of the sheet.
The cap about the fixed normal $\nu_P$ was used only for counting the
crossings. For the integration at $y$, we take the radius $r_0$ of
\textbf{Lemma~\ref{lem:5-2}} sufficiently small that
$0<r_0\leq\min\{1/100,(m+3)^{-1/2}\}$.
In the tangent plane at $y$, write $\xi=w=r\omega$ with $|\omega|=1$,
so that
$e=\mu_r(\nu+w)$ and $\mu=\nu\cdot e=\mu_r=(1+r^2)^{-1/2}$.
Recall that $\mu_0=\mu_{r_0}$ and $\mu_{\rm in}=(1+\mu_0)/2$.
The angular cutoff is defined by
\begin{align*}
    x=\frac{\mu-\mu_0}{1-\mu_0},\qquad
    \chi(\mu)=
     \begin{cases}e^{1-1/x},&x>0,\\
                   0,&x\leq0,\end{cases}
    \qquad B_0=\chi^2 .
\end{align*}
Then $\chi$ is smooth and nondecreasing, and $0\leq\chi\leq1$ on
the cap. Since $x\geq1/2$ for $\mu\geq\mu_{\rm in}$, we have
$\chi\geq e^{-1}$ at every starting point counted above.

For $0<\epsilon<1$, $l=k-1$, $\mathbf z\in(0,\infty)^l$ and $S=\sum_i z_i$,
the height function is defined by
\begin{align}\label{eqn:5-16}
 H(\mathbf z)=\omega\cdot\mathbf z+
                  \epsilon(S-|\mathbf z|^2/S).
\end{align}
By differentiating the quotient in \eqref{eqn:5-16}, we have
\begin{align*}
    \partial_{ij}(|\mathbf z|^2/S)=
     2(\delta_{ij}-\alpha_i-\alpha_j+|\alpha|^2)/S,
    \qquad \alpha_i=z_i/S .
\end{align*}
For the $i$th coordinate vector $e_i$, we therefore have
\begin{align}
 \ell_i:=H_i&=\omega_i+\epsilon|\alpha-e_i|^2,\qquad
            (\min_i\omega_i)S\leq H\leq (\max_i\omega_i+1)S, \notag\\
 H''&=-\frac{2\epsilon}{S}T_\alpha^*T_\alpha,\qquad
 (T_\alpha q)_i=q_i-\alpha_i\sum_jq_j .
 \label{eqn:5-17}
\end{align}
We now apply $H$ first to the actual gaps $r_{i+1}-r_i$ and then to the averaged gaps
$h_{i+1}-h_i$. Let $g,G$ denote the corresponding values, respectively. From now on we
use $g$ to denote the physical height. The span of the block is $t=r_k-r_1$. In the
horizontal variables we write $S=\sum(h_{i+1}-h_i)$. Here $r_i$ is the height of a crossing of
$u=c$ and $h_i$ is its column average.
We introduce both heights for the following reason. When we differentiate
$G$ with respect to the horizontal variables, we fix $e$. On the other hand,
when we differentiate $g$ with respect to the direction, we fix $y$. All the
estimates are uniform for $B\geq2R$.
Let's define $p_j=\nabla_x h_j$, $q_i=p_{i+1}-p_i$, $q_\Sigma=\sum q_i$,
$u_i=q_i-\alpha_iq_\Sigma$ and $\Phi_i=\mathbf B(p_{i+1})-\mathbf B(p_i)$,
where $\mathbf B(p)=p/\sqrt{1+|p|^2}$. Here $p_j$ denotes a slope,
and the well in gap $i$ is specified by $(-1)^{i-1}p$.
For the arrays of horizontal vectors we write
$|u|^2=\sum_i|u_i|^2$ and $|q|^2=\sum_i|q_i|^2$.
By Euler's formula, we have
\begin{equation}\label{eqn:5-18}
 \begin{gathered}
   \nabla_xG=\sum_i\ell_i u_i+(G/S)q_\Sigma, \\
   \sum_i|q_i|^2\leq C_k\bigl(|\nabla_xG|^2+\sum_i|u_i|^2\bigr).
 \end{gathered}
\end{equation}
Indeed, $G/S=\sum_i\alpha_i\ell_i\geq\min_i\omega_i$. Thus
\begin{align*}
    |q_\Sigma|\leq (\min_i\omega_i)^{-1}
          \bigl(|\nabla_xG|+ C_k\textstyle\sum_i|u_i|\bigr),\qquad
    q_i=u_i+\alpha_iq_\Sigma .
\end{align*}

Let's define $\ell_0=\ell_k=0,\ c_j=\ell_{j-1}-\ell_j$ and
$\mathcal J=\sum_i\ell_i\Phi_i$. In particular, by taking the
coefficient of each $\mathbf B(p_j)$, we have
\begin{align*}
    \mathcal J=\sum_{j=1}^k c_j\mathbf B(p_j),\qquad
    \sum_{j=1}^k c_j=0.
\end{align*}

\begin{lemma}\label{lem:5-3}
Let $v$ be as above. With $e_{\rm cap}$ as in
\textbf{Lemma~\ref{lem:4-3}},
let's define $I=\int|\nabla_xv|^2$, $Y_0=\int e_{\rm cap}v^2$
and $C_*=2/\Lambda_k(p)$. Given $0<\epsilon<1$, $\delta>0$ and any
sufficiently small $\delta_s>0$, the estimate \eqref{eqn:5-19}
holds with $c_{\rm H}>0$ and $\max_{i,j}|p_i-p_j|\leq\delta_s$
when the aperture and relative angle are sufficiently small and
$R$ sufficiently large. On this same family of charts, the
physical height $g=H((d_i)_i)$ and the averaged height
$G=H((h_{i+1}-h_i)_i)$ are locally $C^1$ in the line and direction
coordinates and satisfy
\begin{align}\label{eq:height-transfer}
 \tfrac12 d_i\leq h_{i+1}-h_i\leq\tfrac32 d_i,\quad
 t\asymp g\asymp G,\quad |G-g|\leq C_k\Delta=o_R(1),\quad
 \inf g\longrightarrow\infty .
\end{align}
In addition, at fixed $e$, \eqref{eq:column-affine-height} of
\textbf{Lemma~\ref{lem:4-3}} implies
$|h_i-r_i|+|\nabla_xh_i-\nabla_xr_i|\leq C_k\Delta$.
The same pointwise height bounds hold on $\mathcal T_s$ of
\textbf{Lemma~\ref{lem:5-2}}(2). The constants are uniform over $B\geq2R$.
In \eqref{eqn:5-19} we may take $c_{\rm H}=5^{-3/2}/2$ and
$C_L=16/m_b$, where $m_b=\min_{p'=\pm1,\,i}\kappa_i^0(p')b_i(p')^2>0$
for the two fixed unit eigenvectors. In particular these constants
are independent of $\delta_s$, $\epsilon$, $\delta$, the relative
angle, the first cap and the span cutoff. The lower bound on $R$
may depend on all these choices.
The integrals may be summed over branches of this sign.
\end{lemma}
\begin{proof}
We divide the proof into three steps. We first compare the heights of the
crossings with their averages. We then estimate separately the pressure
terms and the terms containing the derivatives of the heights.

\proofstep{1} On both the closure in \textbf{Lemma~\ref{lem:5-2}}(1)
and $\mathcal T_s$ in part (2), the collar and angle bounds hold.
By \eqref{eq:column-affine-height} we have
\begin{align*}
    |h_i-r_i|+|\nabla_xh_i-\nabla_xr_i|\leq C\Delta,\qquad
    |h_{i+1}-h_i-d_i|\leq 2C\Delta .
\end{align*}
Since $\sup\Delta=o_R(1)$ and $\inf_i d_i\longrightarrow\infty$
on both families, we have $4C\sup\Delta\leq\inf_i d_i$ for large $R$.
By adding the resulting
bounds for the gaps, we have $t/2\leq S\leq3t/2$. Since
$\min_i\omega_i\leq H(\mathbf z)/\sum_i z_i\leq1+\max_i\omega_i$
and $|H_i|\leq\max_j\omega_j+4$ for positive gap vectors, by integration
along the segment joining the two gap vectors, we have
\begin{align*}
    |G-g|\leq(\max_j\omega_j+4)\sum_i|h_{i+1}-h_i-d_i|\leq C_k\Delta.
\end{align*}
The lower bound for $g$ follows from $g\geq(\min_i\omega_i)t$.

\proofstep{2} We next consider the terms involving the pressures. In
applying the divergence identity to each column, we use the identity $\mathbf B(p_j)-R_j=-\mathcal F_j/\sigma$.
To apply the product rule in the weak sense, we test the identity for
$\mathbf B(p_j)-R_j$ against $c_j v^2$ and sum over $j$. These functions
are admissible since the $c_j$ are locally Lipschitz and the test has
compact support. By the chain rule,
\begin{align*}
    \sum_j\mathbf B(p_j)\cdot\nabla_xc_j
    =\sum_i\Phi_i\cdot\nabla_x\ell_i
    =\sum_{i,h}H_{ih}\Phi_i\cdot q_h .
\end{align*}
Thus in the sense of distributions we have
\begin{align*}
 \operatorname{div}\mathcal J={}&
 \frac{\sum_i(L\ell)_iP_i-\ell_1P_0-\ell_lP_k}{\sigma}
 +\operatorname{div}\sum_jc_jR_j-\sum_jR_j\cdot\nabla_xc_j\\
 &+\sum_{i,j}H_{ij}\Phi_i\cdot q_j+O_k(e_{\rm cap}).
\end{align*}
Indeed, the coefficient of an interior $P_i$ is
$c_{i+1}-c_i=2\ell_i-\ell_{i-1}-\ell_{i+1}$.
At every end, including the two exterior ends,
\begin{align*}
    P_i=(1-\xi_i)\bigl(W(u)+|\nabla u|^2/2\bigr)_{\rm true}
             +\xi_i\,0\ \geq0
\end{align*}
where we omit the first term if there is no turn. Since
$\ell_1,\ell_l>0$, the outer contribution
$-\ell_1P_0-\ell_lP_k$ is nonpositive. For interior indices
$|\ell_i-\omega_i|\leq4\epsilon$. By the zero boundary values and
the definition of $C_L$ in the statement,
\begin{align*}
 |(L(\ell-\omega))_i|\leq (1+2+1)4\epsilon
                  \leq C_L\epsilon\kappa_i^0b_i^2 .
\end{align*}
Since $P_i\geq0$, it follows that
\begin{align*}
    (L\ell)_i\leq(C_*+C_L\epsilon)\kappa_i^0b_i^2,\qquad
    C_*=2/\Lambda .
\end{align*}
Choose $0<\delta_0\leq\delta/(1+C_*+C_L\epsilon)$ and take the cone
in \eqref{eqn:5-10} sufficiently narrow for this tolerance. Since
$v$ has compact support in $\mathcal O$, by \eqref{eqn:5-1} with
$\eta=v$ and $s=\delta_0$, we have
\begin{align*}
    \sum_i\int_{\mathcal B}(L\ell)_i\,\frac{P_i}{\sigma}v^2\,dx
    &\leq (C_*+C_L\epsilon)\sum_i\kappa_i^0 b_i^2
                    \int_{\mathcal B}\frac{P_i}{\sigma}v^2\,dx\\
    &\leq (C_*+C_L\epsilon+\delta)I+C_{\delta,k,W}Y_0 .
\end{align*}
We emphasize that $C_*=2/\Lambda_k(p)$, where the order of the rates is determined by the
first well. Since the test functions agree on the overlaps, the estimate is
independent of the number of charts containing a given point.

\proofstep{3} It remains to estimate the terms containing the gradients of the
heights. For this purpose let's define $M=D\mathbf B(p_1)$. We orient the
normals $n_i$ at the roots so
that $n_i\cdot e\geq3/4$. By implicit differentiation, we have
$p_i^0=\nabla_xr_i=-\Pi_{e^\perp}n_i/(n_i\cdot e)$. Hence
\begin{align*}
    |p_i^0-p_j^0|\leq(4/3+16/9)|n_i-n_j|.
\end{align*}
Since $\alpha_{\rm col}<\arccos(3/4)<\pi/4$, the oriented normals
make pairwise angles less than $\pi/2$. Thus
$|n_i-n_1|\leq\angle(\R n_i,\R n_1)<\theta_{\rm rel}$
and $|n_i-n_j|\leq2\theta_{\rm rel}$.
We choose the relative angle so that
$2(4/3+16/9)\theta_{\rm rel}\leq\delta_s/2$.
We then take $2C_k\sup\Delta\leq\delta_s/2$. Hence we have
$\max_{i,j}|p_i-p_j|\leq\delta_s$, uniformly in $B$. Moreover,
\begin{align*}
    D\mathbf B(p)=\frac{1}{\sqrt{1+|p|^2}}
    \left(I_m-\frac{p\otimes p}{1+|p|^2}\right)
    \geq (1+|p|^2)^{-3/2}I_m .
\end{align*}
Here $I_m$ is the identity matrix. Since $|p_i^0|\leq\sqrt7/3$ and
$|p_i-p_i^0|\leq C_k\Delta$, all the slopes lie in $|p|\leq2$
for large $R$. On this ball $D\mathbf B$ is Lipschitz and bounded
below by $c_{\rm ell}I_m$ with $c_{\rm ell}=5^{-3/2}$.
By the bound for the relative
angle, we have $\Phi_i=M q_i+O_k(\delta_s|q_i|)$. Since $M\geq c_{\rm ell} I_m$,
by \eqref{eqn:5-17} and \eqref{eqn:5-18}, we have
\begin{align*}
    \sum_{ij}H_{ij}\Phi_i\cdot q_j &= -\frac{2\epsilon}{S}\sum_i(\Phi_i-\alpha_i\sum_j\Phi_j)\cdot u_i \\
      &\leq-\frac{c_{\rm ell}\epsilon}{S}\sum_i|u_i|^2
          +\frac{C_k\epsilon\delta_s}{S}|\nabla_xG|^2 .
\end{align*}
Indeed, by \eqref{eqn:5-18} the mixed term before multiplication
by $2\epsilon/S$ is bounded by
\begin{align*}
    C_k\delta_s|q||u|\leq C'_k\delta_s(|\nabla_xG|+|u|)|u|
    \leq (c_{\rm ell}/4)|u|^2+C''_k\delta_s^2|\nabla_xG|^2
\end{align*}
after choosing $\delta_s$ small. Moreover, $\nabla_x\ell=H''q=-(2\epsilon/S)T_\alpha^*u$,
since $T_\alpha q=u$. By taking the difference between successive components, we have
$|\nabla_x c|\leq C_k\epsilon |u|/S$.
Let's define $|\mathbf R|^2=\sum_j|R_j|^2$. By the estimate preceding
the divergence identity, $\int v^2|\mathbf R|^2\leq C_k\eta_R I+C_kY_0$.
Since $S\geq1$ on the
active family for large $R$, by Young's inequality, we have
\begin{align*}
 v^2\left|\sum_jR_j\cdot\nabla_xc_j\right|
 &\leq (c_{\rm ell}\epsilon/2)v^2|u|^2/S+
             C_k\epsilon v^2|\mathbf R|^2/S,\\
 2|v|\left|\sum_jc_jR_j\cdot\nabla_xv\right|
 &\leq (\delta/2)|\nabla_xv|^2+C_{\delta,k}v^2|\mathbf R|^2 .
\end{align*}
We absorb the term $(c_{\rm ell}\epsilon/2)v^2|u|^2/S$ into half the bound
obtained from $H''$, leaving $c_{\rm H}=c_{\rm ell}/2>0$.
By integrating the remaining error terms in
the preceding two inequalities, we obtain the upper bound
\begin{align*}
    (C_k\epsilon+C_{\delta,k})
          (C_k\eta_R I+C_kY_0).
\end{align*}
For fixed $\epsilon,\delta$ take $R$ sufficiently large that
$(C_k\epsilon+C_{\delta,k})C_k\eta_R\leq\delta/2$.
Including the term $(\delta/2)I$ above, the total error from $\mathbf R$
is at most $\delta I+C_{\delta,k}Y_0$. Hence we obtain
\begin{equation}\label{eqn:5-19}
 \begin{aligned}
 &-\int\mathcal J\cdot\nabla_x(v^2)
  +c_{\rm H}\epsilon\int v^2|u|^2/S\\
 &\qquad\leq(C_*+C_L\epsilon+2\delta)I+C_{\delta,k}Y_0
       +C_k\epsilon\delta_s\int v^2|\nabla_xG|^2/S .
 \end{aligned}
\end{equation}
\end{proof}

\subsection{The radial test function}\label{subsec:5-5}

In this subsection, we construct a test function depending on the distance to
the center of the observation ball and on the height. Let $w=w_j=o(R)$ be the
half-width of the slab. The scales and the radial weight are defined by
\begin{align*}
    \begin{gathered}
L=\sqrt{R\max(1,w)},\qquad L/R\longrightarrow0,\qquad
    (1+w)/L\longrightarrow0,\\
    \rho=(R^2+|y-x_j|^2)^{1/2},\qquad\tau=\log\rho,\qquad\phi=\rho^{-d}.
    \end{gathered}
\end{align*}
Indeed, $(1+w)/L\leq2L/R=2\sqrt{\max(1,w)/R}$ and $w=o(R)$.
We choose $\kappa>1,\ 0<a<2/\kappa,\ 0<b<1,\ \gamma>4$. For $s>0$, let's define
\begin{align*}
    \begin{gathered}
    X=L(\tau/\log R)^b,\qquad \mathcal W(\tau,s)=s^{-1}\min(1,(X/s)^\gamma),\\
    F(\tau,s)=
    \begin{cases}\log(X/s)+1/\gamma,&s\leq X,\\
                     (X/s)^\gamma/\gamma,&s>X.\end{cases}
    \end{gathered}
\end{align*}
In the following we write $\mathcal W_G=\mathcal W(\tau,G)$ and $F_G=F(\tau,G)$.
Since $X_\tau=bX/\tau$, by direct differentiation, we have $F_s=-\mathcal W$ and
\begin{align*}
    \begin{array}{c|ccc}
    &-s\mathcal W_s/\mathcal W & \mathcal W_\tau/\mathcal W & F_{\tau\tau}/F_\tau\\ \hline
    s<X &1&0&-1/\tau\\
    s>X &1+\gamma&b\gamma/\tau&(b\gamma-1)/\tau
    \end{array}
\end{align*}
At $s=X$ we use the derivatives from $s<X$ in the inequalities
below. We justify this convention for the compositions in Step~1
of the proof of \textbf{Lemma~\ref{lem:5-5}}.
Since $s\mathcal W\leq\gamma F$ on both branches, we have
\begin{align}
 F_\tau&=(b/\tau)s\mathcal W,\quad 1\leq-s\mathcal W_s/\mathcal W\leq 1+\gamma,\quad
 0\leq \mathcal W_\tau/\mathcal W\leq\gamma/\tau,\notag\\
 0\leq F_\tau&\leq(\gamma/\tau)F,\qquad
 F_{\tau\tau}\leq(\gamma/\tau)F_\tau .
 \label{eqn:5-20}
\end{align}
By \textbf{Lemma~\ref{lem:5-3}}, $G$ is positive and locally $C^1$
at fixed $e$. The two branches
of $F$ and their first derivatives agree at $s=X$. In particular,
$\mathcal W_G$ and $P_G$ are locally Lipschitz, where $P=dF-F_\tau$.
We specify the errors to be estimated. On the shell
$s\leq\rho<2s$, let's define $a_i=|A_i|$,
$J_s=|\nabla A_1|+a_1^2+a_1/s$. For $v=g,G$, the
following integral is taken over $\mathcal T_s\cap A_s^{\rm cap}$,
with the sum over the blocks and the measure $dS\,d\gamma_e$.
\begin{align*}
    \mathcal E_s(v)=\int\phi\Big[&
    t\mathcal W_v(D_*\zeta)^2+
    \rho^{-1}(F_v+|(F_\tau)_v|)D_*\zeta\\
    &+t^3\mathcal W_v(J_s^2+a_1^2/s^2)+F_v|H_\Sigma|^2\\
    &+t\mathcal W_v\Delta^2(s^{-2}+a_1^2)
    +\mathcal W_v(\Delta J_s+a_1\Delta^2+e_{\rm cap})\Big]\,dS\,d\gamma_e .
\end{align*}
Here a subscript $v$ means evaluation at $(\tau,v)$.
For $\delta_a=2-\kappa a>0$, the total error is defined by
\begin{align*}
    E=E_{j,B}=\sum_{s=2^iR,\ i\geq0}
    \left[\mathcal E_s(g)+\mathcal E_s(G)+s^{-\delta_a}
    +\int_{\mathcal T_s\cap A_s^{\rm cap}}\frac{\phi\Delta^2}{g^2}\,dS\,d\gamma_e\right].
\end{align*}

\begin{lemma}\label{lem:5-4}
Let $\kappa>1$, $0<a<2/\kappa$, $0<b<1$ and
$\gamma>4$. For the cutoffs of \textbf{Lemma~\ref{lem:5-2}}
and either height $v=g,G$, the supported portion of each shell satisfies
\begin{align}\label{eq:shell-low-heights}
 |\{v<a\log s\}\cap\mathcal T_s|\leq C s^{m-2+\kappa a}.
\end{align}
Moreover,
\begin{align}\label{eqn:5-21}
 \lim_{j\longrightarrow\infty}\limsup_{B\longrightarrow\infty}E=0 .
\end{align}
\end{lemma}
\begin{proof}
All integrals include the sum over blocks and the integrations
over first crossings and directions. We estimate the small-height region
on all of $\mathcal T_s$. In the error integrals on a shell we restrict
to $\mathcal T_s\cap A_s^{\rm cap}$, where $t\leq2s$.
By \textbf{Lemma~\ref{lem:5-2}}(4), in the cap the part where
$\zeta$ or $D_*\zeta$ is nonzero lies in
$K_s\subseteq\mathcal T_s\subseteq A'_s$ up to a null set.
Let's define
$\Lambda_s=1+\log(2s)$, $X_s=L(\log(2s)/\log R)^b$.

\proofstep{1} We first estimate the measure of the region in a shell where
the height is small. Let's define $\theta_i=\omega_i/\kappa_i^0$. By the normalization of the weights
in \textbf{Subsection~\ref{subsec:5-4}}, we have $\theta_i>0$ and $\sum_i\theta_i=1$.
Since $S-|\mathbf d|^2/S\geq0$ for $S=\sum_i d_i$, we have
\begin{align*}
    g\geq\sum_i\omega_i d_i=\sum_i\theta_i\kappa_i^0d_i.
\end{align*}
By Jensen's inequality and \eqref{eqn:5-15}, we have
\begin{align*}
    \begin{gathered}
      e^{-\kappa g}\leq\sum_i\theta_i e^{-\kappa\kappa_i^0d_i}, \\
      |\{g<a\log s\}\cap\mathcal T_s|
    \leq s^{\kappa a}\int_{\mathcal T_s}e^{-\kappa g}
    \leq C_{k,W,\kappa}s^{m-2+\kappa a}.
    \end{gathered}
\end{align*}
For the averaged height, by \textbf{Lemma~\ref{lem:5-3}} and
\eqref{eq:height-transfer}, we have $G\geq g-C_k\sup\Delta$ and
$t\asymp g\asymp G$ on the supported set. Hence
\begin{align*}
    |\{G<a\log s\}\cap\mathcal T_s|
    \leq s^{\kappa a}e^{\kappa C_k\sup\Delta}
          \int_{\mathcal T_s}e^{-\kappa g}
    \leq 2C_{k,W,\kappa}s^{m-2+\kappa a}
\end{align*}
for large $R$. This proves \eqref{eq:shell-low-heights}.
Since $|s\partial_s\log \mathcal W(\tau,s)|\leq1+\gamma$, by integrating
between $g$ and $G$, we have
\begin{align*}
    \left|\log\frac{\mathcal W(\tau,G)}{\mathcal W(\tau,g)}\right|
    \leq(1+\gamma)|\log(G/g)|=o_R(1).
\end{align*}
In particular, we have $\mathcal W_G/\mathcal W_g=1+o_R(1)$. For $v=g,G$, we have
\begin{align*}
    \begin{gathered}
    v\mathcal W\leq1,\qquad v^3\mathcal W\leq X_s^2,\qquad
    F+|F_\tau|\leq C(1+\log^+(X_s/v)),\\
    v\mathcal W+F+|F_\tau|\leq C(X_s/v)^\gamma\quad(v\geq X_s).
    \end{gathered}
\end{align*}

\proofstep{2} We now estimate the errors due to the cutoffs. We use $\zeta$ and
$D_*$ as in \eqref{eqn:5-12}. If we fix the first root, then the slope coordinates on the
closed cap have bounded distortion. Hence the norm of the derivative in
these coordinates is comparable to its norm in a spherical chart. In the
following estimates we evaluate $\mathcal W,F,F_\tau$ at $(\tau,v)$ and take either $v=g$ or $v=G$
throughout. The sum of the errors due to the cutoffs is
\begin{align}\label{eqn:5-22}
 \int\phi\{t\mathcal W(D_*\zeta)^2+\rho^{-1}(F+|F_\tau|)D_*\zeta\}.
\end{align}
For either $v=g$ or $G$, let $f$ be one of the five factors in
\eqref{eqn:5-12}. Since $d=m-2$, by the first inequality there the
contribution of this factor to \eqref{eqn:5-22} on $A_s^{\rm cap}$ is bounded by
\begin{align*}
    C s^{2-m}\int_{K_s} t\mathcal W(D_*f)^2+
    C s^{1-m}\int_{K_s}(F+|F_\tau|)D_*f .
\end{align*}
We first consider $f=f_{\rm ang}$ or $f_{\rm curv}$ on a dyadic band with
$D\leq t<2D$, including $t<1$ in the first band. By \eqref{eqn:5-12}
of \textbf{Lemma~\ref{lem:5-2}}, the full derivatives on the tested part
of this band satisfy
\begin{align*}
    \int(D_* f)^2\leq C(D+\Lambda_s)^2s^{m-4},\qquad
    \int D_* f\leq C(D+\Lambda_s)^3s^{m-4}.
\end{align*}
These estimates include every patch contributing to the angular cutoff.
For $D\geq\Lambda_s$ the right sides are at most $CD^2s^{m-4}$
and $CD^3s^{m-4}$, respectively.
Since $t\asymp v$, we can choose $C_k$ so that if $D>C_kX_s$, then
$v>X_s$. For $\Lambda_s\leq D\leq C_kX_s$, the sum of the two contributions is at most
\begin{align*}
    C s^{-2}\sum_D D^2+
    C s^{-3}\sum_D D^3\big[1+\log(C_kX_s/D)\big]
    \leq C\big[(X_s/s)^2+(X_s/s)^3\big].
\end{align*}
Indeed, grouping the terms according to $D\asymp 2^{-l}C_kX_s$, we can bound the two sums by
constant multiples of the convergent series $\sum_{l\geq0}2^{-2l}$ and
$\sum_{l\geq0}(1+l)2^{-3l}$.
For $D\geq\Lambda_s$ and $D>C_kX_s$, both $t\mathcal W$ and $F+|F_\tau|$ are bounded by
$C(X_s/D)^\gamma$. The two sums are then bounded by
\begin{align*}
    C s^{-2}X_s^\gamma\sum_{D>C_kX_s}D^{2-\gamma}
    +C s^{-3}X_s^\gamma\sum_{D>C_kX_s}D^{3-\gamma}
    \leq C\big[(X_s/s)^2+(X_s/s)^3\big]
\end{align*}
since $\gamma>4$. For $D<\Lambda_s$ there are
$O(1+\log\Lambda_s)$ bands, $t\mathcal W\leq C$, and
$F+|F_\tau|\leq C\Lambda_s$ since $v\geq1$ and $X_s\leq Cs$.
Since $D+\Lambda_s\leq2\Lambda_s$, by the estimate on each band,
their total contribution is at most $Cs^{-2}\Lambda_s^{M_*}$ for some
fixed $M_*$.

For $f_{\rm col}$, we recall that the collar estimate holds on the whole shell.
Its contribution to \eqref{eqn:5-22} is at most
\begin{align*}
    C\bigl(s^{2-m}+s^{1-m}\Lambda_s\bigr)\Lambda_s^{P_0}s^{m-4}
    \leq C s^{-2}\Lambda_s^{P_0},
\end{align*}
since $\Lambda_s\leq Cs$. We may increase $M_*$ so that it is at least $P_0$.

On the support of the derivative of $f_{\rm span}$, we have $v\asymp t\asymp
\epsilon_s s$ and $D_*f_{\rm span}\leq C/s$. For the fixed span
cutoff, $\sup_{s=2^i R} X_s/s\leq CL/R\longrightarrow0$, so here $v>X_s$
when $R$ is large. Since $|A'_s|\leq Cs^m$, both terms are bounded by
$Cs^{-m}|A'_s|(X_s/s)^\gamma\leq C(X_s/s)^\gamma$.

Finally, $D_*f_B\leq C/s$ and only the shells $B/2\leq s\leq2B$
contribute. For each fixed $j$, since $b<1$, we have
\begin{align*}
    \frac{X_s}{a\log s}\leq
    \frac{2^{1+b}L}{a(\log R)^b(\log B)^{1-b}}\longrightarrow0
      \qquad\textnormal{as }B\longrightarrow\infty.
\end{align*}
Thus on $v\geq a\log s$ we have $v>X_s$ for all sufficiently large
$B$. On the remaining part we use \eqref{eq:shell-low-heights}.
Since there are at most three such shells, their total contribution
from $f_B$ is bounded by
\begin{align*}
    C\sum_{B/2\leq s\leq2B}
      \left[\Lambda_s s^{-\delta_a}+
           \left(\frac{X_s}{a\log s}\right)^\gamma\right]
      \longrightarrow0\qquad\textnormal{as }B\longrightarrow\infty .
\end{align*}

\proofstep{3} It remains to estimate the errors arising from the curvature
and from the comparison of the two heights. In this step the integrals
over $A_s$ are restricted to $\mathcal T_s\cap A_s^{\rm cap}$.
By \eqref{eqn:5-14} and $t\asymp g\asymp G$, we have
\begin{align*}
 \int_{A_s}\phi t^3\mathcal W(J_s^2+a_1^2/s^2)&\leq C s^{-2}X_s^2,\\
 \int_{A_s}\phi[F|H_\Sigma|^2+t\mathcal W\Delta^2(s^{-2}+a_1^2)]
       &\leq C s^{-2}\Lambda_s,\\
 \int_{A_s}\phi \mathcal W(\Delta J_s+a_1\Delta^2+e_{\rm cap})&\leq C s^{-1}.
\end{align*}
Indeed, by \eqref{eqn:5-14}, $\Delta^2\leq 2\sum_iD_i+2s^{-10}$ and
$J_s^2\leq3(|\nabla A_1|^2+a_1^4+a_1^2/s^2)$, we have
\begin{align*}
    \int_{A_s}\Delta^2&\leq C s^{m-2},&
    \int_{A_s}(\Delta^4+a_1^4+J_s^2+H_\Sigma^2)&\leq C s^{m-4}.
\end{align*}
Since $t\asymp v$, we have $t\mathcal W\leq C$ and
$t^3\mathcal W\leq CX_s^2$. Thus the first two estimates follow
from $F\leq C\Lambda_s$, $\phi\leq s^{2-m}$ and
\begin{align*}
    \int_{A_s}\Delta^2a_1^2
    \leq \left(\int_{A_s}\Delta^4\right)^{1/2}
         \left(\int_{A_s}a_1^4\right)^{1/2}\leq Cs^{m-4}.
\end{align*}
Since $T=M\log\rho$ and $2c_{\rm ph}M>6$,
we have $e_{\rm cap}\leq C(1+M\log\rho)\rho^{-2c_{\rm ph}M}\leq Cs^{-5}$.
On $A_s$ we have $\mathcal W\leq1$ at the tested heights and
$\phi\leq s^{2-m}$, so
\begin{align*}
    \int_{\mathcal T_s}\phi \mathcal W e_{\rm cap}
    \leq C s^{2-m}s^{-5}|A_s'|\leq C s^{-3}.
\end{align*}
For the two remaining terms, by the Cauchy--Schwarz inequality, we have
\begin{align*}
    \int_{A_s}(\Delta J_s+a_1\Delta^2)
      &\leq \|\Delta\|_2\|J_s\|_2+\|a_1\|_2\|\Delta\|_4^2\\
      &\leq Cs^{(m-2)/2}s^{(m-4)/2}=Cs^{m-3}.
\end{align*}
Multiplying by $\sup_{A_s}(\phi\mathcal W)\leq Cs^{2-m}$, we obtain
the third estimate.

To estimate the error in comparing the slopes we distinguish two
regions. On the part where $g\geq a\log s$, we use the second moment of
$\Delta$. On the remaining part we use the fourth moment and the area estimate
in Step~1. Combining these estimates, we have
\begin{align*}
    \int_{A_s}\frac{\phi\Delta^2}{g^2}
    \leq \frac{C}{(\log s)^2}
      + C s^{2-m}(s^{m-4}s^{m-2+\kappa a})^{1/2}
    =\frac{C}{(\log s)^2}+Cs^{-1+\kappa a/2}.
\end{align*}
\proofstep{4} Finally we sum the preceding estimates over the shells. For
any fixed exponent $C$, we first estimate the terms involving logarithms as
follows.
\begin{align*}
    \sum_{i\geq0}(2^iR)^{-2}(1+\log(2^{i+1}R))^C
    \leq C' R^{-2}(1+\log(2R))^C\sum_{i\geq0}4^{-i}(1+i)^C=o(1).
\end{align*}
It remains to sum the terms in the definition of $E$.
For $q=2,3,\gamma$,
\begin{align*}
    \sum_{i\geq0}(X_{2^iR}/(2^iR))^q
    \leq C_q(L/R)^q\sum_{i\geq0}2^{-qi}(1+i)^{bq}.
\end{align*}
By comparison with the integral of $(\log R+x\log2)^{-2}$ for $x\geq0$,
we have $\sum_{i\geq0}(\log(2^i R))^{-2}\leq C/\log R$. Since
$-1+\kappa a/2=-\delta_a/2<0$, the remaining sums are geometric.
By first letting $B\longrightarrow\infty$ and using the estimate for
$f_B$ in Step~2, we obtain
\begin{align*}
    \limsup_{B\longrightarrow\infty}E_{j,B}
    \leq C\left[(L/R)^2+R^{-2}\Lambda_R^{M_*}
             +R^{-1}+(\log R)^{-1}+R^{-\delta_a/2}\right].
\end{align*}
Since $R=R_j\longrightarrow\infty$ and $L/R\longrightarrow0$, this proves
\eqref{eqn:5-21}.
\end{proof}

\subsection{The horizontal estimate}\label{subsec:5-6}

We first fix the direction $e$ and estimate the terms containing
horizontal derivatives. Let's define
$\mu=|\nu(y)\cdot e|$ and denote by $\chi(\mu)$ the cutoff on the cap at the first crossing. The
auxiliary quantities are defined by $B_0=\chi^2,\ \mu_0=\inf_{\{\chi>0\}}\mu$ and $T=1-|\nabla_\Sigma^e\rho|^2$. In what follows we use $dx=\mu\,dS$,
and all the integrals include integration with respect to the direction. We
are going to estimate the following three quantities
\begin{align*}
 U&=\int\phi\rho^{-2} B_0\zeta^2
        (F_G T+F_\tau(\tau,G)|\nabla_\Sigma^e\rho|^2)\,dS\,d\gamma_e,\\
 V&=\int\phi \mathcal W_G B_0\zeta^2 S^{-1}\sum_i|q_i|^2\,dx\,d\gamma_e,\qquad
 D_\chi=\int\phi \mathcal W_g\zeta^2|\nabla_\Sigma^e\chi|^2\,dS\,d\gamma_e .
\end{align*}
Here $d\gamma_e$ is the probability measure on the sphere. We first
apply \eqref{eqn:5-19} for fixed $e$ and then integrate in $e$, using
$dx=\mu\,dS$ once on each graph of the first root in \eqref{eqn:4-3}.

\begin{lemma}\label{lem:5-5}
Under the hypotheses of \textbf{Lemmas~\ref{lem:5-2}--\ref{lem:5-4}},
let $m=n-1\geq10$, $d=m-2$ and suppose that $d<4\Lambda$ for this choice of the first well. Then we can
choose the parameters so that, for some $c_1,c_2>0$,
\begin{align}\label{eqn:5-24}
 c_1U+c_2V\leq X_1+X_2+CD_\chi+CE .
\end{align}
Once the first cap and the parameters in the height and the radial weight are
fixed, we may further decrease the relative angle and the span cutoff without
changing $c_1,c_2$, provided we take $R$ sufficiently large for the new
cutoffs. Here $P=dF-F_\tau$ and
\begin{align*}
    X_1&=\int\phi \mathcal W_G\zeta^2\mathcal J\cdot\nabla_x B_0\,dx\,d\gamma_e,\\
    X_2&=-\int\phi P_G\zeta^2\nabla_\Sigma^e\tau\cdot
                   \nabla_\Sigma^e(\mu^2B_0)\,dS\,d\gamma_e .
\end{align*}
\end{lemma}
\begin{proof}
We divide the proof into five steps. We first apply the stability inequality
to the test function with the radial weight. In order to estimate the terms
containing the radial derivative of this weight we shall integrate by parts
on the first sheet.

\proofstep{1} In \eqref{eqn:5-19} we take $v=(\phi\mathcal W_G)^{1/2}\chi\zeta$. We claim that this is an admissible test
function. Indeed, its support lies in the closure of $\{\zeta>0\}$ in the closed cap,
since $\chi$ vanishes outside the cap. By \textbf{Lemma~\ref{lem:5-2}}(1), for each finite $B$
this support is compactly contained in the charts of consecutive roots.
All factors agree on overlaps for the same window. On each
smaller chart the factors of $\zeta$ are Lipschitz, and so are $G$
and $\mathcal W_G$ by \textbf{Subsection~\ref{subsec:5-5}}. Since $\phi\mathcal W_G$
is positive and continuous on the compact support, its square root
is Lipschitz there. We may cover this support by finitely many such
charts. At the cap boundary we use the same formula with $\chi$
extended smoothly by zero. At any other boundary of the charts
the product is locally zero by compact containment. Hence the
extended function is Lipschitz. By the construction of the averages at the beginning of
\textbf{Subsection~\ref{subsec:5-4}}, each $h_i$ is $C^1$ in the line and
direction coordinates, including at changes of the active ends.
Thus $p_i=\nabla_xh_i$ and $q_i=p_{i+1}-p_i$ are jointly continuous.
The weak derivatives of the cutoffs have measurable representatives
on each chart, so we can integrate in $e$. Up to a null set the nonzero values of $v$
and nonzero derivatives on each shell are confined to
$K_s\subset\mathcal T_s$, where $t\leq\epsilon_s\rho$. In applying the chain rule we need
only consider the contact set, where $G=X(\tau)$. Since the locally Lipschitz
function $G-X(\tau)$ has zero gradient almost everywhere on its
zero set, we have $\nabla_xG=X_\tau\nabla_x\tau$ almost everywhere on the
contact set. Each of the two
functions $K=\mathcal W,P$ has branches $K^-,K^+$ that agree along
$(\tau,X(\tau))$. By differentiating their common trace, we have
\begin{align*}
    K^-_\tau+K^-_s X_\tau=K^+_\tau+K^+_s X_\tau .
\end{align*}
Hence the derivatives of the two compositions agree almost everywhere on the
contact set. In particular, we may use the partial derivatives of the lower
branch on this set.

\proofstep{2} We first consider the terms containing the derivatives of the
heights. By differentiating $v^2$ with $e$ fixed, we have
\begin{align*}
    -\int\mathcal J\cdot\nabla_x(v^2)
     ={}&\int\phi B_0\zeta^2(d\mathcal W-\mathcal W_\tau)_G
                         \mathcal J\cdot\nabla_x\tau\\
       &-\int\phi B_0\zeta^2(\mathcal W_s)_G\mathcal J\cdot\nabla_xG
         -X_1-2\int\phi\mathcal W_G B_0\zeta\mathcal J\cdot\nabla_x\zeta .
\end{align*}
Here $\nabla_x\phi=-d\phi\nabla_x\tau$. Note that in the second integral
$-(\mathcal W_s)_G>0$. Let's define $M_0=D\mathbf B(\nabla_xr_1)$.
Since $p_j-p_1=\sum_{i<j}q_i$, by the Cauchy--Schwarz inequality, we have
$ |p_j-p_1|^2\leq(j-1)\sum_{i<j}|q_i|^2$.
Since $\sum_j c_j=0$ and $\sum_j c_j p_j=\nabla_xG$ for the
averaged heights, by Taylor's formula at $p_1$ we have
\begin{align*}
    \mathcal J-M_0\nabla_xG
      &=\sum_j c_j\big[\mathbf B(p_j)-\mathbf B(p_1)
             -D\mathbf B(p_1)(p_j-p_1)\big]\\
      &\quad+\big[D\mathbf B(p_1)-M_0\big]\nabla_xG,\\
    |\mathcal J-M_0\nabla_xG|
      &\leq C_k\left(\sum_i|q_i|^2+\Delta|\nabla_xG|\right).
\end{align*}
Here we used $|p_1-\nabla_xr_1|\leq C\Delta$ and the uniform
bound for $D^2\mathbf B$ on the ball of slopes.
Let's define $Q^2=\sum_i|q_i|^2$. On the wider cone $\mu\geq3/4$ the least
eigenvalue of $M_0$ is $\mu^3\geq(3/4)^3$. Also
$|\nabla_xG|\leq C_k\delta_s$ and $-\mathcal W_s/\mathcal W$
lies between $1/G$ and $(1+\gamma)/G$. Thus
\begin{align*}
    -(\mathcal W_s)_G\,\mathcal J\cdot\nabla_xG
    \geq\frac{\mathcal W_G}{S}
        \bigl(c|\nabla_xG|^2-C_{\gamma,k}(\delta_s+\Delta)Q^2\bigr).
\end{align*}
Indeed, $G\asymp S$, $|\nabla_xG|\leq C_k Q$, and the Taylor error above,
multiplied by $|\nabla_xG|$, is at most $C_k(\delta_s+\Delta)Q^2$.
By \eqref{eqn:5-18}, $Q^2\leq C_k(|\nabla_xG|^2+|u|^2)$.
Hence, for $0<\epsilon\leq1$, we have
\begin{align*}
    c|\nabla_xG|^2+c_{\rm H}\epsilon|u|^2\geq c_k\epsilon Q^2.
\end{align*}
We integrate this inequality against $\phi\mathcal W_G B_0\zeta^2/S$.
Since $\sup\Delta=o_R(1)$, the sum of the two terms is bounded below by
$[c_k\epsilon-C_{\gamma,k}(\delta_s+o_R(1))]V$.
Next, the error in the radial derivative is bounded by
\begin{align*}
    &C_k\int\frac{\phi \mathcal W_G B_0\zeta^2}{\rho}
          \big(\sum_i|q_i|^2+\Delta|\nabla_xG|\big)\\
    &\qquad\leq (C_k\epsilon_s+\eta)V+
                    C_{\eta,k}\int\phi \mathcal W_G S\Delta^2/\rho^2 .
\end{align*}
Indeed, $S/\rho\leq3t/(2\rho)\leq3\epsilon_s/2$, and
$\Delta|\nabla_xG|/\rho\leq\eta Q^2/(C_k S)+C_{\eta,k}S\Delta^2/\rho^2$
by Young's inequality. The term containing the derivative of
$\zeta$ is bounded by $\eta V+C_{\eta,k}\int\phi \mathcal W_G S|\nabla\zeta|^2$
since $|\mathcal J|\leq C_k(\sum_i|q_i|^2)^{1/2}$.
Since $S\asymp t$, on $s\leq\rho<2s$ the radial Taylor remainder is
bounded by $C\int\phi t\mathcal W_G\Delta^2/s^2$, one of the shell
errors. To estimate the mixed cutoff term, we observe that the least singular
value of the orthogonal projection from the first graph is $\mu\geq3/4$.
Hence we have
\begin{align*}
    \int\phi\mathcal W_G S|\nabla_x\zeta|^2 &\leq C\int\phi t\mathcal W_G|\nabla_\Sigma^e\zeta|^2\,dS\,d\gamma_e \\
      &\leq C\int\phi t\mathcal W_G(D_*\zeta)^2\,dS\,d\gamma_e\leq CE
\end{align*}
by \eqref{eqn:5-22}.

\proofstep{3} We next estimate the term containing the radial derivative. To
this end we integrate by parts on the first sheet. Let's define $p=\nabla_x r_1$ and
denote by $\Pi:T_y\Sigma\to e^\perp$ the orthogonal projection. For fixed $e$, we regard a scalar
function
$f$ on the base as a function on the graph by taking $x=\Pi_{e^\perp}y$.
By the chain rule, we have
$\nabla_\Sigma^e f=\Pi^*\nabla_x f$.
The graph normal is $\pm\mu(e-p)$, where
$\mu=(1+|p|^2)^{-1/2}$. Hence on $e^\perp$
\begin{align*}
    \Pi\Pi^*=I-\mu^2p\otimes p,\qquad
    M_0= D\mathbf B(p)=\mu(I-\mu^2p\otimes p)=\mu\Pi\Pi^* .
\end{align*}
Since $dx=\mu\,dS$, we have
\begin{align*}
    (M_0\nabla_xG\cdot\nabla_x\tau)dx
   =\mu^2(\nabla_\Sigma^e G\cdot\nabla_\Sigma^e\tau)dS.
\end{align*}

Recall that $P=dF-F_\tau$, where the subscripts $G,g$ indicate the
heights at which we evaluate the function. To integrate the radial
derivative, we use $d=m-2$ and
$P_s=-d\mathcal W+\mathcal W_\tau$. Let's define $C_0^*=\mu^2B_0\zeta^2$.
On the first sheet with $y'=y-x_j$ and
$\Delta_\Sigma y=-H_\Sigma\nu$, we have
\begin{align*}
    \begin{gathered}
    \nabla_\Sigma\tau=\frac{(y')^T}{\rho^2},\qquad
    \Delta_\Sigma\rho^2=2m-2H_\Sigma y'\cdot\nu,\\
    \operatorname{div}_\Sigma(\phi\nabla_\Sigma\tau)
    =\frac{\phi}{\rho^2}\bigl(mT-H_\Sigma y'\cdot\nu\bigr).
    \end{gathered}
\end{align*}
Indeed, $\phi\nabla_\Sigma\tau=\tfrac12\rho^{-d-2}\nabla_\Sigma\rho^2$.
Since $d+2=m$, by the product rule, we have
\begin{align*}
    \operatorname{div}_\Sigma(\phi\nabla_\Sigma\tau)
    =\rho^{-d-2}\bigl[\tfrac12\Delta_\Sigma\rho^2
                 -(d+2)|\nabla_\Sigma\rho|^2\bigr].
\end{align*}
By the chain rule,
\begin{align*}
    (d\mathcal W-\mathcal W_\tau)_G\nabla_\Sigma G=(P_\tau)_G\nabla_\Sigma\tau
   -\nabla_\Sigma(P_G).
\end{align*}
Integrating the last term by parts against $\phi
C_0^*\nabla_\Sigma\tau$ on the charts covering the compact support, we see that the full
contribution of the radial derivative is
\begin{align*}
    &\int\frac{\phi\mu^2B_0\zeta^2}{\rho^2}
    \bigl[mP_GT+(P_\tau)_G|\nabla_\Sigma^e\rho|^2
          -P_G H_\Sigma (y-x_j)\cdot\nu\bigr]\,dS\,d\gamma_e\\
    &\qquad+\int\phi P_G\nabla_\Sigma^e\tau\cdot\nabla_\Sigma^e(\mu^2B_0\zeta^2)
          \,dS\,d\gamma_e .
\end{align*}
We take $R$ so large that $d>\gamma/\log R$. By
\eqref{eqn:5-20}, we have
$P_G\geq(d-\gamma/\log R)F_G>0$ and
$(P_\tau)_G\geq(d-\gamma/\log R)(F_\tau)_G$.
Since $|(y-x_j)\cdot\nu|\leq\rho\sqrt T$, by Young's inequality, we have
\begin{align*}
    P_G|H_\Sigma(y-x_j)\cdot\nu|
    \leq \tfrac m2P_GT+\tfrac1{2m}P_G\rho^2H_\Sigma^2 .
\end{align*}
Since $P_G\leq dF_G$, the contribution of the second term is at most
$C\int\phi F_G H_\Sigma^2\leq CE$. Since $m/2\geq1$, the remaining
two positive integrals have sum at least $\mu_0^2(d-\gamma/\log R)U$.
In the identity
\begin{align*}
    \nabla_\Sigma C_0^*=2\mu^2 B_0\zeta\nabla_\Sigma\zeta+
                        \zeta^2\nabla_\Sigma(\mu^2B_0),
\end{align*}
the contribution of the first term is bounded by
$C\int\phi\rho^{-1}(F_G+|(F_\tau)_G|)D_*\zeta$ since
$|\nabla_\Sigma\tau|\leq 1/\rho$. This term is included in
\eqref{eqn:5-22}. Moving the second term to the right we obtain $X_2$. The term
containing $\nabla_x B_0$ in the gap part is $X_1$.

\proofstep{4} We now estimate the Dirichlet integral of the test function.
For $K=(\phi \mathcal W_G)^{1/2}$, by direct differentiation, we have
\begin{align*}
    \nabla_x v=\frac{v}{2}\left[
    \left(-d+\frac{(\mathcal W_\tau)_G}{\mathcal W_G}\right)\nabla_x\tau
    +\frac{(\mathcal W_s)_G}{\mathcal W_G}\nabla_xG\right]
    +K(\zeta\nabla_x\chi+\chi\nabla_x\zeta).
\end{align*}
Let $v_1$ denote the term containing $\nabla_x\tau$ in this formula.
We use the inequality
\begin{align*}
    |\nabla_x v|^2\leq(1+\delta)|v_1|^2+ (1+\delta^{-1})|\nabla_xv-v_1|^2.
\end{align*}
The scalar coefficient of
$\nabla_x\tau$ inside the bracket has modulus at most $d$ for large
$R$, by \eqref{eqn:5-20}.
On $s\leq\rho<2s$ we have $\log s\geq\tau-\log2$ and
$\tau\geq\log R$. Hence, if $G\geq a\log s$, then we have
\begin{align*}
    (F_\tau)_G=(b/\tau)G\mathcal W_G
    \geq ab(1-\log2/\tau)\mathcal W_G
    \geq ab(1-\log2/\log R)\mathcal W_G .
\end{align*}
On the complementary region, by \eqref{eq:shell-low-heights} of
\textbf{Lemma~\ref{lem:5-4}}, the contribution on $A_s$ is bounded by
\begin{align*}
    C s^{-m}|\{G<a\log s\}\cap\mathcal T_s|\leq C s^{-2+\kappa a},
\end{align*}
since $\mathcal W_G\leq1$, $\phi\leq s^{2-m}$ and
$|\nabla_x\tau|\leq C/s$ there. The sum over $s=2^iR$ is
at most $CR^{-2+\kappa a}/(1-2^{-2+\kappa a})$, one of the errors in $E$.
The integral of the squared term involving the height derivative is
bounded by $C_{\delta,\gamma,k}
 (\inf G)^{-1}V$, by $|(\mathcal W_s)_G|/\mathcal W_G\leq(1+\gamma)/G$,
$S\asymp G$, and $|\nabla_xG|^2\leq C_k\sum_i|q_i|^2$.
The integrals of the two squared terms involving cutoff derivatives
are bounded by $C_\delta(D_\chi+E)$. Here we have used
$\mathcal W_G/\mathcal W_g=1+o_R(1)$, bounded projection distortion and
$t\geq1$ in \eqref{eqn:5-22}. Finally
$|\Pi^* v_0|\geq\mu|v_0|$ on $e^\perp$, hence
$|\nabla_x\tau|^2 dx\leq\mu_0^{-1}\rho^{-2}|\nabla_\Sigma^e\rho|^2dS$.
Consequently
\begin{align*}
    I\leq\frac{(1+\delta)d^2}{4\mu_0 ab(1-\log2/\log R)}U
            +\frac{C_{\delta,\gamma,k}}{\inf G}V+C_\delta(D_\chi+E).
\end{align*}
\proofstep{5} Finally we choose the constants. It is here that we use the
assumption $d<4\Lambda$. Let's define $\theta_*=C_*d/4=d/(2\Lambda)<2$. We make the choices in the following
order. First we take
\begin{align*}
    1<\kappa<2/\theta_*,\qquad
    a=\tfrac12(\theta_*+2/\kappa),\qquad
    b=\tfrac12(1+\theta_*/a).
\end{align*}
Then $ab=(a+\theta_*)/2$ and $\theta_*<ab<a<2/\kappa$. We fix $\gamma>4$.
Since $\mu_0=(1+r_0^2)^{-1/2}\longrightarrow1$ as $r_0\downarrow0$, we may choose
$\mu_0>(\theta_*/(ab))^{1/3}$. With this cap fixed, let's define
\begin{align*}
    K_r=\frac{d^2}{4\mu_0ab},\qquad
    a_{\rm init}=\mu_0^2d-C_*K_r
       =\frac d{\mu_0}\left(\mu_0^3-\frac{\theta_*}{ab}\right)>0,
    \qquad A_*=C_*+C_L\epsilon+2\delta .
\end{align*}
We choose $0<\epsilon,\delta<1$ so that
$2K_r C_L\epsilon\leq a_{\rm init}/4$ and $K_r(C_*+4)\delta\leq a_{\rm init}/4$.
Then
\begin{align*}
    K_r[(1+\delta)A_*-C_*]
    \leq K_r[2C_L\epsilon+(C_*+4)\delta]\leq a_{\rm init}/2 .
\end{align*}
Thus $a_{\rm rad}:=\mu_0^2d-(1+\delta)A_*K_r\geq a_{\rm init}/2$.
With these parameters fixed, choose the pressure tolerance
$\delta_0$ in \textbf{Lemma~\ref{lem:5-3}} corresponding to $\epsilon,\delta$.
We take the first cap and the relative angle sufficiently small
for both Step~5 of the proof of \textbf{Lemma~\ref{lem:4-3}} and
\textbf{Proposition~\ref{prop:5-1}}. In applying these results we first fix the
small error $\gamma_{\rm col}$ in the comparison of the two tails
and then the depth $Q$ in that comparison. The exponent $\gamma>4$
in the radial weight remains fixed. When we narrow the cap, $\mu_0$
increases. Thus
$a_{\rm rad}$ can only increase, as $K_r=d^2/(4\mu_0ab)$ decreases. We use
the same cap to count the crossings. The terms involving the derivative
of this cutoff are included in $D_\chi$ and $X_1,X_2$.
Since $dx=\mu\,dS$ and $0\leq\chi,\zeta\leq1$, the cap error in
\eqref{eqn:5-19} satisfies
\begin{align*}
    \int Y_0\,d\gamma_e
    &=\iint e_{\rm cap}\phi\mathcal W_G\chi^2\zeta^2\mu\,dS\,d\gamma_e
      \leq\sum_s\mathcal E_s(G)\leq E .
\end{align*}
The estimates in Step~2 use the whole of
$\Delta=(\sum_iD_i)^{1/2}+\rho^{-5}$. In particular, since $S\leq3t/2$,
the integral containing $S\Delta^2/\rho^2$ there is at most $CE$.
Since $|\nabla_xG|^2\leq C_k Q^2$, the last term of
\eqref{eqn:5-19} is bounded by $C_k\epsilon\delta_s V$.
For simplicity we write $\Delta_R=\sup\Delta$ on the tested charts and $z_R=\log2/\log R$.
After inserting the bound for $I$, the coefficient of $U$ on the left
is at least
\begin{align*}
    a_{\rm rad}-\frac{\mu_0^2\gamma}{\log R}
                -(1+\delta)A_*K_r\frac{z_R}{1-z_R}.
\end{align*}
The coefficient of $V$ is at least
\begin{align*}
    c_k\epsilon
     -C_{\gamma,k}(1+\epsilon)\delta_s-C_k\epsilon_s-2\eta
     -C_{\gamma,k}\Delta_R-\frac{A_*C_{\delta,\gamma,k}}{\inf G}.
\end{align*}
The first three negative terms arise, respectively, from the
linearization of $\mathbf B$ and the signed column estimate, the bound
$S/\rho\leq3\epsilon_s/2$, and the two applications of Young's inequality.
We choose $\delta_s,\epsilon_s,\eta>0$ so that the absolute value of each
of these terms is at most $c_k\epsilon/8$. We then take
$\lambda_b=3\epsilon_s/2$. Here we use that $c_{\rm H}=5^{-3/2}/2$
in \eqref{eqn:5-19}. In Step~2, if $Q^2\leq C_0(|\nabla_xG|^2+|u|^2)$
as in \eqref{eqn:5-18}, we may take
$c_k=\min\{c,5^{-3/2}/2\}/C_0$, independently of $\delta_s$.
With $\delta_s$ now fixed, we decrease the first cap if necessary
to satisfy the aperture condition in \textbf{Lemma~\ref{lem:5-3}} for this
$\delta_s$ and the chosen $\epsilon,\delta$. This only increases
$a_{\rm rad}$, as shown above. We fix this final cap in the
crossing count, then take the relative angle sufficiently small
for all these conditions and finally take $R$ sufficiently large.
The constants in these estimates depend only on the cone
$\mu\geq3/4$,
$k,W$ and the fixed weight parameters. Derivatives of the actual
cutoffs occur in $D_\chi,X_1,X_2$ or $C E$.
By \eqref{eqn:5-10} and the comparison of $G$ with
the physical gaps, $\Delta_R\longrightarrow0$ and $\inf G\longrightarrow\infty$ uniformly
in $B>2R$. We may therefore choose $R$ so large that the sum of the
absolute values of the last two negative terms in the coefficient of $V$
is at most $c_k\epsilon/8$, and the corresponding sum for
$U$ is at most $a_{\rm rad}/2$. Hence we can take
$c_1=a_{\rm rad}/2$ and $c_2=c_k\epsilon/4$.
If we further decrease the relative angle or the upper bound for the span,
then these constants remain unchanged, provided we take $R$ sufficiently
large for the new cutoffs. This proves \eqref{eqn:5-24}.
\end{proof}

\subsection{Integration over directions}\label{subsec:5-7}

It remains to estimate the two terms containing the derivative of the cutoff
with respect to the direction. In order to estimate $X_1$ we have to vary all
the endpoints on a line simultaneously as we vary its direction. For this
purpose let's define $t_j=r_j-r_1$, $2\leq j\leq k$, and regard $g$ as a function of these
distances, namely $K(t_2,\dots,t_k)=H(t_2,t_3-t_2,\dots,t_k-t_{k-1})$.

Throughout this subsection we write $c_j=K_j(\mathbf t)$ for $2\leq j\leq k$ when we use the actual
heights of the crossings. In $\mathcal J$ we continue to evaluate the coefficients at
the averaged heights.
For the chosen sign, we take the normal at the first root to be
$\nu=p\nabla u(y)/|\nabla u(y)|$. For this choice of $p$, we have
$p u_e(y)=\mu|\nabla u(y)|>0$ on the whole slope disk. It follows that the
restriction to this sign introduces no new boundary in the disk.
In this subsection the direction integrals at $y$ range over the entire
disk $|\xi|\leq r_0$ for this orientation. On shell $s$ this is precisely
the restriction to $A_s^{\rm cap}$ in \eqref{eqn:5-12}.
For fixed $y$, the coordinates for the direction are defined by $e=\mu(\nu+\xi)$,
$r=|\xi|,\ \mu_s=(1+s^2)^{-1/2}$, $h_j^0=\mu t_j,\ h=\mu g$,
$U_j=\mu\nabla_\Sigma^e t_j$, and $Y=\max_j|U_j|$.
With $p_j^0=\nabla_x r_j$, by the chain rule for the projection, we have
\begin{align*}
    U_j=\mu\Pi^*(p_j^0-p_1^0),\qquad
    \mu_0^2|p_j^0-p_1^0|\leq |U_j|\leq |p_j^0-p_1^0|.
\end{align*}
Indeed, the singular values of $\Pi$ lie between $\mu$ and one.
By \eqref{eqn:5-10}, both normals oriented toward
$e$ lie in a cap of half-angle $\alpha_{\rm col}<\pi/4$. Thus
$|n_j-n_1|=2\sin(\angle(\ell_j,\ell_1)/2)\leq\theta_{\rm rel}$.
By the slope formula $p_j^0=-\Pi_{e^\perp}n_j/(n_j\cdot e)$, we have
$Y\leq(4/3+16/9)\theta_{\rm rel}$ on the whole support.
Let's define
\begin{align*}
    \begin{gathered}
    J=\int_r^{r_0}s\mu_s^{m+3}B_0'(\mu_s)\mathcal W(\tau,h/\mu_s)\,ds,\qquad
    \widehat J=\mu^{-m-1}J,\\
    \mathcal C=\int\phi \zeta^2h\widehat J|A_1|^2,\qquad
    \mathcal Y=\int\phi \mathcal W_g B_0\zeta^2Y^2/g ,
    \end{gathered}
\end{align*}
with measure $dS\,d\gamma_e$. We regard $J$ as a function of
$(\tau,h,r)$. At fixed $\tau,h>0$, the equality $h/\mu_s=X(\tau)$
holds for at most one $s\in[0,r_0]$. Hence, by the local Lipschitz
bound for $\mathcal W$ and dominated convergence, we can differentiate
under the integral with respect to $\tau$ and $h$. By \eqref{eqn:5-20},
we have
\begin{align*}
    h|\widehat J_h|\leq(1+\gamma)\widehat J,\qquad
    |\widehat J_\tau|\leq(\gamma/\tau)\widehat J .
\end{align*}
For $r\leq s\leq r_0$, we have $g\leq h/\mu_s\leq g/\mu_0$.
Thus, by the logarithmic derivative bound for $\mathcal W$,
\begin{align*}
    \mu_0^{1+\gamma}\mathcal W_g
          \leq\mathcal W(\tau,h/\mu_s)\leq\mathcal W_g.
\end{align*}
Since $d\mu_s=-s\mu_s^3\,ds$ and $B_0'\geq0$, we have
\begin{align*}
    \widehat J&=\mu^{-m-1}\int_{\mu_0}^\mu
                   z^mB_0'(z)\mathcal W(\tau,h/z)\,dz,\\
    \mu_0^{m+1+\gamma} B_0(\mu)\mathcal W_g
        &\leq\widehat J\leq \mu_0^{-1}B_0(\mu)\mathcal W_g .
\end{align*}

\begin{lemma}\label{lem:5-6}
With the notation and cutoffs of \textbf{Lemmas~\ref{lem:5-2}--\ref{lem:5-5}},
let $m=n-1\geq10$. Given any $\eta>0$, we can choose the aperture for the relative angles between
the normals sufficiently small so that
\begin{align}\label{eqn:5-25}
 X_1+X_2\leq-\tfrac14\mathcal C+\eta\mathcal Y+C_\eta E .
\end{align}
The estimate holds on the full set of directions for the chosen sign
at the first crossing. On the open charts, with the first crossing
fixed, we also have
\begin{align*}
    D_\xi h_j^0=h_j^0U_j,\qquad D_\xi h=\sum_{j=2}^k c_jh_j^0U_j .
\end{align*}
\end{lemma}
\begin{proof}
We divide the proof into four steps. We first integrate with respect to the
direction using the heights of the actual crossings. We then estimate the
error due to the replacement of these heights by their averages. Finally we
consider the term involving the radial derivative.

\proofstep{1} At the first crossing $y$ let $A=D_\Sigma\nu$ and
let $\Pi:T_y\Sigma\to e^\perp$ be the orthogonal projection as before.
For $2\leq j\leq k$ we denote by $N_j$ the unit normal at
$Z_j=y+t_je=y+h_j^0(\nu+\xi)$ pointing towards $e$. Let's define
\begin{align*}
    \alpha_j^N=N_j\cdot\nu,\qquad N_j^T=N_j-\alpha_j^N\nu,\qquad
    V_j=\Pi^{-1}[\mathbf B(\nabla_xr_j)-\mathbf B(\nabla_xr_1)] .
\end{align*}
Writing $P_e$ for orthogonal projection onto $e^\perp$, we have
$P_e N_j=-\mathbf B(\nabla_x r_j)$ and
$\Pi^{-1}P_e b=b-(b\cdot\nu)e/\mu$. Hence
\begin{align*}
    V_j=\Pi^{-1}P_e(\nu-N_j)=-N_j^T+(\alpha_j^N-1)\xi .
\end{align*}
For $v\in T_y\Sigma$, differentiating $u(Z_j)=c$ first in $y$ at
fixed $e$ and then in $\xi$ at fixed $y$, we have
\begin{align*}
    U_j&=-\frac{N_j^T}{N_j\cdot(\nu+\xi)},\qquad
    D_{\xi,v}h_j^0=h_j^0 U_j\cdot v,\\
    D_{\xi,v} Z_j&=h_j^0\big[v+(U_j\cdot v)(\nu+\xi)\big]
                   =h_j^0d_{y,v}^e Z_j .
\end{align*}
Since $\alpha_j^N>0$ by the common cone condition and $N_j\cdot(\nu+\xi)\leq1/\mu$, we have
$|N_j^T|\leq CY$, $1-\alpha_j^N=|N_j^T|^2/(1+\alpha_j^N)\leq CY^2$ and
$|V_j|\leq CY$.

In the difference $\mathscr D=D_{\xi,v}-h_j^0\nabla^e_{y,v}$ the
derivatives of $N_j$ as an ambient vector cancel by the formula for
$D_{\xi,v}Z_j$. For tangent fields we project the derivatives onto
$T_y\Sigma$. Since $\nabla_\Sigma^e\log\mu=A\xi$ and
$\xi=e/\mu-\nu$, we have
\begin{align*}
    \mathscr D \alpha_j^N&=-h_j^0 N_j^T\cdot Av,\qquad
    \mathscr D N_j^T=h_j^0 \alpha_j^N A v,\\
    \mathscr D\xi&=v+h_j^0\big[Av+(\xi\cdot Av)\xi\big].
\end{align*}
By differentiating the expression for $V_j$ we obtain
\begin{align*}
    \mathscr D V_j
    &=-h_j^0\alpha_j^N A v-h_j^0(N_j^T\cdot Av)\xi+(\alpha_j^N-1)\mathscr D\xi\\
    &=-h_j^0Av+(\alpha_j^N-1)v+h_j^0(V_j\cdot Av)\xi .
\end{align*}
By the homogeneity of $K$, we have
\begin{align*}
    \begin{gathered}
    h=\sum c_j h_j^0,\quad D_\xi h=\sum c_j h_j^0U_j,\quad
    \mu\nabla_\Sigma^e g=\sum c_jU_j,\\
    |D_\xi c_j|\leq CY,\qquad |\nabla_\Sigma^e c_j|\leq CY/t .
    \end{gathered}
\end{align*}
Indeed, $D_\xi t_i=t_i(U_i+\mu^2\xi)$ and
$\sum_{i=2}^k K_{ji}t_i=0$ by homogeneity. Thus
\begin{align*}
    D_\xi c_j=\sum_{i=2}^k K_{ji}t_i U_i,\qquad
    \nabla_\Sigma^e c_j=\mu^{-1}\sum_{i=2}^k K_{ji} U_i .
\end{align*}
Let $D_0$ denote the fixed matrix carrying the vector
$(t_2,\ldots,t_k)$ to $(t_2,t_3-t_2,\ldots,t_k-t_{k-1})$.
Since $K=H\circ D_0$ is homogeneous of degree one and the sum of
the physical gaps is $t$, by \eqref{eqn:5-17} we have
\begin{align*}
    |D^2K|\leq\|D_0\|^2|H''|
    \leq 2\epsilon\|D_0\|^2\|T_\alpha\|^2/t\leq C_k/t .
\end{align*}
The two estimates now follow from $0<t_i\leq t$ and $\mu\geq3/4$.

In all the integrations by parts below, $\zeta$ is locally Lipschitz
in the base point and the direction on the charts of
\textbf{Lemma~\ref{lem:5-2}}. For finite $B$ only finitely many smaller charts
are needed on its support in the closed cap. On each chart we may use
the weak product rule, or first mollify in local coordinates and
pass to the limit in $W^{1,2}$. The compact support in the open
charts removes their boundary terms after summation with a partition
of unity. Terms at the edge of the cap are treated separately below.

\proofstep{2} We now compute $X_1$ for the heights of the actual crossings.
For this purpose we first find the area element in the direction variable.
We choose orthonormal coordinates in $T_y\Sigma$. If $e=\mu(\nu+\xi)$, then the metric matrix of
the cap is
\begin{align*}
    \begin{gathered}
      (g_{ij}):=(\partial_{\xi_i}e\cdot\partial_{\xi_j}e)_{ij}
       =\mu^2(I-\mu^2\xi\otimes\xi), \\
      \det(g_{ij})=\mu^{2m}(1-\mu^2|\xi|^2)=\mu^{2m+2}.
    \end{gathered}
\end{align*}
Hence $d\gamma_e=C_m\mu^{m+1}d\xi$. Since $dx=\mu\,dS$ and
$\nabla_\Sigma^e\mu=\mu A\xi$, the angular factor with respect to
$C_m\phi\zeta^2\,dS\,d\xi$ is
\begin{align*}
    \mu^{m+3}B_0'(\mu)\mathcal W_g\,\xi\cdot A\sum_{j=2}^k c_jV_j .
\end{align*}
Let's define $Q=\sum_{j=2}^kc_jV_j$. For fixed $y$, the total derivative
with respect to the direction is
\begin{align*}
    D_\xi J=-\mu^{m+3}B_0'(\mu)\mathcal W_g\xi+J_h D_\xi h .
\end{align*}
On the cap boundary $|\xi|=r_0$ the two integration limits defining
$J$ coincide, so $J(\tau,h,r_0)=0$. Thus the boundary term vanishes.
Since $A=A(y)$ is independent of the direction, we can now integrate by parts
in the direction variable.
Using $d\gamma_e=C_m\mu^{m+1}d\xi$, we see that $X_1$ evaluated at the
physical heights is
\begin{align*}
    &\int\phi\zeta^2\widehat J\sum_j
       \{c_j A:D_\xi V_j+V_j\cdot A D_\xi c_j\}
   \\
    &\quad+\int\phi\zeta^2\widehat J_h Q\cdot A D_\xi h
    +2\int\phi\zeta\widehat J Q\cdot A D_\xi\zeta .
\end{align*}
Here all three integrals are taken with respect to $dS\,d\gamma_e$. In
the term containing $h_j^0\nabla_\Sigma^e V_j$ we integrate by parts on
the first sheet for fixed $e$. More precisely,
\begin{align*}
    \int\phi\zeta^2\widehat J c_jh_j^0 A:\nabla_\Sigma^eV_j
    =-\int V_j\cdot
          \operatorname{div}_\Sigma^e\!\big(\phi\zeta^2 c_jh_j^0\widehat J A\big).
\end{align*}
We separate the derivatives of the relative heights from those of
$\mu$, $r$, $\tau$ and the other coefficients. The contributions of
the relative heights are
\begin{align*}
    (\nabla_\Sigma^e h_j^0)_{\mu\ \mathrm{fixed}}=U_j,\qquad
    (\nabla_\Sigma^e h)_{\mu\ \mathrm{fixed}}=\sum c_j U_j .
\end{align*}
The first derivative contributes $-\widehat J\sum c_j V_j\cdot A U_j$,
and the second is multiplied by $\widehat J_h$.
By the formula for $\mathscr D V_j$ in Step~1 we have
\begin{align*}
    A:(D_\xi V_j-h_j^0\nabla_\Sigma^e V_j)
    =-h_j^0|A|^2+(\alpha_j^N-1)H_\Sigma+h_j^0\,\xi\cdot A^2V_j .
\end{align*}
Since $|c_j|\leq C_{k,W}$, $h_j^0\leq\mu t$ and
$h\geq\mu t\min_i\omega_i$, we have $\sum_j|c_j|h_j^0\leq C_{k,W}h$.
Using $\sum_j c_jh_j^0=h$, $|H_\Sigma|\leq\sqrt m\,|A|$ and
the bounds of Step~1 we obtain
\begin{align*}
    \sum_j c_j A:(D_\xi V_j-h_j^0\nabla_\Sigma^e V_j)
    \leq -(1-CY)h|A|^2+C|A|Y^2 .
\end{align*}
Omitting the factor $\phi\zeta^2$, the term from the derivative
of $h_j^0$ at fixed $\mu$ is bounded in absolute value by
$C\widehat J|A|Y^2$ since $|V_j|+|U_j|\leq CY$.
The terms in which a height derivative acts on the kernel have sum
\begin{align*}
    \widehat J_h\left[
     (\sum c_jV_j)\cdot A(\sum c_jh_j^0U_j)
     -(\sum c_j h_j^0 V_j)\cdot A(\sum c_jU_j)\right].
\end{align*}
Indeed, $|V_j|\leq CY$, $\sum_j|c_j|h_j^0\leq Ch$ and
$h|\widehat J_h|\leq(1+\gamma)\widehat J$, so its absolute value is
at most $C_\gamma\widehat J |A|Y^2$. The sum of the contributions from the two
derivatives of $c_j$ is bounded by
\begin{align*}
    C\widehat J\sum_j |A||V_j|
         (|D_\xi c_j|+h_j^0|\nabla_\Sigma^e c_j|)
          \leq C\widehat J |A|Y^2 .
\end{align*}
Combining these estimates with the estimate for the leading term,
we obtain the following pointwise upper bound.
\begin{align*}
    -(1-C_{\rm ang}Y)h\widehat J|A|^2+C_{\rm ang}\widehat J|A|Y^2 .
\end{align*}
Here $C_{\rm ang}\geq1$ may be taken to be the larger constant for the two
orders at the fixed cap, independently of any further decrease of
$\theta_{\rm rel}$. Let's define $y_*=(4/3+16/9)\theta_{\rm rel}$,
so $Y\leq y_*$. Since $h=\mu g$ and
$\widehat J\leq\mu_0^{-1}\mathcal W_g B_0$, by Young's inequality, we have
\begin{align*}
    C_{\rm ang}\widehat J|A|Y^2
    \leq \tfrac18 h\widehat J|A|^2+
         2C_{\rm ang}^2\mu_0^{-2}y_*^2\mathcal W_g B_0Y^2/g .
\end{align*}
We choose $y_*$ so that $C_{\rm ang}y_*\leq1/8$ and
$2C_{\rm ang}^2\mu_0^{-2}y_*^2\leq\eta/4$. After multiplying by $\phi\zeta^2$ and
integrating, we have the upper bound $-3\mathcal C/4+\eta\mathcal Y/4$.

Keeping the $t_j$ fixed, we estimate the remaining coefficient as follows.
\begin{align*}
    \big|(\operatorname{div}_\Sigma^e(h_j^0\widehat J A))_{\mathbf t}\big|
    \leq Ct\mathcal W_g(\chi^2|\nabla A|+\chi |A|^2+\chi^2|A|/\rho).
\end{align*}
More explicitly, with $\mathbf t=(t_2,\dots,t_k)$ held fixed,
$h_j^0=\mu t_j$ and $h=\mu K(\mathbf t)$, so
\begin{align*}
    (\nabla_\Sigma^e[h_j^0\widehat J])_{\mathbf t}
    =h_j^0\big[
     (-m\widehat J+h\widehat J_h)\nabla_\Sigma^e\log\mu
     +\mu^{-m-1}J_r\nabla_\Sigma^e r
     +\widehat J_\tau\nabla_\Sigma\tau
    \big].
\end{align*}
To obtain the divergence estimate, we use $|\operatorname{div}_\Sigma A|\leq\sqrt
m\,|\nabla_\Sigma A|$. For the derivatives of the kernel, we have
$|J_r|\leq Cr\chi\mathcal W_g$,
$|J_\tau|\leq C\chi^2\mathcal W_g$ and
$|\nabla_\Sigma^e\log\mu|+|\nabla_\Sigma^e r|\leq C|A|$ almost everywhere.
On each shell the following quantities are defined by $a_1=|A|$ and
$J_s=|\nabla_\Sigma A|+a_1^2+a_1/s$ on $s\leq\rho<2s$.
For convenience, the function $Z_Y=(\phi\mathcal W_g/g)^{1/2}\chi\zeta Y$ is chosen so that
$\int Z_Y^2=\mathcal Y$. In the integral over the directions, we use
$|D_\xi\zeta|\leq tD_*\zeta$. In the integral over the first sheet, we use
$|\nabla_\Sigma^e\zeta|\leq D_*\zeta$ and $h_j^0\leq t$.
Using the divergence bound above and $|\nabla_\Sigma\phi|\leq C\phi/\rho$,
we can bound the sum of the terms involving derivatives of these
coefficients, of $\phi$ or of $\zeta$ by
\begin{align*}
    C\int Z_Y(\phi\mathcal W_g g)^{1/2}
                   [t a_1 D_*\zeta+tJ_s].
\end{align*}
Note that the factor $\chi$ in $Z_Y$ occurs also in the term
containing $J_r$, since $B_0'=2\chi\chi'$.
Where $D_*\zeta\ne0$ in this cap, we have $ta_1\leq C$ almost everywhere
by \eqref{eqn:5-12}.
Since $g\asymp t$, Young's inequality bounds the last display by
\begin{align*}
    \frac{\eta}{4}\mathcal Y+C_\eta\sum_s\int_{A_s^{\rm cap}}\phi\mathcal W_g
          [t(D_*\zeta)^2+t^3J_s^2]
    \leq \frac{\eta}{4}\mathcal Y+C_\eta E .
\end{align*}
Here each shell integral is restricted to the tested charts.
The first integral is included in \eqref{eqn:5-22}. For the second one,
we use the estimate for $J_s^2$ in \textbf{Lemma~\ref{lem:5-4}}.
For finite $B$, by \textbf{Lemma~\ref{lem:5-2}}, the support over the closed cap lies strictly
inside the open charts of consecutive roots.
For the integration
on the first sheet at fixed $e$, we extend the coefficient $h_j^0\widehat J$
by zero for $r\geq r_0$. This extension is locally Lipschitz, since the
integral defining $J$ has length $r_0-r$ and its integrand is locally
bounded with bounded first derivatives almost everywhere on the charts.
Equivalently, we may replace the lower limit by $\min(r,r_0)$.
The terms using $B_0$ also extend by zero since
$B_0(\mu_0)=B_0'(\mu_0)=0$. Thus neither integration introduces a
boundary term, even when $\zeta$ is positive at $r=r_0$.
\proofstep{3} We next estimate the error arising from the use of the
averaged heights. With $M_0$ as above, we write $\delta F=F_G-F_g,\ \delta F_\tau=(F_\tau)_G-(F_\tau)_g$. The corresponding vector
for the actual heights is defined by $Z=\sum_{j=2}^kc_j[\mathbf B(\nabla_xr_j)-\mathbf B(\nabla_xr_1)]$. By Taylor's formula at the first
physical slope, we have
\begin{align*}
    \mathcal W_G\mathcal J-\mathcal W_g Z=-M_0\nabla_x\delta F+
    M_0\delta F_\tau\nabla_x\tau+O(\mathcal W_g[\Delta Y+\Delta^2]).
\end{align*}
To see how the remainder depends on the slopes, let's define $p_i^0=\nabla_xr_i$,
$\widehat p_i=\nabla_xh_i$ and $p_*=p_1^0$. By \textbf{Lemma~\ref{lem:5-3}},
$|\widehat p_i-p_i^0|\leq C_k\Delta$ and $|G-g|\leq C_k\Delta$.
The projection estimate for $U_j$ implies $|p_i^0-p_*|\leq\mu_0^{-2}Y$.
For $v$ in the fixed ball of slopes, let's define
$T(v)=\mathbf B(v)-\mathbf B(p_*)-M_0(v-p_*)$.
Since $M_0=D\mathbf B(p_*)$, we have $|DT(v)|\leq C|v-p_*|$. Thus
\begin{align*}
    |T(p_i^0)|\leq C Y^2,\qquad
    |T(\widehat p_i)-T(p_i^0)|
    \leq |\widehat p_i-p_i^0|\int_0^1
    C|p_i^0+v(\widehat p_i-p_i^0)-p_*|\,dv
    \leq C\Delta(Y+\Delta).
\end{align*}
This also bounds the change of the first endpoint, for which $T(p_1^0)=0$.
The physical and averaged relative height vectors have components
$t_j=r_j-r_1$ and $\widehat t_j=h_j-h_1$, so their difference has norm
at most $C_k\Delta$. On the line segment joining these vectors,
the gaps are positive and the span is comparable to $g$ by
\eqref{eq:height-transfer}. Applying \eqref{eqn:5-17} after the fixed linear change
of variables from relative heights to gaps, we have $|K_j(\widehat{\mathbf t})-K_j(\mathbf t)|
\leq C_k\Delta/g$. Also
$|\mathcal W_G-\mathcal W_g|\leq C\mathcal W_g\Delta/g$ by
the logarithmic derivative bound. The coefficient and weight changes
multiply $O(Y^2)$ physical remainders, and the remaining changes
are $O(\Delta(Y+\Delta))$. Since $Y\leq C$ and $g\geq1$, their
combined size is $O(\mathcal W_g[\Delta Y+\Delta^2])$. The linear
terms are $M_0(\mathcal W_G\nabla_xG-\mathcal W_g\nabla_xg)$,
as in the displayed formula since $F_s=-\mathcal W$.
For fixed $\tau$, $F_\tau=(b/\tau)s\mathcal W$ is continuous across
$s=X$ and
\begin{align*}
    (F_\tau)_s=0\quad(s<X),\qquad
    (F_\tau)_s=-(b\gamma/\tau)\mathcal W\quad(s>X).
\end{align*}
On the interval between $g$ and $G$, $\mathcal W(\tau,s)\asymp \mathcal W_g$.
By integrating these derivatives and $F_s=-\mathcal W$, with the interval split at $X$
when necessary, we have $|\delta F|\leq C \mathcal W_g\Delta$ and
$|\delta F_\tau|\leq C(b\gamma/\tau)\mathcal W_g\Delta$. To differentiate the
coefficients in $x$, let's define $s=r_1(x)$ and $p=\nabla_xs$. Let $e_i$ be an
orthonormal basis of $e^\perp$. The lifts of these vectors to the graph
are $E_i=e_i+(\partial_i s)e$. On each cap, we orient $\nu$ towards $e$ so that
$\mu=\nu\cdot e=(1+|p|^2)^{-1/2}\geq\mu_0$ and $|E_i|\leq C$.
With $A=D_\Sigma\nu$ and $e^\top=e-\mu\nu$, by differentiating
$\langle\nu,E_j\rangle=0$, we have
\begin{align*}
    \mu\,\partial_{ij}s&=-\langle AE_i,E_j\rangle, \\
      \nabla^\Sigma_{E_i}E_j&=(\partial_{ij}s)e^\top, \\
      \partial_i M_0&=D^2\mathbf B(p)[\partial_i p].
\end{align*}
Thus $|D_x M_0|\leq C|A|$. Since
$\nabla^\Sigma_{E_i}e^\top=-\mu AE_i$, we also have
\begin{align*}
    \partial_j\mu&=\langle AE_j,e^\top\rangle, \\
      \partial_{ij}\mu&=
    \langle(\nabla^\Sigma_{E_i}A)E_j+A(\nabla^\Sigma_{E_i}E_j),e^\top\rangle
    -\mu\langle AE_i,AE_j\rangle .
\end{align*}
For the fixed smooth cutoff on the cap, we have $|(\chi^2)'|\leq C\chi$ and
$|(\chi^2)''|\leq C$. Hence $B_0=(\chi^2)(\mu)$ satisfies
\begin{align*}
    |D_xB_0|\leq C\chi |A|,\qquad
    |D_x^2B_0|\leq C(|\nabla^\Sigma A|+|A|^2).
\end{align*}
For the term containing $\nabla_x\delta F$, by integration by parts we have
\begin{align*}
    -\int\phi\zeta^2 M_0\nabla_x\delta F\cdot\nabla_xB_0
    =\int\delta F\,\operatorname{div}_x(\phi\zeta^2 M_0\nabla_xB_0).
\end{align*}
There is no boundary term, since $\nabla_xB_0=0$ where $\mu=\mu_0$
and $\zeta$ has compact support in the charts over the closed cap.
By $|D_x\phi|\leq C\phi/\rho$, we have
\begin{align*}
    |\operatorname{div}_x(\phi\zeta^2M_0\nabla_xB_0)|
    \leq C\phi(\zeta^2 J_s+\zeta\chi |A|\,|\nabla_x\zeta|).
\end{align*}
At fixed $e$, the horizontal coordinate is the orthogonal projection
of the first sheet onto $e^\perp$. Its differential $\Pi$ has least
singular value $\mu\geq3/4$, so
\begin{align*}
    |\nabla_x\zeta|\leq\mu^{-1}|\Pi^*\nabla_x\zeta|
   =\mu^{-1}|\nabla_\Sigma^e\zeta|\leq(4/3)D_*\zeta.
\end{align*}

For the term involving the derivative of the cutoff, by Young's inequality,
we have
\begin{align*}
    \int\phi \mathcal W_g\Delta\zeta\chi|A|\,|\nabla_x\zeta|
    \leq C\int\phi \mathcal W_g\big[t(D_*\zeta)^2+\Delta^2|A|^2/t\big]\leq CE
\end{align*}
by the shell estimates and $t\geq1$ on this support.
To estimate the remaining terms in the comparison, let's define $a_1=|A|$. Since
$|\nabla_x\tau|\leq C/\rho$, $|\nabla_x B_0|\leq C\chi a_1$
and $a_1/\rho\leq J_s$ on the shell, we have
\begin{align*}
    \phi\zeta^2|\delta F_\tau M_0\nabla_x\tau\cdot\nabla_xB_0|
    &\leq C\phi \mathcal W_g\Delta J_s,\\
    \phi\zeta^2 \mathcal W_g\Delta^2|\nabla_xB_0|
    &\leq C\phi \mathcal W_g a_1\Delta^2 .
\end{align*}
Both terms are included in $\mathcal E_s(g)$. For the remaining term
in the Taylor expansion we use Young's inequality with the full height
error $\Delta$. Since $g\asymp t$, we have
\begin{align*}
    C\int\phi\zeta^2\mathcal W_g\chi a_1\Delta Y
    \leq\tfrac\eta4\mathcal Y+
         C_\eta\int\phi\mathcal W_g g a_1^2\Delta^2
    \leq\tfrac\eta4\mathcal Y+C_\eta E .
\end{align*}
Consequently $X_1\leq-3\mathcal C/4+3\eta\mathcal Y/4+C_\eta E$.

\proofstep{4} We finally consider the term containing the radial derivative.
In $X_2$ we first replace $P_G$ by $P_g$. The error due to this replacement is
bounded by $C\int\phi \mathcal W_g\Delta |A|/\rho\leq CE$. For fixed $y$ and $0<r<r_0$, write $\xi=r\omega$,
$\omega\in\mathbb S^{m-1}\subset T_y\Sigma$. Then
$\nabla_\Sigma^e\tau=(y-x_j)^T/\rho^2$ is independent of $\omega$. The angular factor is the restriction of the following linear
function to the unit sphere.
\begin{align*}
    Y_1(\omega)=\mu r(\mu^2B_0)'\nabla_\Sigma^e\tau\cdot A\omega .
\end{align*}
Thus $X_2$ with $P_g$ in place of $P_G$ is
$-\int\phi P_g\zeta^2Y_1\,dS\,d\gamma_e$. We write
$Y_1(\omega)=v\cdot\omega$ for fixed $y,r$. The extension
$z\mapsto v\cdot z$ is harmonic in $\R^m$. At $z=s\omega$,
by the polar-coordinate formula, we have
\begin{align*}
    0=\Delta_{\R^m}(sY_1)
      =s^{-1}\big[(m-1)Y_1+\Delta_{\mathbb S^{m-1}}Y_1\big].
\end{align*}
For each fixed $y,r$, the first $k-1$ crossings following $y$,
when they exist, determine the block uniquely. By the compact
containment in \textbf{Lemma~\ref{lem:5-2}}(1), $P_g\zeta^2$ extends
by zero to a Lipschitz function on the sphere. Since
$|\nabla_\omega Y_1|\leq |v|\leq C\chi|A|/\rho$, by integration by
parts we have
\begin{align*}
    \int_{\mathbb S^{m-1}}Y_1 P_g\zeta^2
    =\frac1{m-1}\int_{\mathbb S^{m-1}}\nabla_\omega Y_1\cdot
      \bigl(\zeta^2\nabla_\omega P_g+2P_g\zeta\nabla_\omega\zeta\bigr).
\end{align*}
For a unit vector $v\perp\omega$, by the formula for $D_\xi t_j$, we have
$D_{\omega,v}t_j=rt_j U_j\cdot v$, since $\xi\cdot v=0$.
Hence $|D_\omega g|\leq C_{k,W}tY$. For fixed $y,r$, both
$\tau$ and $X(\tau)$ are independent of $\omega$. On each open
branch of $P=dF-F_\tau$ we have $|P_s|\leq C\mathcal W$ and
$|P|\leq CF$. The values of $P$ agree at $s=X(\tau)$, so $P_g$
is locally Lipschitz on the charts. On the contact set
$\{g=X(\tau)\}$, both $g$ and $P_g$ are constant. Their weak
angular gradients vanish almost everywhere on that set, by the
level-set property of Lipschitz functions. Thus on both branches
and on the contact set we have, almost everywhere,
\begin{align*}
    |\nabla_\omega P_g|\leq C\mathcal W_g|\nabla_\omega g|
                     \leq C_{k,W}\mathcal W_g tY.
\end{align*}
The term with $\nabla_\omega P_g$ therefore has absolute value at most
\begin{align*}
    C\int\phi\mathcal W_g\zeta^2\chi |A|tY/\rho
    \leq\tfrac\eta4\mathcal Y+
            C_\eta\int\phi\mathcal W_g g t^2|A|^2/\rho^2 .
\end{align*}
The last integral is bounded by $CE$ in view of the shell estimate for
$\phi t^3\mathcal W_g a_1^2/s^2$, since $g\asymp t$ and $\rho\geq s$ on $A_s$.
For the derivative of the cutoff, we use
$|D_\omega\zeta|\leq r tD_*\zeta$ and $t|A|\leq C$ on the support of this
derivative. Hence its contribution is at most
\begin{align*}
    C\int \phi(F_g/\rho) t|A|D_*\zeta
    \leq C\int\phi\rho^{-1}F_gD_*\zeta\leq CE
\end{align*}
by \eqref{eqn:5-22}. Hence we have $|X_2|\leq\eta\mathcal Y/4+C_\eta
E$. Combining the estimates for $X_1$ and $X_2$, we
obtain \eqref{eqn:5-25} since $\mathcal C\geq0$.
\end{proof}

\begin{lemma}\label{lem:5-7}
Under the hypotheses of \textbf{Lemma~\ref{lem:5-6}}, fix the first cap with
$0<r_0\leq\min\{1/100,(m+3)^{-1/2}\}$, where $m\geq10$.
Let $D_\chi,V$ be the integrals defined at the beginning of
\textbf{Subsection~\ref{subsec:5-6}}, and let $E$ be the sum of the nonnegative
terms defined before \textbf{Lemma~\ref{lem:5-4}}. If the relative angle is
sufficiently small and $R$ sufficiently large for this angle, then the last two error
terms satisfy
\begin{align*}
    D_\chi\leq C(\inf g)^{-1}\mathcal C+CE,\qquad
    \mathcal Y\leq C_kV+C_k E .
\end{align*}
\end{lemma}
\begin{proof}
\proofstep{1} We estimate $D_\chi$ by integrating by parts in
the slope disk at a fixed first crossing $y$. Since
$D_\xi\mu=-\mu^3\xi$ and $\nabla_\Sigma^e\mu=\mu A_1\xi$, we have
\begin{align*}
    |\nabla_\Sigma^e\chi|\leq\mu_0^{-2}|A_1|\,|D_\xi\chi| .
\end{align*}
Recall that $\chi=e^{1-1/x}$ for $x=(\mu-\mu_0)/(1-\mu_0)>0$.
On the open disk we have
\begin{align*}
    \frac{\Delta_\xi\chi}{\chi}
        =\frac{1-2x}{x^4}|D_\xi x|^2+\frac{\Delta_\xi x}{x^2}.
\end{align*}
At $|\xi|=r_0$, $|D_\xi x|=\mu_0^3r_0/(1-\mu_0)>0$, and
$\Delta_\xi x$ is bounded on the closed disk. Hence the right-hand
side tends to $+\infty$ at the boundary and
$-\Delta_\xi\chi\leq C\chi$ throughout the disk.

Since $h=\mu g$, by \textbf{Lemma~\ref{lem:5-6}} we have
\begin{align*}
    |D_\xi\log g|&\leq\mu^2r+
        h^{-1}\sum_j|c_j|h_j^0|U_j|\leq r_0+C_kY,\\
    |D_\xi\mathcal W_g|&\leq(1+\gamma)\mathcal W_g|D_\xi\log g|
         \leq C\mathcal W_g\qquad\text{a.e.}
\end{align*}
Here $\tau$ is fixed, and on $\{g=X(\tau)\}$ both angular derivatives
vanish almost everywhere. At each direction the first $k-1$ crossings
after $y$ determine the block uniquely. By compact containment in
\textbf{Lemma~\ref{lem:5-2}}(1), $\zeta^2\mathcal W_g$ extends by
zero off the charts to a Lipschitz function on the closed disk for
each finite $B$. Since $\chi=0$ on the boundary, by integration by
parts in $d\xi$ we have
\begin{align*}
    I_y&:=\int_{|\xi|<r_0}\zeta^2\mathcal W_g|D_\xi\chi|^2\,d\xi\\
    &=-\int\zeta^2\mathcal W_g\chi\Delta_\xi\chi\,d\xi
       -\int\chi D_\xi\chi\cdot D_\xi(\zeta^2\mathcal W_g)\,d\xi\\
    &\leq\tfrac12 I_y+
        C\int\mathcal W_g\chi^2(\zeta^2+|D_\xi\zeta|^2)\,d\xi .
\end{align*}
In the last inequality we used
$|D_\xi(\zeta^2\mathcal W_g)|\leq C\mathcal W_g\zeta(\zeta+|D_\xi\zeta|)$
and Young's inequality. Multiplying by $\phi|A_1|^2$, integrating in
$y$ and using $d\gamma_e=C_m\mu^{m+1}d\xi$, we obtain
\begin{align*}
    D_\chi&\leq C\int\phi |A_1|^2 \mathcal W_g B_0
                (\zeta^2+|D_\xi\zeta|^2)\,dS\,d\gamma_e\\
           &\leq\frac{C}{\inf g}\mathcal C+
              C\int\phi t\mathcal W_g(D_*\zeta)^2\,dS\,d\gamma_e
            \leq\frac{C}{\inf g}\mathcal C+CE .
\end{align*}
Indeed, by the lower bound for $\widehat J$ above and $h\geq\mu_0g$,
we have $\mathcal W_g B_0\leq C\widehat J$. On the support of
$D_\xi\zeta$ we have $|D_\xi\zeta|\leq tD_*\zeta$,
$t|A_1|\leq C$ and $t\geq1$ by \textbf{Lemma~\ref{lem:5-2}} for
large $R$. We then use \eqref{eqn:5-22}.

\proofstep{2} It remains to prove the second inequality. To this end we
compare the two slopes at each endpoint. By \textbf{Lemma~\ref{lem:5-3}}, the actual slope $p_i^0=\nabla_xr_i$
and the averaged slope $p_i=\nabla_xh_i$ satisfy $|p_i-p_i^0|\leq C_h\Delta$. Since $p_j-p_1=\sum_{i=1}^{j-1}q_i$, we have
\begin{align*}
    |U_j|\leq|p_j^0-p_1^0|\leq\sum_{i=1}^{j-1}|q_i|+2C_h\Delta,
    \qquad Y^2\leq2(k-1)\sum_i|q_i|^2+8C_h^2\Delta^2 .
\end{align*}
Here $C_h$ is the height constant on the fixed column cone.
Let's define $c_\omega=\min_{p=\pm1,i}\omega_i(p)>0$.
By \eqref{eq:height-transfer}, $S\leq3t/2$ and $g\geq c_\omega t$.
By Step~1 of the proof of \textbf{Lemma~\ref{lem:5-4}}, we also
have $\mathcal W_g\leq2\mathcal W_G$ for large $R$.
Since $dx=\mu\,dS$, $\mu\geq\mu_0$ and $\mathcal W_g\leq1/g$, we have
\begin{align*}
    \mathcal Y\leq\frac{8(k-1)}{\mu_0c_\omega}V+
          8C_h^2\int\phi \Delta^2/g^2\leq C_Y(V+E).
\end{align*}
If we further decrease the relative angle, then the charts on which we test
the equation still lie in the same cone. Hence $C_Y$ is independent of the
relative angle and of the parameter $\eta$ in Young's inequality in \textbf{Lemma~\ref{lem:5-6}}.
This completes the proof.
\end{proof}

\subsection{Proof of the multiplicity estimates}

\begin{proof}[Proof of \textbf{Theorem~\ref{thm:1-1}} and \textbf{Theorem~\ref{thm:1-2}(ii)}]
In the planar case, since $|u|\leq1$ and $[-1,1]$ is compact,
the sequence $u(-R_j\nu_P)$ has at least one convergent subsequence.
Let $-p$ be any of its subsequential limits. By
\textbf{Lemma~\ref{lem:wells}}, we have $p=\pm1$. We pass to the
corresponding subsequence. At a nonzero regular
point $z_0$ of a general blowdown, let $k=N(V,z_0)$ and take the sign $p$
in \eqref{eqn:5-8}. In both cases \textbf{Lemma~\ref{lem:5-1}}
provides observation balls $B_{R_j}(x_j)$ and slab widths
$w_j=o(R_j)$ for this choice of $p$. We claim that $d\geq4\Lambda_k(p)$.

Suppose to the contrary that $d<4\Lambda_k(p)$. We estimate the
integral $U=U_{j,B}$ in \textbf{Lemma~\ref{lem:5-5}} in two ways,
where $R=R_j$ and $B>2R_j$.

\proofstep{1} We first show that $U_{j,B}\leq C E_{j,B}$, with $C$
independent of $j$ and $B$. Fix the first cap and the parameters of the
height and radial weight as in \textbf{Lemma~\ref{lem:5-5}}.
By \textbf{Lemma~\ref{lem:5-7}}, we have
\begin{align*}
    D_\chi\leq C_A(\inf g)^{-1}\mathcal C+C_A E,\qquad
    \mathcal Y\leq C_Y(V+E).
\end{align*}
Here $C_Y$ is independent of the relative angle, and by
\textbf{Lemma~\ref{lem:5-5}} we may decrease this angle without
changing $c_1,c_2$. Choose $\eta>0$ so that $\eta C_Y\leq c_2/4$.
We now choose the relative angle small enough for
\textbf{Lemmas~\ref{lem:5-6} and~\ref{lem:5-7}} and fix the three
thresholds $\beta_0,\beta_1,\beta_2$ as in \textbf{Subsection~\ref{subsec:5-2}}.
In particular, $C_A$ and $c_\Gamma>0$ are independent of $j$ and $B$.
Let $C_D$ denote the coefficient of $D_\chi$ in \eqref{eqn:5-24}.
Combining \eqref{eqn:5-24} and \eqref{eqn:5-25} with the two estimates
above, for all large $j$ we have
\begin{align*}
    c_1U+c_2V
    &\leq-\tfrac14\mathcal C+\eta\mathcal Y+C_D D_\chi+C E\\
    &\leq-\left(\tfrac14-\frac{C_D C_A}{\inf g}\right)\mathcal C
        +\tfrac14c_2V+C'E .
\end{align*}
Since $B_0'\geq0$, by the definition of $J$ we have $J\geq0$
and hence $\mathcal C\geq0$. By \eqref{eqn:5-10},
$g\geq c_\omega\sum_i d_i\longrightarrow\infty$ uniformly on the
tested supports. Thus for all sufficiently large $j$ and every
$B>2R_j$ we have
\begin{align*}
    c_1U_{j,B}+\tfrac34 c_2 V+\tfrac18\mathcal C\leq C'E_{j,B}.
\end{align*}
By \eqref{eqn:4-2} the supports remain in the region of stability
for every such $B$. Since $U,V\geq0$, by \eqref{eqn:5-21} we obtain
\begin{align*}
    \lim_{j\longrightarrow\infty}\limsup_{B\longrightarrow\infty}U_{j,B}=0 .
\end{align*}

\proofstep{2} We now restrict the integral to the crossings counted
in \textbf{Lemma~\ref{lem:5-1}}. By \eqref{eqn:5-9} and \eqref{eqn:5-11},
for all large $j$ we have
\begin{align*}
    \mathfrak a(\mathcal G_{j,p})\geq\tfrac12 c_\Gamma R_j^m,\qquad
    \zeta_B=1\quad\textnormal{on }\mathcal G_{j,p}.
\end{align*}
Since $\mu>\beta_0>\mu_{\rm in}$ on this family, by the definition
of $\chi$ in \textbf{Subsection~\ref{subsec:5-4}} we have
$\chi(\mu)\geq e^{-1}=:c_\chi$.
All the averaged gaps are defined on this set. Summing the inequalities
$h_{i+1}-h_i\leq3 d_i/2$ in \textbf{Lemma~\ref{lem:5-3}},
\eqref{eq:height-transfer}, we have $S\leq3t/2$. Since
$t\leq2w_j/\beta_2$, by the height bound in \eqref{eqn:5-17}, we have
\begin{align*}
    0<G\leq (1+\max_i\omega_i)S\leq C_G(1+w_j),\qquad
    C_G=\max\{1,3(1+\max_{p'=\pm1,\,i}\omega_i(p'))/\beta_2\}.
\end{align*}
Since $(1+w_j)/L\longrightarrow0$ and $X\geq L$, for all large $j$
we have $G<X$ on $\mathcal G_{j,p}$. Consequently,
\begin{align*}
    F(\tau,G)=\log(X/G)+1/\gamma
    \geq\log\frac{L}{C_G(1+w_j)}=:\ell_j\longrightarrow\infty .
\end{align*}
On every chart $F>0$ and $F_\tau=(b/\tau)G\mathcal W_G\geq0$.
Since $\nabla_\Sigma^e\rho=(y-x_j)^T/\rho$, we have
\begin{align*}
    T=1-\frac{|(y-x_j)^T|^2}{\rho^2}
      =\frac{R_j^2+|(y-x_j)\cdot\nu|^2}{\rho^2}
      \geq \frac{R_j^2}{\rho^2}.
\end{align*}
On $\mathcal G_{j,p}$ we also have
$|y-x_j|\leq R_j$, so $T\geq1/2$ and
$\phi/\rho^2=\rho^{-m}\geq2^{-m/2}R_j^{-m}$. Hence for every $B>2R_j$,
\begin{align*}
    U_{j,B}
       &\geq\int_{\mathcal G_{j,p}}\rho^{-m}\chi^2 F(\tau,G)T\,d\mathfrak a\\
       &\geq 2^{-m/2-1}c_\chi^2 R_j^{-m}\ell_j\,
                \mathfrak a(\mathcal G_{j,p})
        \geq 2^{-m/2-2}c_\chi^2 c_\Gamma\ell_j .
\end{align*}
This contradicts Step~1. Thus $d\geq4\Lambda_k(p)$.

For the prescribed plane this proves \eqref{eqn:1-3}. The second
assertion of \textbf{Theorem~\ref{thm:1-1}} follows from
\textbf{Lemma~\ref{lem:2-1}}, since $d=n-3$. At a regular point
of multiplicity $N$, we have $n-3\geq4\Lambda_N(p)\geq4\Lambda_{N,W}$.
Since $n$ is an integer, this proves \eqref{eqn:1-4}.
\end{proof}

\section{The radial Toda system}\label{sec:6}

We first construct the heights of the layers. Fix the order $p_i=(-1)^{i-1}p$
of the wells and recall the rates $\lambda_i$ in \textbf{Section~\ref{sec:1}}.
For the normalization $g(0)=0$, the interaction coefficients are defined by
$K_i=2\lambda_i^2(A_{p_i}^{(0)})^2/\sigma>0$, as in
\cite[(4.34) and (4.46)]{Liu}. We look for radial functions
$f_1<\cdots<f_k$ on $\R^m$ satisfying the Toda system
\begin{align}\label{eqn:6-1}
 \Delta f_j=I_{j-1}-I_j,\qquad
 I_i=K_i e^{-\lambda_i(f_{i+1}-f_i)},\qquad I_0=I_k=0 .
\end{align}
In fact, all the $I_i$ will be constant multiples of the same function.

\begin{lemma}\label{lem:6-1}
If $d=m-2\geq8$, then the equation $\Delta\phi=e^{-\phi}$ on $\R^m$ has a
smooth radial solution with $\phi(0)=\phi'(0)=0$ and
\begin{align}\label{eqn:6-3}
 0<r^2e^{-\phi(r)}\leq2d\quad(r>0),\qquad
 \lim_{r\longrightarrow\infty}r^2e^{-\phi(r)}=2d .
\end{align}
Moreover, $0\leq\phi'(r)\leq\min(r/m,2/r)$ for $r>0$, and
$|\phi''(r)|+\phi'(r)/r\leq C/(1+r^2)$.
\end{lemma}
\begin{proof}
We use the regular radial orbit of the Gelfand equation in
\cite[(34)--(35), Lemma~13 and the paragraph following it]{BGP}.
With $s=\log r$, the variables of that paper satisfy
\begin{align*}
    v'=w-dv,\qquad w'=(2+v)w,\qquad
    w<0,\qquad \lim_{s\to\infty}(v,w)=(-2,-2d).
\end{align*}
Since $m=d+2\geq10$, by the invariant region in
\cite[proof of Proposition~19, (44)]{BGP} we have
\begin{align*}
    -2\leq v\leq0,\qquad
    w\geq -2d+(v+2)\frac{d+\sqrt{d(d-8)}}2\geq-2d.
\end{align*}
To check the normalization, let's define
$U(r)=\log(-w(\log r))-2\log r$. Near zero this is the regular
solution $u$ of $-\Delta u=\lambda e^u$ plus $\log\lambda$,
since $w(\log r)=-\lambda r^2 e^{u(r)}$ in \cite[(34)]{BGP}.
Thus $U$ is smooth at zero, and for every $r>0$ we have
\begin{align*}
    rU'(r)=v(\log r),\qquad r^2\Delta U=v'+dv=w=-r^2e^U.
\end{align*}
For $a=e^{-U(0)/2}$, the function $\phi(r)=-U(ar)-2\log a$
satisfies the equation and the initial conditions. Since
$r^2e^{-\phi(r)}=-w(\log(ar))$, we obtain \eqref{eqn:6-3}.
Moreover, $0\leq r\phi'(r)=-v(\log(ar))\leq2$. Hence $\phi\geq0$ and
\begin{align*}
    \phi'(r)=r^{1-m}\int_0^r s^{m-1}e^{-\phi(s)}\,ds\leq r/m,\qquad
    \phi''=e^{-\phi}-(m-1)\phi'/r.
\end{align*}
By \eqref{eqn:6-3} and $e^{-\phi}\leq1$ we obtain the remaining estimate.
\end{proof}

\begin{proposition}[The heights of the layers]\label{prop:6-1}
Let $d\geq8$. For $\phi$ in \textbf{Lemma~\ref{lem:6-1}}, let's define
\begin{align*}
    \phi_\epsilon(y)&=\phi(\epsilon|y|)-2\log\epsilon,\qquad
    f_j=b_j\phi_\epsilon+c_j,\qquad b_j=h_{j-1}-h_j,\\
    c_1&=0,\qquad c_{i+1}-c_i=\lambda_i^{-1}\log(K_i/h_i).
\end{align*}
For all sufficiently small $\epsilon>0$, we have $f_1<\cdots<f_k$, and the $f_j$ solve \eqref{eqn:6-1} with $I_i=h_i e^{-\phi_\epsilon}$.
Moreover, $\inf_y(f_{i+1}-f_i)\to\infty$ as $\epsilon\downarrow0$.
For fixed $\epsilon>0$, as $|y|\to\infty$ we have
$f_j=O(\log|y|)$ and $f_{i+1}-f_i=(2/\lambda_i)\log|y|+O(1)$.
\end{proposition}
\begin{proof}
By \textbf{Section~\ref{sec:2}}, $h_i>0$ and $b_{i+1}-b_i=1/\lambda_i$.
Since $\Delta\phi_\epsilon=e^{-\phi_\epsilon}$, we have
\begin{align*}
    \lambda_i(f_{i+1}-f_i)=\phi_\epsilon+\log(K_i/h_i),\quad
    I_i=h_i e^{-\phi_\epsilon},\quad
    \Delta f_j=(h_{j-1}-h_j)e^{-\phi_\epsilon}.
\end{align*}
Since $\phi$ is increasing and $\phi(0)=0$, we have
\begin{align*}
    \min_y(f_{i+1}-f_i)
    =\lambda_i^{-1}\log\frac{K_i}{h_i\epsilon^2}\longrightarrow\infty.
\end{align*}
The last assertion follows from $\phi(r)=2\log r-\log(2d)+o(1)$
by \eqref{eqn:6-3}.
\end{proof}

\section{Entire solutions with a prescribed order of the wells}\label{sec:7}

In this section we construct the solution in \textbf{Theorem~\ref{thm:1-2}(i)}.
Fix $k\geq2$ and the well $p$ in the first gap. We assume throughout that
$d\geq4\Lambda_k(p)$. By \eqref{eqn:2-1}, $D_w b=2b$ and $b\neq0$, so $d\geq8$.
We take the heights in \textbf{Proposition~\ref{prop:6-1}}. For
$s_j=(-1)^{j-1}p$, the profile of the $j$th layer is defined by
$g_j(t)=g(s_jt)$, where $g(0)=0$ and $g'=\sqrt{2W(g)}$.
Since $s_i=p_i=-s_{i+1}$, we have
\begin{align*}
    g_i(x)=g_{i+1}(-x)=g(p_i x),\qquad
    \int_{\R}(g_j')^2=\int_{-1}^1\sqrt{2W(v)}\,dv=\sigma.
\end{align*}

In the following we write $y\in\R^m$ and $t\in\R$. We will translate each layer
separately. For constant translations $|\tau_j|\leq1$, let's define
\begin{align*}
    \begin{gathered}
    q_j=f_j+\tau_j,\quad D_i=q_{i+1}-q_i,\quad P_i=e^{-\lambda_iD_i},
    \\ V=e^{-\phi_\epsilon},\quad
    \mu=\frac{\epsilon}{\sqrt{1+\epsilon^2|y|^2}},\quad
    P=\mu^2,\quad M=1+|\log\mu|.
    \end{gathered}
\end{align*}
We shall always assume $0<\epsilon\leq\epsilon_0(k,W,m)$, where $\epsilon_0$ will be decreased if necessary. Unless otherwise
stated, constants depend only on $k,W,m$ and are independent of $y$ and $\epsilon$. Note that $q_j$ now
denotes a height. By the expression for the heights and \eqref{eqn:6-3}, we have
\begin{align*}
    P_i=\frac{h_i}{K_i}V e^{-\lambda_i(\tau_{i+1}-\tau_i)}
    \asymp V\asymp P,\qquad D_i\leq CM .
\end{align*}
Indeed, for $r=\epsilon|y|$ the ratio $V/P=(1+r^2)e^{-\phi(r)}$
is positive and continuous and tends to $2d$ at infinity.
Since $|\tau_i|\leq1$, taking logarithms yields
$\lambda_iD_i=2|\log\mu|+O(1)$. We shall also use, for any
fixed $A,\xi>0$, the estimate
\begin{align*}
   \mu^\xi M^A\leq\sup_{s\geq0} e^{-\xi s}(1+s)^A<\infty .
\end{align*}
We first derive the estimates for the derivatives of the heights that will be used
below. By \textbf{Lemma~\ref{lem:6-1}}, we have $0\leq\phi'(r)\leq\min(r/m,2/r)$ and
$|\phi''|+|\phi'/r|\leq C/(1+r^2)$. If $r\geq1$, then by differentiating the radial
equation we obtain
\begin{align*}
    \phi'''=-e^{-\phi}\phi'-(m-1)(\phi''/r-\phi'/r^2)=O(r^{-3}).
\end{align*}
It follows that the third derivatives of $Y\mapsto\phi(|Y|)$ are bounded by
$C(|\phi'''|+|\phi''|/r+|\phi'|/r^2)$. On the other hand, since the solution is
smooth at the origin, its third derivatives are bounded on the unit ball. Hence, by
rescaling and using the formula for the heights in \textbf{Proposition~\ref{prop:6-1}}, we
have $\lvert D_y^a f_j\rvert\leq C\mu^a$ for $a=1,2,3$.
Let's define $\rho_j=|\nabla f_j|^2$. For $a=0,1,2$ we have
$|D_y^a P_i|+|D_y^a\rho_j|\leq C P\mu^a$. Indeed,
$\nabla P_i=-\lambda_iP_i\nabla D_i$, $\nabla\rho_j=2D^2f_j\nabla f_j$ and
\begin{align*}
    \partial_{ab}P_i&=P_i(\lambda_i^2\partial_aD_i\,\partial_bD_i
                       -\lambda_i\partial_{ab}D_i), \\
      \partial_{ab}\rho_j&=2\sum_l
    (\partial_{al}f_j\,\partial_{bl}f_j+\partial_l f_j\,\partial_{abl}f_j).
\end{align*}

\subsection{A correction in one gap}\label{subsec:7-1}

We construct the correction due to one neighboring layer. In this
subsection $p$ denotes the well in the gap under consideration.
Let's define $G(x)=g(px)$, $\lambda=\lambda_p$, $c_p=-pA_p^{(0)}$, $K=2\lambda^2c_p^2/\sigma$ and $L_G=-\partial_x^2+W''(G)$. At the right end, we have
\begin{align*}
    G-p&=c_p e^{-\lambda x}+O(e^{-2\lambda x}), \\
      W''(G)&=\lambda^2+W'''(p)c_p e^{-\lambda x}+O(e^{-2\lambda x}).
\end{align*}
The first expansion follows from \textbf{Subsection~\ref{subsec:3-1}},
and the second from Taylor's formula. Both hold with any fixed
number of derivatives. Indeed, the first derivative of $G$ is
estimated in that subsection. For each integer $r\geq0$, writing
$W'(p+a)=\lambda^2a+a^2B(a)$ with $B$ smooth near zero, we have
\begin{align*}
    G^{(r+2)}=\lambda^2\partial_x^r(G-p)
        +\partial_x^r\big((G-p)^2B(G-p)\big).
\end{align*}
If the first expansion holds through order $r$, then the last term
is $O(e^{-2\lambda x})$ by the product rule. The assertion follows
by induction and the same Taylor expansion for $W''$.
In particular, for either choice of
$\eta=\pm1$ we have
\begin{align*}
    \lim_{x\longrightarrow+\infty} e^{\lambda_{\eta p}x}|G'(\eta x)|
    =\lambda_{\eta p}A_{\eta p}^{(0)}>0 .
\end{align*}
Since $|G'(\eta x)|=g'(p\eta x)>0$ also on compact intervals,
we have $|G'(\eta x)|\asymp e^{-\lambda_{\eta p}x}$ for $x\geq0$.

Let's define $B_p^\infty=-W'''(p)c_p^2/\lambda^2$ and choose a smooth cutoff function
$0\leq\chi\leq1$ such that it is equal to zero for $x\leq0$ and to one for $x\geq1$.
The reason for this choice of the constant is that, for $H_0=\chi(c_p e^{\lambda x}+B_p^\infty)$, the constant term in $L_GH_0$ vanishes. Indeed, we have
$\lambda^2B_p^\infty+W'''(p)c_p^2=0$. At $+\infty$ we have
\begin{align*}
    e^{\lambda x}(G',G'')&\longrightarrow(-\lambda c_p,\lambda^2c_p), \\
      e^{-\lambda x}(H_0,H_0')&\longrightarrow(c_p,\lambda c_p).
\end{align*}
Hence $H_0G''-H_0'G'\longrightarrow2\lambda^2c_p^2=2\lambda_p^2(A_p^{(0)})^2$. On the other hand,
at $-\infty$ the boundary term vanishes since $H_0=0$ for $x<0$. The inhomogeneous
term is defined by $F=KG'-L_GH_0$. Since $L_GG'=0$, by integration by parts we obtain
\begin{align*}
    \int_{\R}FG'\dd x=K\sigma-[H_0G''-H_0'G']_{-\infty}^{+\infty}
                      =K\sigma-2\lambda^2c_p^2=0.
\end{align*}
By the above orthogonality condition we can solve the equation by variation of
constants. For this purpose the auxiliary function is defined by $v(0)=0$ and
$v'(x)=-G'(x)^{-2}\int_{-\infty}^x F(s)G'(s)\dd s$.
If $x>1$, then by the orthogonality condition we can write the integral as
$-\int_x^\infty FG'$. Since for $x>1$ we have $F=O(e^{-\lambda x})$ and $\lvert G'\rvert\asymp e^{-\lambda x}$ by the above expansion, we obtain $\lvert\int_x^\infty FG'\rvert\leq C e^{-2\lambda x}$. If $x<0$, then we have $F=KG'$ and
$\lvert\int_{-\infty}^x FG'\rvert\leq C e^{2\lambda_{-p}x}$. We have
$L_G(G'v)=-(G')^{-1}((G')^2v')'=F$. Moreover, by the above integral estimates and the
formula for the derivative, we obtain $v'=O(1)$ and $v=O(1+|x|)$. It follows that
$H_p=H_0+G'v$ satisfies
\begin{equation}\label{eqn:7-1}
 L_GH_p=KG',\qquad
 H_p(x)=\begin{cases}
 c_p e^{\lambda x}+B_p^\infty+O((1+x)e^{-\lambda x}),&x\longrightarrow+\infty,\\
 O((1+|x|)e^{-\lambda_{-p}|x|}),&x\longrightarrow-\infty .
 \end{cases}
\end{equation}
We claim that the estimates for the remainders in \eqref{eqn:7-1} still hold after
any fixed number of differentiations. In fact, if $x\geq1$, then we have
\begin{align*}
    L_GH_0=c_pe^{\lambda x}\big(W''(G)-\lambda^2\big)
                 +B_p^\infty W''(G).
\end{align*}
By the expansions above, after cancellation of the constant term we have
$|\partial_x^a L_GH_0|\leq C_a e^{-\lambda x}$ for each $a\geq0$.
Thus $|\partial_x^a F|+|\partial_x^aG'|\leq C_a|G'|$
at this end. The same bound holds at the other end since $F=KG'$
there. By the quotient rule, $G''/G'$ and $F/G'$ have bounded
derivatives of every order. Differentiating
$v''=-2(G''/G')v'-F/G'$ and using $v'=O(1)$, we obtain
$v^{(a)}=O(1)$ for every fixed $a\geq1$. By applying the product rule to $G'v$ we
obtain the claim. Since we measure $x$ from either layer towards the same well $p$,
the constant $B_p^\infty$ is the same in both corrections to this gap.

\subsection{The approximate solution}\label{subsec:7-2}

In this subsection, we construct an approximate solution by adding the corrections due
to the two neighboring layers. Let's define $S(v)=\Delta v-W'(v)$. In the cell
centered at $q_j$ we write $z=t-q_j(y)$ and $\psi_j(z)=g_j'(z)$. Keeping $t$ fixed,
by the chain rule we have
\begin{align*}
    S(g_j(z))=-\psi_j(z)\Delta f_j+g_j''(z)|\nabla f_j|^2 .
\end{align*}
Since $L_{g_j}\psi_j=0$, we have
\begin{align*}
    L_{g_j}(z\psi_j)=zL_{g_j}\psi_j-2\psi_j'=-2g_j''.
\end{align*}
Hence, if we add $\rho_jB_j$, where $B_j=-z\psi_j/2$ and $\rho_j=|\nabla f_j|^2$,
then the term $\rho_jg_j''$ cancels to first order. We now consider the interaction
with a neighboring layer. For each $\delta\in\{-1,1\}$ satisfying $1\leq j+\delta\leq k$, let's define $x=\delta z$ and $i=\min(j,j+\delta)$. In the following formula,
$p=p_i=s_j\delta$ denotes the well facing this neighbor. The corresponding correction
is defined by
\begin{align}\label{eqn:7-2}
 P_iH_p(x)+\chi(x)\big[g(p(D_i-x))-p-P_i c_p e^{\lambda_i x}\big].
\end{align}
Adding these corrections to $g_j(z)+\rho_j B_j(z)$ in the $j$th cell, we obtain
$U^{(j)}$. If $x<0$, then the cutoff vanishes and the correction due to this neighbor
reduces to $P_i H_p(x)$.

We next join the two profiles in the strip of width two centered at
$(q_i+q_{i+1})/2$. In this strip we take $\theta_0 U^{(i)}+(1-\theta_0)U^{(i+1)}$,
where the smooth cutoff $\theta_0$ is evaluated at $t-(q_i+q_{i+1})/2$, takes values
in $[0,1]$ and equals one on $(-\infty,-1]$ and zero on $[1,\infty)$. Outside the
strips we take the profile in the nearest cell. The function thus obtained is denoted
by $U_\tau$. Since $P_i\leq C\epsilon^2$, the strips are disjoint for all
sufficiently small $\epsilon$.

We separate the part of the error in the translation directions. Its coefficients
and the remainder are defined by
\begin{align*}
    T_j=K_{j-1}P_{j-1}-K_jP_j-\Delta f_j,\qquad
    E_\tau=S(U_\tau)-\sum_jT_j\psi_j(t-q_j),
\end{align*}
where we omit the terms corresponding to missing neighbors. In the following the
exponent in $M^C$ depends only on $k,W,m$. We will show that the projection of the
remainder onto each translation direction is of higher order than the remainder
itself.

\begin{lemma}[Estimate of the error]\label{lem:7-1}
For $T=1$ or $T=\partial_{\tau_l}$, we have
\begin{equation}\label{eqn:7-3}
 \begin{aligned}
   \|TE_\tau\|_{L^2_t}+\|TE_\tau\|_{L^\infty_t}&\leq CM^C P^{3/2}, \\
   \int_{\R}|TE_\tau|\,|\psi_j(t-q_j)|\dd t&\leq CM^CP^2 .
 \end{aligned}
\end{equation}
Moreover, we have $\|U_\tau\|_{L^\infty(\R^{m+1})}\leq2$ uniformly
in the shifts. More precisely, in the cell nearest $q_j$ we have
\begin{align*}
   |U_\tau(y,t)-g_j(t-q_j(y))|\leq C\mu(y).
\end{align*}
On the strip $|t-(q_i+q_{i+1})/2|\leq1$, for every $l$ we have
\begin{equation}\label{eq:join-shift}
 \begin{aligned}
    U_\tau
       &=g_i(t-q_i)+g_{i+1}(t-q_{i+1})-p_i+P_iB_{p_i}^\infty+R,\\
    |\partial_{\tau_l}R|+\mu^{-1}|\nabla_y\partial_{\tau_l}R|
       &\leq CM P^{3/2}.
 \end{aligned}
\end{equation}
\end{lemma}
\begin{proof}
We use the smooth extension of $W$ in \textbf{Section~\ref{sec:1}}.
By \eqref{eqn:7-1}--\eqref{eqn:7-2}, in a finite half-cell the
incoming tail is bounded by $CP_i e^{\lambda_i(D_i/2+1)}
\leq C\sqrt{P_i}\leq C\mu$, and the remaining corrections are $O(P)$.
On an outer half-line they are bounded by
$CP(1+|z|)e^{-\lambda_{p_{\rm out}}|z|}$, where $p_{\rm out}$
is the corresponding well. In a joining strip both profiles are
within $C\mu$ of the same well. Thus the asserted comparison holds
also for their convex combination. Since $|g_j|\leq1$, we have
$|U_\tau|\leq2$ for all sufficiently small $\epsilon$.

\proofstep{1} We estimate the error in a single cell, together with
its first derivatives in the translations. In this proof a dot denotes
$\partial_{\tau_\ell}$ at fixed $(y,t)$ and $[A]=|A|+|\dot A|$
for this fixed $\ell$.
Thus $[AB]\leq[A][B]$. We have
\begin{align*}
    \dot z=-\delta_{j\ell},\quad \dot x=\delta\dot z,\quad
    \dot D_i=\delta_{i+1,\ell}-\delta_{i\ell},\quad
    \dot P_i=-\lambda_iP_i\dot D_i,\qquad\dot\rho_j=0 .
\end{align*}
In particular $\dot x,\dot D_i$ are constant in $y$. For any
summand $b\,h(x)$ with $b=P_i$ or $\rho_j$, we have
\begin{align*}
    \Delta_y(bh)&=h\Delta b+
    h'(2\nabla b\cdot\nabla_y x+b\Delta_y x)+bh''|\nabla_y x|^2,\\
    {}[\Delta_y(bh)]&\leq CP^2\sum_{a=0}^3 |h^{(a)}(x)|.
\end{align*}
Indeed $[D_y^a b]\leq CP\mu^a$ for $a\leq2$,
$|\nabla_y x|\leq C\mu$ and $|\Delta_y x|\leq CP$.

If $|z|\leq2$, then by the expansion in \textbf{Subsection~\ref{subsec:7-1}},
the expression in brackets in \eqref{eqn:7-2} and its derivatives
through order three in $(x,D_i)$ are $O(P^2)$. Since
$G'(x)=\delta\psi_j(z)$, the terms of first order in $S(U^{(j)})$
are
\begin{align*}
    -\Delta f_j\,\psi_j+\rho_jg_j''-\rho_jL_{g_j}B_j
    -\sum_{i\sim j}\delta K_iP_i\psi_j=T_j\psi_j .
\end{align*}
Here $i\sim j$ means that gap $i$ is adjacent to layer $j$,
with $\delta=1$ for $i=j$ and $\delta=-1$ for $i=j-1$.
The correction and its shift derivative are $O(P)$. By Taylor's
formula and the preceding product rule, we have
$[S(U^{(j)})-T_j\psi_j]\leq CP^2$.

We next consider the case $1\leq x\leq D_i/2+1$. Let's define $a=G(x)-p$,
$v=g(p(D_i-x))-p$ and $E_+=c_pe^{\lambda_i x}$. In this case we can write the profile
in the following form
\begin{align*}
    U^{(j)}=G+v+J,\qquad
    J=P_i(H_p-E_+)+\rho_jB_j+P_{i'}H_{-p}(-x),
\end{align*}
where the last term occurs only if there is a neighbor on the other side. Since
$P_iE_+=c_p e^{-\lambda_i(D_i-x)}$, by the differentiated expansions
in \textbf{Subsection~\ref{subsec:7-1}} we have
\begin{align*}
    [a]&\leq Ce^{-\lambda_i x},\qquad
    [v]\leq CP e^{\lambda_i x},\qquad
    [v-P_iE_+]\leq CP^2 e^{2\lambda_i x},\\
    H_p-E_+&=B_p^\infty+O((1+x)e^{-\lambda_i x}),\qquad
    [J]\leq CP .
\end{align*}
Let's define $F(s)=W'(p+s)$. Since $F(0)=0$, $F'(0)=\lambda_i^2$
and $F'(a)=W''(G)$, by Taylor's formula we have
\begin{align*}
    R_1&=F(a)+F(v)-F(a+v)-(\lambda_i^2-W''(G))v\\
       &=-av^2\int_0^1\int_0^1(1-s)F'''(sv+ha)\,\dd h\,\dd s,\\
    R_2&=W'(G+v+J)-W'(G+v)-W''(G)J\\
       &=vJ\int_0^1 W'''(G+sv)\,\dd s
         +J^2\int_0^1(1-s)W'''(G+v+sJ)\,\dd s .
\end{align*}
Both the integrals and their shift derivatives are bounded, since
$[a]+[v]+[J]\leq C$ and $W$ is smooth. Hence
\begin{align*}
    [R_1]+[R_2]\leq C\big([a][v]^2+[v][J]+[J]^2\big)
             \leq CP^2(1+e^{\lambda_i x}).
\end{align*}
To compute $L_GJ$, note that for $\widehat G(s)=g(-ps)$ we have
$\widehat G(-x)=G(x)$ and $\widehat G'(-x)=-G'(x)$. Thus by
\eqref{eqn:7-1}, $L_G[H_{-p}(-x)]=-K_{i'}G'(x)$ if the opposite neighbor is present.
Since $L_GE_+=(W''(G)-\lambda_i^2)E_+$, we have
\begin{align*}
    L_GJ=(K_iP_i-K_{i'}P_{i'})G'+\rho_jg_j''
          +P_i(\lambda_i^2-W''(G))E_+ .
\end{align*}
We omit $K_{i'}P_{i'}$ if there is no opposite neighbor.
Since $G'=\delta\psi_j$, the coefficient of $\psi_j$ after subtracting
$L_GJ$ is $-\Delta f_j-\delta(K_iP_i-K_{i'}P_{i'})=T_j$.
In particular the contribution of gap $i$ is $-K_iP_i\psi_i$ in
the lower cell and $K_iP_i\psi_{i+1}$ in the upper cell.
Since $\partial_t^2v=F(v)$ and
$\Delta_y G=-\psi_j\Delta f_j+\rho_jg_j''$, we have
\begin{align*}
    S(U^{(j)})-T_j\psi_j
    =(\lambda_i^2-W''(G))(v-P_iE_+)+R_1-R_2+\Delta_y(v+J).
\end{align*}
Here $[\lambda_i^2-W''(G)]\leq C[a]$.
For $s=D_i-x=\delta(q_{j+\delta}-t)$ we have
\begin{align*}
    \Delta_yv&=G''(s)|\nabla f_{j+\delta}|^2
                    +\delta G'(s)\Delta f_{j+\delta},\\
    {}[\Delta_yv]&\leq CP e^{-\lambda_i s}\leq CP^2 e^{\lambda_i x}.
\end{align*}
By \eqref{eqn:7-1}, the functions $H_p-E_+$, $B_j(\delta x)$ and
$H_{-p}(-x)$ have bounded derivatives through order three for $x\geq1$.
By the product rule above, $[\Delta_y J]\leq CP^2$. Consequently
\begin{align*}
    [S(U^{(j)})-T_j\psi_j]\leq CP^2(1+e^{\lambda_i x}).
\end{align*}

It remains to consider the two unbounded half-cells. The profile approaches $p_{\rm out}=-s_1$ below $q_1$ and $p_{\rm out}=s_k$ above $q_k$. Since the only neighboring
layer faces the well $-p_{\rm out}$, the corresponding coordinate is $x=-|z|$. Hence
the correction on the outer half-line is $J=\rho_jB_j(z)+P_iH_{-p_{\rm out}}(-|z|)$.
By \eqref{eqn:7-1} each profile in $J$ and its derivatives is bounded by
$C(1+|z|)e^{-\lambda_{p_{\rm out}}|z|}$. The first-order terms
cancel exactly as at the center, so
\begin{align*}
    S(U^{(j)})-T_j\psi_j
    &=\Delta_y J-
      \big[W'(g_j+J)-W'(g_j)-W''(g_j)J\big],\\
    {}[\Delta_y J]+[J]^2
    &\leq C P^2(1+|z|)^2 e^{-\lambda_{p_{\rm out}}|z|}.
\end{align*}
By the formula for $R_2$ with $v=0$, the nonlinear remainder and
its shift derivative are bounded by $C[J]^2$. Thus the error and
its shift derivative are $O(P^2)$ in $L^2_t$ and $L^\infty_t$ on
each outer half-line.

\proofstep{2} We now estimate the contribution of the other layers. The coefficients
$T_l$ and their first derivatives with respect to the shifts are $O(P)$. In the finite half-cell $0\leq x\leq D_i/2+1$, the layer facing
$q_j$ satisfies
\begin{align*}
    [\psi_{j+\delta}(t-q_{j+\delta})]\leq Ce^{-\lambda_i(D_i-x)}
            \leq CPe^{\lambda_i x}.
\end{align*}

Suppose now that at least one center lies between $q_l$ and the point under
consideration. Starting from that layer and moving towards $t$, we denote the first
intervening center by $q_{l'}$. Let's define $a=\min(l,l')$. Since the distance in
this case includes at least one full gap, we have
\begin{align*}
    |\psi_l(t-q_l)|+|\psi_l'(t-q_l)|
    \leq C e^{-\lambda_a|t-q_l|}
    =C P_a e^{-\lambda_a|t-q_{l'}|}.
\end{align*}
On the half-cell $I$ under consideration, let's define
$\lambda_* = \min(\lambda_+,\lambda_-)$. Since $I$ lies on one side
of $q_{l'}$, we have
\begin{align*}
    \|\psi_l\|_{L^\infty(I)}\leq CP,\qquad
    \|\psi_l\|_{L^2(I)}^2
    \leq CP^2\int_0^\infty e^{-2\lambda_* s}\dd s
    =\frac{CP^2}{2\lambda_*}.
\end{align*}
Here and below $\psi_l$ in these norms is evaluated at $t-q_l$. The same estimates hold for $\psi_l'$.
Thus the contribution of a distant term $T_l\psi_l$ in either norm is at most $CP^2$, even after
one differentiation with respect to a shift. This applies also to the two
unbounded half-cells.

\proofstep{3} We next consider the error in joining two adjacent cells. In the
joining strip, the two expressions have the common term
$g_i(t-q_i)+g_{i+1}(t-q_{i+1})-p_i+P_iB_{p_i}^\infty$.
Let's define
$U_L=U^{(i)}$, $U_R=U^{(i+1)}$, $D=U_L-U_R$,
$c=(q_i+q_{i+1})/2$ and $\theta=\theta_0(t-c)$.
After subtracting the common term, the correction in each cell is
\begin{align*}
    P_i(H_{p_i}(x)-c_{p_i}e^{\lambda_i x}-B_{p_i}^\infty)
      +\rho_j B_j(\delta x)+P_{i'}H_{-p_i}(-x),
\end{align*}
where again we omit the last term if there is no opposite neighbor.
By \eqref{eqn:7-1} and $x=D_i/2+O(1)$, each profile in this
expression and its first two derivatives are bounded by
$C(1+x)e^{-\lambda_i x}\leq CM\sqrt P$.
Since $|\nabla_y x|\leq C\mu$, $\nabla_y\dot x=0$ and
$[\nabla_y P_i]+[\nabla_y\rho_j]\leq C\mu P$, we have
\begin{align*}
    [D]+[\partial_tD]+\mu^{-1}[\nabla_yD]\leq CM P^{3/2}.
\end{align*}
The same bound holds for each correction after subtraction of the common term.
For $U_\tau=U_R+\theta D$ we have
\begin{align*}
    S(U_\tau)-\theta S(U_L)-(1-\theta)S(U_R)
    =D\Delta\theta+2\nabla\theta\cdot\nabla D+R_\theta .
\end{align*}
Since $\nabla\theta=\theta_0'(-\nabla_yc,1)$ and
$\Delta\theta=(1+|\nabla_y c|^2)\theta_0''-(\Delta_y c)\theta_0'$,
we have $[\nabla\theta]+[\Delta\theta]\leq C$ and
$[\nabla_y\theta]\leq C\mu$. If $R_L,R_R$ are the remainders
after subtraction of the common term, then
$R=R_R+\theta D$. By the preceding estimates we have
\begin{align*}
    [R]+\mu^{-1}[\nabla_yR]
       &\leq [R_R]+\mu^{-1}[\nabla_yR_R]
             +C[D]+C\mu^{-1}[\nabla_yD]\leq CM P^{3/2}.
\end{align*}
This proves \eqref{eq:join-shift}.
The nonlinear term $R_\theta$ is
$\theta W'(U_R+D)+(1-\theta)W'(U_R)-W'(U_R+\theta D)$.
By Taylor's formula it equals
\begin{align*}
    D^2\int_0^1(1-s)
    \big[\theta W'''(U_R+sD)-\theta^2 W'''(U_R+s\theta D)\big]\dd s .
\end{align*}
Since $|\dot\theta|+|\dot U_R|\leq C$, we have
$[R_\theta]\leq C[D]^2\leq CM^2P^3$.
When the shift derivative acts on the weights of the two cell errors,
the additional term is $\dot\theta\,(S(U_L)-S(U_R))$. By Steps~1
and~2 and $[\psi_j]\leq C\sqrt P$ at either endpoint, we have
\begin{align*}
    [S(U_L)]+[S(U_R)]+\sum_l[T_l\psi_l]\leq CP^{3/2}.
\end{align*}
Combining the preceding estimates, we obtain $[E_\tau]\leq CM P^{3/2}$
throughout the strip.

\proofstep{4} Consider a finite half-cell $I$, with $0\leq x\leq D_i/2$.
By Steps~1--3, for $T=1$ or $T=\partial_{\tau_l}$ and every $j$ we have
\begin{align*}
    |TE_\tau|\leq CM P^2 e^{\lambda_i x},\qquad
    |\psi_j(t-q_j)|\leq C e^{-\lambda_i x}.
\end{align*}
Indeed, in the joining strip $e^{\lambda_i x}\asymp P^{-1/2}$.
For the opposite endpoint we use $D_i-x\geq x$, and for each
remaining layer we use Step~2 and $P\leq C e^{-\lambda_i x}$.
Since $D_i\leq CM$ and $e^{\lambda_iD_i}\leq C/P$, we obtain
\begin{align*}
    \|TE_\tau\|_{L^\infty(I)}&\leq CM P^{3/2},\\
    \|TE_\tau\|_{L^2(I)}^2
      &\leq CM^2P^4\int_0^{D_i/2}e^{2\lambda_i x}\,dx\leq CM^2P^3,\\
    \int_I|TE_\tau|\,|\psi_j(t-q_j)|\,dt
      &\leq CM P^2D_i\leq CM^2P^2 .
\end{align*}
On either outer half-line both norms of $TE_\tau$ are $O(P^2)$ by
Steps~1 and~2. Since $\|\psi_j\|_2=\sqrt\sigma$, by the Cauchy--Schwarz
inequality the last integral is also $O(P^2)$ there. Summing over
the half-cells proves \eqref{eqn:7-3}.
\end{proof}

\subsection{Translations and the linear equation}\label{subsec:7-3}

In this subsection, we study the linearized equation at the approximate solution. To
this end we first estimate the functions obtained by differentiating with respect to
the individual translations. Let's define
$U=U_0$, $\mathcal R=S(U)$, $L=-\Delta+W''(U)$ and $\Phi_j=-\partial_{\tau_j}U_\tau|_{\tau=0}$.
For simplicity we write $\psi_j=\psi_j(t-f_j(y))$. Unless a subscript refers to $y$, the scalar products and
norms are taken with respect to $t$. The norm used below is defined by
$\|v\|_{2,\infty}=\|v\|_2+\|v\|_\infty$.

\begin{lemma}\label{lem:7-2}
For all indices $i,j,l$, with the error in the linearized equation defined by $J_j=L\Phi_j+(V/2)\sum_l(D_w)_{lj}\Phi_l$, we have
\begin{equation}\label{eqn:7-4}
 \begin{aligned}
   \|\Phi_j-\psi_j\|_{2,\infty}&\leq CM^CP, \\
   \|\nabla_y(\Phi_j-\psi_j)\|_2&\leq CM^CP^{3/2}, \\
   \|\nabla_y\Phi_j\|_2&\leq C\mu ,
 \end{aligned}
\end{equation}
\begin{equation}\label{eqn:7-5}
 \begin{aligned}
   |\langle\Phi_i,\Phi_j\rangle-\sigma\delta_{ij}|&\leq CM^CP, \\
   |\langle\Phi_i,\nabla_y\Phi_j\rangle|&\leq CM^C P^{3/2},
 \end{aligned}
\end{equation}
\begin{equation}\label{eqn:7-6}
 \begin{aligned}
   \|\mathcal R\|_{2,\infty}+\max_j\|J_j\|_{2,\infty}&\leq CM^CP^{3/2}, \\
   |\langle\mathcal R,\Phi_i\rangle|+|\langle J_j,\Phi_i\rangle|
 &\leq CM^CP^2 ,
 \end{aligned}
\end{equation}
and
\begin{align}\label{eqn:7-7}
 |\langle W'''(U)\Phi_i\Phi_j,\Phi_l\rangle|\leq CM^C\sqrt P .
\end{align}
\end{lemma}
\begin{proof}
Recall that $P_i\asymp V\asymp P$, $|\nabla f_j|\leq C\mu$
and $|\nabla\rho_j|\leq C\mu P$ by the estimates at the beginning of this section.

If $x\geq1$, then $D_i-x=\delta(q_{j+\delta}-t)$, so the correction
in \eqref{eqn:7-2} equals
\begin{align*}
    g_{j+\delta}(t-q_{j+\delta})-p
       +P_i\big(H_p(x)-c_pe^{\lambda_i x}\big).
\end{align*}
Its first term contributes precisely
$\delta_{l,j+\delta}\psi_{j+\delta}(t-f_{j+\delta})$ to $\Phi_l$.
The last term and its shift derivatives are $O(P(1+x)^C)$ by
\eqref{eqn:7-1}. For $x<0$, the correction $P_iH_p(x)$ decays
at the rate corresponding to the well on that side.

If $0\leq x\leq1$, then we regard \eqref{eqn:7-2} as a function of the two
independent variables $X=(x,D_i)$. With this notation we have
\begin{align*}
    \mathcal B(x,D)=e^{-\lambda_iD}H_p(x)+\chi(x)R(D-x),
    \qquad R(s)=g(ps)-p-c_pe^{-\lambda_i s}.
\end{align*}
For $a=0,1,2$, by the expansions in \textbf{Subsection~\ref{subsec:7-1}}
we have $|R^{(a)}(D_i-x)|\leq C e^{-2\lambda_i(D_i-x)}\leq CP^2$.
Since $\chi$ and $H_p$ have bounded derivatives through order two on
$[0,1]$, it follows that $|D_X^a\mathcal B(X)|\leq CP$ for these $a$.
Write a dot for $\partial_{\tau_l}$. We have
$|\dot X|\leq2$, $|\nabla_y X|\leq C\mu$ and
$\nabla_y\dot X=0$, since the shifts are constant in $y$.
Hence, for each horizontal coordinate $y_b$,
\begin{align*}
    |\partial_{\tau_l}\mathcal B(X)|\leq CP,\qquad
    |\partial_{y_b}\partial_{\tau_l}\mathcal B(X)|
    =|D_X^2\mathcal B(X)[\partial_{y_b}X,\dot X]|\leq C\mu P .
\end{align*}

For the slope correction, recall that $B_j=-z g_j'/2$.
Since $g_j''=W'(g_j)$ and $g_j'''=W''(g_j)g_j'$, on the side
facing the well $p$ we have
\begin{align*}
    |B_j(z)|+|B_j'(z)|+|B_j''(z)|
    \leq C(1+|z|)e^{-\lambda_p|z|}.
\end{align*}
Here $\dot z=-\delta_{lj}$ and $\dot\rho_j=0$. Thus
\begin{align*}
    \partial_{\tau_l}(\rho_jB_j(z))&=-\delta_{lj}\rho_jB_j'(z),\\
    \nabla_y\partial_{\tau_l}(\rho_jB_j(z))
    &=-\delta_{lj}\big(B_j'(z)\nabla_y\rho_j
                        -\rho_j B_j''(z)\nabla_y f_j\big).
\end{align*}
The two expressions are bounded by $CP(1+|z|)e^{-\lambda_p|z|}$
and $C\mu P(1+|z|)e^{-\lambda_p|z|}$, respectively.

In the joining strip we differentiate \eqref{eq:join-shift}.
The two profile terms correspond to translations of the adjacent layers,
and $|\partial_{\tau_l} P_i|+\mu^{-1}|\nabla_y\partial_{\tau_l}P_i|
\leq CP$. If there is at least one center between $f_l$ and $t$,
then by the exponential decay on the side of the first gap crossed,
\begin{align*}
    |\psi_l|+\mu^{-1}|\nabla_y\psi_l|
       \leq C e^{-\lambda_{\min(l,l')}|f_l-f_{l'}|}
                 e^{-\lambda_*|t-f_{l'}|}
       \leq CP e^{-\lambda_*|t-f_{l'}|},
\end{align*}
where $\lambda_*=\min(\lambda_+,\lambda_-)$ and $f_{l'}$ is the first
center between $f_l$ and $t$.
On $0\leq x\leq1$ the adjacent profile omitted from the leading
term satisfies the same bound with $l'=j$ and a larger constant,
since $D_i-x\geq D_i-1$. Hence on every finite half-cell
\begin{align*}
    |\Phi_l-\psi_l|+\mu^{-1}|\nabla_y(\Phi_l-\psi_l)|\leq CM^C P.
\end{align*}
On the unbounded half-cells we have in addition the factor
$(1+|z|)e^{-\lambda_*|z|}$. Integrating in $t$, using the bound
$CM$ for the length of the finite half-cells and
$\|\nabla_y\psi_l\|_2\leq\|\psi_l'\|_2|\nabla f_l|\leq C\mu$,
we obtain \eqref{eqn:7-4}.

To estimate the inner products, recall that on the side facing $p$,
$|\psi_j|+|\psi_j'|\leq Ce^{-\lambda_p|t-f_j|}$. For two
adjacent layers we have
\begin{align*}
    e^{-\lambda_i(t-f_i)}e^{-\lambda_i(f_{i+1}-t)}
   =e^{-\lambda_i(f_{i+1}-f_i)}
\end{align*}
between the two centers.
Outside this interval one factor is $O(P)$ and the other has bounded
integral. If $i<l<j$, then we split the integral at $t=f_l$. For $t\leq f_l$, the distance to layer $j$ includes the entire gap
to its left. Similarly, for $t\geq f_l$, the distance to layer $i$
includes the entire gap to its right. Thus
\begin{align*}
    \sup_{t\leq f_l}(|\psi_j|+|\psi'_j|)&\leq C e^{-\lambda_{j-1}D_{j-1}}, \\
      \sup_{t\geq f_l}(|\psi_i|+|\psi'_i|)&\leq C e^{-\lambda_iD_i}.
\end{align*}
Each exponential is $O(P)$, and the other factor has bounded
$L^1$ norm. It follows that, for $i\neq j$,
\begin{align*}
    \int_{\R}(|\psi_i\psi_j|+|\psi_i\psi'_j|)\dd t\leq CMP .
\end{align*}
If $i=j$, then we have $\int\psi_j^2=\sigma$ and $\int\psi_j\psi_j'=0$. Since
$\nabla_y\psi_j=-\psi_j'\nabla f_j$, by \eqref{eqn:7-4} we obtain \eqref{eqn:7-5}.

To estimate the error in the linearized equation we differentiate
the identity in \textbf{Subsection~\ref{subsec:7-2}},
\begin{align*}
    \Delta U_\tau-W'(U_\tau)
    =E_\tau+\sum_j T_j\psi_j(t-q_j),\qquad
    T_j=K_{j-1}P_{j-1}-K_jP_j-\Delta f_j .
\end{align*}
By \textbf{Proposition~\ref{prop:6-1}}, at zero translation $T_j=(h_{j-1}-h_j)V-\Delta f_j=0$.
Hence $\mathcal R=E_0$, and the terms $T_l\partial_{\tau_j}\psi_l$ disappear upon differentiation. Since $\partial_{\tau_l}P_i=\lambda_iP_i
(\delta_{li}-\delta_{l,i+1})$, the $j$th row is
\begin{align*}
    \left.\partial_{\tau_l}T_j\right|_0
    =\frac V2\big[
    w_{j-1}(\delta_{l,j-1}-\delta_{lj})
    +w_j(\delta_{l,j+1}-\delta_{lj})\big]
    =-\frac V2(D_w)_{jl} .
\end{align*}
At either endpoint we omit the term corresponding to the missing edge. Here each factor is
$\lambda_iK_iP_i=\lambda_i h_iV=w_iV/2$ for the prescribed
gap $p_i$. By differentiating $E_\tau$, we have
\begin{align*}
    \partial_{\tau_j}E_\tau|_0=L\Phi_j+(V/2)\sum_l(D_w)_{lj}\psi_l .
\end{align*}
We first apply \eqref{eqn:7-3} with $\psi_i$. If we replace $\psi_i$ by $\Phi_i$,
then the error is bounded by $CM^CP^{3/2}\|\Phi_i-\psi_i\|_2$. If we also replace the
last $\psi_l$ by $\Phi_l$, then the additional error is of order $CM^CPV$. Thus we
obtain \eqref{eqn:7-6}. Moreover, we have $\|L\Phi_j\|_\infty\leq CP$.

It remains to prove the last estimate. We first consider the case when all three
indices coincide. In this case we use the following cancellation. By differentiating
$g_j''=W'(g_j)$ twice and integrating by parts, we obtain
\begin{align*}
    L_{g_j}g_j''=-W'''(g_j)(g_j')^2,\qquad
    \int W'''(g_j)(g_j')^3=-\int (L_{g_j}g_j'')g_j'=0 .
\end{align*}
In the cell nearest $f_j$ we have $|U-g_j(t-f_j)|\leq C\sqrt P$
by \textbf{Lemma~\ref{lem:7-1}}. Outside this cell,
$\int|\psi_j|^3\leq C\sum_{i\sim j}e^{-3\lambda_iD_i/2}\leq CP^{3/2}$.
This proves the assertion when the indices coincide.
Otherwise we use the above product estimate for two distinct indices and the $L^\infty$
bound for the third factor. In these integrals the error in replacing any $\psi_i$ by $\Phi_i$
is bounded by $CM^CP$. This completes the proof of \eqref{eqn:7-7}.
\end{proof}

We now solve two linear equations, one in the space spanned by the translations and
the other in its orthogonal complement. Let the vectors $e_i$ form an orthonormal
basis of eigenvectors of $D_w$ with eigenvalues $l_i$, $0\leq i<k$. We choose
$e_0=k^{-1/2}(1,\ldots,1)$. Let's define $\Theta_i=e_i\cdot\Phi$ and $V_i=l_iV/2$. In
the following we fix $\alpha=7/4$ and $\xi=1/8$, so that $M^C\leq C'\mu^{-\xi}$.

\begin{lemma}[Solvability of the linearized equations]\label{lem:7-3}
Assume $d\geq4\Lambda_k$. For all sufficiently small $\epsilon$,
there is a constant $c>0$, independent of $y,\epsilon$, such that
\begin{align}\label{eqn:7-8}
 \int_{\R}(|z_t|^2+W''(U(y,t))z^2)\,dt\geq c\|z\|_{L^2_t}^2
 \quad\textnormal{if }z\in H^1(\R),\quad
 \langle z,\Phi_j(y,\cdot)\rangle=0\ (1\leq j\leq k).
\end{align}
Moreover, we have the following solvability results.
\begin{enumerate}
\item For a measurable radial function $F_i$ and a measurable radial vector
field $G_i$ satisfying
$|F_i|\leq K\mu^{\alpha+2}$, $|G_i|\leq K\mu^{\alpha+1}$,
we can choose a radial solution $a_i=a_i(|y|)$ depending linearly
on the data such that
\begin{align*}
    (-\Delta_y-V_i)a_i=F_i+\operatorname{div}G_i,\qquad
    |a_i|\leq CK\mu^\alpha,\quad |\nabla a_i|\leq CK\mu^{\alpha+1}.
\end{align*}
The equation holds in the weak sense and the gradient estimate holds almost everywhere.
\item If $H_0$ is measurable and $\|H_0(y,\cdot)\|_2\leq K\mu^{\alpha+1}$ almost everywhere,
then there is a unique $w$ on $\R^{m+1}$, depending linearly on $H_0$,
with $w\in H^1(B\times\R)$ for every bounded horizontal ball $B$, satisfying
\begin{align*}
    \langle w,\Phi_j\rangle=0,\qquad
    \|w(y,\cdot)\|_2\leq CK\mu^{\alpha+1}
    \quad\textnormal{for almost every }y,
\end{align*}
and
\begin{align*}
    \int_{\R^{m+1}}(\nabla w\cdot\nabla\zeta+W''(U)w\zeta)
    =\int_{\R^{m+1}}H_0\zeta
\end{align*}
for every $\zeta\in H^1(\R^{m+1})$ of compact horizontal support with
$\langle\zeta,\Phi_j\rangle=0$ for all $j$ and almost every $y$.
\end{enumerate}
\end{lemma}
\begin{proof}
\proofstep{1} We claim that $l_0=0$ and $2\leq l_i\leq\Lambda_k$ for all $i>0$. In
fact, if $B$ denotes the forward difference matrix and the diagonal matrix is defined
by $R_w=\operatorname{diag}(w_i)$, then the positive eigenvalues of $D_w=B^TR_wB$ are
precisely the eigenvalues of $A=R_w^{1/2}BB^TR_w^{1/2}$.
By \textbf{Section~\ref{sec:2}}, $h_i,w_i>0$ and $BB^Th=(1/\lambda_i)_i$.
The positive vector $v_i=\sqrt{w_i}/\lambda_i$ satisfies
\begin{align*}
    (R_w^{1/2}v)_i=w_i/\lambda_i=2h_i,
    \qquad (Av)_i=2\sqrt{w_i}(BB^Th)_i=2v_i.
\end{align*}
If $a$ is sufficiently large, then $aI-A$ is nonnegative and irreducible. Since the
eigenvector obtained above is positive, by the Perron--Frobenius theorem we know that
the largest eigenvalue of this matrix is $a-2$. This proves the claim.

Let's define $r=\epsilon|y|$, $F=\epsilon^{-2}F_i$ and $G=\epsilon^{-1}G_i\cdot y/|y|$. Denote the rescaled unknown again by $a_i$. In terms of $r$ we have the
following equation
\begin{align*}
    -\big[r^{m-1}(a_i'+G)\big]'
       =r^{m-1}\big[(l_i/2)e^{-\phi(r)}a_i+F\big].
\end{align*}
Since $\mu=\epsilon(1+r^2)^{-1/2}$, we have
\begin{align*}
    |F|\leq CK\epsilon^\alpha(1+r)^{-\alpha-2},\qquad
    |G|\leq CK\epsilon^\alpha(1+r)^{-\alpha-1}.
\end{align*}

\proofcase{1} If $i=0$, then the solution is defined by
\begin{align*}
    b(r)=r^{1-m}\int_0^r s^{m-1}F(s)\dd s,\qquad
    a_0(r)=\int_r^\infty(b(t)+G(t))\dd t .
\end{align*}
We have $|b(r)|\leq CK\epsilon^\alpha r$ on $r\leq1$.
On $r\geq1$, since $m-2-\alpha>0$, we have
$|b(r)|\leq CK\epsilon^\alpha r^{-\alpha-1}$.
Since $a'_0=-b-G$, we have both bounds and
$r^{m-1}(a'_0+G)\longrightarrow0$ as $r\downarrow0$.

\proofcase{2} If $i>0$, then we require $a_i(0)=0$.
For $a\in C([0,L])$ and $0\leq r\leq L$, let's define
\begin{align*}
    b_a(r)&=-\int_0^r\Big(\frac tr\Big)^{m-1}
      \big[(l_i/2)e^{-\phi(t)}a(t)+F(t)\big]\,dt,\qquad b_a(0)=0,\\
    \mathcal T a(r)&=\int_0^r(b_a(t)-G(t))\,dt .
\end{align*}
We use the norm $\|a\|_A=\sup_{0\leq r\leq L}e^{-Ar}|a(r)|$,
where $A>0$ is chosen so that $l_i/(2A^2)\leq1/2$.
Since $e^{-\phi}\leq1$ and $\int_0^r e^{-A(r-t)}\,dt\leq1/A$, we have
\begin{align*}
    \|b_a-b_{\widetilde a}\|_A
        &\leq\frac{l_i}{2A}\|a-\widetilde a\|_A,\\
    \|\mathcal T a-\mathcal T\widetilde a\|_A
        &\leq\frac1A\|b_a-b_{\widetilde a}\|_A
         \leq\tfrac12\|a-\widetilde a\|_A .
\end{align*}
Thus the fixed point $a_i$ exists on each $[0,L]$. By uniqueness
these solutions agree on overlaps and depend linearly on $(F,G)$.
Writing $b=b_{a_i}$, since $\|a_i\|_A\leq2\|\mathcal T 0\|_A
\leq CK\epsilon^\alpha$ we obtain
\begin{align*}
    \sup_{[0,L]}(|a_i|+|b|)\leq C_L K\epsilon^\alpha .
\end{align*}
By differentiating the integrals, for almost every $r>0$ we have
$a_i'=b-G$ and $b'=-(m-1)b/r-(l_i/2)e^{-\phi}a_i-F$.

It remains to estimate the solution for large $r$. Let's define $x=\log r$ and $Z=(r^\alpha a_i,r^{\alpha+1}b)$. Since $\partial_x=r\partial_r$, we have
\begin{align*}
    Z'=A(x)Z-\binom{r^{\alpha+1}G}{r^{\alpha+2}F},
    \qquad
    A(x)=\begin{pmatrix}\alpha&1\\
    -(l_i/2)r^2e^{-\phi(r)}&\alpha-d\end{pmatrix}.
\end{align*}
The inhomogeneous term is $O(K\epsilon^\alpha)$ for $r\geq1$.
By \eqref{eqn:6-3}, $A(x)\longrightarrow A_\infty$. Its limiting eigenvalues
are $\alpha-\nu_\pm$, where
\begin{align*}
    \nu_\pm=\frac{d\pm\sqrt{d^2-4dl_i}}2,\qquad
    \nu_-=\frac{2l_i}{1+\sqrt{1-4l_i/d}}\geq l_i\geq2>\alpha .
\end{align*}
In particular, we have
\begin{align*}
    J=\int_0^\infty\|e^{sA_\infty}\|\dd s<\infty.
\end{align*}
We point out
that this is also true in the case of a double root. Indeed, in this case we have
$(A_\infty-(\alpha-d/2)I)^2=0$ and hence
\begin{align*}
    e^{sA_\infty}=e^{-(d/2-\alpha)s}
             [I+s(A_\infty-(\alpha-d/2)I)] .
\end{align*}
Here $d/2-\alpha\geq4-7/4>0$. Choose $x_0$ sufficiently large so that $J\sup_{x\geq x_0}\|A(x)-A_\infty\|<1/2$. By variation of constants, $\sup_{[x_0,x_1]}|Z|$ is
bounded by $C|Z(x_0)|+CK\epsilon^\alpha+
\frac12\sup_{[x_0,x_1]}|Z|$ for any $x_1>x_0$. Absorbing the last term and using $a_i'=b-G$, we obtain
\begin{align*}
    |a_i(r)|+(1+r)|a_i'(r)|\leq CK\epsilon^\alpha(1+r)^{-\alpha}.
\end{align*}
Since $|\nabla_y a_i|=\epsilon|a_i'(r)|$ almost everywhere, we have the desired estimates.

To complete the proof of the first assertion, we verify the equation at the origin.
For each $i$, by the integral equation we have
\begin{align*}
    r^{m-1}(a_i'+G)
    =-\int_0^r t^{m-1}\big[(l_i/2)e^{-\phi(t)}a_i(t)+F(t)\big]\,\dd t
    =O(K\epsilon^\alpha r^m).
\end{align*}
When we test on $r>\delta$, the boundary term at $r=\delta$
is bounded by $C K\epsilon^\alpha\delta^m$ times the supremum of
the test function. Letting $\delta\downarrow0$ proves the weak
equation across the origin for bounded measurable data.

\proofstep{2} Fix $y$ and let $D=\min_i(f_{i+1}(y)-f_i(y))$.
By \textbf{Proposition~\ref{prop:6-1}}, $D\to\infty$ uniformly in $y$
as $\epsilon\downarrow0$. The sum of the profiles is defined by
\begin{align*}
    G_*(t)=\sum_{i=1}^k g_i(t-f_i)-p\frac{1+(-1)^k}{2}.
\end{align*}
By the spectral gap in \cite[Lemma~4.8]{Liu}, the vertical form with
potential $W''(G_*)$ bounds $c_0\|v\|_{H^1(\R)}^2$ from below whenever
$D$ is sufficiently large and $v\perp\psi_i$ for every $i$.
Here we use the smooth extension of $W$ in \textbf{Section~\ref{sec:1}},
which satisfies \cite[(1.1)]{Liu}. For $p=-1$, the increasing
profile for $\widetilde W(s)=W(-s)$ is $\widetilde g(s)=-g(-s)$.
In the notation of \cite[(4.29)]{Liu} we then have
\begin{align*}
    \sum_{i=1}^k\widetilde g((-1)^{i-1}(t-f_i))-\frac{1+(-1)^k}{2}
    =-G_*(t),\qquad \widetilde W''(-G_*)=W''(G_*).
\end{align*}
The corresponding translation functions are $-\psi_i$, so the
orthogonality conditions are unchanged.

In the cell nearest $f_j$, the limiting values of the other profiles
cancel the constant in $G_*$. Since $|t-f_l|\geq D/2$ for $l\ne j$,
by the decay of the profiles and \textbf{Lemma~\ref{lem:7-1}} we have
\begin{align*}
    |U-G_*|&\leq |U-g_j(t-f_j)|+|G_*-g_j(t-f_j)|\\
    &\leq C\mu+Ck e^{-\min_q\lambda_q D/2}=o_\epsilon(1)
\end{align*}
uniformly in $y,t$.
Next, for $z\perp\Phi_i$ denote by $h$ its $L^2$ projection onto the space spanned by the $\psi_i$. Since $\langle z,\psi_i\rangle=\langle z,\psi_i-\Phi_i\rangle$,
by \eqref{eqn:7-4} these inner products are bounded by $CM^CP\|z\|_2$ in absolute value.
By the estimates of $\int|\psi_i\psi_j|$ for $i\ne j$ in the proof of
\textbf{Lemma~\ref{lem:7-2}}, the Gram matrix of the $\psi_i$ converges
uniformly to $\sigma I$. Since their $H^1$ norms are independent of $y$, we obtain
$\|h\|_{H^1}\leq CM^CP\|z\|_2$. Writing $z=v+h$ and denoting the vertical quadratic
form by $Q_{G_*}$, by the boundedness of $W''(G_*)$ and Young's inequality we have
\begin{align*}
    Q_{G_*}(z)\geq c_0\|v\|_{H^1}^2
     -C\|v\|_{H^1}\|h\|_{H^1}-C\|h\|_{H^1}^2
    \geq \tfrac{c_0}{2}\|v\|_{H^1}^2-C'\|h\|_{H^1}^2 .
\end{align*}
Since $\|v\|_2^2=\|z\|_2^2-\|h\|_2^2$ and
$\|W''(U)-W''(G_*)\|_\infty=o_\epsilon(1)$,
we obtain \eqref{eqn:7-8} for sufficiently small $\epsilon$.

\proofstep{3} We now solve the equation on the orthogonal complement. To begin with,
we consider the equation in $B_T^m\times\R$ with zero boundary values in the
horizontal variables. The space of admissible functions is closed in $H^1$, since
$z\mapsto\langle z,\Phi_j\rangle$ is a bounded operator from $L^2(B_T^m\times\R)$ to
$L^2(B_T^m)$. For $\Omega_T=B_T^m\times\R$, by \eqref{eqn:7-8} we have
\begin{align*}
    Q_{U,T}(w)&:=\int_{\Omega_T}\big(|\nabla w|^2+W''(U)w^2\big)
         \geq\int_{\Omega_T}\big(|\nabla_y w|^2+cw^2\big),\\
    \int_{\Omega_T}|w_t|^2
       &\leq Q_{U,T}(w)+\|W''(U)\|_\infty\int_{\Omega_T}w^2
       \leq (1+c^{-1}\|W''(U)\|_\infty) Q_{U,T}(w).
\end{align*}
Since $H_0\in L^2(\Omega_T)$, we can apply the Lax--Milgram theorem.
For simplicity we write $w$ for the solution $w_T$ on this cylinder.

We next show that the solution satisfies an estimate independent of the radius of the
ball. For this purpose let's define $h_\delta=(\|w\|_2^2+\delta^2)^{1/2}$ and take
$\varphi(y) w/h_\delta$ as a test function, where $0\leq\varphi\in C_c^\infty(B_T^m)$. This function
satisfies all the orthogonality conditions. For any fixed $\delta>0$ the derivative of the
map $z\mapsto z/(\|z\|_2^2+\delta^2)^{1/2}$ on the Hilbert space $L^2(\R_t)$ has norm at most $2/\delta$.
The Sobolev chain rule in $y$ therefore bounds the horizontal derivatives in $L^2$, while the vertical derivative is
$\varphi w_t/h_\delta\in L^2$. The test is in the constrained $H^1$
space and has compact horizontal support. For a horizontal derivative
$\partial_i$, by the Cauchy--Schwarz inequality we have
\begin{align*}
    \left\langle\partial_iw,\partial_i(\varphi w/h_\delta)\right\rangle &= \partial_i\varphi\,\partial_i h_\delta
     +\frac{\varphi}{h_\delta}
          \big(\|\partial_i w\|_2^2-|\partial_i h_\delta|^2\big) \\
      &\geq\partial_i\varphi\,\partial_i h_\delta .
\end{align*}
The vertical and potential terms are at least
$c\varphi\|w\|_2^2/h_\delta$ by \eqref{eqn:7-8}.
We have $|\nabla h_\delta|\leq\|\nabla_yw\|_2$ and
$0\leq h_\delta-\|w\|_2\leq\delta$. In the horizontal term we may
write $\int\nabla\varphi\cdot\nabla h_\delta=-\int h_\delta\Delta\varphi$,
which converges to $-\int\|w\|_2\Delta\varphi$. Also
$\|w\|_2^2/h_\delta\longrightarrow\|w\|_2$ and $\|w\|_2^2/h_\delta\leq\|w\|_2$.
Hence, by applying the dominated convergence theorem on the support of $\varphi$, we
obtain $(-\Delta_y+c)\|w\|_2\leq\|H_0\|_2$ in the sense of distributions. For
$\beta=\alpha+1$ and $S=1+\epsilon^2|y|^2$ we have
\begin{align*}
    \frac{\Delta_y\mu^\beta}{\mu^\beta}
    =\epsilon^2\left(-\frac{\beta m}{S}
                 +\frac{\beta(\beta+2)(S-1)}{S^2}\right).
\end{align*}
Choose $\epsilon$ sufficiently small so that the absolute value of the above expression is
less than or equal to $c/2$. Then $(-\Delta_y+c)(2K\mu^\beta/c)\geq K\mu^\beta$. The map $v\mapsto\|v\|_2$ on $L^2(\R)$ is Lipschitz and vanishes
at zero. Hence $\|w\|_2\in H^1_0(B_T^m)$ by the zero boundary condition.
Taking $h=(\|w\|_2-2K\mu^\beta/c)_+$ as a test function in the difference
of the two inequalities, by approximation we obtain
$\int_{B_T^m}(|\nabla h|^2+ch^2)\leq0$. Thus $\|w\|_2\leq 2K\mu^\beta/c$ uniformly in $T$.

For any smooth horizontal cutoff function $\varphi$, taking $\varphi^2w$ as test function, we obtain
\begin{align*}
    \int\varphi^2|\nabla w|^2
    \leq C\int_{B_T^m}
    \big[(\varphi^2+|\nabla\varphi|^2)\|w\|_2^2
                +\varphi^2\|H_0\|_2\|w\|_2\big]\,dy .
\end{align*}
For each bounded horizontal ball $B$, choose $\varphi\in C_c^\infty(\R^m)$
equal to one on $B$. By the bounds for $\|w\|_2$ and $\|H_0\|_2$,
the right-hand side is bounded independently of $T$ for all sufficiently large $T$.
By a diagonal argument we may assume that $w_T\rightharpoonup w$ in $H^1(B\times\R)$ for every bounded
horizontal ball $B$. Since $\eta(y)\Phi_j(y,t)\in L^2(B\times\R)$ for $\eta\in C_c^\infty(B)$,
we have
\begin{align*}
    \int_B\eta\langle w,\Phi_j\rangle\dd y
    =\lim_{T\longrightarrow\infty}\int_B\eta\langle w_T,\Phi_j\rangle\dd y=0 .
\end{align*}
Thus $w$ satisfies the orthogonality conditions on almost every vertical line. Since any admissible test
function of compact horizontal support can be used for all sufficiently large $T$,
the limit satisfies the weak equation. For any measurable $E\subset B$, by weak lower
semicontinuity,
\begin{align*}
    \int_E\|w(y,\cdot)\|_2^2\,\dd y
    \leq \liminf_{T\longrightarrow\infty}\int_E\|w_T(y,\cdot)\|_2^2\,\dd y
    \leq (2K/c)^2\int_E\mu^{2\beta}\,\dd y .
\end{align*}
This implies the desired estimate almost everywhere.

It remains to prove uniqueness. If there are two such solutions, let's define
$h(y)=\|w_1(y,\cdot)-w_2(y,\cdot)\|_2$. By the same argument as for $h_\delta$ above,
we have $(-\Delta_y+c)h\leq0$. For each $s>0$, the function $(h-s)_+$ has compact
support, since $h\leq C\mu^\beta$ and $\mu(y)\longrightarrow0$. Taking this function as a test
function, we obtain
\begin{align*}
    \int |\nabla(h-s)_+|^2+c\int h(h-s)_+\leq0 .
\end{align*}
Letting $s\downarrow0$, we obtain $h=0$. This proves uniqueness. By uniqueness, the solution depends linearly on $H_0$.
\end{proof}

\subsection{Solving the nonlinear equation}\label{subsec:7-4}

Let's define $\Psi a=\sum_{i=0}^{k-1} a_i\Theta_i$. We use the same basis
for the proof of existence and the proof of stability.

\begin{proposition}[Existence of an entire solution]\label{prop:7-1}
Assume that $k\geq2$ and $d=m-2\geq4\Lambda_k$. For all sufficiently small
$\epsilon>0$, there is a smooth solution $u$ of $\Delta u=W'(u)$
with $|u|\leq1$, radial in $y$, such that
\begin{align*}
    u=U+\Psi a+w,\qquad |a(y)|\leq C\mu(y)^{7/4},\qquad
    |w(y,t)|\leq C\mu(y)^{11/4}.
\end{align*}
\end{proposition}
\begin{proof}
\proofstep{1} We first derive the equations for the two components of
the correction. By \eqref{eqn:7-4} and the definition of $\Theta_i$, we have
\begin{align*}
    \|\Theta_i\|_{2,\infty}
    \leq\sum_{j=1}^k |(e_i)_j|
          \big(\|\psi_j\|_{2,\infty}+CM^C\mu^2\big)\leq C,
    \qquad \|\nabla_y\Theta_i\|_2\leq C\mu .
\end{align*}

For later integrations by parts, fix $\epsilon>0$ and a bounded horizontal ball $B$.
Since the $q_j$ are bounded on $B$, for $|t|$ sufficiently large we are
in an outer half-cell. There, with $j=1$ or $k$ and $\ell$ the adjacent gap,
$z=t-q_j$ and $p_{\rm out}=-p_\ell$ (that is, $-s_1$ below
$q_1$ and $s_k$ above $q_k$), by \eqref{eqn:7-2} we have
\begin{align*}
    U_\tau=g_j(z)+\rho_j B_j(z)+P_\ell H_{-p_{\rm out}}(-|z|),
    \qquad B_j(z)=-zg_j'(z)/2 .
\end{align*}
By \eqref{eqn:7-1} and the decay of $g_j'$,
$|B_j^{(a)}(z)|+|H_{-p_{\rm out}}^{(a)}(-|z|)|
\leq C(1+|z|)e^{-\lambda_{p_{\rm out}}|z|}$ for $0\leq a\leq2$.
Since the coefficients and the derivatives of the arguments are bounded on $B$,
by differentiating first in a shift and then in $y,t$, we have
\begin{align*}
    |\Theta_i|+|\nabla\Theta_i|
    \leq C_{B,\epsilon}(1+|t|)e^{-\min(\lambda_+,\lambda_-)|t|}.
\end{align*}

For any $v$ we have
\begin{align*}
    S(U+v)=\mathcal R-Lv-\big[W'(U+v)-W'(U)-W''(U)v\big].
\end{align*}
We look for a solution of the form $v=\Psi a+w$. For pairs radial in
the horizontal variables, the norm is defined by
\begin{align*}
    \|(a,w)\|_*=\operatorname*{ess\,sup}_{y}
    \max\{\mu^{-\alpha}|a|,\ \mu^{-\alpha-1}|\nabla a|,\
                 \mu^{-\alpha-1}\|w\|_2\}.
\end{align*}
We take $a\in W^{1,\infty}_{\rm loc}(\R^m;\R^k)$ with its locally Lipschitz representative, and
$w\in L^\infty_{\rm loc}(\R^m;L^2(\R))$, with finite norm as above.
We require $\langle w,\Theta_i\rangle=0$ for almost every $y$.

We claim that these pairs form a Banach space. Indeed, if we take a Cauchy sequence,
then its first components converge locally in $W^{1,\infty}$ to some $a$, and its
second components converge locally in $L^\infty_y(L^2_t)$ to some $w$. By passing to
the limit in the weighted estimates and the constraints, we obtain the claim.

For any pair in the closed unit ball, the truncation of $w$ is defined by $w_c=\max(-\mu^\alpha,\min(w,\mu^\alpha))$. Let's
define $z_c=\Psi a+w_c$ and
\begin{align*}
    D_0=\mathcal R-\{W'(U+z_c)-W'(U)-W''(U)z_c\}.
\end{align*}
To derive the projected equations, let's define
$N_{ij}=\langle\Theta_i,\Theta_j\rangle$,
$C_{ij}=\langle\Theta_i,\nabla_y\Theta_j\rangle$ and
$T_{ij}=\langle\Theta_i,L\Theta_j\rangle$. The error in the direction of the $j$th
eigenvector is defined by $J_j^*=e_j\cdot(J_1,\ldots,J_k)$. Since $D_we_j=l_je_j$, by
\textbf{Lemma~\ref{lem:7-2}} we have
\begin{align*}
    (L+V_j)\Theta_j&=J_j^*, \\
      \|J_j^*\|_{2,\infty}&\leq C\mu^{3-\xi}, \\
      |\langle\Theta_i,J_j^*\rangle|&\leq C\mu^{4-\xi}.
\end{align*}
Since $V\asymp\mu^2$ and the $e_i$ form an orthonormal basis, we have
\begin{align*}
    \begin{gathered}
    |N-\sigma I|\leq C\mu^{2-\xi},\qquad
    |C_{ij}|\leq C\mu^{3-\xi},\qquad
    \langle L\Theta_i,w\rangle=\langle J_i^*,w\rangle,\\
    T_{ij}+\sigma V_i\delta_{ij}
    =\langle\Theta_i,J_j^*\rangle
         -V_j(N_{ij}-\sigma\delta_{ij})=O(\mu^{4-\xi}) .
    \end{gathered}
\end{align*}
Here we use the orthogonality of $w$ before truncation.
In particular, for all sufficiently small $\epsilon$, we have $N\geq(\sigma/2)I$.

For each $(a,w)$ in the closed unit ball, its image is defined to
be the pair of solutions in \textbf{Lemma~\ref{lem:7-3}} for the
following data computed at $(a,w)$. In each equation $i$ is fixed
and we sum over $j$ from $0$ to $k-1$.
\begin{align*}
    \sigma F_i={}&\langle\Theta_i,D_0\rangle-\langle L\Theta_i,w\rangle
    -(T_{ij}+\sigma V_i\delta_{ij})a_j
    -(C_{ji}-C_{ij})\cdot\nabla a_j,\\
    \sigma G_i={}&(N_{ij}-\sigma\delta_{ij})\nabla a_j
                         -2\langle\nabla_y\Theta_i,w\rangle,\\
    H_0={}&D_0-\sum_j a_j(L+V_j)\Theta_j
                        +2\sum_j\nabla a_j\cdot\nabla_y\Theta_j .
\end{align*}
We now verify the formula for the projection onto $\Theta_i$. By the product rule and
the identity $\nabla N_{ij}=C_{ij}+C_{ji}$, we have in the sense of distributions
\begin{align*}
    \langle\Theta_i,L(\Psi a)\rangle
    &=-N_{ij}\Delta a_j-2C_{ij}\cdot\nabla a_j+T_{ij}a_j\\
    &=-\operatorname{div}(N_{ij}\nabla a_j)
          +(C_{ji}-C_{ij})\cdot\nabla a_j+T_{ij}a_j .
\end{align*}
Here it suffices to assume that $w$ is locally square integrable in $y$ with values
in $L^2(\R_t)$. Hence, for $\gamma\in C_c^\infty(\R^m)$, the projection of $Lw$ is
defined by duality. Since $\langle\Theta_i,w\rangle=0$, we have
\begin{align*}
    \langle\Theta_i,Lw\rangle[\gamma]
    &:=\int_{\R^m}\langle w,L(\gamma\Theta_i)\rangle\dd y\\
    &=\int_{\R^m}
    \big(\gamma\langle L\Theta_i,w\rangle
        -2\nabla\gamma\cdot\langle\nabla_y\Theta_i,w\rangle\big)\dd y .
\end{align*}
Indeed the omitted term is $-(\Delta\gamma)\langle\Theta_i,w\rangle$.
All products are integrable by \eqref{eqn:7-4}--\eqref{eqn:7-6}.
For $w\in H^1(B\times\R)$ on each bounded horizontal ball,
this pairing agrees with the weak form tested against $\gamma\Theta_i$,
by integration by parts with cutoffs in $t$. Thus the contribution
besides $\langle L\Theta_i,w\rangle$ is
$2\operatorname{div}\langle\nabla_y\Theta_i,w\rangle$. With
$F_i,G_i$ defined above, the full projected identity is
\begin{align*}
    \langle\Theta_i,L(\Psi a+w)-D_0\rangle
    =\sigma\big[(-\Delta_y-V_i)a_i-F_i-\operatorname{div}G_i\big].
\end{align*}

For a constrained test function $\zeta$ as in \textbf{Lemma~\ref{lem:7-3}}(2),
the product rule and \eqref{eqn:7-4} imply
$\langle\Theta_j,\zeta\rangle\in H^1(\R^m)$ with compact support.
Hence
\begin{align*}
    \langle-\Theta_j\Delta a_j,\zeta\rangle
    =\int_{\R^m}\nabla a_j\cdot\nabla\langle\Theta_j,\zeta\rangle\dd y=0 .
\end{align*}
Moreover, we have $\langle V_j\Theta_j,\zeta\rangle=0$. Thus we obtain the formula
for $H_0$ without using any estimate for the second derivatives of $a_j$.

We claim that the map thus defined preserves radial symmetry. Indeed, since $f_j$,
$|\nabla f_j|^2$ and the midpoints are radial in $y$, we have
$U_\tau(Oy,t)=U_\tau(y,t)$ for all $O\in O(m)$. By differentiating with respect to
$\tau$, we obtain the same identity for each mode. If the data are radial, then
$F_i,H_0$ are radial and $G_i(Oy)=OG_i(y)$. For the scalar equations we take the
radial solutions of \textbf{Lemma~\ref{lem:7-3}}(1). Since both the constrained equation for
$w$ and the weighted estimate are invariant under rotations, by uniqueness we have
$w(Oy,t)=w(y,t)$.

\proofstep{2} We now prove that this map is a contraction of the closed unit
ball into itself. Since both solution operators in
\textbf{Lemma~\ref{lem:7-3}} are linear, it suffices to estimate
the differences of the data and their values at $(a,w)=(0,0)$.

We now consider two distinct pairs in the closed unit ball. We use a tilde to
distinguish the second pair and denote the difference by $\delta$. Let's define
$b=\|(\delta a,\delta w)\|_*$. Since the truncation is $1$-Lipschitz, we have
\begin{align*}
    \|\delta w_c\|_2\leq b\mu^{\alpha+1},\qquad
    \|\delta(\Psi a)\|_{2,\infty}\leq Cb\mu^\alpha .
\end{align*}
Since $|z_c|+|\widetilde z_c|\leq C\mu^\alpha$, by Taylor's formula we have
\begin{align*}
    \|\delta D_0\|_2&\leq Cb\mu^{2\alpha}, \\
      |\langle\Theta_i,\delta D_0\rangle|
      &\leq Cb(\mu^{2\alpha+1-\xi}+\mu^{3\alpha}).
\end{align*}
To see why the second estimate holds, we consider separately the quadratic terms
involving only $a$. Their coefficients satisfy $\frac12\langle W'''(U)\Theta_j\Theta_l,\Theta_i\rangle
=O(\mu^{1-\xi})$ by \eqref{eqn:7-7}.
For instance, the mixed quadratic term in the difference is a sum
of products $\delta(\Psi a)w_c$ and
$(\Psi\widetilde a)\delta w_c$. The absolute value of their pairing with $W'''(U)\Theta_i$ is bounded by $Cb\mu^{2\alpha+1}$. The difference of the two $w_c^2$
terms is bounded by
$C(\|w_c\|_2+\|\widetilde w_c\|_2)\|\delta w_c\|_2
\leq Cb\mu^{2\alpha+2}$.
For the cubic remainder $R(s)$ of $W'(U+s)$ after the quadratic
term, we have $|R'(s)|\leq C|s|^2$. Hence
\begin{align*}
    |\langle\Theta_i,R(z_c)-R(\widetilde z_c)\rangle|
      &\leq C\|\Theta_i\|_2\mu^{2\alpha}\|z_c-\widetilde z_c\|_2
        \leq Cb\mu^{3\alpha}.
\end{align*}
Combining these estimates with \eqref{eqn:7-5}--\eqref{eqn:7-6} and substituting
into the right-hand sides, we obtain
\begin{align*}
    |\delta F_i|/(Cb)&\leq
    \mu^{2\alpha+1-\xi}+\mu^{3\alpha}+\mu^{\alpha+4-\xi},\\
    |\delta G_i|/(Cb)&\leq\mu^{\alpha+3-\xi}+\mu^{\alpha+2},\\
    \|\delta H_0\|_2/(Cb)&\leq\mu^{2\alpha}+\mu^{\alpha+3-\xi}+\mu^{\alpha+2}.
\end{align*}
With $\alpha=7/4$ and $\xi=1/8$, we divide each inequality by the weight in the
corresponding linear estimate. Since $0<\mu\leq\epsilon\leq1$, it suffices to keep
the smallest exponent in each inequality. Thus we obtain
\begin{align*}
    \frac{|\delta F_i|}{\mu^{\alpha+2}}&\leq Cb\mu^{\alpha-1-\xi}
        =Cb\mu^{5/8}, \\
      \frac{|\delta G_i|}{\mu^{\alpha+1}}&\leq Cb\mu, \\
      \frac{\|\delta H_0\|_2}{\mu^{\alpha+1}}&\leq Cb\mu^{\alpha-1}
        =Cb\mu^{3/4}.
\end{align*}
If the pair is zero, then only $\mathcal R$ and its projections remain. By
\eqref{eqn:7-6}, after division by the weights the corresponding exponents are
$3-\xi-(\alpha+1)=1/8$ and $4-\xi-(\alpha+2)=1/8$. Hence, by taking the second pair
to be zero in the difference estimates, we see that the data satisfy the hypotheses
of \textbf{Lemma~\ref{lem:7-3}} throughout the unit ball.
Hence the Lipschitz constant of the map is at most $C\epsilon^{5/8}$ and the norm of
the image of the origin is at most $C\epsilon^{1/8}$. If $\epsilon$ is sufficiently small, then both are less than $1/2$.
The map is therefore a contraction of the closed unit ball into itself,
and has a unique fixed point there.

We next show that at this fixed point the equation $L(\Psi a+w)=D_0$ holds for every
smooth compactly supported test function $\zeta$. Let's define
$\beta_i=(N^{-1})_{ij}\langle\Theta_j,\zeta\rangle$. Then $\zeta-\Psi\beta$ belongs
to the constrained $H^1$ space and $\beta$ has compact horizontal support. Taking
$\zeta-\Psi\beta$ as a test function in the equation on the orthogonal complement and
$\beta_i$ in the scalar equations, we obtain the assertion by adding the resulting
identities. To justify this choice, note that the decay estimate in Step~1 permits
differentiation of $N$ under the integral and ensures
$\Theta_i\in H^1(B\times\R)$ on each bounded horizontal ball.
Thus $\beta$ is $C^1$ with compact support and $\Psi\beta\in H^1$.
We may use $\beta$ in the scalar equations by approximation since the radial
solutions satisfy these equations in the sense of distributions on $\R^m$.

\proofstep{3} It remains to show that the truncation leaves the solution unchanged.
To this end we evaluate the coefficients of the translation modes at an arbitrary
point $X_0=(y_0,t_0)$ and keep these values fixed. Let's define $\mu_0=\mu(y_0)$ and
$Z=w+\Psi(a-a(y_0))$. In $B_2(X_0)$ the weights are comparable, since
\begin{align*}
    |\nabla_y\log\mu|=\frac{\epsilon^2|y|}{1+\epsilon^2|y|^2}
    \leq\epsilon/2,\qquad e^{-\epsilon}\mu_0\leq\mu(y)\leq e^{\epsilon}\mu_0 .
\end{align*}
For the locally Lipschitz representative of $a$, by the gradient bound on $B_2(y_0)$ we
have $|a(y)-a(y_0)|\leq C\mu_0^{11/4}|y-y_0|$.
Since $\|\Theta_i\|_2\leq C$, by integrating in $y$ we have
\begin{align*}
    \int_{B_2(X_0)}|Z|^2
    \leq 2\int_{B_2(y_0)}
        \big(\|w(y,\cdot)\|_2^2+C|a(y)-a(y_0)|^2\big)\,\dd y
    \leq C\mu_0^{11/2}.
\end{align*}
By the definition of $D_0$, \eqref{eqn:7-6}, and
$\|L\Theta_i\|_\infty\leq C\mu^2$,
\begin{align*}
    K:=\|LZ\|_{L^\infty(B_2)} &=\big\|D_0-\textstyle\sum_i a_i(y_0)L\Theta_i\big\|_{L^\infty(B_2)} \\
      &\leq C(\mu_0^{23/8}+\mu_0^{7/2}+\mu_0^{15/4}) \\
      &\leq C\mu_0^{11/4}.
\end{align*}
The three powers on the right-hand side come from $\mathcal R$, the quadratic
remainder in $z_c$ and the terms with constant coefficients $a_i(y_0)$, respectively.

Since $W''(U)$ is uniformly bounded and $LZ$ is bounded by $K$,
the interior local boundedness estimate \cite[Theorem~8.17]{GT},
applied to $Z$ and $-Z$ with operator $-L$, $p=2$ and $q>n$, implies
\begin{align*}
    \|Z\|_{L^\infty(B_1(X_0))}
        &\leq C\big(\|Z\|_{L^2(B_2(X_0))}+\|LZ\|_{L^{q/2}(B_2(X_0))}\big)\\
        &\leq C\mu_0^{11/4}.
\end{align*}
Take $p_0>n$. Since $Z$ and $\Delta Z$ are locally bounded, by the interior $W^{2,p_0}$ estimate for the
Poisson equation and the Sobolev embedding theorem, $Z\in C^{1,1-n/p_0}_{\rm loc}$ \cite[Chapters~7 and~9]{GT}.
In particular $w=Z-\Psi(a-a(y_0))$ is continuous. At $X_0$ we have $Z=w$. If $C\epsilon<1$, then $|w(X_0)|<\mu_0^{7/4}$ at every point. Thus $w_c=w$
and $u=U+\Psi a+w$ satisfies $\Delta u=W'(u)$ weakly.

Since $u=U+Z+\sum_i a_i(y_0)\Theta_i$ near $X_0$, it is locally $C^{1,1-n/p_0}$.
By the interior Schauder estimates \cite[Chapter~6]{GT}, we have $u\in C^\infty$.

Finally, $\|u\|_\infty\leq2+C\epsilon^\alpha$ by \textbf{Lemma~\ref{lem:7-1}}
and the bounds for $a$, $\Theta_i$ and $w$.
Since the extension of $W$ chosen in \textbf{Section~\ref{sec:1}} satisfies
$sW'(s)>0$ for $|s|>1$, by \cite[Lemma~A.2(2)]{PartI} we have $|u|\leq1$.
\end{proof}

\subsection{Stability, the zero set and the blowdown}\label{subsec:7-5}

\begin{proof}[Proof of \textbf{Theorem~\ref{thm:1-2}(i)}]
Fix $p$ and assume $d\geq4\Lambda_k(p)$. Let $u$ be the solution
in \textbf{Proposition~\ref{prop:7-1}}.

\proofstep{1} We first estimate the quadratic form. We use the notation
$N_{ij},C_{ij},T_{ij},J_j^*$ in Step~1 of the proof of
\textbf{Proposition~\ref{prop:7-1}}. For a function $U$, the bilinear
form is defined by $Q_U(v,z)=\int(\nabla v\cdot\nabla z+W''(U)vz)$.
For $\zeta\in C_c^\infty(\R^{m+1})$,
let's define
\begin{align*}
    b_i=(N^{-1})_{ij}\langle\Theta_j,\zeta\rangle,\qquad
    z=\zeta-\Psi b,\qquad \langle\Theta_i,z\rangle=0.
\end{align*}
We sum over repeated indices. Since the change of basis from the
$\Phi_j$ to the $\Theta_i$ is orthogonal, $z$ is orthogonal to each
$\Phi_j$ and \eqref{eqn:7-7} holds also for the $\Theta_i$.
As in Step~2 of the proof of \textbf{Proposition~\ref{prop:7-1}},
we have $b\in C_c^1(\R^m;\R^k)$ and $\Psi b,z\in H^1$.
No radial symmetry of $b$ is needed. By the two projection
identities in Step~1 of that proof, with $a=b$ and $w=z$, testing
against $b_i$ by approximation in $H^1$ and using
$\langle L\Theta_i,z\rangle=\langle J_i^*,z\rangle$, we have
\begin{align*}
    Q_U(\Psi b,\Psi b)
    &=\int_{\R^m}\big[N_{ij}\nabla b_i\cdot\nabla b_j
       +b_i(C_{ji}-C_{ij})\cdot\nabla b_j+T_{ij}b_i b_j\big]\,dy,\\
    Q_U(\Psi b,z)
    &=\int_{\R^m}\big[b_i\langle J_i^*,z\rangle
            -2\nabla b_i\cdot\langle\nabla_y\Theta_i,z\rangle\big]\,dy.
\end{align*}

Let's define $\mathcal V=W''(u)-W''(U)$. Recall that $\alpha=7/4$
and $\xi=1/8$. We use the smooth extension in
\textbf{Subsection~\ref{subsec:1-1}}. Since $|U|\leq2$ and $|u|\leq1$,
by Taylor's formula we have
\begin{align*}
    |\mathcal V-W'''(U)(u-U)|
    \leq \tfrac12\|W^{(4)}\|_{L^\infty([-2,2])}|u-U|^2.
\end{align*}
Thus by $u-U=\Psi a+w$ and \eqref{eqn:7-7} we have
\begin{align*}
    \|\mathcal V\|_\infty&\leq C\mu^\alpha,\\
    |\langle\mathcal V\Theta_i,\Theta_j\rangle|
    &\leq \sum_l |a_l|\,|\langle W'''(U)\Theta_l\Theta_i,\Theta_j\rangle|
        +C(\mu^{\alpha+1}+\mu^{2\alpha})\\
    &\leq C(\mu^{\alpha+1-\xi}+\mu^{\alpha+1}+\mu^{2\alpha})
     \leq C\mu^{21/8}.
\end{align*}
By \eqref{eqn:7-8} we have
$Q_u(z,z)\geq(c-C\epsilon^\alpha)\int\|z\|_2^2\,dy$.
Using the estimates on $C_{ij}$, $J_i^*$ and $\nabla_y\Theta_i$,
by Young's inequality we obtain
\begin{align*}
    |b_i(C_{ji}-C_{ij})\cdot\nabla b_j|
    &\leq C\mu^{3-\xi}|b|\,|\nabla b|
     \leq C\mu^{3/4}|\nabla b|^2+C\mu^5|b|^2,\\
    2|Q_u(\Psi b,z)|
    &\leq C\int\big[(\mu^{3-\xi}+\mu^\alpha)|b|+\mu|\nabla b|\big]\|z\|_2\,dy\\
    &\leq \frac c2\int\|z\|_2^2\,dy
       +C\int(\mu^{2\alpha}|b|^2+\mu^2|\nabla b|^2)\,dy .
\end{align*}
Since $N=\sigma I+O(\mu^{2-\xi})$,
$T_{ij}=-\sigma V_i\delta_{ij}+O(\mu^{4-\xi})$ and
$V_i=l_iV/2\leq dV/8$, for small $\epsilon$ we conclude that
\begin{align*}
    \sigma^{-1}Q_u(\zeta)\geq
    \int_{\R^m}\Big[(1-C\mu^{3/4})|\nabla b|^2
          -\Big(\frac d8 V+C\mu^{21/8}\Big)|b|^2\Big]\,dy.
\end{align*}

\proofstep{2} We prove that this last integral is nonnegative, including
when $d=4\Lambda_k(p)$. Let's define $Y=\epsilon y$, $s=|Y|^2$,
$T=1+s$ and $v(Y)=b(Y/\epsilon)$. Since $\mu=\epsilon T^{-1/2}$
and $V=\epsilon^2 e^{-\phi(|Y|)}$, we have
\begin{align*}
    C\mu^{3/4}&\leq E:=\eta T^{-1/4},\qquad
    C\epsilon^{-2}\mu^{21/8}\leq\eta T^{-5/4},\qquad
    \eta=C\epsilon^{5/8}.
\end{align*}
Thus, after division by $\epsilon^{2-m}$, it suffices to prove
\begin{align*}
    \int_{\R^m}(1-E)|\nabla v|^2\,dY\geq
    \int_{\R^m}\Big(\frac d8 e^{-\phi}+\eta T^{-5/4}\Big)|v|^2\,dY .
\end{align*}

For $F=T^{-d/4}$, by direct differentiation we have
\begin{align*}
    T^2\Big(-\frac{\Delta F}F-\frac d8 e^{-\phi}\Big)
    =\frac{dm}{2}+\frac{d^2s}{4}-\frac d8(1+s)^2 e^{-\phi}
    \geq\frac{7d}{8}.
\end{align*}
Indeed, by \textbf{Lemma~\ref{lem:6-1}}, if $s\geq2d$ then
$e^{-\phi}\leq2d/s$ and the right-hand side before the inequality is at least
$d-d^2/(4s)\geq7d/8$. If $0\leq s\leq2d$, then by $e^{-\phi}\leq1$
we obtain a concave quadratic polynomial with endpoint values $dm/2-d/8$
and $7d/8$.

To control the error at infinity, let's define $q=\tfrac12 T^{-1/4}$ and
$Z=F(1-q)>0$. Since $\nabla\log F=-dY/(2T)$ and $\nabla q=-qY/(2T)$,
we have
\begin{align*}
    \Delta q+2\nabla\log F\cdot\nabla q
    &=\frac q{T^2}\Big(-\frac{mT}{2}+\frac{5s}{4}+\frac{ds}{2}\Big)
     =\frac q{T^2}\Big(-\frac m2+\frac s4\Big),\\
    T^2\Big(-\frac{\Delta Z}Z-\frac d8 e^{-\phi}\Big)
    &\geq\frac{7d}{8}+\frac q{1-q}\Big(-\frac m2+\frac s4\Big)\\
    &\geq\frac{7d}{8}-\frac m2+\frac{s}{8T^{1/4}}
     \geq\frac{T^{3/4}}8.
\end{align*}
Here $q\leq1/2$ and $7d/8-m/2=3d/8-1\geq2$.
Since $4T\partial_s\log Z=-d+q/(1-q)<0$, both $Z$ and $E$ decrease in $s$,
so $\nabla E\cdot\nabla Z\geq0$. Using $T e^{-\phi}\leq1+2d$, we obtain
\begin{align*}
    -\frac{\operatorname{div}((1-E)\nabla Z)}Z-\frac d8 e^{-\phi}
    &\geq\frac{1-E}{8T^{5/4}}-\frac d8 E e^{-\phi}\\
    &\geq\frac{1-\eta-d(1+2d)\eta}{8T^{5/4}}
     \geq\eta T^{-5/4}
\end{align*}
for sufficiently small $\epsilon$. By \eqref{eq:ground-state}
with $a=1-E$ and $\psi=v_i/Z$, summing over the components and
using the compact support of $v$, we have
\begin{align*}
    \int(1-E)|\nabla v|^2
    =\int(1-E)Z^2|\nabla(v/Z)|^2
       +\int\frac{-\operatorname{div}((1-E)\nabla Z)}Z |v|^2 .
\end{align*}
This proves the desired inequality. Consequently $Q_u(\zeta)\geq0$,
and the same holds for every $\zeta\in C_c^1$ by approximation.

\proofstep{3} We show that the zero set consists of $k$ ordered graphs.
Recall that $U=U_0$, so $q_j=f_j$ and
$g_j(z)=g(s_jz)$ with $s_j=(-1)^{j-1}p$.
For $X=(y,t)$, choose $j$ such that $f_j(y)$ is nearest to $t$.
We claim that
\begin{align}\label{eqn:7-9}
   |u(X)-g_j(t-f_j(y))|
   +|\nabla u(X)-g_j'(t-f_j(y))e_n|\leq C\mu(y).
\end{align}
The estimate for $u$ follows from \textbf{Lemma~\ref{lem:7-1}},
\eqref{eqn:7-4} and \textbf{Proposition~\ref{prop:7-1}}.
For the gradient, we compare $u$ in $B_1(X)$ with the exact solution
$G(y',t')=g_j(t'-f_j(y))$, keeping $y$ fixed.
Since $|\nabla\log\mu|\leq\epsilon$ and $|\nabla f_l|\leq C\mu$,
for $(y',t')\in B_1(X)$ we have
\begin{align*}
   e^{-\epsilon}\leq\mu(y')/\mu(y)\leq e^\epsilon,\qquad
   |f_l(y')-f_l(y)|\leq Ce^\epsilon\mu(y).
\end{align*}
If $f_j(y')$ is still nearest to $t'$, then $|u(y',t')-G(y',t')|\leq C\mu(y)$
since $g_j'$ is bounded. Otherwise, since the minimum gap tends to infinity,
we have crossed just one midpoint, say that of gap $i$. Both $t'$ and
the midpoint at $y'$ differ from the midpoint at $y$ by at most a fixed
constant. Thus both profiles at $t'$ differ from $p_i$ by at most
$C e^{-\lambda_i D_i(y)/2}=C\sqrt{h_iV(y)/K_i}\leq C'\mu(y)$
by \textbf{Proposition~\ref{prop:6-1}}. Consequently
$\|u-G\|_{L^\infty(B_1(X))}\leq C\mu(y)$ in either case.
Since $\Delta(u-G)=W'(u)-W'(G)$, by the interior gradient estimate we have
\begin{align*}
    |\nabla(u-G)(X)|\leq C\big(\|u-G\|_{L^\infty(B_1(X))}
                +\|\Delta(u-G)\|_{L^\infty(B_1(X))}\big)\leq C\mu(y).
\end{align*}

If $|t-f_j(y)|\geq1$ for the nearest height, then by \eqref{eqn:7-9}
we have
\begin{align*}
    |u(y,t)|\geq\min\{g(1),-g(-1)\}-C\epsilon>0
\end{align*}
for all sufficiently small $\epsilon$. In the $j$th strip
$|t-f_j(y)|\leq1$
we have $s_j\partial_tu\geq\frac12\min_{[-1,1]}g'>0$, and the values
of $u$ at $f_j(y)\pm1$ have opposite signs. Hence there is exactly one
zero on each vertical segment of this strip. By the implicit function
theorem these zeros form a smooth entire graph. Since $s_1=p$, we have
$p\,u>0$ between the first two graphs.

\proofstep{4} We prove that $V_R\longrightarrow k|P|$ for
$P=\R^m\times\{0\}$. In the cell nearest $f_j(y)$
let's define $K(y,t)=g_j'(t-f_j(y))$. Since
$2W(g_j)=(g_j')^2$ and $|W'(g_j)|\leq C|g_j'|$ by the nondegeneracy
of both wells, by Taylor's formula and \eqref{eqn:7-9} we have
\begin{align*}
    |e_u-K^2|&\leq \tfrac12\big||\nabla u|^2-K^2\big|
                    +|W(u)-W(g_j(t-f_j))|\\
              &\leq C\big(\mu|K|+\mu^2\big).
\end{align*}
Fix a continuous test function $\zeta(X,S)$ supported in $|X|\leq L$.
Since $\int_\R |K(y,t)|\,dt\leq\sum_j\int_\R |g_j'|=2k$
and $\mu\leq|y|^{-1}$ for $y\ne0$, we obtain
\begin{align*}
    \int_{B_{LR}^m\times[-LR,LR]}|e_u-K^2|
    &\leq C_L\int_0^{LR}(r^{m-2}+Rr^{m-3})\,dr
     \leq C_L R^{m-1}.
\end{align*}
Thus replacing $e_u$ by $K^2$ in $V_R(\zeta)$ introduces an error
of order $O_\zeta(R^{-1})$.

Let $I_j(y)$ be the interval of $z=t-f_j(y)$ corresponding to the $j$th cell,
and write $S_u=(\nabla u)^\perp$ with the convention of
\textbf{Section~\ref{sec:1}} at critical points. With $y=RY$ and $t=f_j(RY)+z$,
we have
\begin{align*}
    \sigma V_R(\zeta)
    &=\sum_{j=1}^k\int_{|Y|\leq L}\int_{I_j(RY)}
        \zeta\big((Y,t/R),S_u(RY,t)\big)|g_j'(z)|^2\,dz\,dY+o(1).
\end{align*}
For fixed $Y\ne0$ and $z\in\R$, by \textbf{Proposition~\ref{prop:6-1}},
$t/R\to0$ and $z\in I_j(RY)$ for all sufficiently large $R$.
By \eqref{eqn:7-9} we have
$\nabla u(RY,t)\to g_j'(z)e_n\ne0$, so $S_u(RY,t)\to P$.
Since $|g_j'|^2$ is integrable with integral $\sigma$, by the dominated
convergence theorem we obtain
\begin{align*}
    \lim_{R\to\infty}V_R(\zeta)=k\int_{\R^m}\zeta((Y,0),P)\,dY .
\end{align*}
This proves existence for the prescribed first well.

Choose $p$ with $\Lambda_k(p)=\Lambda_{k,W}$. If $n\geq n_{k,W}$,
then $n-3\geq4\Lambda_k(p)$ and the construction applies.
Conversely, any globally stable solution is stable outside a ball.
If $V_{R_j}\longrightarrow k|P|$, then each $z\in P\setminus\{0\}$
is a regular point of multiplicity $k$. Thus by \eqref{eqn:1-4},
proved in \textbf{Section~\ref{sec:5}}, we have $n\geq n_{k,W}$.
\end{proof}

\section*{Acknowledgments} 
	 C. Gui and M. Zhao were supported by the National Natural Science Foundation of China (Grant No. 12531010). C. Gui was also supported by University of Macau research grants CPG2024-00016-FST, CPG202500032-FST, CPSRG20263-0002711-FST, MYRG-GRG2023- 00139-FST-UMDF, UMDF Professorial Fellowship of Mathematics, Macao SAR FDCT0003/2023/RIA1 and Macao SAR FDCT0024/2023/RIB1. Yong Liu was supported by the National Key R\&D Program of China under grant 2022YFA1005400 and by the National Natural Science Foundation of China under grant 12471204. Kelei Wang was supported by the National Key R\&D Program of China under grant 2022YFA1005602 and by NSFC grants 12425108 and 12221001. The research of J.~Wei is partially supported by GRF of RGC of Hong Kong entitled ``On critical and supercritical Fujita equation''. M. Zhao was also supported by the Sichuan Province Science and Technology Program (Grant No. 2025ZYD0157).
	
	\begin{samepage}
	\noindent\textbf{Declaration of AI usage}
The authors used ChatGPT 6.2 to explore the proof.   The authors independently
verified theorem statements and proofs and take full responsibility
for the contents of the paper.
	\par
	\end{samepage}


\begin{thebibliography}{99}

\bibitem{DKPW}
M. del Pino, M. Kowalczyk, F. Pacard and J. Wei,
\emph{Multiple-end solutions to the Allen--Cahn equation in $\R^2$},
J. Funct. Anal. \textbf{258} (2010), no.~2, 458--503.

\bibitem{Devyver}
B. Devyver, \emph{On the finiteness of the Morse index for Schr\"odinger operators},
Manuscripta Math. \textbf{139} (2012), 249--271.

\bibitem{GT}
D. Gilbarg and N.~S. Trudinger, \emph{Elliptic partial differential
equations of second order}, Classics in Mathematics, Springer,
Berlin, 2001.

\bibitem{HT}
J. E. Hutchinson and Y. Tonegawa,
\emph{Convergence of phase interfaces in the van der Waals--Cahn--Hilliard theory},
Calc. Var. Partial Differential Equations \textbf{10} (2000), 49--84.

\bibitem{PartI}
C. Gui, J. Jin, Y. Liu, K. Wang, J. Wei and M. Zhao,
\emph{Finite Morse index solutions of the Allen--Cahn equation I: Natural energy growth in every dimension}, \href{https://arxiv.org/abs/2612.20838}{arXiv:2612.20838}.

\bibitem{Liu}
Y. Liu, T. Luo, K. Wang, J. Wei, Y. Wei and K. Wu,
\emph{Sheeting property and rigidity for stable solutions to the Allen--Cahn equation},
\href{https://arxiv.org/abs/2610.08499v1}{arXiv:2610.08499v1}.

\bibitem{Modica}
L. Modica, \emph{A gradient bound and a Liouville theorem for nonlinear Poisson equations},
Comm. Pure Appl. Math. \textbf{38} (1985), 679--684.

\bibitem{TodaWang}
K. Wang, \emph{Stable and finite Morse index solutions of Toda system},
J. Differential Equations \textbf{268} (2019), no.~1, 60--79.

\bibitem{Landkof}
N. S. Landkof, \emph{Foundations of modern potential theory},
Grundlehren der mathematischen Wissenschaften, vol.~180,
Springer-Verlag, Berlin, 1972.

\bibitem{BGP}
E. Berchio, F. Gazzola and D. Pierotti,
\emph{Gelfand type elliptic problems under Steklov boundary conditions},
Ann. Inst. H. Poincar\'e Anal. Non Lin\'eaire \textbf{27} (2010), no.~1, 315--335.

\bibitem{FS}
R.~L. Frank and R. Seiringer,
\emph{Non-linear ground state representations and sharp Hardy inequalities},
J. Funct. Anal. \textbf{255} (2008), no.~12, 3407--3430.

\bibitem{Simon}
L. Simon, \emph{Lectures on geometric measure theory},
Proc. Centre Math. Anal. Austral. Nat. Univ., vol.~3,
Australian National University, Canberra, 1983.

\end{thebibliography}
\end{document}